\documentclass[11pt,reqno]{amsart}
\usepackage[margin=1.03in]{geometry}
\usepackage[T1]{fontenc}
\usepackage{lmodern}
\usepackage{amsmath,amssymb,amsthm,mathrsfs,microtype}
\usepackage{booktabs,longtable,tabularx,array}
\usepackage{needspace}
\usepackage{tikz-cd}
\usetikzlibrary{arrows.meta}
\usepackage[colorlinks=true,linkcolor={blue!50!black},citecolor={green!35!black},urlcolor={blue!60!black},bookmarksnumbered=true,hypertexnames=false]{hyperref}
\newcommand{\Q}{\mathbf Q}
\newcommand{\C}{\mathbf C}
\newcommand{\A}{\mathbf A}
\newcommand{\Z}{\mathbf Z}
\newcommand{\Qp}{\mathbf Q_p}
\newcommand{\Zp}{\mathbf Z_p}
\newcommand{\F}{\mathbf F}
\newcommand{\OO}{\mathcal O}
\newcommand{\CL}{\mathscr L}
\newcommand{\Sel}{\operatorname{Sel}}
\DeclareFontFamily{U}{wncy}{}
\DeclareFontShape{U}{wncy}{m}{n}{<->wncyr10}{}
\DeclareSymbolFont{cyrletters}{U}{wncy}{m}{n}
\DeclareMathSymbol{\Sha}{\mathord}{cyrletters}{"58}
\newcommand{\ord}{\operatorname{ord}}
\newcommand{\rank}{\operatorname{rank}}
\newcommand{\corank}{\operatorname{corank}}
\newcommand{\loc}{\operatorname{loc}}
\newcommand{\Fitt}{\operatorname{Fitt}}
\newcommand{\Ann}{\operatorname{Ann}}
\newcommand{\Tr}{\operatorname{Tr}}
\newcommand{\Gal}{\operatorname{Gal}}
\newcommand{\GL}{\operatorname{GL}}
\newcommand{\Hom}{\operatorname{Hom}}

\newcommand{\eps}{\epsilon}
\newcommand{\Frob}{\operatorname{Frob}}
\newcommand{\T}{\mathbb T}
\newcommand{\adm}{\mathrm{adm}}

\newcommand{\Nm}{\operatorname{N}}
\newcommand{\Sv}{H^1_{\mathrm{rel},\mathrm{str}}}
\newcommand{\Svb}{H^1_{\mathrm{str},\mathrm{rel}}}
\newcommand{\Svad}{H^1_{\mathrm{rel},\mathrm{str},\adm}}

\newcolumntype{P}[1]{>{\raggedright\arraybackslash}p{#1}}
\newcolumntype{L}{>{\raggedright\arraybackslash}X}
\theoremstyle{plain}
\newtheorem{theorem}{Theorem}[section]
\newtheorem{mainthm}{Theorem}

\newtheorem{proposition}[theorem]{Proposition}
\newtheorem{lemma}[theorem]{Lemma}
\newtheorem{corollary}[theorem]{Corollary}

\newtheorem*{oathm}{Announced theorem}
\newtheorem*{oacor}{Corollary}
\theoremstyle{definition}
\newtheorem{definition}[theorem]{Definition}
\theoremstyle{remark}
\newtheorem{remark}[theorem]{Remark}
\numberwithin{equation}{section}
\allowdisplaybreaks[2]
\hypersetup{pdftitle={Notes on the p-converse to the Gross-Zagier and Kolyvagin theorem for odd p, as announced by OpenAI},
pdfauthor={Ashay Burungale and Ye Tian}}
\begin{document}
\title[Notes on the $p$-converse for odd $p$]
{Notes on the $p$-converse to the Gross--Zagier and Kolyvagin
theorem for odd $p$, as announced by OpenAI}
\author{Ashay Burungale}
\address{Department of Mathematics, The University of Texas at Austin, 2515 Speedway, Stop C1200, Austin, TX 78712, USA}
\email{ashayk@utexas.edu}
\author{Ye Tian}
\address{Academy of Mathematics and Systems Science, Morningside Center of Mathematics, Chinese Academy of Sciences, Beijing 100190, China}
\email{ytian@math.ac.cn}
\date{December 2026}
\begin{abstract}
OpenAI has announced a proof of the $p$-converse to the
theorem of Gross--Zagier and Kolyvagin: for every elliptic
curve $E/\Q$ and every prime $p$, if the $p^\infty$-Selmer
group of $E$ over $\Q$ has $\Zp$-corank $r\in\{0,1\}$,
then $E$ has analytic rank and Mordell--Weil rank $r$, and
its Tate--Shafarevich group is finite. The first general
converses in rank one are due to Skinner and to W.~Zhang,
at good ordinary primes; the announced theorem places no
condition on $p$.

These notes present the announced strategy for odd $p$. It
refines Skinner's approach through Heegner points and
congruences on unitary groups: the anticyclotomic tower is
replaced by a deformation along ring-class characters of
auxiliary prime conductor, which keeps the local conditions
at $p$ fixed. We place the strategy in the context of
earlier work, motivate its steps and simplify some of them.
We prove the Selmer upper bound and the vanishing of toric
periods for a torsion Heegner point at every reduction type.
We then deduce the converse for odd $p$ from the automorphic
lower bound and a period normalization quoted from the
announced proof. The auxiliary quadratic fields are chosen
by classical non-vanishing and a mixed moment of quadratic
twists proved here, sidestepping the announced proof of
Goldfeld's conjecture.
\end{abstract}
\maketitle
\tableofcontents

\section{Introduction}\label{s:introduction}

Let $E$ be an elliptic curve over $\Q$ of conductor $N$,
and let $L(E,s)$ be its Hasse--Weil $L$-function. The Birch and
Swinnerton-Dyer conjecture predicts
\[
\rank E(\Q)=\ord_{s=1}L(E,s),\qquad \#\Sha(E/\Q)<\infty,
\]
and a formula for the leading coefficient of
$L(E,s)$ at $s=1$ \cite{BSD}. Here $\Sha(E/\Q)$ is the
Tate--Shafarevich group. The order of vanishing
$\ord_{s=1}L(E,s)$ is the analytic rank of $E$. By the
theorems of Gross--Zagier \cite{GZ} and Kolyvagin
\cite{K}, together with modularity \cite{W95,TW,BCDT} and
non-vanishing theorems for quadratic twists
\cite{BFH,MM}, the conjecture holds in the following form
when the analytic rank is at most one:
\begin{equation}\label{eq:intro-GZK}
\ord_{s=1}L(E,s)=r\in\{0,1\}
\quad\Longrightarrow\quad
\rank E(\Q)=r,\qquad\#\Sha(E/\Q)<\infty.
\end{equation}

The converse problem asks for the reverse implication of
\eqref{eq:intro-GZK},
starting from arithmetic information. For a prime $p$,
let $\Sel_{p^\infty}(E/\Q)\subset H^1(\Q,E[p^\infty])$ be the
$p^\infty$-Selmer group, and put
\[
s_p(E)=\corank_{\Zp}\Sel_{p^\infty}(E/\Q).
\]
The Kummer exact sequence
\[
0\longrightarrow E(\Q)\otimes\Qp/\Zp
\longrightarrow\Sel_{p^\infty}(E/\Q)
\longrightarrow\Sha(E/\Q)[p^\infty]\longrightarrow0
\]
shows that $s_p(E)=\rank E(\Q)+\corank_{\Zp}\Sha(E/\Q)[p^\infty]$.
The $p$-converse to the theorem of Gross--Zagier and
Kolyvagin is the implication
\begin{equation}\label{eq:intro-pconverse}
s_p(E)=r\in\{0,1\}
\quad\Longrightarrow\quad \ord_{s=1}L(E,s)=r.
\end{equation}
In corank zero it asks for the non-vanishing of $L(E,1)$
from the finiteness of a Selmer group. In corank one the
difficulty is visible in the Kummer sequence: a Selmer
group of corank one need not come from a point of
infinite order, since a priori it could come from the
divisible part of $\Sha(E/\Q)[p^\infty]$. We therefore seek a point of infinite order.

Converse theorems are central to the study of the
conjecture in families. A typical elliptic curve over $\Q$
is expected to have rank zero or one. Bhargava and Shankar
determined the average sizes of Selmer groups of elliptic
curves over $\Q$ ordered by height \cite{BSh1,BSh2,BSh}; combined with
converse theorems, these averages show that positive
proportions of elliptic curves over $\Q$ have rank zero and
rank one \cite{BSh2,BSh,BS}. Bhargava, Skinner and Zhang proved
that more than $66\%$ of elliptic curves over $\Q$ have rank
zero or one, satisfy the Birch and Swinnerton-Dyer rank
conjecture and have finite Tate--Shafarevich group
\cite{BSZ}. If the Selmer averages were known for
infinitely many primes, the same argument would give these
conclusions for $100\%$ of elliptic curves
\cite[Section~4, Theorem~27]{BSZ}. In families, converses at
infinitely many large primes therefore suffice, under
conditions that hold for most curves, such as good ordinary reduction at
$p$. The first general $p$-converse theorems, in rank one,
were proved in this setting by Skinner \cite{Sk} and
W.~Zhang \cite{Z}.

For an individual curve the question is sharper. The
conjecture predicts $s_p(E)=\ord_{s=1}L(E,s)$ at every prime
$p$, whatever the reduction type, and the Selmer corank may
be known at only one prime: for the cube-sum curves
below it is computed at $p=3$, a prime of additive
reduction. Guided by the conjecture, the methods of Skinner
and Zhang, together with the Iwasawa theory of Heegner
points, have since been extended to wider classes of primes
(see Section~\ref{ss:intro-prior}), and for odd primes of
good reduction \eqref{eq:intro-pconverse} is now known
under mild hypotheses. At primes of additive reduction the
rank-one case has been out of reach in general, since these
methods require control of the local conditions at $p$
along a tower ramified at $p$.

OpenAI's paper \emph{The Selmer converse for elliptic
curves at every prime}, abbreviated OA1 \cite{OA1},
announces the following result.
\begin{oathm}
For every elliptic curve $E/\Q$, every prime $p$, and
$r\in\{0,1\}$,
\[
s_p(E)=r\quad\Longrightarrow\quad
\ord_{s=1}L(E,s)=\rank E(\Q)=r,\qquad \#\Sha(E/\Q)<\infty.
\]
\textup{(cf.~\cite[Theorem~1.1]{OA1})}
\end{oathm}
The theorem places no hypothesis on the reduction type of
$E$ at $p$, on the residual representation $E[p]$, or on
the localization of Selmer classes at $p$. The case $p=2$ is
treated by a different method in the companion paper OA2
\cite{OA2}. Among the consequences of the announced theorem
is Sylvester's conjecture.
\begin{oacor}[Sylvester's conjecture]
Every prime $\ell\equiv4,7,8\pmod9$ is a sum of two rational
cubes. \textup{(cf.~\cite[Corollary~10.1]{OA1})}
\end{oacor}
This was proved by Yin for $\ell\equiv4,7\pmod9$
\cite{Yin} and by the authors for $\ell\equiv8\pmod9$
\cite{BT}. These proofs construct the solutions
from Heegner points. The announced theorem provides another proof,
which is not explicit. The curve
$E_\ell:X^3+Y^3=\ell Z^3$, with origin $[1:-1:0]$, has
additive reduction at $3$, and it is classical that
$s_3(E_\ell)=1$. The origin is the only rational point
with $Z=0$, so a rational point of infinite order exhibits
$\ell$ as a sum of two rational cubes. A rank-one
$3$-converse for $E_\ell$ would therefore suffice, but at a
prime of additive reduction it was out of reach
\cite[Section~1.2.2]{BT}. The proof in \cite{BT} proceeds
instead through an auxiliary split prime and a division
before a vanishing trace, two ingredients that recur in
OA1 (see Section~\ref{ss:relation}).

For a fixed $E$, OA2 announces a proof of Goldfeld's
conjecture: half of the quadratic twists of $E$ have
analytic rank zero and half have analytic rank one, with
squarefree parameters $d$ ordered by $|d|$. It combines
Smith's determination of the distribution of $s_2(E^d)$
for every $E$ \cite[Theorem~1.1]{Smith}, which removes the
technical conditions of earlier distribution theorems
\cite{SmithI,SmithII}, with the
$2$-converse announced there. Rank equality and
finiteness of $\Sha(E^d/\Q)$ would consequently hold for a
density-one set of twists.

For odd $p$ the announced strategy refines Skinner's. As
there, the converse is reduced to the non-triviality of a
Heegner point over an imaginary quadratic field in which
$p$ splits, and this non-triviality is detected through
congruences on a unitary group of signature $(3,1)$.
Skinner deforms along the anticyclotomic $\Zp$-extension,
which is ramified at $p$, and starts from a Selmer class
with non-zero localization at $p$. The key idea of OA1 is
a \emph{tame deformation}, along ring-class characters of
growing $p$-power order whose conductors are auxiliary
primes. Deformations along such characters go back to
Wiles's proof of the Iwasawa main conjecture for totally
real fields \cite{Wi}. These characters are trivial at $p$,
so the local conditions at $p$ stay fixed at every
reduction type; and a choice of Frobenius elements at the
auxiliary primes excludes the lifts that zero localization
would otherwise allow.

\subsection{Main results}\label{ss:main-results}
We prove the arithmetic part of the announced strategy at
every reduction type, and deduce the converse from two
statements quoted from OA1: a normalization \eqref{hyp:N} of
toric periods, and the automorphic lower bound of
Theorem~\ref{thm:automorphic}.

\begin{mainthm}[Conditional odd-$p$ converse]\label{thm:main-converse}
Assume \eqref{hyp:N} and the automorphic lower bound of
Theorem~\ref{thm:automorphic}. For every elliptic curve
$E/\Q$ and every odd prime $p$,
\[
s_p(E)=r\in\{0,1\}\quad\Longrightarrow\quad
\ord_{s=1}L(E,s)=\rank E(\Q)=r,\qquad \#\Sha(E/\Q)<\infty.
\]
\textup{(see Theorem~\ref{thm:deduction})}
\end{mainthm}

The deduction rests on two auxiliary imaginary quadratic
fields with prescribed splitting, for which three quadratic
twists of $E$ have prescribed analytic ranks (see
Section~\ref{sss:intro-fields}). OA1 obtains them from
Goldfeld's conjecture, whose proof is announced in OA2.
Here the first field comes from classical non-vanishing
theorems for a single family of twists \cite{BFH,FH}, and
the second from simultaneous non-vanishing for the twists of
two forms by the same character, which follows from a mixed
moment.

\begin{mainthm}[Mixed moment]\label{thm:intro-mm}
Let $f,g$ be distinct primitive weight-two forms with trivial
nebentypus, and let $M=8P$, where $P$ is odd, squarefree and
divisible by every odd prime dividing their levels. Put
\[
\mathscr D_M^{\mathrm{sp}}=
\{d>0\text{ squarefree}:d\equiv7\pmod8,
       \ \chi_{-d}(q)=1\ (q\mid P)\}.
\]
Suppose the twists of $f$ and $g$ in this family have root
numbers $+1$ and $-1$, respectively. For every non-negative,
non-zero function $J\in C_c^\infty((1,2))$, one has
\[
\sum_{d\in\mathscr D_M^{\mathrm{sp}}}
L(\tfrac12,f\otimes\chi_{-d})L'(\tfrac12,g\otimes\chi_{-d})J(d/X)
=CX\log X+O_{f,g,M,J}\bigl(X(1+\log\log X)^3\bigr),
\qquad C>0.
\]
Here the $L$-functions are in unitary normalization.
\textup{(see Theorem~\ref{thm:mm-fixed-split})}
\end{mainthm}
In particular both factors are non-zero for arbitrarily
large $d$ in the family. Applied to the newforms of $E$ and
of its twist by the first field, this provides the second
field (see Proposition~\ref{prop:fields}).

Two further results proved here may be of independent
interest. The passage from Heegner points to toric periods
rests on an identity on the canonical section of the
ordinary locus of $X_0(N)$, which expresses the primitive of
the $p$-depleted newform of $E$ through the $p$-adic
logarithm of $E$, at every reduction type (see
Section~\ref{ss:intro-lower-arith} and
Proposition~\ref{prop:primitive}); for $p\nmid N$ it goes
back to Bertolini--Darmon--Prasanna
\cite[Proposition~3.24]{BDP}. And when $E$ has non-split
multiplicative reduction at an odd prime $\ell\ne p$, a
single imaginary quadratic field would suffice: the converse
then reduces to an analogue over that field of the
automorphic lower bound, which remains open (see
Corollary~\ref{cor:nonsplit}).

\subsection{Earlier converses}\label{ss:intro-prior}
The first converse theorems came from Iwasawa theory,
by specializing a main conjecture at the trivial
character. Rubin's proof of the main conjecture for
imaginary quadratic fields yields a rank-zero converse for
CM curves at primes not dividing the number of units in
the CM field \cite[\S11]{Ru}; \cite{BT0} removes this
restriction. At good ordinary primes, the
divisibility in the cyclotomic main conjecture proved by
Skinner--Urban leads to the rank-zero converse under their
hypotheses; Kato's Euler system provides the opposite
divisibility \cite{Ka,SU}. Finiteness of the Selmer group
makes the characteristic power series non-zero at the
trivial character, and the divisibility then implies
$L(E,1)\ne0$.

Skinner's rank-one converse \cite[Theorem~B]{Sk} works over
an imaginary quadratic field $K$ in which $p$ splits, and
assumes that the Selmer group of $E$ over $K$, of corank
one, has non-zero localization at $v$. The Greenberg
Selmer group then vanishes by duality, so the
characteristic ideal of the corresponding anticyclotomic
Iwasawa module is non-zero at the trivial character. Wan's
divisibility in the anticyclotomic main conjecture,
obtained from congruences between Klingen Eisenstein series
and cusp forms on $\mathrm{GU}(3,1)$ \cite{W} (see also
\cite{CLW,CLWa}), then makes
the anticyclotomic $p$-adic $L$-function $\CL_p(E/K)$ non-zero
there. The $p$-adic Waldspurger formula of
Bertolini--Darmon--Prasanna \cite{BDP,LZZ},
\[
\CL_p(E/K)(\mathbf1)=C_{E,K,p}\,\log_v(y)^2,
\qquad C_{E,K,p}\ne0,
\]
then shows that the Heegner point $y$ has non-zero
$p$-adic logarithm, hence infinite order.
Section~\ref{s:prior} recalls the precise form of this
approach and its ordinary and residual hypotheses.

W.~Zhang's rank-one converse rests instead on Kolyvagin's
conjecture, the non-vanishing of the system of
Kolyvagin's derived Heegner classes, which Zhang proved by
level raising under ordinary and residual ramification
hypotheses. The relation of this system to Selmer coranks
then shows that the Heegner point has infinite order in
corank one, with no localization hypothesis
\cite[Theorem~1.3]{Z}, and leads to the $p$-converse over
$\Q$ under these hypotheses \cite[Theorem~1.4(i)]{Z}. The
two approaches, through main conjectures and through
Kolyvagin systems, underlie most later converses.

The Iwasawa theory of Heegner points offers another
treatment of zero localization. A non-zero class in an
Iwasawa module can specialize to zero at the trivial
character, and what controls specialization is an index.
Perrin-Riou's Heegner point main conjecture relates the
index of the norm-compatible Heegner class to the torsion
of the dual Selmer module \cite{PR}. Howard proved one
divisibility \cite{Ho}; the opposite divisibility, proved
under their respective hypotheses in \cite{WHeeg,BCK},
leads to the converse by descent. Related developments yield
converses for CM curves \cite{BT1,BCST}, at supersingular
primes by Castella--Wan \cite{CW} (see also \cite{BBL}), at
Eisenstein primes by Castella--Grossi--Lee--Skinner
\cite{CGLS}, and at multiplicative primes
\cite{SZ,Ven,CasMult}; see
\cite[Sections~3--4]{BST} and \cite{BCS,BCGS,Zeta,Swe}.

\subsection{Strategy of the proof}\label{ss:strategy}
We now describe the steps in more detail, with references
to the sections where they are treated.

\subsubsection{Heegner points and Greenberg Selmer groups}
\label{ss:intro-heegner}
Fix an odd prime $p$ and suppose that $r=s_p(E)\in\{0,1\}$.
Let $T=T_pE$ be the $p$-adic Tate module, put
$V=T\otimes_{\Zp}\Qp$, and write $\rho$ for the Galois
action on $T$ and $V$. Choose a negative fundamental
discriminant $D$ such that every prime dividing $2Np$
splits in $K=\Q(\sqrt D)$ and the quadratic twist $E^D$ has
analytic rank $1-r$. Such fields
exist by non-vanishing theorems for quadratic twists
\cite{BFH,FH}; the field used below is chosen together with
a second field $K'$ (see Section~\ref{sss:intro-fields}).
The Bloch--Kato Selmer group $H_f^1(K,V)$, defined by the
Kummer local conditions, decomposes under complex
conjugation as
\[
H_f^1(K,V)\simeq H_f^1(\Q,V)\oplus H_f^1(\Q,V\otimes\chi_D),
\]
where $\chi_D$ is the quadratic character of $K/\Q$. The
two summands have dimensions $r$ and $1-r$, by the
hypothesis and Gross--Zagier--Kolyvagin, respectively. Thus
$H_f^1(K,V)$ is one-dimensional.

Since every prime dividing $N$ splits in $K$, there is an
ideal $\mathfrak n$ of $\OO_K$ with
$\OO_K/\mathfrak n\simeq\Z/N\Z$, hence CM
points $x_f\in X_0(N)(K[f])$ of each conductor $f$ prime to
$N$, where $K[f]$ is the ring-class field of $K$ of
conductor $f$, the abelian extension of $K$ with
$\Gal(K[f]/K)\simeq\operatorname{Pic}(\Z+f\OO_K)$.
For a modular parametrization $\varphi:X_0(N)\to E$
normalized by $\varphi(\infty)=0$, put
\[
y_f=\varphi(x_f)\in E(K[f]),\qquad
y=\Tr_{K[1]/K}\,y_1\in E(K).
\]
If $y$ has infinite order, the Gross--Zagier formula
\cite[Theorem~I.6.3]{GZ} implies $\ord_{s=1}L(E/K,s)=1$. Since
$L(E/K,s)=L(E,s)L(E^D,s)$ and $L(E^D,s)$ vanishes to
order $1-r$, the analytic rank of $E$ is $r$, and
Kolyvagin's theorem \cite{K} yields $\rank E(\Q)=r$ and the
finiteness of $\Sha(E/\Q)$. It therefore suffices to prove
that $y$ has infinite order.

\begin{definition}\label{def:intro-modified}
Write $p=v\bar v$ in $K$, and let $S$ be a finite set of
places, stable under complex conjugation, containing those
above $Np\infty$. Write
$G_K=\Gal(\overline K/K)$ and let $G_{K,S}$ be its quotient
corresponding to the maximal extension of $K$ unramified
outside $S$. The \emph{Greenberg Selmer groups} are
\begin{equation}\label{eq:intro-modified}
\begin{aligned}
\Sv(K,V)&=\ker\bigl(H^1(G_{K,S},V)\to H^1(K_{\bar v},V)\bigr),\\
\Svb(K,V)&=\ker\bigl(H^1(G_{K,S},V)\to H^1(K_v,V)\bigr).
\end{aligned}
\end{equation}
\end{definition}
They are relaxed at one prime above $p$ and strict at the
other, and are the Selmer groups detected by
anticyclotomic $p$-adic $L$-functions. Complex conjugation
$c$ exchanges them. Their size depends on the localization
of $H_f^1(K,V)$. Write $H_f^1(K,V)=\Qp a$. If
$\loc_v(a)\ne0$, Poitou--Tate duality implies $\Sv(K,V)=0$.
If $\loc_v(a)=0$, then $r=1$, since for $r=0$ the class $a$
is the Kummer class of a point of infinite order on $E^D$,
whose localization is non-zero. The class $a$ then comes
from $E/\Q$, and there is a class $h$ with
$\loc_v(h)\ne0$ such that
\begin{equation}\label{eq:intro-zero-loc}
\Sv(K,V)=\Qp a\oplus\Qp h,\qquad \Svb(K,V)=\Qp a\oplus\Qp h^c
\end{equation}
(see Proposition~\ref{prop:base-groups}). In the first case,
under the hypotheses of \cite[Theorem~B]{Sk}, anticyclotomic
Iwasawa theory shows that $y$ has infinite order (see
Section~\ref{ss:intro-prior}). In the second case $E(K)$ has
rank zero, since a point of infinite order would have
non-zero localization, and $y$ is torsion. The proof shows
that this case does not occur, and the information comes
from how the two classes of $\Sv(K,V)$ behave in a
deformation.

\subsubsection{The tame deformation and the upper bound}
\label{ss:ideas}
The tame deformation, the main idea of OA1, is based on
ring-class characters ramified only at auxiliary primes, in
the spirit of Wiles's horizontal method \cite{Wi}.
Following OA1, Chebotarev's theorem produces rational
primes $q_i$ split in $K$, cyclic quotients $\Delta_{q_i}$ of order
$p^{n_i}$ of the ring-class groups $\Gal(K[q_i]/K)$,
with $n_i\to\infty$, and the corresponding characters
\[
\tau_{q_i}\colon G_K\longrightarrow\Delta_{q_i}\simeq\Z/p^{n_i}\Z,
\]
which are anticyclotomic, ramified only at $q_i$, and
trivial on the decomposition groups at the primes in $S$
(see Proposition~\ref{prop:primes}). Since these characters are
trivial at $p$, twisting by them does not change the local
conditions at $p$, whatever the reduction type of $E$
there.

To measure orders of vanishing at the trivial character,
the character variable is expanded at finite precision.
For a fixed integer $b\ge1$ and a constant $c_b$
depending only on $b$,
\[
(1+t)^{p^{n_i}}=1\quad\text{in}\quad(\OO/p^{n_i-c_b})[t]/(t^b),
\]
where $\OO$ is the ring of integers of a finite extension
$k/\Qp$. Hence $g\mapsto(1+t)^{\pm\tau_{q_i}(g)}$ is a character
of $G_K$ with values in this truncated ring, and
$\rho(g)(1+t)^{\pm\tau_{q_i}(g)}$ is a deformation of $V$ at
precision $p^{n_i-c_b}$. Passing to a limit over $i$ with
uniformly bounded cochains (see Section~\ref{ss:finite-precision})
leads to cohomology over
\[
R_b=k[t]/(t^b).
\]
This ring plays the role of an anticyclotomic Iwasawa
algebra truncated at order $b$ at the trivial character,
but its characters are ramified only away from $p$.
We write $\psi=(1+t)^\tau$ for the limiting coefficient
action\footnote{It is defined on sequences of Galois
elements, one in each $G_{K,Sq_i}$, and is not a continuous
character of $G_K$.}.
The deformed
Greenberg Selmer group is
\begin{equation}\label{eq:intro-deformed}
S_b^\pm=\Sv(K,M_b^\pm),\qquad
M_b^\pm=(V\otimes_{\Qp}k)\otimes_kR_b(\psi^{\pm1}),
\end{equation}
in the cohomology with uniformly bounded cochains of
Section~\ref{ss:finite-precision}, called admissible there.
The local conditions and finite-precision construction are given
in Definitions~\ref{def:admissible} and~\ref{def:deformed-selmer}.
At $b=1$ this is $\Sv(K,V\otimes k)$; length over $R_b$ means
$k$-dimension.

In the non-zero-localization case $S_1^\pm=0$, and division
by $t$ shows $S_b^\pm=0$ for every $b$. In the
zero-localization case the dimension of $S_1^\pm$ does not
bound the length of the deformation (see
Section~\ref{ss:zero-localization}): a class of $S_1^\pm$
may extend to classes of $S_b^\pm$ for larger $b$, and each
such extension adds to the length. Reduction modulo $t$
maps $S_2^\pm$ to $S_1^\pm$, and a class of $S_1^\pm$
\emph{lifts to $b=2$} if it lies in the image, that is, if
it extends to first order in the character variable. One
must show that no non-zero class of $S_1^\pm$ lifts in this
sense. At $b=2$, writing a cochain as $x+tx'$, the cocycle relation is
\begin{equation}\label{eq:intro-cocycle}
\partial x'=\mp\tau_{q_i}\cup x,\qquad
(\tau_{q_i}\cup x)(g,g')=\tau_{q_i}(g)\rho(g)x(g').
\end{equation}
Thus $x$ lifts only if the cup product $\tau_{q_i}\cup x$ is
a coboundary, with a primitive $x'$ satisfying the local
conditions of $S_2^\pm$. Pairing \eqref{eq:intro-cocycle} with a class of the opposite
Greenberg Selmer group $\Svb(K,V)$ and applying global
reciprocity shows that a liftable class lies in the
kernel of a pairing
\[
H_\gamma\colon\Sv(K,V)\times\Svb(K,V)\longrightarrow\Qp,
\]
an evaluation of a cup-product primitive at the limiting
Frobenius element\footnote{The
primes $q_i$ are chosen so that their Frobenius elements
converge, on all fixed Galois data unramified outside $S$,
to an element $\gamma$ with $\eps(\gamma)=1$ and
$\det(\rho(\gamma)-1)\ne0$ (see
Proposition~\ref{prop:primes}).} $\gamma$ of the primes $q_i$. In the
bases $(a,h)$ and $(a,h^c)$ of \eqref{eq:intro-zero-loc}
its matrix is
\begin{equation}\label{eq:intro-pairing}
\begin{pmatrix}0&\kappa\\-\kappa&0\end{pmatrix},
\end{equation}
and $\gamma$ can be chosen so that $\kappa\ne0$. For this
choice of Frobenius elements at the auxiliary primes the
pairing is non-degenerate, so no non-zero class of
$\Sv(K,V)$ lifts to $b=2$. Along the anticyclotomic tower
the analogous obstruction is a derived height pairing,
whose non-degeneracy does not follow from corank one (see
Section~\ref{ss:zero-localization}); in the tame
deformation it is obtained by a choice of Frobenius
elements. Repeated division by $t$ then
shows that the coefficient inclusion $t^{b-1}\colon R_1\to
R_b$ induces an isomorphism
\begin{equation}\label{eq:intro-upper}
S_1^\pm\xrightarrow{\ \sim\ }S_b^\pm,\qquad \dim_kS_b^\pm=2
\qquad\text{for every }b
\end{equation}
(see Proposition~\ref{prop:upper}; cf.~\cite[Proposition~3.7]{OA1}).
The two classes survive at every truncation, but only in
the last coefficient.

\subsubsection{Heegner points of conductor \texorpdfstring{$q_i$}{qi} and the toric period}
\label{ss:intro-lower-arith}
For the lower bound, the Heegner points of conductor $q_i$
are weighted by the tame character. Let
$\mathcal G_{q_i}=\Gal(K[q_i]/K)$. With compatible choices of
CM points, the norm relation in $E(K)\otimes\Q$
\begin{equation}\label{eq:intro-norm}
\Tr_{K[q_i]/K}\,y_{q_i}=(a_{q_i}-2)\,y,\qquad
a_q=q+1-\#E(\F_q),
\end{equation}
connects these points to $y$, and the weighted
logarithms
\begin{equation}\label{eq:intro-weighted}
\CL_{q_i}^\pm(E/K)(t)=\sum_{g\in\mathcal G_{q_i}}(1+t)^{\mp u_{q_i}(g)}
\log_{E,p}\bigl(y_{q_i}^{\,g}\bigr)
\end{equation}
are their images under the $p$-adic logarithm. Here
$u_{q_i}(g)$ is the integer representative of $\tau_{q_i}(g)$
used in Definition~\ref{def:weighted}. Vanishing to an
order in $t$ means that the retained coefficients tend
to zero along the chosen primes. By
\eqref{eq:intro-norm}, the value of $\CL_{q_i}^\pm(E/K)$ at
$t=0$ is $(a_{q_i}-2)\log_{E,p}(y)$: specialization at the
trivial character is the trace.
Suppose that $y$ is torsion. Then $\CL_{q_i}^\pm(E/K)(0)=0$
for every $i$, and once a fixed torsion contribution is
removed, the weighted Kummer classes vanish at $t=0$ and
are divisible by $t$.

When the localization is zero, two further orders of
vanishing follow, for different reasons. The class
divided by $t$ specializes at $t=0$ into
$H_f^1(K,V)\otimes k=k\,a$, which is fixed by complex
conjugation. On the
other hand, conjugation acts on the weighted classes
through inversion of the character, and
\[
(1+t)^{-1}-1=-t+O(t^2),
\]
so the same specialization is anti-invariant. It is
therefore zero, and the class is divisible by $t^2$.
The next specialization again lies in $k\,a$. It need not
vanish, but its localization at $v$ does, because $a$
itself has zero localization at $v$. The weighted classes
are thus divisible by $t^2$ globally and by $t^3$ after
localization at $v$, and in either case
(see Proposition~\ref{prop:heegner})
\begin{equation}\label{eq:intro-bstar}
\CL_{q_i}^\pm(E/K)(t)\longrightarrow0\pmod{t^{b_*}},
\qquad
b_*=\begin{cases}1,&\loc_v(H_f^1(K,V))\ne0,\\ 3,&\loc_v(H_f^1(K,V))=0.\end{cases}
\end{equation}

Let $f=\sum a_nu^n$ be the newform of $E$, in the cusp
parameter $u$ at $\infty$, and $f^{[p]}=\sum_{p\nmid n}a_nu^n$
its $p$-depletion. The lower bound is formulated with toric
periods $P_{0,q_i}(m)$: integrals over the CM torus of
$f^{[p]}$, raised to weight $2m$ by the Maass--Shimura
operator, against the tame character twisted by a fixed
algebraic character (see Definition~\ref{def:toric-periods}).
As $m$ tends to zero $p$-adically, their CM values tend to
those of the primitive
$F_0=\theta^{-1}f^{[p]}=\sum_{p\nmid n}(a_n/n)u^n$, where
$\theta=u\,d/du$. The following identity expresses these
values through logarithms of Heegner points. Write $N=N'p^a$ with $p\nmid N'$, let $X^{\rm can}$
be the canonical section of the ordinary locus of $X_0(N)$,
let $\mathsf V$ be the quotient by the canonical subgroup of
order $p$, and put $\varphi^*\omega_E=c_\varphi\omega_f$.
Then
\begin{equation}\label{eq:intro-primitive}
F_0=c_\varphi^{-1}\sum_re_rp^{-r}
(\log_{E,p}\circ\varphi)\circ\mathsf V^r
\qquad\text{on }X^{\rm can},
\end{equation}
where $\sum_re_rX^r$ is $1-a_pX+pX^2$, $1-a_pX$ or $1$
according as $a=0$, $a=1$ or $a\ge2$ (see
Proposition~\ref{prop:primitive}). The proof is based on
analyticity of $\log_{E,p}\circ\varphi$ on whole residue
discs, the Hecke relation at $p$ and $UF_0=0$. Grouping the
CM points into local norms makes the comparison uniform in
$i$. Together with the normalization \eqref{hyp:N},
\eqref{eq:intro-bstar} then leads to the vanishing of
$P_{0,q_i}$ to order $b_*$, uniformly in $i$ (see
Proposition~\ref{prop:period-log}).

\subsubsection{The automorphic lower bound}\label{sss:intro-lower}
The lower bound comes from congruences between a theta lift
and cusp forms. The toric period $P_{0,q_i}$ controls all
boundary constant terms of the theta lift, while an
index-one Fourier--Jacobi coefficient has valuation bounded
above. When the period is close to zero, the normalized lift is
congruent to a cusp form to high precision, and
the index-one coefficient keeps this congruence
non-trivial. Lifting to
characteristic-zero cusp forms and passing to their Galois
representations produces Selmer classes. Congruences of
this kind go back to Ribet and underlie the Eisenstein
congruence method \cite{Ri,SU,W}; here they hold over the
Artin rings $R_b$.

The construction is made over the real quadratic field
$F=\Q(\sqrt{DD'})$, with $L=KK'$ for a second imaginary
quadratic field $K'=\Q(\sqrt{D'})$. The quaternion algebra
ramified exactly at the two real places of $F$ carries
the base change of $E$. The associated form on a definite unitary group has a theta lift to a
group of signature $(3,1)$ at both real places. The standard parameter
has one elliptic constituent and two character constituents (see Proposition~\ref{prop:theta-parameter}).

The theta lift $\Theta$ is not cuspidal in general, and
two of its Fourier coefficients are compared. Its constant
term along the parabolic subgroup stabilizing an isotropic
line, the boundary of $\Theta$, is a binary theta lift, a
multiple $S_{q_i}(m)$ of a fixed vector. The Rallis inner product formula, the
factorization of $L(\tfrac12,\pi_{E,L}\otimes\eta)$ over
$L/K$ and Waldspurger's formula give, up to local factors
controlled uniformly in $i$ and $m$,
\begin{equation}\label{eq:intro-square}
S_{q_i}(m)^2\ \doteq\ P_{0,q_i}(m)^2\,P_{1,q_i}(m)^2,
\end{equation}
where $P_{1,q_i}$ is the toric period of the twist $E^{D'}$,
which stays bounded.
Vanishing of $P_{0,q_i}$ to order $b_*$ then makes the
whole boundary vanish to order $b_*$. On the other hand,
after averaging over a fixed finite set of translates, the
Fourier--Jacobi coefficient of index one becomes the product
of a fixed non-zero torus period of $\phi$ and two unary
theta periods of Hecke characters of $L$. The two unary
characters have prescribed product, so auxiliary twists
are applied to them in inverse pairs. The
non-vanishing theorem of Burungale--He--Tian--Ye
\cite{BHTY} excludes only finitely many twists in a
suitable tower, so one inverse pair makes both unary
periods non-zero at classical weights. They depend on two degrees $j_1,j_2$
with $j_1+j_2+1=m$, and vary $p$-adic analytically with
them. Choosing $j_1\to s_0$ and $j_2\to-1-s_0$
$p$-adically, for a point $s_0$ at which the limiting
periods are non-zero, produces weights $m\to0$ at which the
unary periods have valuation bounded above. Since
$P_{0,q_i}$ vanishes to order $b_*$ on a whole $p$-adic
neighborhood of weight zero, these weights can be taken
where the boundary is close to zero, that is, divisible by
$t^{b_*}$ up to a precision that tends to infinity with $i$
(see Section~\ref{ss:bhty}). After normalization the lift
is congruent to cusp forms over $R_{b_*}$, and their Galois
representations lead to extensions with the Greenberg local
conditions. These extensions form a module with vanishing
zeroth Fitting ideal, whose $R_{b_*}$-dual injects into the
deformed Greenberg Selmer group over $L$; restriction
identifies the latter with $S_{b_*}^\pm$ (see below). A
module over $R_b$ with vanishing Fitting ideal has length at
least $b$, which leads to
\begin{equation}\label{eq:intro-lower}
\dim_kS_{b_*}^\pm\ge b_*\qquad\text{for at least one sign}
\end{equation}
(see Theorem~\ref{thm:automorphic}).

For this lower bound, the index-one coefficient need not
be a $p$-adic unit: its valuation is to stay bounded above
while the boundary precision tends to infinity.
Characteristic-zero non-vanishing of Hecke $L$-values
supplies a non-zero limiting period, and OA1 obtains the
bound at the same weights and in the same lattice from
analytic variation and uniform estimates, which we quote
(see Proposition~\ref{prop:theta-output} and
Section~\ref{ss:relation}).

Working over $F$ requires the second field $K'$. Over $L$
the Bloch--Kato Selmer group acquires the summand
$H_f^1(K,V\otimes\chi_{D'})$, where $\chi_{D'}$ is the
quadratic character of $K'/\Q$. It is one-dimensional and
generated by the Kummer class of a point of infinite order
on the rank-one member of the pair $E^{D'},E^{DD'}$, so its
localization at $v$ is non-zero (see
Section~\ref{ss:auxiliary-fields}), and restriction
identifies $S_b^\pm$ with its analogue $H_b^\pm$ over $L$
(see Section~\ref{ss:finite-precision}). The upper bound
\eqref{eq:intro-upper} computed over $K$ applies
to the module in which the construction over $L$ produces
classes. Section~\ref{sss:intro-fields} explains how the
two fields are chosen.

\subsubsection{The auxiliary quadratic fields}\label{sss:intro-fields}
The construction thus involves two imaginary quadratic fields
$K=\Q(\sqrt D)$ and $K'=\Q(\sqrt{D'})$, with quadratic twists
$E^D$ and $E^{D'}$ of analytic rank $1-r$ and $E^{DD'}$ of
analytic rank $r$, and with prescribed splitting at the
primes dividing $2Np$ (see Proposition~\ref{prop:fields}). OA1 obtains them from
Goldfeld's conjecture on the analytic ranks of quadratic
twists, whose proof is announced in OA2. For $K'$,
non-vanishing theorems for a single family of twists
suffice \cite{BFH,FH}. Once $K'$ is fixed, the choice of
$K$ requires a single discriminant at which the twists of two different
forms, those of $E$ and $E^{D'}$, have a non-zero central
value and a non-zero central derivative. Theorem~\ref{thm:intro-mm}, proved in
Section~\ref{s:completed-mixed-moment} following Li, Zhou and
Huang \cite{LiTwists,ZhouTwists,HuangMix}, supplies simultaneous
non-vanishing in this family. Proposition~\ref{prop:fields}
then constructs $K,K'$ without Goldfeld's conjecture.

\subsubsection{The comparison of the two bounds}
\label{sss:intro-comparison}
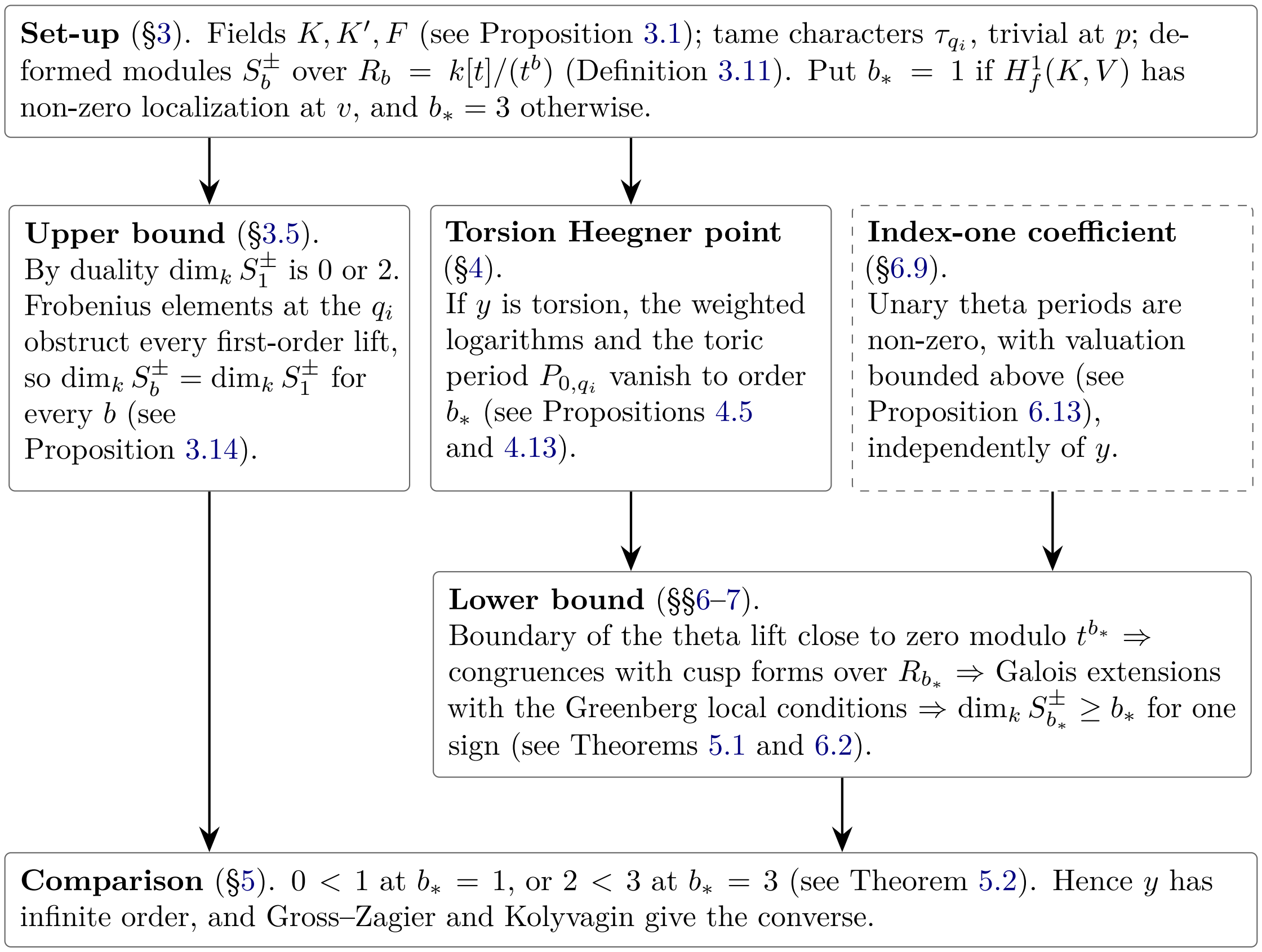
\begin{figure}[htbp]
\centering
\begin{tikzpicture}[
 box/.style={draw=black!60,rounded corners=2pt,align=left,
             text width=4.35cm,inner sep=5pt,font=\small,
             anchor=north},
 wide/.style={box,text width=14.35cm},
 rowbox/.style={draw=black!60,rounded corners=2pt,inner sep=5pt,
             font=\small,anchor=north},
 arr/.style={-{Stealth[length=3mm,width=2.4mm]},line width=.8pt}]
\node[wide] (setup) at (0,0) {\textbf{Set-up} (\S\ref{s:tame}).\enspace
Fields $K,K',F$ (see Proposition~\ref{prop:fields}); tame characters
$\tau_{q_i}$, trivial at $p$; deformed modules $S_b^\pm$ over
$R_b=k[t]/(t^b)$ (Definition~\ref{def:deformed-selmer}). Put
$b_*=1$ if $H_f^1(K,V)$ has non-zero localization at $v$, and
$b_*=3$ otherwise.};
\node[rowbox] (upper) at (-4.95,-2.35) {\begin{minipage}[t][3.0cm][t]{4.35cm}\raggedright\hyphenpenalty=10000
\textbf{Upper bound} (\S\ref{ss:obstruction}).\\
By duality $\dim_kS_1^\pm$ is $0$ or~$2$. Frobenius elements at
the $q_i$ obstruct every first-order lift, so
$\dim_kS_b^\pm=\dim_kS_1^\pm$ for every $b$
(see Proposition~\ref{prop:upper}).\end{minipage}};
\node[rowbox] (heeg) at (0,-2.35) {\begin{minipage}[t][3.0cm][t]{4.35cm}\raggedright\hyphenpenalty=10000
\textbf{Torsion Heegner point} (\S\ref{s:heegner}).\\
If $y$ is torsion, the weighted logarithms and the toric period
$P_{0,q_i}$ vanish to order $b_*$ (see Propositions~\ref{prop:heegner}
and~\ref{prop:period-log}).\end{minipage}};
\node[rowbox,dashed] (unary) at (4.95,-2.35) {\begin{minipage}[t][3.0cm][t]{4.35cm}\raggedright\hyphenpenalty=10000
\textbf{Index-one coefficient} (\S\ref{ss:bhty}).\\
Unary theta periods are non-zero, with valuation bounded above
(see Proposition~\ref{prop:theta-output}), independently of~$y$.\end{minipage}};
\node[box,text width=9.25cm,align=flush left] (lower) at (2.48,-6.65) {\textbf{Lower bound} (\S\S\ref{s:automorphic}--\ref{s:galois-ext}).\\
Boundary of the theta lift close to zero modulo $t^{b_*}$
$\Rightarrow$ congruences with cusp forms over $R_{b_*}$
$\Rightarrow$ Galois extensions with the Greenberg local
conditions $\Rightarrow$ $\dim_kS_{b_*}^\pm\ge b_*$ for one sign
(see Theorems~\ref{thm:automorphic} and~\ref{thm:length}).};
\node[wide] (concl) at (0,-9.95) {\textbf{Comparison} (\S\ref{s:deduction}).\enspace
$0<1$ at $b_*=1$, or $2<3$ at $b_*=3$ (see Theorem~\ref{thm:deduction}).
Hence $y$ has infinite order, and Gross--Zagier and Kolyvagin
give the converse.};
\draw[arr] (setup.south -| upper.north)--(upper.north);
\draw[arr] (setup.south -| heeg.north)--(heeg.north);
\draw[arr] (heeg.south)--(heeg.south |- lower.north);
\draw[arr] (unary.south)--(unary.south |- lower.north);
\draw[arr] (upper.south)--(upper.south |- concl.north);
\draw[arr] (lower.south)--(lower.south |- concl.north);
\end{tikzpicture}
\caption{Structure of the proof for one system of tame
characters, with the sections where each step is treated. The
upper bound holds for both signs and the lower bound for at
least one; the dashed step does not use the torsion of $y$.
Section~\ref{s:over-K} discusses a variant without base change
to $F$.}
\label{fig:odd-proof-flow}
\end{figure}

Suppose that $y$ is torsion. Then the toric period
vanishes to order $b_*$, and \eqref{eq:intro-lower} yields
$\dim_kS_{b_*}^\pm\ge b_*$ for one sign. The upper bound
holds for both signs: $S_b^\pm=0$ when the localization is
non-zero, and $\dim_kS_b^\pm=2$ by \eqref{eq:intro-upper}
when it is zero. Together they would give $0\ge1$ or
$2\ge3$ (see Theorem~\ref{thm:deduction} and
Figure~\ref{fig:odd-proof-flow}). Hence $y$ has infinite
order, and Gross--Zagier and Kolyvagin give the converse.
In particular the zero-localization case, in which $E(K)$
has rank zero and $y$ is torsion, does not occur. In the
non-zero-localization case only the constant term is needed,
as in Skinner's criterion; the vanishing to order three
treats the additional zero-localization case.

\subsection{Relation to Skinner's approach and to OA1}\label{ss:relation}
The strategy is closest to Skinner's \cite{Sk}. As there,
the converse is reduced to the non-triviality of a Heegner
point over an imaginary quadratic field in which $p$
splits; the Selmer groups that carry the information are
Greenberg Selmer groups, relaxed at one prime above $p$ and
strict at the other; and the information is extracted from
congruences on a unitary group of signature $(3,1)$, which
in Skinner's work enter through Wan's divisibility
\cite{W}. Two features of Skinner's approach limit its
applicability. The Selmer group of $E$ over $K$ is assumed
to have non-zero localization at $v$, so that the Greenberg
Selmer group vanishes. The deformation runs along the
anticyclotomic $\Zp$-extension, which is ramified at $p$,
so the local conditions at $p$ are to be followed up the
tower; the required local control is unavailable in general
at additive primes (see Sections~\ref{ss:zero-localization}
and~\ref{ss:additive}). The tame deformation and the choice
of Frobenius elements remove both restrictions, and the
congruences on the unitary group are carried out along the
tame deformation, over the Artin rings $R_b$ (see
Section~\ref{sss:intro-lower}). These congruences come from
a theta lift in place of Klingen Eisenstein series (see
Section~\ref{ss:why-theta}).

The tame deformation goes back to Wiles's horizontal
Iwasawa theory \cite{Wi}. In his proof of the main
conjecture for totally real fields, the classes obtained
from congruences lose the required local conditions at $p$
at the trivial zeros, and Wiles recovers them by twisting
by characters of increasing $p$-power order and passing to
a limit. The zero-localization case is a counterpart of his
trivial zeros: in both, a degeneracy of the local
conditions at $p$ defeats the direct argument. The limit
over the auxiliary primes $q_i$ is taken in the same spirit
(see Section~\ref{ss:finite-precision}).

The authors' proof of Sylvester's conjecture \cite{BT} has a
structural parallel. It chooses an auxiliary split prime by
Chebotarev and divides a CM orbit by $1-\omega$ before its
vanishing trace is taken; the non-zero division boundary,
detected by Frobenius, recovers information lost in the
trace. Here the augmentation parameter is $t$, and the
successive divided classes are compared with the tame Selmer
upper bound. For an informal account see \cite{Blog}.

References to OA1 are to the edition identified in the
bibliography. The selection of auxiliary primes
\cite[Proposition~3.2]{OA1} and the local reciprocity
calculation \cite[(3.10)--(3.12)]{OA1} are proved in
Section~\ref{s:tame} (see Proposition~\ref{prop:primes} and
Lemma~\ref{lem:lift-kernel}), so that the upper bound rests
on no result of OA1; it is stated as an equality of
dimensions (see Proposition~\ref{prop:upper}), where
\cite[Proposition~3.7]{OA1} has the bound $\le2$. Since the
tame characters are trivial at $p$, the coefficients of the
weighted logarithms are logarithms of points of $E(\Qp)$
(see Proposition~\ref{prop:heegner}), and the bound for the
local degrees of ring-class fields in \cite[Lemma~3.8]{OA1}
is not needed. The period--logarithm comparison of
\cite[\S5.3]{OA1} is replaced by the identity
\eqref{eq:intro-primitive}, whose proof is based on
the operator $U$ on the canonical section in place of rigid
analytic continuation.

Two statements are quoted from OA1: the normalization
\eqref{hyp:N} of the toric periods \cite[\S\S4.4
and~5.2]{OA1}, and the automorphic lower bound
\cite[\S\S5--9]{OA1} (see Theorem~\ref{thm:automorphic}), in
which the torsion of $y$ enters only through the period
estimate \cite[(5.3)]{OA1}. Theorem~\ref{thm:main-converse}
is thus conditional on these two statements.
Sections~\ref{s:automorphic}
and~\ref{s:galois-ext} describe the proof of the lower
bound, and Appendix~\ref{app:source-map} lists the results
of OA1 on which it rests. We have not independently verified
OA1's derivation of the upper bound for the valuation of the
index-one coefficient from characteristic-zero non-vanishing
(see Section~\ref{ss:bhty}).

\subsection{Outlook}\label{ss:intro-over-K}
Corollary~\ref{cor:nonsplit} isolates a case in which one
imaginary quadratic field would suffice. A definite unitary
group over $\Q$ requires a discrete-series place non-split
in $K$, compatible with $w(E/K)=-1$; Proposition~\ref{prop:Q}
provides the exact criterion~\eqref{eq:Q}. The transfer and the
simultaneous local theta data needed for the lower bound
over $K$ remain open (see Section~\ref{ss:automorphic-K}).

OA2 treats $p=2$ by a different method. Whether the tame
method extends to that prime is open: neither the
construction of auxiliary primes nor the uniform automorphic
estimates are available at $2$, and the half-integral-weight
theta moments would require new estimates.

\subsection{Organization}
Section~\ref{s:prior} recalls earlier converses and the
ordinary comparison. Sections~\ref{s:tame}--\ref{s:deduction}
contain the tame Selmer upper bound, the vanishing of the
toric period and the conditional deduction of the converse.
Sections~\ref{s:automorphic} and~\ref{s:galois-ext} describe
the theta construction and the Galois extensions used for
the automorphic lower bound. Section~\ref{s:over-K} studies
the construction with one imaginary quadratic field, and
Section~\ref{s:completed-mixed-moment} proves the mixed moment
used to choose the auxiliary fields. The appendices contain
cohomological and integral details and a correspondence with OA1.

\subsection{Notation}\label{ss:notation}
\begin{itemize}
\item We fix an algebraic closure $\overline\Q$ of $\Q$ and
embeddings $\overline\Q\hookrightarrow\C$ and
$\overline\Q\hookrightarrow\overline\Q_p$ for every prime $p$.
For a number field $M$, $G_M$ is its absolute Galois group.
If $p$ splits in an imaginary quadratic field $K$, we write
$p=v\bar v$, with $v$ induced by the fixed embedding into
$\overline\Q_p$; $c$ denotes complex conjugation.
\item $E/\Q$ is an elliptic curve of conductor $N$, with
global root number $w(E)$, and $\pi_E$ is the unitary
cuspidal automorphic representation of $\GL_2(\A_\Q)$
attached to $E$. For a prime $p$, $T=T_pE$,
$V=T\otimes_{\Zp}\Qp$, and $\rho\colon G_\Q\to\GL(T)$ is the
Galois action, also written $\rho$ on $V$. From
Section~\ref{s:tame} on, $p$ is odd and $s_p(E)=r\in\{0,1\}$.
For a number field $M$, $H_f^1(M,V)$ is the Bloch--Kato
Selmer group defined by the Kummer local conditions.
\item Galois cohomology is continuous cochain
cohomology, except for the deformed groups, which are
formed with the complex of bounded cochains of
Definition~\ref{def:admissible}.
\item $k/\Qp$ is a fixed finite coefficient extension, with
ring of integers $\OO$.
For $R_b=k[t]/(t^b)$, length means $k$-dimension.
\item $\eps\colon G_\Q\to\Zp^\times$ is the cyclotomic
character, and de Rham weights are normalized so that
$\eps^{-1}$ has weight $1$. Frobenius elements in the
cohomological calculations are arithmetic; smooth
characters in the automorphic parameters use geometric
reciprocity, as in \cite[\S2.3]{OA1}.
\end{itemize}

The parameters and local-condition labels used throughout are
collected here for reference.
\begin{center}\small
\begin{tabularx}{\textwidth}{@{}P{0.25\textwidth}L@{}}
\toprule
Notation & Meaning\\
\midrule
$\Sv$, $\Svb$ & Conditions in the order $(v,\bar v)$:
relaxed--strict and strict--relaxed.\\
$S_b^\pm$, $H_b^\pm$ & Their bounded tame deformations over
$K$ and $L$, respectively; restriction identifies them.\\
$i$, $q_i$, $n_i$ & Auxiliary conductor index, split conductor
prime and exponent in $|\Delta_{q_i}|=p^{n_i}$.\\
$\Delta_{q_i}$, $\tau_{q_i}$ & Cyclic ring-class quotient at conductor $q_i$ and the corresponding Galois character.\\
$\nu_{q_i}$, $X_{q_i}$ & Universal character of $\Delta_{q_i}$ and its chosen group-ring generator.\\
$t$, $b$ & Tame character parameter and truncation level;
$X_{q_i}\mapsto1+t$ is performed at finite $p$-power precision.\\
$m$ & Classical weight parameter tending to zero $p$-adically
and to infinity in the usual ordering.\\
$V$, $\mathsf V$, $L_E$ & Tate-module representation,
canonical-subgroup Frobenius operator, and
$\log_{E,p}\circ\varphi$.\\
$L=KK'=KF$ & Biquadratic CM field, with real quadratic subfield $F$.\\
$\CL_p(E/K)$ & Anticyclotomic $p$-adic $L$-function,
in the squared BDP normalization.\\
$\CL_p^{\mathrm{BDP}}(E/K)$ & Its square-root normalization
(see Section~\ref{ss:ordinary-cubic}).\\
$\CL_{q_i}^\pm(E/K)$ & Weighted logarithms of the Heegner
points of conductor $q_i$; evaluation at $t$ is written
$\CL_{q_i}^\pm(E/K)(t)$.\\
$P_{j,q_i}(m)$, $Q_{j,q_i}(m)$ & Toric periods and their
CM-sum expressions for $j=0,1$.\\
$S_{q_i}(m)$ & Binary theta scalar controlling the
boundary of the theta lift.\\
$\mathcal G_{q_i}$, $\mathcal K_{q_i}^\pm$ & Ring-class
Galois group and finite-stage weighted Kummer classes.\\
$\mathscr K_{b'}^\pm$ & Bounded admissible Kummer class at
truncation level $b'$.\\
\bottomrule
\end{tabularx}
\end{center}

\subsection*{Acknowledgements}
The authors are grateful to Chris Skinner for many
illuminating discussions.
They also thank Manjul Bhargava, Frank Calegari, Daniel Disegni,
Marco Sangiovanni Vincentelli, Alex Smith and Wei Zhang for
helpful discussions.

\subsection*{Use of AI tools}
ChatGPT and Claude were used to assist in reading the
OpenAI manuscripts and in drafting and revising the
exposition. The authors are responsible for the
mathematical arguments and the final text.

\section{Anticyclotomic Iwasawa theory and earlier converses}
\label{s:prior}

We first recall the Greenberg Selmer groups and Skinner's
Heegner-point criterion, which assumes that the Bloch--Kato
Selmer group over an imaginary quadratic field has non-zero
localization at $p$. We then explain the difficulty when the
localization is zero, and why additive reduction presents
a separate local difficulty. These two issues motivate the
tame deformation of Section~\ref{s:tame}.

\subsection{Local conditions and localization}
\begin{definition}\label{def:finite}
At a finite place $w$ of a number field $M$, put
\[
H_f^1(M_w,V)=
\operatorname{im}\bigl(E(M_w)^\wedge_p\otimes_{\Zp}\Qp
\longrightarrow H^1(M_w,V)\bigr),
\quad
E(M_w)^\wedge_p=\varprojlim_n E(M_w)/p^nE(M_w).
\]
The global finite Selmer group $H_f^1(M,V)$ consists of
classes whose localizations lie in these spaces.
Here finite refers to the local condition. Its dimension is
\[
\dim_{\Qp}H_f^1(M,V)
=\corank_{\Zp}\Sel_{p^\infty}(E/M).
\]
We denote this corank by $s_p(E/M)$,
so $s_p(E)=s_p(E/\Q)$.
\end{definition}

Fix an imaginary quadratic field $K$ of discriminant
$D$, with $p=v\bar v$.
Let $S$ be a finite set of places of $K$, stable under
complex conjugation, containing the archimedean places, the
places above $Np$, and any fixed auxiliary conductors.
Write $G_{K,S}$ for the Galois group of the maximal extension
unramified outside $S$.

Replacing the finite condition by the full local
condition at one prime above $p$ and by zero at the other
yields the groups detected by anticyclotomic $p$-adic
$L$-functions.

\begin{definition}\label{def:modified}
The full local condition is called relaxed, and the zero
local condition strict. The \emph{Greenberg Selmer groups}
are
\begin{align}
\Sv(K,V)&=\ker\bigl(H^1(G_{K,S},V)\xrightarrow{\loc_{\bar v}}
 H^1(K_{\bar v},V)\bigr),\label{eq:modified}\\
\Svb(K,V)&=\ker\bigl(H^1(G_{K,S},V)\xrightarrow{\loc_v}
 H^1(K_v,V)\bigr).\nonumber
\end{align}
\end{definition}
The two subscripts record the local conditions in the fixed
order $(v,\bar v)$: $\Sv$ is relaxed at $v$ and strict at
$\bar v$, and $\Svb$ has the opposite conditions. Complex
conjugation exchanges them. We use this ordered notation
also for discrete Selmer groups; taking a Pontryagin dual
does not reverse the labels.

For these elliptic coefficients over $\Qp$ and at fixed
local fields, $H^1(K_w,V)=0$ at finite $w\nmid p$.
Indeed local torsion is finite, so $H^0(K_w,V)=0$; the
Weil pairing identifies $V^*(1)$ with $V$, local duality
implies $H^2(K_w,V)=0$, and the Euler characteristic away from
$p$ is zero. At either $p$-place,
\[
\dim_{\Qp} H^1(K_w,V)=2,\qquad \dim_{\Qp} H_f^1(K_w,V)=1.
\]
These facts hold at arbitrary reduction type. By the
vanishing at $w\nmid p$, a class in $H^1(G_{K,S'},V)$ is unramified outside
$S$ for $S\subset S'$, so the groups of
Definition~\ref{def:modified} do not depend on $S$; from
Section~\ref{ss:fixed-character} on, $S$ is the set fixed
there. The local logarithm on $E(\Qp)$ has torsion kernel,
so a non-torsion point has non-zero Kummer localization
in $H^1(\Qp,V)$. Consequently, if $H_f^1(K,V)$ is
one-dimensional with zero localization at $p$, it is not
spanned by the Kummer class of a point of infinite order.

\begin{lemma}\label{lem:local-nonzero}
Suppose $H_f^1(K,V)=\Qp a$ and $\loc_v(a)\ne0$.
Then $\Sv(K,V)=\Svb(K,V)=0$.
\end{lemma}
\begin{proof}
We compare the localizations at the two $p$-places.
For $w\mid p$, put $F_w=H_f^1(K_w,V)$ and
$Q_w=H^1(K_w,V)/F_w$; the image in $Q_w$ is the
\emph{singular part} of a local class. A class strict
at $\bar v$ has zero singular part there.
The space $\Qp a$ is stable under conjugation, so both
$p$-localizations of $a$ are non-zero.
Poitou--Tate duality identifies the singular image of
$H^1(G_{K,S},V)$ in $Q_v\oplus Q_{\bar v}$ with the
annihilator of the localization of $H_f^1(K,V)$ in
$F_v\oplus F_{\bar v}$.
That annihilator is a line whose non-zero vectors have
both coordinates non-zero.
A class strict at $\bar v$ then has zero singular
image, so belongs to $H_f^1(K,V)$. Its zero
localization at $\bar v$ then kills it.
The other group follows by conjugation.
\end{proof}

\subsection{The main-conjecture divisibility and the BDP formula}
Let $K_\infty/K$ be the anticyclotomic $\Zp$-extension,
$\Gamma=\Gal(K_\infty/K)$, and $\Lambda=\Zp[[\Gamma]]$.
Write $A_E=V/T$. With $v$ the place used for the
logarithm below, the Selmer group of \cite[Section~2.7]{Sk}
is the discrete Greenberg Selmer group in
$H^1(K_\infty,A_E)$ with zero restriction to inertia
above $v$, unrestricted
condition above $\bar v$, no condition at the other places
of the fixed set $S$, and unramified conditions away from
$S$; it is the discrete analogue of $\Svb(K,V)$. Let
$X_{\mathrm{str},\mathrm{rel}}$ be its Pontryagin dual. This
Iwasawa module has the orientation opposite to that of
$S_b^\pm$ below. The condition above $v$ concerns inertia
only; after specialization with $\Qp$-coefficients it agrees
with the strict condition of \eqref{eq:modified}, since the
possible unramified local classes vanish:
$H^0(K_v,V)=0$.

We recall Skinner's theorem for elliptic curves. Its
hypotheses are the following: $N$ is squarefree, $p\ge5$,
$E$ has good ordinary reduction at $p$, $E[p]$ is irreducible and ramified at an odd
prime inert or ramified in $K$, and $2,p$ split in $K$.
In addition, if $(D,N)\ne1$, the primes dividing $(D,N)$
have non-split multiplicative reduction and the primes
dividing $N/(D,N)$ split in $K$.
These are \cite[Theorem~B(a)--(d)]{Sk}.

Let $\CL_p(E/K)$ be the anticyclotomic $p$-adic
$L$-function in the squared BDP normalization. It
interpolates central values of twists of $E$ over $K$,
and its value at the trivial character is proportional
to the square of a Heegner logarithm. Write
$\CL_p^S(E/K)$ for its $S$-imprimitive version, with the Euler factors at the places of $S$ away
from $p$ removed, for the imprimitive set used in
\cite[\S2.7]{Sk}; these are the $p$-adic $L$-functions of
\cite[\S\S2.6--2.7]{Sk}. Under these hypotheses $X_{\mathrm{str},\mathrm{rel}}$ is
torsion, and Wan's work yields
\begin{equation}\label{eq:iwasawa}
\operatorname{char}_\Lambda(X_{\mathrm{str},\mathrm{rel}})\Lambda_{\Qp}^{\rm ur}
\subseteq (\CL_p^S(E/K))\Lambda_{\Qp}^{\rm ur},
\qquad
\Lambda_{\Qp}^{\rm ur}=
\bigl(\Zp^{\rm ur}\widehat\otimes_{\Zp}\Lambda\bigr)[1/p],
\end{equation}
where $\Zp^{\rm ur}$ is the ring of integers in the
completed maximal unramified extension.
See \cite[Proposition~2.7.2]{Sk} and \cite{W}.
The inclusion says that a characteristic generator is a
multiple of $\CL_p^S(E/K)$. If the former is non-zero at the
trivial character, so is the latter. Skinner obtains this anticyclotomic divisibility from
Wan's Rankin--Selberg result. The underlying automorphic
construction rests on congruences between Klingen Eisenstein
series and cusp forms on $\mathrm{GU}(3,1)$; the
non-degeneracy needed there is coprimeness of a suitable
Fourier--Jacobi functional with the relevant $p$-adic
$L$-function. Remark~\ref{rem:char-zero} discusses the role of characteristic-zero
non-vanishing in this comparison.

The $p$-adic Waldspurger formula identifies the value at
the trivial character; in the imprimitive form of
\cite[Proposition~2.6.1]{Sk},
\begin{equation}\label{eq:BDP}
\CL_p^S(E/K)(\mathbf1)=C_{E,K,p}^S\log_v(y)^2,
\qquad C_{E,K,p}^S\ne0.
\end{equation}
Here $y$ is the Heegner point in Skinner's theorem, possibly obtained
from a Shimura curve. Periods, the choice of differential,
and the non-zero Euler factors are included in $C_{E,K,p}^S$
(see also \cite{BDP,LZZ}).

\begin{proposition}\label{prop:old}
Assume the hypotheses of \cite[Theorem~B]{Sk} recalled
above. If $H_f^1(K,V)=\Qp a$ with $\loc_v(a)\ne0$, then the
Heegner point $y$ has infinite order.
\end{proposition}
\begin{proof}
Lemma~\ref{lem:local-nonzero} shows that
$\Sv(K,V)=\Svb(K,V)=0$. The specialization calculation of
\cite[Proposition~2.7.3]{Sk} makes a generator of
$\operatorname{char}_\Lambda(X_{\mathrm{str},\mathrm{rel}})$ non-zero at $\mathbf1$.
Inclusion \eqref{eq:iwasawa} then implies
$\CL_p^S(E/K)(\mathbf1)\ne0$, and \eqref{eq:BDP} yields
$\log_v(y)\ne0$.
\end{proof}

\subsection{Zero localization}\label{ss:zero-localization}
If $\loc_v(a)=0$, the method above cannot start, since
both Greenberg Selmer groups are then non-zero;
for the fields used
in these notes each is two-dimensional
(see Proposition~\ref{prop:base-groups}).

The difficulty is to control how far the initial classes, those in the
Greenberg Selmer group at the trivial character, lift in the character
variable. Their dimension alone does not determine the order of
vanishing of the Iwasawa characteristic power series. For example, $k[[u]]/(u^{e_1})\oplus k[[u]]/(u^{e_2})$
with $e_1,e_2\ge1$ has a two-dimensional kernel of multiplication by $u$, while its
characteristic power series vanishes to order $e_1+e_2$ at $u=0$. One must exclude lifts of every non-zero initial
class, not just of the vectors of one basis.
Along the fixed
anticyclotomic tower the relevant obstruction is a
Bockstein map, or an associated derived height pairing
\cite{BD2,How}. Corank one does not imply its
non-degeneracy. In the tame deformation of
Section~\ref{s:tame}, non-degeneracy is obtained instead by
choosing the Frobenius elements at the auxiliary primes.

The Heegner point main conjecture supplies information
of a different kind: it controls specialization through
an index. Let $\mathcal S$ be the rank-one Iwasawa
Selmer module, let $\kappa_\infty$ be its norm-compatible
Heegner class, and let $X_{\rm tors}$ be the torsion part\footnote{Under
Howard's hypotheses, $X_{\rm tors}$ is pseudo-isomorphic
to $M_0\oplus M_0$ for a torsion $\Lambda$-module $M_0$
\cite{Ho}.} of the dual Selmer module. The divisibility used
for the converse is
\[
\operatorname{char}_\Lambda(X_{\rm tors})
\subseteq
\operatorname{char}_\Lambda
(\mathcal S/\Lambda\kappa_\infty)^2.
\]
For generators, this says that the square of the
Heegner index divides the characteristic generator of
$X_{\rm tors}$. At a height-one prime it bounds twice the
order of the Heegner index by the order of the
characteristic ideal of $X_{\rm tors}$.
Perrin-Riou formulated the conjecture \cite{PR}; Howard's
Kolyvagin-system argument proves the opposite
divisibility \cite{Ho}; the displayed direction is
proved under their hypotheses in \cite{WHeeg,BCK}.
Cornut--Vatsal prove the requisite Heegner
non-vanishing \cite{CV}. Combined with the main-conjecture
divisibility and descent, this leads to converses
allowing zero localization; see \cite{CW,CGLS}.
Non-zero $\kappa_\infty$ alone
does not imply non-zero specialization; the index
and control arguments are needed
\cite[Section~4.3]{BST}.

\subsection{The same vanishing in the ordinary tower}
\label{ss:ordinary-cubic}
To clarify the tame upper bound, we compare the extra order of
vanishing with its analogue in the ordinary anticyclotomic tower. This comparison
assumes good ordinary reduction and the usual control
and reciprocity statements of ordinary Heegner-point
theory, under the hypotheses of the corresponding results
in \cite{BCK,BCST}. It is not used in the deduction at
arbitrary reduction type.

Choose a generator $\gamma_{\rm ac}$ of $\Gamma$, put
$t_{\rm ac}=\gamma_{\rm ac}-1$, and write
\[
\mathscr R=\widehat{\Lambda_{(t_{\rm ac})}}\simeq\Qp[[t_{\rm ac}]].
\]
Let $\mathbb T_{\rm ac}=T\otimes_{\Zp}\Lambda$ have the
universal anticyclotomic action, let $\mathcal S$ be its
compact ordinary Selmer module, and let
$\kappa_\infty\in\mathcal S$ be the ordinary stabilized
Heegner class. The standard specialization formula is
\[
\kappa_\infty(0)=u\operatorname{Kum}(y),\qquad
u\in\Qp^\times.
\]
The scalar includes the non-zero ordinary stabilization
factors.

Unlike the tame character, this universal character is
non-trivial at $p$, so preservation of local conditions
under division needs a separate argument. The ordinary
filtration is
\[
0\longrightarrow F^+V\longrightarrow V\longrightarrow
F^-V\longrightarrow0.
\]
Put $F^+T=T\cap F^+V$, $F^-T=T/F^+T$ and
$F^\pm\mathbb T_{\rm ac}=F^\pm T\otimes_{\Zp}\Lambda$,
with the universal anticyclotomic action.
The quotient $F^-V$ is unramified with Frobenius
eigenvalue different from one: the ordinary unit root
cannot be one, by the complex absolute values of the
Frobenius roots. Hence $H^0(K_w,F^-V)=0$ for $w\mid p$.
The coefficient exact sequence then makes
$H^1(K_w,F^-\mathbb T_{\rm ac})_{\mathscr R}$
$t_{\rm ac}$-torsion-free.
Consequently a global class whose multiple by $t_{\rm ac}$ is
ordinary is itself ordinary. At fixed places away from
$p$ the local cohomology of $V$ at augmentation is
zero, so the corresponding local terms disappear after
localization. Every divided specialization then
lies in $H_f^1(K,V)$. The vanishing of $H^0(K,V)$ makes
these global divisions unique.

\begin{proposition}\label{prop:ordinary-cubic}
Assume the ordinary control and reciprocity statements
above. If $H_f^1(K,V)=\Qp a$ with $a^c=a$ and
$\loc_v(a)=0$, if $w(E)=-1$, and if $y$ is torsion, then
\[
\kappa_\infty\in t_{\rm ac}^2\mathcal S_{\mathscr R},\qquad
\loc_v(\kappa_\infty)
 \in t_{\rm ac}^3 H^1(K_v,F^+\mathbb T_{\rm ac})_{\mathscr R}.
\]
\end{proposition}
\begin{proof}
Torsion of $y$ implies $\kappa_\infty=t_{\rm ac}\kappa_1$.
The conjugation formula for the norm-compatible Heegner
family inverts $\gamma_{\rm ac}$, with Fricke scalar
$-w(E)=1$ and a translation unit of augmentation one.
Thus $\kappa_1(0)$ is anti-invariant. It belongs to the
invariant line $\Qp a$, so it is zero, giving
$\kappa_\infty=t_{\rm ac}^2\kappa_2$ in the ordinary Selmer module.
Now $\kappa_2(0)\in\Qp a$ localizes to zero.
Since $H^0(K_v,F^-V)=0$, the map from
$H^1(K_v,F^+V)$ to $H^1(K_v,V)$ is injective, so this
specialization is already zero in the ordinary line.
The coefficient exact sequence for $F^+\mathbb T_{\rm ac}$
provides the third local factor.
\end{proof}

To compare normalizations, write
$\CL_p^{\mathrm{BDP}}(E/K)$ for the \emph{square-root}
BDP function, whose square is $\CL_p(E/K)$, up to a factor
invertible at augmentation. The explicit reciprocity law
has the form
\[
\operatorname{Log}_v(\loc_v\kappa_\infty)
 =U_{\mathrm{BDP}}\CL_p^{\mathrm{BDP}}(E/K),
\]
where, after the usual unramified scalar extension,
$\operatorname{Log}_v$ is an $\mathscr R$-linear map on the
localized ordinary cohomology, regular at augmentation,
and $U_{\mathrm{BDP}}$ is a unit there. These are the properties of the explicit reciprocity law used here;
see \cite[Theorem~4.4]{BCK} and
\cite[Theorem~4.0.1]{BCST} in their respective settings.
The proposition then leads to the conditional orders
\begin{equation}\label{eq:ordinary-cubic-orders}
\ord_{t_{\rm ac}}\CL_p^{\mathrm{BDP}}(E/K)\ge3,
\qquad \ord_{t_{\rm ac}} \CL_p(E/K)\ge6.
\end{equation}
The BDP function interpolates critical values at algebraic
characters and is evaluated here by continuation in weight.

The ordinary converse already excludes divisibility of $\kappa_\infty$
by $t_{\rm ac}$:
under rank-one control, the dual Selmer module has rank one
and one-dimensional augmentation quotient, hence no torsion
over $\mathscr R$. The main-conjecture divisibility makes the
Heegner index a unit (see the observation following
Theorem~B of \cite{BCK}). The tame proof instead relies on the
Frobenius obstruction to bound the relaxed--strict deformation
by length two and needs cubic vanishing of the period itself.

\subsection{Local control at additive primes}\label{ss:additive}
Besides the treatment of zero localization, the
Iwasawa-theoretic proofs need control of the local
conditions at $p$ along the tower. Let $K_n$ be a finite
layer of $K_\infty/K$ and $w$ a place above $p$. The local
condition at $w$ is the Kummer image of
$E(K_{n,w})^\wedge_p$ (see Definition~\ref{def:finite}).
As the ramification at $p$ grows, one must compare these
conditions under restriction and corestriction, relate their
limit to the local condition of the Iwasawa Selmer group,
and control specialization back to $K$. At good
ordinary primes the ordinary filtration of $V$ supplies the
required description, and at good supersingular primes
crystalline methods and signed local conditions replace
it. In the potentially ordinary and potentially
multiplicative additive cases a stable line still exists,
which facilitates the local analysis; the comparison of
local conditions and the required main-conjecture
divisibility still depend on further hypotheses. In the potentially
supersingular case there is no stable line over $\Qp$, and
the description of the local conditions along the tower
was the principal obstacle. Some additive cases are known:
the rank-zero converse for CM curves at every prime
\cite{BT0}, and potentially good ordinary Eisenstein cases
\cite{KY}.

The tame method varies ring-class characters with
conductor prime to $p$, as in Wiles's horizontal Iwasawa
theory \cite{Wi}. They are trivial on the decomposition
groups at $p$, so the local condition there
stays fixed at every reduction type, and the coefficients
of the weighted logarithms of Heegner points are
logarithms of points of $E(\Qp)$ (see
Proposition~\ref{prop:heegner}).

\section{The tame deformation and the upper bound}\label{s:tame}

We deform the Greenberg Selmer group along ring-class
characters of conductor prime to $p$, following Wiles
\cite{Wi} and OA1, and prove the upper bound of
Proposition~\ref{prop:upper}.
Throughout, $p$ is an odd prime and $E/\Q$ is an elliptic
curve with $s_p(E)=r\in\{0,1\}$. By the $p$-parity theorem
of T.~and V.~Dokchitser \cite[Theorem~1.4]{DD}, the root
number of $E$ is $w(E)=(-1)^r$.

\subsection{The auxiliary quadratic fields}\label{ss:auxiliary-fields}
Three quadratic twists of $E$ with prescribed analytic
ranks are needed. The twist by $D$ makes the Selmer group
over $K=\Q(\sqrt D)$ one-dimensional. The twists by $D'$
and $DD'$ control the Selmer group over the biquadratic
field $L=KK'$, over which the theta lift of
Section~\ref{s:automorphic} is constructed. One of the two
fields is chosen by non-vanishing in one family of twists,
and the other by the mixed moment of
Theorem~\ref{thm:mm-fixed-split}. In OA1 both choices use
Goldfeld's conjecture, whose proof is announced in OA2.

\begin{proposition}
\label{prop:fields}
There are coprime negative odd fundamental discriminants
$D,D'$ such that every prime dividing $2Np$ splits in
$K=\Q(\sqrt D)$ and in $K'=\Q(\sqrt{D'})$, every prime
dividing $D'$ splits in $K$, and
\[
\ord_{s=1}L(E^D,s)=1-r,\qquad
\ord_{s=1}L(E^{D'},s)=1-r,\qquad
\ord_{s=1}L(E^{DD'},s)=r.
\]
For such $D,D'$, put $F=\Q(\sqrt{DD'})$ and $L=KK'=KF$.
Then $L/F$ is unramified at every finite place, the only
roots of unity in $L$ are $\pm1$, and $L$ does not contain
the CM field of $E$ if $E$ has CM.
\textup{(cf.~\cite[Lemma~2.3 and Proposition~2.4]{OA1})}
\end{proposition}

\begin{proof}
By the $p$-parity theorem \cite[Theorem~1.4]{DD},
$w(E)=(-1)^r$. Let $D'$ be a negative fundamental
discriminant such that
every prime dividing $2Np$ splits in $\Q(\sqrt{D'})$. Since
$\chi_{D'}(N)=1$ and $\chi_{D'}(-1)=-1$, the root number
of $E^{D'}$ is $\chi_{D'}(-N)w(E)=-w(E)=(-1)^{1-r}$. The
theorem in the introduction of \cite{BFH}, applied with the
set of primes dividing $2Np$, treats both root signs, and
provides infinitely many such $D'$ with
$\ord_{s=1}L(E^{D'},s)=1-r$ \cite[Introduction and
\S9]{BFH}; for $r=1$ see also \cite[Theorem~B]{FH} and
\cite[\S3]{Sk}. Fix one.

Let $M$ be $8$ times the product of the odd primes dividing
$Np|D'|$, and put $D=-d$ with $d\in\mathscr D_M^{\mathrm{sp}}$
(see Section~\ref{ss:mm-completed-moment}). Every prime
dividing $2Np|D'|$ splits in $K=\Q(\sqrt D)$; in particular
$\bigl(\frac{D}{|D'|}\bigr)=1$. As above, $E^D$ has root
number $(-1)^{1-r}$, and $E^{DD'}$ has root number
$w(E)=(-1)^r$, since $DD'>0$ and every prime dividing $N$
splits in both fields. Apply
Theorem~\ref{thm:mm-fixed-split} to the newforms of $E$ and
$E^{D'}$, with the central value taken for the one of even
twist sign: $E^{D'}$ if $r=0$, and $E$ if $r=1$. The two
newforms are distinct, since their levels $N$ and
$N{D'}^2$ differ. The theorem provides $d$ of arbitrarily
large size with $\ord_{s=1}L(E^{D},s)=1-r$ and
$\ord_{s=1}L(E^{DD'},s)=r$.

If $E$ has CM by $K_{\rm CM}$, the conductor of $E$ is
$|d_{K_{\rm CM}}|$ times the norm of the conductor of its Hecke
character, so the primes ramified in $K_{\rm CM}$ divide $N$.
They split in $K$ and $K'$, so $K_{\rm CM}\ne K,K'$; the
imaginary quadratic subfields of $L$ are exactly $K$ and $K'$,
so $K_{\rm CM}\not\subset L$.
Since $DD'$ is squarefree and $\equiv1\pmod4$,
$\operatorname{disc}(F)=DD'$, and the conductor--discriminant
formula yields
$|\operatorname{disc}(L)|=|D|\,|D'|\,DD'=\operatorname{disc}(F)^2$.
The relative discriminant of the CM extension $L/F$ is
therefore trivial. Since $2$ splits
completely in $L$, an embedding $L\hookrightarrow\Q_2$ puts
its roots of unity inside $\mu(\Q_2)=\{\pm1\}$.
\end{proof}

The ranks required in the construction are
\begin{center}\small
\begin{tabular}{@{}lll@{}}
\toprule
Curve & Analytic rank required & Role\\
\midrule
$E$ & To be proved equal to $r$ & Original Selmer summand\\
$E^D$ & $1-r$ & Makes $\dim_{\Qp} H_f^1(K,V)=1$\\
$E^{D'}$ & $1-r$ & Auxiliary summand over $L$\\
$E^{DD'}$ & $r$ & Completes that rank-one summand\\
\bottomrule
\end{tabular}
\end{center}
The analytic ranks of the last two twists add to one, so
$E^{D'}$ has analytic rank one over $K$. Over $G_K$, the twists by $D'$ and by $DD'$
are isomorphic because $\chi_D|_{G_K}=1$; this identifies
the auxiliary representation with the one used in
\cite[Proposition~2.4]{OA1}.

Let $\chi_D$ and $\chi_{D'}$ be the quadratic characters of
$K/\Q$ and $K'/\Q$. Restriction yields
\begin{equation}\label{eq:finite-quadratic}
H_f^1(K,V)\simeq H_f^1(\Q,V)\oplus
H_f^1(\Q,V\otimes\chi_D).
\end{equation}
The first summand has dimension $s_p(E)=r$. Since $E^D$
has analytic rank $1-r$, the theorems of Gross--Zagier and
Kolyvagin give $E^D$ rank $1-r$ and finite
Tate--Shafarevich group, so the second summand has
dimension $1-r$, and
\[
\dim_{\Qp}H_f^1(K,V)=r+(1-r)=1.
\]
Over $L$, the identity
$\operatorname{Ind}_{G_L}^{G_K}\mathbf1=\mathbf1\oplus\chi_{D'}|_{G_K}$
adds the summand $H_f^1(K,V\otimes\chi_{D'})$. It is the sum
of the Selmer groups of $E^{D'}$ and $E^{DD'}$ over $\Q$,
whose analytic ranks are $1-r$ and $r$. Again by
Gross--Zagier and Kolyvagin, both have finite
Tate--Shafarevich groups and total rank one, so this
summand is one-dimensional and spanned by the Kummer class
of a point of infinite order, and its localization at
either prime above $p$ is non-zero.

With $K'$ fixed, as in the proof, the conditions on $K$
say that $L(E^{D}/K',s)=L(E^{D},s)L(E^{DD'},s)$ has a
simple zero at $s=1$. Since the two factors have opposite
root numbers, this means that the even one is non-zero at
$s=1$ and the odd one has a simple zero. This asks for the
non-vanishing of a central value and of a central
derivative for the twists of the two different forms
attached to $E$ and $E^{D'}$ by the same character
$\chi_D$, which Theorem~\ref{thm:mm-fixed-split} supplies.
The construction over $K$ in Section~\ref{s:over-K} needs
only one twist.

\subsection{The initial Greenberg Selmer groups}
\label{ss:base-groups}
Let $p=v\bar v$ in $K$ and let $c$ denote complex
conjugation. The Greenberg Selmer groups of
Definition~\ref{def:modified} are determined as follows.

\begin{proposition}\label{prop:base-groups}
If $\loc_v(H_f^1(K,V))\ne0$, then $\Sv(K,V)=\Svb(K,V)=0$.
If $\loc_v(H_f^1(K,V))=0$, then $r=1$, $\rank E(K)=0$,
$H_f^1(K,V)=\Qp a$ with $a^c=a$, and there is a class
$h\in\Sv(K,V)$ with $\loc_v(h)\ne0$ such that
\begin{equation}\label{eq:base-two}
\Sv(K,V)=\Qp a\oplus\Qp h,\qquad
\Svb(K,V)=\Qp a\oplus\Qp h^c.
\end{equation}
\textup{(cf.~\cite[Lemma~3.1]{OA1})}
\end{proposition}

\begin{proof}
The non-zero-localization assertion is
Lemma~\ref{lem:local-nonzero}.
In the zero-localization case, a point of infinite order
cannot span $H_f^1(K,V)$, since its local
logarithm is non-zero. If $r=0$, the twist $E^D$ has rank
one and supplies such a generator, so $r=1$. The twist
$E^D$ then has rank zero and finite Tate--Shafarevich
group, so $H_f^1(K,V)$ comes from $H_f^1(\Q,V)$ and is
fixed by $c$. A point of infinite order on $E(\Q)$ would again
have non-zero localization; since $E^D(\Q)$ also has rank
zero, $\rank E(K)=0$. Poitou--Tate duality leads to
\eqref{eq:base-two}; the linear algebra, including the
construction of $h$, is in Appendix~\ref{app:duality}.
\end{proof}

\subsection{Auxiliary primes}
\label{ss:fixed-character}
The characters of the deformation are ring-class
characters of $K$ whose conductors are auxiliary primes
$q_i$. Their choice must take into account finitely many
characters fixed in advance, which are used later to
vary the weight and to control the theta lift. The first
is an algebraic Hecke character of the norm-one torus
\[
U_1(K/\Q)=\ker\bigl(\Nm_{K/\Q}:
\operatorname{Res}_{K/\Q}\mathbf G_m\to\mathbf G_m\bigr):
\]
we fix a character $\mathcal C$ of
$U_1(K/\Q)(\Q)\backslash U_1(K/\Q)(\A_\Q)$ of infinity type
$z\mapsto z$, with finite conductor supported on split
primes away from $2NpDD'$. We use the same letter for its pullback by
$\Nm_{L/K}$ to $U_1(L/F)$ and write $\mathcal C_p$ for
its $p$-adic Galois avatar. The latter has compact unit
image and is evaluated at Frobenius elements, as in
Proposition~\ref{prop:primes} and Section~\ref{ss:bhty}. The
local Hecke character at $p$ is different: in the
distinguished coordinate its value at a uniformizer has
valuation $-1$ \cite[\S2.3]{OA1}, and it is this value that
enters the local functional equations at $p$ in
Appendix~\ref{app:local-factors}. The local components are
normalized as in \cite[\S2.3]{OA1}. We also fix finitely many
finite-order characters, chosen in Section~\ref{ss:bhty}.
These characters, the vector of $\pi^\vee$ and the
finite local test vectors of Section~\ref{s:automorphic} depend
only on $E$, $p$, the auxiliary fields and $\mathcal C$,
not on the primes $q_i$. The finite-order character $\xi_0$ used
below selects the non-zero elliptic torus period in
Section~\ref{ss:positive}; together with $\mathcal C^m$, it
determines the product of the two unary characters in
\eqref{eq:unary-product}.
The order of choices is: the branch
determined by $\mathcal C$ and $\xi_0$,
and a sufficiently large fixed power of $p$; classical degrees
$j_1,j_2$; the auxiliary prime $\mathfrak l$ and the inverse
twists of Section~\ref{ss:bhty}; then $S$, $\mathcal R$, $\gamma$
and the primes $q_i$. Only afterwards are the limiting point
$s_0$ and the approximating degrees of \eqref{eq:degrees} chosen.
Let $S$ be the finite set
of places consisting of the archimedean places, the places
above $2NpDD'$, and the places dividing the conductors of
all these characters, together with their conjugates; thus
$S$ is stable under complex conjugation. Fix a finite
extension $k/\Qp$
containing the coefficients of $\rho$ and of these
characters, with ring of integers $\OO$.

The auxiliary primes must satisfy three conditions: the
characters must be trivial at the places of $S$, so that
the local conditions there do not move; their $p$-power
orders must grow, so that the available $p$-adic precision
grows; and their Frobenius elements must converge to an
element $\gamma$ at which Selmer classes can be detected.
Passing to the limit along the primes requires compatible
choices at every precision, and we fix a non-principal
ultrafilter $\mathcal U$ on the indices; all limits below
are along $\mathcal U$.

For the condition at $S$ we use a finite list of
elements of $K^\times$. Choose finitely many prime ideals
$\mathfrak a_j$ of $\OO_K$, prime to
the places of $S$, whose classes generate the cyclic
factors of a decomposition of $\operatorname{Pic}(\OO_K)$,
of orders $h_j$. Let $\mathcal R\subset K^\times$
consist of a generator of each $\mathfrak a_j^{h_j}$; for
each finite place $w\in S$, a generator of
$w\prod_j\mathfrak a_j^{-e_{w,j}}$, where
$[w]=\prod_j[\mathfrak a_j]^{e_{w,j}}$ in
$\operatorname{Pic}(\OO_K)$; a basis of the $S$-units of $K$
modulo torsion; and the complex conjugates of all these
elements.

\begin{definition}[Good Frobenius elements]\label{def:good-element}
An element $\gamma\in G_L$ is \emph{good} if
\[
\eps(\gamma)=1,\qquad
\det(\rho(\gamma)-1)\ne0,\qquad
\mathcal C_p(\gamma)\ \text{is not a root of unity},
\]
and $\gamma$ fixes the $p$-power roots of every element
of $\mathcal R$.
\end{definition}

\begin{proposition}
\label{prop:primes}
Good elements exist, and for every good element
$\gamma\in G_L$ there are distinct rational primes $q_i$, split
completely in $L$ and prime to $S$, primes
$\mathfrak q_i$ of $K$ above them with Frobenius elements
$\Frob_{\mathfrak q_i}\in G_L$, and surjective characters
\[
\tau_{q_i}\colon G_K\twoheadrightarrow\Delta_{q_i}\simeq\Z/p^{n_i}\Z,
\qquad n_i\longrightarrow\infty,\qquad v_p(q_i-1)-n_i=O(1),
\]
onto cyclic quotients $\Delta_{q_i}$ of $\Gal(K[q_i]/K)$,
with the following properties. Each $\tau_{q_i}$ is
anticyclotomic, surjective on inertia at $\mathfrak q_i$,
and trivial on the decomposition groups at the places of
$S$. For every finite Galois extension $M/K$ unramified
outside $S$, the elements $\Frob_{\mathfrak q_i}$ and $\gamma$
have the same image\footnote{In
particular $\rho(\Frob_{\mathfrak q_i})\to\rho(\gamma)$,
$q_i=\eps(\Frob_{\mathfrak q_i})\to1$ and
$\mathcal C_p(\Frob_{\mathfrak q_i})\to\mathcal C_p(\gamma)$,
and the values of every fixed continuous cochain on
$G_{K,S}$ at $\Frob_{\mathfrak q_i}$ converge to its value
at $\gamma$.} in $\Gal(M/K)$ for all sufficiently large $i$.
\textup{(cf.~\cite[Proposition~3.2]{OA1})}
\end{proposition}

Triviality at $S$ keeps the local conditions at the places
of $S$ fixed under the deformation, and the condition
$\det(\rho(\gamma)-1)\ne0$ is used to remove inertia at the
auxiliary primes. The truncation levels $b$
used below are fixed integers, and one system of primes
serves all of them, since each fixed $b$ discards only
finitely many indices. In the zero-localization case,
$\gamma$ is refined in Proposition~\ref{prop:obstruction},
preserving these properties, before the primes are chosen;
this is why the proposition is stated for every good
$\gamma$. The proof is based on Chebotarev's theorem, as in
\cite[Proposition~3.2]{OA1}; besides class field theory,
Chebotarev's theorem and the open image theorem, it rests on
the independence of the $p$-power radicals of $\mathcal R$
from the image of $(\rho,\mathcal C_p)$.

\begin{proof}
We first construct the ring-class quotient at a split
prime satisfying the power-residue conditions. We then
choose a sequence of such primes by Chebotarev, with the
prescribed limiting Frobenius.

\emph{The characters.} Since $2$ splits in $K$, the only
units of $\OO_K$ are $\pm1$. Let $q$ be a rational prime
split in $K$ and not below $S$, at whose primes the
elements of $\mathcal R$ are units, and put
$\OO_q=\Z+q\OO_K$. Extension of ideals yields an
exact sequence
\[
1\longrightarrow(\OO_K/q)^\times/(\Z/q)^\times
\longrightarrow\operatorname{Pic}(\OO_q)
\longrightarrow\operatorname{Pic}(\OO_K)\longrightarrow1,
\]
since $\OO_K^\times=\{\pm1\}$ lies in $(\Z/q)^\times$.
Writing $q=\mathfrak q\bar{\mathfrak q}$, the ratio of
the two residues identifies the kernel with $\F_q^\times$.
Complex conjugation acts by inversion on
$\operatorname{Pic}(\OO_q)$, since $\mathfrak b\bar{\mathfrak b}
=(\Nm\mathfrak b)$ for every ideal $\mathfrak b$ prime to
$q$. Suppose that $p^n\mid q-1$ and that every element of
$\mathcal R$ is a $p^n$th power in both residue fields at
$q$. Choose a surjection $\F_q^\times\to\Z/p^n\Z$ and
extend it to $\operatorname{Pic}(\OO_q)$ by the value $0$
on the classes of the $\mathfrak a_j$. This is well
defined: $[\mathfrak a_j]^{h_j}$ is the class of the
chosen generator of $\mathfrak a_j^{h_j}$, which lies in
the kernel and is represented there by the ratio of its two
residues, a $p^n$th power. Composing with the Artin map of
the ring-class field $K[q]$ produces
$\tau:G_K\to\Z/p^n\Z$, ramified only above $q$, with
$\tau(cgc^{-1})=-\tau(g)$. Local units at $\mathfrak q$ map
onto the kernel, so $\tau$ is surjective on inertia at
$\mathfrak q$. A finite place $w\in S$ is unramified in
$K[q]$, and its class in $\operatorname{Pic}(\OO_q)$ is the
product of $\prod_j[\mathfrak a_j]^{e_{w,j}}$ and the class
of the chosen generator of $w\prod_j\mathfrak a_j^{-e_{w,j}}$;
hence $\tau(\Frob_w)=0$. The archimedean places of $K$ are
complex. Hence $\tau$ is trivial on the decomposition groups
at $S$, and we put $\Delta=\operatorname{Pic}(\OO_q)/\ker\tau$.

\emph{Good elements.} Let
$H=G_{L(\mu_{p^\infty})}$. On $H$ the Kummer cocycles of the
elements of $\mathcal R$ are homomorphisms, which together
give $\delta:H\to\Zp(1)^{\mathcal R}$. Let $\mathfrak k$ and
$\mathfrak r$ be the Lie algebras of $\delta(H)$ and of
$(\rho,\mathcal C_p)(H)$, and let $\mathfrak g\subset\mathfrak k
\oplus\mathfrak r$ be that of the joint image. Both
projections of $\mathfrak g$ are surjective, so Goursat's
lemma provides an isomorphism $\mathfrak k/\mathfrak k_0\simeq
\mathfrak r/\mathfrak r_0$, where $\mathfrak k_0=\mathfrak g
\cap\mathfrak k$ and $\mathfrak r_0=\mathfrak g\cap\mathfrak r$;
it is compatible with conjugation by $G_L$, which preserves
$H$. Conjugation by $\sigma\in G_L$ acts on $\mathfrak k$ by
$\eps(\sigma)$, since $\delta(\sigma h\sigma^{-1})=\eps(\sigma)\delta(h)$
for $h\in H$. The quotient $\mathfrak r/\mathfrak r_0$ is
abelian, hence a quotient of
$\mathfrak r/[\mathfrak r,\mathfrak r]$, on which an open
subgroup of $G_L$ acts trivially. Indeed, if $E$ has no CM,
then $\rho(H)=\rho(G_L)\cap\mathrm{SL}_2(\Zp)$, since
$\det\rho=\eps$, and this is open in $\mathrm{SL}_2(\Zp)$ by
Serre's open image theorem; as $\mathfrak{sl}_2$ is perfect,
$\mathfrak r/[\mathfrak r,\mathfrak r]$ is a quotient of the
Lie algebra of $\mathcal C_p(H)$, on which conjugation is
trivial. If $E$ has CM by $K_{\rm CM}$, put
$H'=H\cap G_{LK_{\rm CM}}$, of index at most two in $H$; then
$(\rho,\mathcal C_p)(H')$ is abelian with Lie algebra
$\mathfrak r$, and conjugation by $G_{LK_{\rm CM}}$ is trivial
on $\mathfrak r$. An element of this open subgroup with
$\eps\ne1$ acts on the common quotient by $1$ and by
$\eps\ne1$, so the quotient is zero and
$\mathfrak r_0=\mathfrak r$. Thus the subgroup
$H_{\mathcal R}=\ker\delta$, which fixes all $p$-power roots
of unity and of the elements of $\mathcal R$, has open image
under $(\rho,\mathcal C_p)$ in $(\rho,\mathcal C_p)(H)$.
Indeed, the image of this kernel has the full target
Lie algebra and hence contains an open subgroup of the
compact $p$-adic analytic target.

On this image neither $\det(\rho-1)$ nor $\mathcal C_p-1$
vanishes identically on an open subgroup. For the first,
$\rho(H)$ is open in $\mathrm{SL}_2(\Zp)$, or, with CM,
$\rho(H')$ is open in a norm-one torus; in the first case
$\det(\rho(h)-1)=0$ only for unipotent $\rho(h)$, in the
second only for $\rho(h)=1$. For the second, $\mathcal C_p(H)$ is infinite:
otherwise a power $\mathcal C_p^n$ would be trivial on $H$,
hence a function of $\eps$ on $G_L$; since conjugation by
$c$ normalizes $G_L$, inverts the anticyclotomic character
$\mathcal C_p$ and fixes $\eps$, it would follow that
$\mathcal C_p^{2n}$ is trivial on $G_L$, contradicting the
infinity type of $\mathcal C$. Choose an open subgroup $U'$ of the image of
$H_{\mathcal R}$ on which $\mathcal C_p$ has no non-trivial
torsion and on which both functions are given by convergent
power series in coordinates. Their zero sets are nowhere
dense in $U'$, so some $\gamma\in H_{\mathcal R}$ has image in
$U'$ outside both. It is good.

\emph{The primes.} Let $\gamma$ be good. Since
$\eps(\Frob_q)=q\neq1$, $\gamma$ is not itself a Frobenius
element; the primes are obtained from $\gamma g^{p^{n_i}}$,
where $g^{p^{n_i}}$ tends to $1$ and prescribes $v_p(q_i-1)$.
Choose
$g\in G_L$ with $\eps(g)\in1+p\Zp$ of infinite order and
with pro-$p$ procyclic closure; replacing an element by its
$p$-primary component in its procyclic closure does not
change its value under $\eps$. Then $g^{p^m}\to1$ in every
finite quotient of $G_L$, and $v_p(\eps(g)^{p^m}-1)=m+e_0$ with
$e_0=v_p(\eps(g)-1)$. For $\alpha\in\mathcal R$ with Kummer
cocycle $\delta_\alpha$, since $\eps(\gamma)=1$ and
$\delta_\alpha(\gamma)=0$,
\[
\delta_\alpha(\gamma g^{p^m})
=\delta_\alpha(g^{p^m})
=\frac{\eps(g)^{p^m}-1}{\eps(g)-1}\,\delta_\alpha(g)
\in p^m\Zp(1),
\]
so $\gamma g^{p^m}$ fixes the $p^m$th roots of the elements
of $\mathcal R$. Let $M_1\subset M_2\subset\cdots$ be finite
Galois extensions of $K$, unramified outside $S$, whose union
is the maximal such extension, and let $n_i\to\infty$. Let
$M_i'$ be the Galois closure over $\Q$ of the compositum of
$M_i$, $L$, $\Q(\mu_{p^{n_i+e_0+1}})$ and the fields
generated by the $p^{n_i}$th roots of the elements of
$\mathcal R$. By Chebotarev's theorem there are a rational
prime $q_i$, unramified in $M_i'$, not below $S$, at whose primes the
elements of $\mathcal R$ are units, and different from
$q_1,\dots,q_{i-1}$, and a prime of $M_i'$ above it whose
Frobenius is the image of $\gamma g^{p^{n_i}}$. Let
$\mathfrak q_i$ be the prime of $K$ below it. Since
$\gamma g^{p^{n_i}}\in G_L$, the prime $q_i$ splits completely
in $L$; since $q_i\equiv\eps(\gamma g^{p^{n_i}})\pmod
{p^{n_i+e_0+1}}$, $v_p(q_i-1)=n_i+e_0$; and every element of
$\mathcal R$ is a $p^{n_i}$th power in the residue field at
$\mathfrak q_i$, hence, $\mathcal R$ being stable under
conjugation, also at $\bar{\mathfrak q}_i$. The first part of
the proof provides $\tau_{q_i}$ and $\Delta_{q_i}$. Finally, let
$\Frob_{\mathfrak q_i}$ be a Frobenius element at a prime of
$\overline\Q$ above the chosen prime of $M_i'$; it lies in
$G_L$, since $q_i$ splits completely in $L$. For
$i\ge j$ we have $M_j\subset M_i'$, so its image in
$\Gal(M_j/K)$ is that of $\gamma g^{p^{n_i}}$, which equals
that of $\gamma$ once $p^{n_i}$ kills the $p$-power order of
the image of $g$.
\end{proof}

\begin{remark}\label{rem:raw}
Averaging over the groups attached to $q_i$ would divide
by $q_i-1$, $|\Delta_{q_i}|$ or $[K[q_i]:K]$, whose $p$-adic
valuations grow with $i$, and would lose the precision
gained from the growing orders $p^{n_i}$. Heegner corestriction and
the toric periods are formed with unnormalized sums at
$q_i$, and the cleared local factors are inverted using
$\det(\rho(\gamma)-1)\ne0$.
We refer to this as the convention of unnormalized sums;
the local normalizations are recorded in
Appendix~\ref{app:local-factors}.
\end{remark}

\subsection{Finite precision and bounded cochains}\label{ss:finite-precision}
To measure orders of vanishing at the trivial character,
the tame character is expanded in a variable $t$ modulo
powers of $p$, before passing to characteristic zero; the
identities between cochains, and division by $t$, then
pass to the limit along the primes because the cochains
are uniformly bounded.

Fix an integer $b\ge1$ and put $R_b=k[t]/(t^b)$.
Let $\nu_{q_i}$ be the universal character of $\Delta_{q_i}$,
with values in $\OO[\Delta_{q_i}]^\times$.
Write $X_{q_i}$ for the group-ring element corresponding
to $1\in\Z/p^{n_i}\Z\simeq\Delta_{q_i}$; thus the
universal character on $G_K$ is $X_{q_i}^{\tau_{q_i}}$.
The augmentation map sends $X_{q_i}$ to $1$.

The substitution $X_{q_i}\mapsto1+t$ is available at finite
precision: for a constant $c_b$ depending on $b$,
\[
(1+t)^{p^{n_i}}=1
\quad\text{in}\quad
(\OO/p^{n_i-c_b})[t]/(t^b).
\]
One may take $c_1=0$ and
$c_b=\max_{1\le j<b}v_p(j)$ for $b>1$, after
discarding the finitely many indices with $p^{n_i}<b$. Indeed
$v_p\bigl(\tbinom{p^n}{j}\bigr)=n-v_p(j)$ for $1\le j\le p^n$.

In characteristic zero the substitution has no analogue.
In
$k[\Delta_{q_i}]$ the augmentation ideal is
$(1-e_i)k[\Delta_{q_i}]$, where
$e_i=|\Delta_{q_i}|^{-1}\sum_{g\in\Delta_{q_i}}[g]$.
It is idempotent, so its powers measure no order
of vanishing. Correspondingly, for $b>1$ the element
$1+t$ has infinite order in $R_b^\times$: the linear
coefficient of $(1+t)^n$ is $n$. The substitution
therefore precedes the limit and the inversion of $p$.
This order of operations retains the derivatives in
$t$, which inverting $p$ first would erase.

Each step below loses a bounded amount of $p$-adic
precision, and the precision gained from the growing
orders $p^{n_i}$ is useful only if these losses stay
bounded. Accordingly, a \emph{constant} is a bound, for
denominators or for losses of precision, that depends
only on the data fixed before the primes $q_i$: $E$, $p$,
the auxiliary fields, the characters of
Section~\ref{ss:fixed-character} with their local test
vectors and levels, the truncation level, and fixed
periods. Constants are independent of $i$, of the weight,
of the $p$-adic precision and of finite extensions of the
coefficients; the coefficient fields of individual
automorphic forms may grow with $i$. Bounds for cochains
are uniform in all Galois arguments.

The first-order behavior is already visible at $b=2$,
where the coefficient action is
$\rho(g)(1\pm t\tau_{q_i}(g))$ at the working precision.
Write a cochain as $x+tx'$, and let $\partial$ denote the
coboundary. The cocycle condition says that $x$ is a
cocycle for $\rho$ and that
\[
\partial x'=\mp\tau_{q_i}\cup x,\qquad
(\tau_{q_i}\cup x)(g,g')=\tau_{q_i}(g)\rho(g)x(g').
\]
A cocycle $x$ lifts to $b=2$ only if this cup
product is a coboundary; the lift must in addition
satisfy the Greenberg local conditions. This equation is
the starting point of Section~\ref{ss:obstruction}.

The admissible complex is built from families of cochains with one
bound on their denominators. Families are identified
when their difference tends uniformly to zero at
increasing precision. A family represents a cocycle when
its differential tends uniformly to zero; uniformity is
required on all tuples of Galois elements. These
conditions allow cohomology and coefficient division to
be taken in the limit. For a sign $\pm$, the notation
$M_b^\pm$ denotes the elliptic coefficients $V\otimes k$
deformed to truncation level $b$ by the tame character or its
inverse, as the following definition makes precise.

\begin{definition}
\label{def:admissible}
Let $G_{q_i}=G_{K,Sq_i}$ and
$T_b=(T\otimes_{\Zp}\OO)[t]/(t^b)$.
A bounded degree-$j$ cochain is represented by continuous
maps on $G_{q_i}^j$ with values in
\[
p^{-C_{\mathrm{den}}}T_b/p^{A_i}T_b,\qquad
A_i\longrightarrow\infty,\qquad A_i+C_{\mathrm{den}}\le n_i-c_b,
\]
for one $C_{\mathrm{den}}\ge0$ independent of $i$ and of all arguments.
For the sign $\pm$, the action at this precision is
$\rho(g)(1+t)^{\pm\tau_{q_i}(g)}$.
To compare two representatives, reduce them to their
common precision. Two families are identified when their
difference tends uniformly to zero on all tuples,
coefficientwise,
along $\mathcal U$. The finite-stage differentials define
a complex $C^\bullet_\adm(M_b^\pm)$.
Local complexes use the chosen decomposition groups.
\textup{(cf.~\cite[Definition~3.3]{OA1})}
\end{definition}

The coefficient action can also be described on the
group of sequences of elements of the $G_{q_i}$, modulo
$\mathcal U$, with $\tau$ the $p$-adic limit of the
$\tau_{q_i}$ and $\rho$ its compact limit. We write
$\psi=(1+t)^\tau$ and
\[
M_b^\pm=(V\otimes_{\Qp}k)\otimes_kR_b(\psi^{\pm1}).
\]
This notation\footnote{The
limiting action $\psi$ is defined on sequences of Galois
elements, and is not a continuous character of $G_K$.} refers to Definition~\ref{def:admissible}. Fixed data unramified outside $S$, such as $\rho$, $\eps$ and
$\mathcal C_p$, have limits in their fixed compact target groups. The
cochains do not, because their Galois groups $G_{q_i}$ vary with $i$;
the ultrafilter selects compatible approximations at each precision. 
\begin{remark}[Comparison with horizontal methods]
Limits along characters of increasing $p$-power order and
auxiliary conductor go back to Wiles's treatment of trivial
zeros \cite{Wi}; limits along auxiliary primes also
occur in Taylor--Wiles patching \cite{TW} and in patched
Euler systems \cite[Section~2]{Swe}. Here the auxiliary
primes play the following role: the condition
$\det(\rho(\gamma)-1)\ne0$ removes inertia at them
(see Lemma~\ref{lem:constant}), and the derivative
information is retained in the coefficient variable $t$.
\end{remark}

\begin{lemma}
\label{lem:constant}
For $j=0,1$, inflation from $G_{K,S}$ induces an
isomorphism
\[
H^j(G_{K,S},V\otimes k)\xrightarrow{\ \sim\ }
H^j\bigl(C^\bullet_\adm(M_1^\pm)\bigr),
\]
and the analogous local maps at the places of $S$ are
isomorphisms. The same holds with $V$ replaced by
$V\otimes\chi_{D'}$, which is unramified at the auxiliary
primes and satisfies $\chi_{D'}(\gamma)=1$.
\textup{(cf.~\cite[Lemma~3.4]{OA1})}
\end{lemma}

\begin{proof}
We first identify the global cohomology in degree one.
Let an admissible class be represented by the continuous
one-cochains $z_i$ of Definition~\ref{def:admissible}.
Their differentials tend uniformly to zero. Multiplying
all $z_i$ by one fixed power of $p$ makes their values
integral; this is the common denominator bound in that
definition. Fix an integer $N\ge1$. We will recover a
cocycle on $G_{K,S}$ modulo $p^N$ by starting at precision
$p^{N+d}$, where $d$ will be independent of $i$ and $N$.
For indices in a set belonging to $\mathcal U$, their
cocycle identities hold modulo $p^{N+d}$, since the
differential errors tend uniformly to zero.

At $b=1$ the tame coefficient character specializes to
one, so the action is just $\rho$. The only extra
ramification allowed in $G_{q_i}=G_{K,Sq_i}$ is at the
primes above $q_i$. Inertia there acts trivially on
the elliptic coefficients, and the cocycle relation
therefore makes $z_i$ a homomorphism on inertia.
The wild inertia is pro-$q_i$, and the prime-to-$p$
part of tame inertia also has zero image in the additive
$p$-primary coefficient group. It remains to treat
the pro-$p$ tame inertia.
For a tame $p$-inertia generator $\sigma_i$, the
Frobenius relation yields
\[
(\rho(\Frob_{\mathfrak q_i})-q_i)z_i(\sigma_i)=0.
\]
The matrices being inverted converge to $\rho(\gamma)-1$, since
$q_i\to1$. This limit is invertible, so the inverse matrices have
uniformly bounded denominators. Choose $d$ clearing
these denominators, also at the conjugate prime.
The displayed relation then makes $z_i(\sigma_i)$ zero
modulo $p^N$. Thus reduction from precision $N+d$ to
$N$ kills inertia at both auxiliary primes, and the
cocycles factor through $G_{K,S}$.

At each fixed precision there are only finitely many
continuous cocycles on $G_{K,S}$ with these finite
coefficients. Indeed, a cocycle together with the
coefficient action defines a homomorphism to a fixed
finite semidirect product. Its kernel cuts out an
extension of bounded degree, unramified outside $S$;
Hermite--Minkowski finiteness implies the assertion.
The ultrafilter selects such cocycles compatibly at
all precisions. Write $c_N$ for the selected cocycle modulo
$p^N$. For each $N$, the reduction of $z_i$ agrees with
the inflation of $c_N$ for a set of indices in $\mathcal U$.
Their inverse limit $z$ is continuous, and $z_i-\inf(z)$
tends uniformly to zero: for each $N$ its values lie in
$p^N$ for $\mathcal U$-almost all $i$. Thus $z$ represents
the original admissible class, not just its finite reductions.
Bounded zero-cochains have compact limits, so
coboundaries are identified as well. Restoring the
fixed denominator leads to coefficients in $V\otimes k$.
Conversely, pulling back a continuous cocycle along
$G_{K,Sq_i}\twoheadrightarrow G_{K,S}$, that is,
inflating it, produces an admissible family. In degree zero,
the assertion is the corresponding statement about
invariants. The local comparison follows the same finite
coefficient argument on the fixed local Galois group,
with no moving prime to remove.
\end{proof}

\begin{remark}
In this comparison the ultrafilter can be replaced by a
diagonal subsequence: there are only finitely many choices
at each of the countably many finite precisions.
\end{remark}

At cochain level, division by $t$ is a shift of
coefficients. In cohomology a class with zero constant
specialization may have a representative whose constant
term is a coboundary rather than zero; one first subtracts
the corresponding twisted coboundary, whose linear
coefficient changes the divided class.
Appendix~\ref{app:cocycle} carries this out for the first
and second divided Heegner classes, and shows that the
corrections vanish in positive degree locally at $p$. The vanishing of $V^{G_K}$ makes
the division unique, and a local left inverse bounds the
local primitives.

\begin{lemma}\label{lem:division}
Let $b\ge2$. Multiplication by $t$, which identifies
$R_{b-1}$ with $tR_b$, and reduction modulo $t$ give an exact
sequence of complexes
\[
0\longrightarrow C^\bullet_\adm(M_{b-1}^\pm)
\xrightarrow{\,t\,}C^\bullet_\adm(M_b^\pm)
\longrightarrow C^\bullet_\adm(M_1^\pm)
\longrightarrow0.
\]
The induced map
\[
H^1\bigl(C^\bullet_\adm(M_{b-1}^\pm)\bigr)
\xrightarrow{\,t\,}H^1\bigl(C^\bullet_\adm(M_b^\pm)\bigr)
\]
is injective, with image the kernel of reduction modulo
$t$. A class $x$ over $R_{b-1}$ satisfies the strict,
respectively finite, local condition at a place above $p$
if and only if $tx$ does. The same holds with $M_b^\pm$
replaced by $M_b^\pm\otimes\chi_{D'}$.
\end{lemma}

\begin{proof}
The maps in the displayed sequence first act on
cochains, before imposing the cocycle condition.
In each cochain degree, lift a constant cochain by
adding zero higher coefficients, or divide a cochain
with zero constant coefficient by shifting its
coefficients. These operations prove exactness of the
sequence of complexes.
At fixed $b$ the losses of precision are bounded.
The degree-zero comparison and $V^{G_K}=0$ give
injectivity in the long exact sequence.
At $w\mid p$ the character is trivial, so the two
local spaces are
\[
H^1(K_w,V\otimes k)\otimes R_b,\qquad
H_f^1(K_w,V\otimes k)\otimes R_b.
\]
The map from truncation $b-1$ is injective both on local
cohomology and on its quotient by the finite subspace.
This proves preservation of the local conditions.

These assertions also hold with bounded representatives.
Choose finitely many global $g_j$ such that
$u\mapsto((\rho(g_j)-1)u)_j$ is injective, using
$V^{G_K}=0$, and choose a linear left inverse over $k$.
If a bounded constant cocycle is a coboundary, evaluating
on these $g_j$ bounds a primitive by one fixed denominator.
At a fixed $p$-place the same argument relies on
$V^{G_{K_w}}=0$ and bounds local primitives. At finite precision these statements hold after reducing the precision
by a fixed amount; the remaining precision still tends to infinity. The
comparison with the fixed Kummer subspace is likewise
finite-dimensional and costs a fixed denominator.
The same arguments apply to $V\otimes\chi_{D'}$, since
$(V\otimes\chi_{D'})^{G_K}=0$ and $\chi_{D'}$ is trivial
on the decomposition groups at $p$, which splits in $K'$.
\end{proof}

\begin{definition}\label{def:deformed-selmer}
Let $S_b^\pm=\Svad(K,M_b^\pm)$ denote the kernel
of localization at $\bar v$, with unrestricted condition
at $v$, unrestricted conditions at the other places
of $S$ and at the primes above $q_i$, and unramified
conditions outside $Sq_i$. Define $H_b^\pm$ in the
same way over $L$: zero localization at the places above
$\bar v$, and unrestricted conditions at the places above
$v$, $S$ and $q_i$.
\end{definition}

The module $S_b^\pm$ deforms the Greenberg Selmer group
$\Sv(K,V)$ over
$K$, and $H_b^\pm$ is its counterpart over $L$, which is
where the theta lift produces classes. The sign $\pm$
refers to the characters $\psi^{\pm1}$. At the fixed places
away from $p$ the local cohomology of $V$ vanishes, so the
unrestricted conditions there are automatic; at the primes $q_i$ this is replaced by
Lemma~\ref{lem:constant}.

For $b=1$, Lemma~\ref{lem:constant} removes the
ramification at the auxiliary primes and identifies
\[
S_1^\pm=\Sv(K,V\otimes k).
\]
The proof of Lemma~\ref{lem:local-nonzero} applies to
the twist $V\otimes\chi_{D'}$ as well, with $\chi_{D'}$
restricted to $G_K$: it is self-dual, extends
to $G_\Q$, and its Bloch--Kato Selmer group over $K$ is
one-dimensional with non-zero localization at $v$ by
Section~\ref{ss:auxiliary-fields}.

Restriction and the quadratic decomposition for $L/K$
give
\[
H_b^\pm\simeq
S_b^\pm\oplus
\Svad(K,M_b^\pm\otimes\chi_{D'}).
\]
Restriction and corestriction can be applied at each
finite stage and commute with the coefficient
differentials. Their two compositions are the sum of
the two conjugates and multiplication by $2$.
The projectors have denominator
$2$, a unit since $p$ is odd. They preserve boundedness
and the stated local conditions, so the decomposition
passes to the admissible complexes. The second summand is
zero for $b=1$ by Lemma~\ref{lem:constant} and the
preceding paragraph; repeated coefficient
division makes it zero for every fixed $b$.
Thus $H_b^\pm\simeq S_b^\pm$. The automorphic
construction can work over $L$ without
changing the arithmetic module whose size is computed
over $K$.

\subsection{Obstructing first-order lifts}\label{ss:obstruction}
\subsubsection{The obstruction pairing}\label{sss:obstruction-pairing}
A first-order lift of $x\in S_1^\pm$ means a class in
$S_2^\pm$ whose reduction is $x$. By the expansion at $b=2$ in
Section~\ref{ss:finite-precision}, its
linear coefficient $x_i'$ solves $\partial x_i'=\mp\tau_{q_i}\cup x$.
The lift must also satisfy the Greenberg local
conditions. Pairing with a class subject to the opposite
local conditions and applying global reciprocity leads to a
necessary condition: a class with a first-order lift lies
in the kernel of the pairing defined below.

The pairing evaluates a cup-product primitive at the
limiting Frobenius element $\gamma$, corrected so that it
depends only on cohomology classes. Following \cite[(3.5)--(3.8) and Lemmas~3.5--3.6]{OA1},
take classes $x,d\in H^1(G_{K,S},V)$ whose
Weil-pairing cup product is locally zero at both
$p$-places. This condition is symmetric in $x,d$.
The groups $H^1(K_w,V)$ at the other places vanish,
and degree-two localization for $\Qp(1)$ is injective.
Indeed, the integral kernel is finite by Poitou--Tate
duality and finiteness of the $S$-class group. It
disappears after tensoring with $\Qp$.
Hence the global cup product is zero.
Choose cocycle representatives and a continuous
primitive $\beta$ with
\[
(\partial\beta)(g,g')=
e\bigl(x(g),\rho(g)d(g')\bigr),
\]
where $e:V\times V\to\Qp(1)$ is the Weil pairing.
The value $\beta(\gamma)$ depends on the representatives;
the invertibility of $\rho(\gamma)-1$ allows a local
correction,
\[
z_\gamma(x,d;\beta)=
\beta(\gamma)-
e\bigl((\rho(\gamma)-1)^{-1}x(\gamma),d(\gamma)\bigr).
\]
Fixing a basis of $\Qp(1)$ lets us view these
evaluations, and the pairing below, as scalars.
Define
\[
H_\gamma(x,d)=z_\gamma(x,d;\beta)
-z_\gamma(x^c,d^c;\beta^c).
\]
Here, for a cochain $f$ with values in $V$ or $\Qp(1)$,
$f^c(g_1,\dots,g_j)=c\cdot f(cg_1c^{-1},\dots,cg_jc^{-1})$,
with $c$ acting through $\rho(c)$, respectively through
$\eps(c)=-1$; since $e$ is Galois equivariant, $\beta^c$
is a primitive for $(x^c,d^c)$.
Two primitives differ by a one-cocycle with values in
$\Qp(1)$. As the class group of $K$ is finite, its class
is a combination of Kummer classes of $S$-units, and its
value at $\gamma$ vanishes, since $\eps(\gamma)=1$ and
$\mathcal R$ contains a basis of the $S$-units modulo
torsion; so $z_\gamma$ is independent of the primitive.
Replacing $x$ by $x+\partial u$ changes the primitive by
$u\cup d$ and the subtracted term by the same evaluation
$e(u,d(\gamma))$. Replacing $d$ by $d+\partial w$ changes the
primitive by $-x\cup w$; with
$\mathbf x=(\rho(\gamma)-1)^{-1}x(\gamma)$, the corrected evaluation
changes by
\[
-e\bigl(\rho(\gamma)\mathbf x,\rho(\gamma)w\bigr)+e(\mathbf x,w)=0,
\]
since $\det\rho(\gamma)=\eps(\gamma)=1$. Thus
$z_\gamma(x,d)$, and hence $H_\gamma$, depends only on the
cohomology classes \textup{(cf.~\cite[Lemma~3.5]{OA1})}.

The pairing $H_\gamma$ is symmetric, $H_\gamma(x,d)=H_\gamma(d,x)$, on this domain
of pairs; it changes sign under conjugation,
$H_\gamma(x^c,d^c)=-H_\gamma(x,d)$; and it is defined on
$\Sv(K,V)\times\Svb(K,V)$, since at each $p$-place one of
the two classes is strict. The larger domain also
contains the pairs $(a,h)$ and $(h^c,h)$ used to compute
the matrix entries. The conjugation identity follows
from the definition. For symmetry, put
$\mathfrak e(g)=e(x(g),d(g))$.
Then $\partial\mathfrak e=d\cup x-x\cup d$, so
$\beta+\mathfrak e$ is a primitive for $(d,x)$. Write $A=\rho(\gamma)-1$,
$\mathbf x=A^{-1}x(\gamma)$ and $\mathbf d=A^{-1}d(\gamma)$.
The corrected evaluations differ by
\begin{align*}
&z_\gamma(d,x;\beta+\mathfrak e)-z_\gamma(x,d;\beta)\\
&\qquad=e(A\mathbf x,A\mathbf d)
       +e(\mathbf x,A\mathbf d)+e(A\mathbf x,\mathbf d)\\
&\qquad=e(\rho(\gamma)\mathbf x,\rho(\gamma)\mathbf d)
       -e(\mathbf x,\mathbf d)\\
&\qquad=(\eps(\gamma)-1)e(\mathbf x,\mathbf d)=0.
\end{align*}
Derived height pairings along the anticyclotomic tower
come from a Bockstein and duality construction of the
same shape; here the character is the tame one, and its
Frobenius elements can be chosen, which makes the pairing
non-degenerate (see Proposition~\ref{prop:obstruction}).

\subsubsection{Global reciprocity and liftable classes}
\label{sss:reciprocity-upper}
\begin{lemma}
\label{lem:lift-kernel}
Let $x\in S_1^\pm=\Sv(K,V\otimes k)$ be the reduction of a
class in $S_2^\pm$, for either sign. Then $H_\gamma(x,d)=0$
for every $d\in\Svb(K,V)$.
\textup{(cf.~\cite[Lemma~3.5]{OA1})}
\end{lemma}
\begin{proof}
We test a first-order lift against an arbitrary class
of the opposite Greenberg Selmer group. Global
reciprocity will express the resulting obstruction
as $H_\gamma(x,d)$.
Write $s=\pm1$ for the coefficient sign, and fix cocycle
representatives $x$ of a class in $\Sv(K,V)$ and $d$ of a
class in $\Svb(K,V)$, and a primitive $\beta$. Represent a
first-order lift of $x$, at stage $i$, by $x+tx_i'$ with
constant coefficient equal to the inflation of $x$
up to a uniformly vanishing error. Subtract a bounded
twisted coboundary as before Lemma~\ref{lem:division},
then reduce the precision so that the error is zero
there. At this precision $\partial x_i'=-s\,\tau_{q_i}\cup x$. Since $\tau_{q_i}$ is a homomorphism and
$\partial\beta=x\cup d$, the Leibniz rule yields
$\partial(x_i'\cup d)=-s\,\tau_{q_i}\cup x\cup
d=\partial(s\,\tau_{q_i}\cup\beta)$, so
\[
Z_i=x_i'\cup d-s\,\tau_{q_i}\cup\beta
\]
is a two-cocycle on $G_{K,Sq_i}$ with values in
$\OO(1)/p^{N_i}$, after scaling by $p^C$. Here $N_i\to\infty$
along $\mathcal U$ and $N_i\le\min(n_i,N_i')-C$, where at
stage $i$ the differential of $x+tx_i'$ and the defect of its
local triviality at $\bar v$ vanish modulo $p^{N_i'}$, and the
constant $C$ absorbs the denominators of $x$, $d$, $\beta$,
$x_i'$ and of the local primitives below. By global reciprocity the
local invariants of $Z_i$ at the places of $S$ and above
$q_i$ sum to zero.

At a place $w\in S$ the character $\tau_{q_i}$ is trivial, so
$x_i'$ is a local cocycle. If $w=v$, or $w\nmid p$, then
$d=\partial\mathbf d_w$ locally with $\mathbf d_w$ bounded,
since $d$ is strict at $v$ and $H^1(K_w,V)=0$ for $w\nmid p$;
thus $Z_i=x_i'\cup\partial\mathbf d_w=-\partial(x_i'\cup
\mathbf d_w)$. If $w=\bar v$, the lift is locally a
coboundary, so $x_i'=\partial u_w$ with $u_w$ bounded, and
$Z_i=\partial(u_w\cup d)$. The archimedean places are complex.
All these invariants vanish.

At $\mathfrak q_i$ the cocycles $x$ and $d$ are unramified.
With $\Frob_i=\Frob_{\mathfrak q_i}$ as in Proposition~\ref{prop:primes}, put
\[
\mathbf x_i=(\rho(\Frob_i)-1)^{-1}x(\Frob_i),\qquad
\mathbf d_i=(\rho(\Frob_i)-1)^{-1}d(\Frob_i);
\]
these are bounded, since $\rho(\Frob_i)\to\rho(\gamma)$, and
$x=\partial\mathbf x_i$, $d=\partial\mathbf d_i$ on the
decomposition group, as both sides agree on $\Frob_i$ and
vanish on inertia. As $\partial(\tau_{q_i}\cup\mathbf
x_i)=-\tau_{q_i}\cup x$, the cochain $x_i'-s\,\tau_{q_i}\cup\mathbf x_i$
is a local cocycle, and its cup product with
$d=\partial\mathbf d_i$ is a coboundary. Hence, up to local
coboundaries,
\[
Z_i\equiv-s\,\tau_{q_i}\cup z_i,\qquad
z_i=\beta-\mathbf x_i\cup d,
\]
where $z_i$ is a local one-cocycle, since
$\partial z_i=x\cup d-\partial\mathbf x_i\cup d=0$.
It is unramified because $\beta$ and $d$ inflate from
$G_{K,S}$. Its Frobenius value is
$z_i(\Frob_i)=z_{\Frob_i}(x,d;\beta)$, the corrected evaluation
with $\Frob_i$ in place of $\gamma$. As $q_i\equiv1\pmod
{p^{n_i}}$, Frobenius acts trivially on $\OO(1)/p^{N_i}$.
Both $z\mapsto\operatorname{inv}(\tau_{q_i}\cup z)$ and
$z\mapsto z(\Frob_i)$ are isomorphisms from
$H^1_{\rm ur}(K_{\mathfrak q_i},\OO(1)/p^{N_i})$ onto
$\OO/p^{N_i}$: the second by definition, the first by local
class field theory, since $\operatorname{inv}(\tau_{q_i}\cup
\delta_u)=\pm\tau_{q_i}(\operatorname{rec}(u))$ for the Kummer
class $\delta_u$ of a local unit $u$ and $\tau_{q_i}$ is
surjective on inertia at $\mathfrak q_i$. They therefore
differ by a unit $\upsilon_i$, and
$\operatorname{inv}(\tau_{q_i}\cup z_i)=\upsilon_i\,z_i(\Frob_i)$.
At $\bar{\mathfrak q}_i$, with Frobenius
$c\Frob_ic$, transport of structure by $c$ yields the same
multiplier $\upsilon_i$, since $c$ inverts $\tau_{q_i}$ and acts by
$-1$ on $\Zp(1)$. The evaluation there is
$z_{c\Frob_ic}(x,d;\beta)=-z_{\Frob_i}(x^c,d^c;\beta^c)$, by
the definition of $f^c$. The two primes above $q_i$
together contribute $-s\,\upsilon_iH_{\Frob_i}(x,d)$, where
$H_{\Frob_i}$ is the expression defining $H_\gamma$ with
$\Frob_i$ in place of $\gamma$.

Global reciprocity shows that $p^CH_{\Frob_i}(x,d)\equiv0\pmod
{p^{N_i}}$. By Proposition~\ref{prop:primes} the values of
$x$, $d$ and $\beta$ at $\Frob_i$ and $c\Frob_ic$ converge to
those at $\gamma$ and $c\gamma c$, so $H_{\Frob_i}(x,d)\to
H_\gamma(x,d)$, while $N_i\to\infty$. Hence
$H_\gamma(x,d)=0$, for either sign $s$.
\end{proof}

\subsubsection{Choosing Frobenius}\label{sss:choosing-frobenius}
\begin{proposition}
\label{prop:obstruction}
Suppose that $\loc_v(H_f^1(K,V))=0$, and let $a,h$ be as in
Proposition~\ref{prop:base-groups}. There is a good element
$\gamma$ for which the matrix of $H_\gamma$ in the bases
$(a,h)$ of $\Sv(K,V)$ and $(a,h^c)$ of $\Svb(K,V)$ is
\[
\begin{pmatrix}0&\kappa\\-\kappa&0\end{pmatrix},
\qquad\kappa\ne0.
\]
For the primes of Proposition~\ref{prop:primes} attached to
such $\gamma$, no non-zero class of $S_1^\pm$ is the
reduction of a class of $S_2^\pm$.
\textup{(cf.~\cite[Lemmas~3.5--3.6]{OA1})}
\end{proposition}
\begin{proof}
First compute the matrix of the pairing in the bases
of Proposition~\ref{prop:base-groups}, with rows indexed
by $(a,h)$ and columns by $(a,h^c)$. We then vary
$\gamma$ while preserving its required abelian data to
make the remaining matrix entry non-zero.
Since $a^c=a$, the conjugation sign implies
$H_\gamma(a,a)=0$; symmetry and the conjugation sign give
$H_\gamma(h,h^c)=H_\gamma(h^c,h)=-H_\gamma(h,h^c)$, hence
$H_\gamma(h,h^c)=0$, and
$H_\gamma(h,a)=H_\gamma(a,h)=-H_\gamma(a,h^c)$. It remains
to make $\kappa=H_\gamma(a,h^c)$ non-zero.

The relevant class is $d^-=h^c-h$.
The classes $a$ and $d^-$ have opposite conjugation
signs. Moreover $\loc_v(d^-)=-\loc_v(h)\ne0$, so they are
independent. Since $a$ is strict at both $p$-places,
the corrected pairing with $a$ is defined for
both $h$ and $h^c$, and bilinearity of $z_\gamma$ yields
\[
\kappa=H_\gamma(a,h^c)
=z_\gamma(a,h^c)-z_\gamma(a,h)
=z_\gamma(a,d^-).
\]
Accordingly, the primitive in the commutator calculation
below is chosen for the pair $(a,d^-)$.

We show that the joint image of the cocycles $a,d^-$ on
$\ker\rho$ spans $V\oplus V$. On the
image of $\rho$, a central scalar $z\ne1$ implies
$H^1(\rho(G_K),V)=0$ by Sah's lemma: the cocycle relation yields
$(z-1)f(g)=(g-1)f(z)$. Restriction to $\ker\rho$ is
therefore injective. The span of the joint image is a
$G_K$-submodule of $V\oplus V$ surjecting onto both factors.
Since $V|_{G_K}$ is absolutely irreducible with
$\operatorname{End}_{G_K}(V)=\Qp$, a proper such submodule is
the graph of a scalar map, and a scalar relation between
the restrictions of $a$ and $d^-$ would contradict the
injectivity of restriction and the independence of $a$ and
$d^-$; hence the joint image spans $V\oplus V$. Passing to the subgroup over $L$ leaves this
span unchanged: on $\ker\rho$ the two cocycles are
homomorphisms, $g^2\in G_L$, and their values at $g^2$
are twice those at $g$.

The image properties used here, namely a non-trivial
central homothety in $\rho(G_K)$, absolute irreducibility of
$V|_{G_K}$ and $\operatorname{End}_{G_K}(V)=\Qp$, follow from
the open image theorem when $E$ has no CM. If $E$ has CM by
$K_{\rm CM}$, then $\rho(G_{KK_{\rm CM}})$ is open in the CM
Cartan subgroup, so it contains an open subgroup of the
scalar homotheties. Since $K_{\rm CM}$ is not equal to
$K$, an element of $G_K$ not in $G_{KK_{\rm CM}}$ exchanges the
two characters of $V|_{G_{KK_{\rm CM}}}$, which are distinct; hence
$V|_{G_K}$ is absolutely irreducible and its commuting
algebra is $\Qp$.

On $\ker\rho\cap G_L$, the primitive satisfies
\[
\beta([g,g'])=
-e(a(g),d^-(g'))+e(a(g'),d^-(g)).
\]
The alternating form on the right is
non-degenerate on $V\oplus V$, so some commutator
$\sigma$ has non-zero primitive value, while
$a(\sigma)=d^-(\sigma)=0$ automatically.
All abelian characters kill $\sigma$.
On $\ker\rho$ the cyclotomic character is trivial,
so the Kummer cocycles of the elements of the list
$\mathcal R$ of Section~\ref{ss:fixed-character}, including
those attached to the ideal-class relations, are
homomorphisms there and also kill this commutator.
Replacing $\gamma$ by $\gamma\sigma^m$ keeps
$\gamma$ good, since $\rho(\sigma)=1$ and
$\mathcal C_p(\sigma)=1$, while changing
the corrected primitive value by a non-zero
multiple of $m$. Some $m$ makes $\kappa\ne0$.
In this way a non-abelian adjustment of $\gamma$ changes the
obstruction value while leaving all fixed abelian data
unchanged. Proposition~\ref{prop:primes} then provides
primes $q_i$ with this refined limiting Frobenius, and
Lemma~\ref{lem:lift-kernel} excludes first-order lifts
of every non-zero initial class.
\end{proof}

The choice of the primes thus depends on the Selmer
classes themselves. By Appendix~\ref{app:duality}, $d^-$
is a relaxed class of $E^D$ over $\Q$, whereas
$a$ comes from $E$ over $\Q$: the obstruction pairs a
locally zero class of $E$ with a relaxed class of the
rank-zero twist. For comparisons of local Selmer
conditions under dihedral twists see also \cite{MR}.

\begin{proposition}
\label{prop:upper}
Take the primes of Proposition~\ref{prop:primes}, with
$\gamma$ as in Proposition~\ref{prop:obstruction} when
$\loc_v(H_f^1(K,V))=0$, and let $b\ge1$. If
$\loc_v(H_f^1(K,V))\ne0$, then $H_b^\pm=0$. If
$\loc_v(H_f^1(K,V))=0$, then multiplication by $t^{b-1}$
induces an isomorphism $H_1^\pm\xrightarrow{\sim}H_b^\pm$;
in particular $tH_b^\pm=0$ and $\dim_kH_b^\pm=2$.
\textup{(cf.~\cite[Proposition~3.7]{OA1})}
\end{proposition}

\begin{proof}
The first case follows from $S_1^\pm=0$ and
Lemma~\ref{lem:division}. In the second case the
reduction $S_b^\pm\to S_1^\pm$ factors through
$S_2^\pm$ when $b\ge2$, so
Proposition~\ref{prop:obstruction} makes it zero.
Lemma~\ref{lem:division} then shows that
$S_b^\pm=tS_{b-1}^\pm$; the inclusion
$tS_{b-1}^\pm\subset S_b^\pm$ holds because
multiplication by $t$ preserves the strict
condition at $\bar v$. Repeating shows that $S_b^\pm$ is the
image of $S_1^\pm$ under $t^{b-1}$.
Multiplication from the shorter truncations is
injective by Lemma~\ref{lem:division}, so this
space is isomorphic to $S_1^\pm$, is killed
by $t$, and has dimension two. The quadratic
decomposition transfers the result to $H_b^\pm$.
\end{proof}

Two different maps occur here. The coefficient inclusion induces the isomorphism
$H_1^\pm\xrightarrow{\,t^{b-1}\,}H_b^\pm$; the reduction
$H_b^\pm\to H_1^\pm$ is zero for $b\ge2$. Thus $H_b^\pm$
is non-zero for every $b$ in the zero-localization case,
although no non-zero initial class lifts. To contradict
these dimensions, a lower bound must give length at
least one in the first case and at least three in the
second.

\section{Heegner points and the vanishing of the toric period}\label{s:heegner}

If $y$ is torsion, the weighted logarithms of the Heegner
points of conductor $q_i$ vanish to order at least one,
and to order at least three when the localization is zero
(see Proposition~\ref{prop:heegner}). The period--logarithm
comparison transfers this vanishing to the toric periods
(see Proposition~\ref{prop:period-log}).

\subsection{Heegner points and the norm relation}\label{ss:cm-points}
Since every prime dividing $N$ splits in $K$, there is an
ideal $\mathfrak n$ of $\OO_K$ with
$\OO_K/\mathfrak n\simeq\Z/N\Z$. Fix a modular
parametrization $\varphi:X_0(N)\to E$ with
$\varphi(\infty)=0$.

\begin{definition}\label{def:heegner-points}
For a positive integer $f$ prime to $N$, let $\OO_f=\Z+f\OO_K$ be
the order of conductor $f$, and let $K[f]$ be its ring-class
field. The \emph{Heegner point of conductor $f$} is the
point $x_f\in X_0(N)(K[f])$ given by the cyclic $N$-isogeny
$\C/\OO_f\to\C/(\mathfrak n\cap\OO_f)^{-1}$, and
\[
y_f=\varphi(x_f)\in E(K[f]),\qquad
y=\Tr_{K[1]/K}\,y_1\in E(K).
\]
\end{definition}
See \cite[Chapter~I, \S\S2--3]{GZ}. When $p\mid N$, we take the $p$-part of $\mathfrak n$ to be
$v^{\ord_p(N)}$. The CM elliptic curves have ordinary
reduction above $p$, since $p$ splits in $K$, and this
choice puts the Heegner points on the component of
$X_0(N)$ at $p$ containing the canonical subgroups, where
the $p$-adic comparison of Section~\ref{ss:primitive}
takes place. The images of cusps under $\varphi$ are
torsion, of fixed order; identities affected by them are
read in $E\otimes\Q$.

For a prime $q\nmid N$ split in $K$, the $q+1$ cyclic
$q$-isogenies from $\C/\OO_K$ consist of the two isogenies
given by the primes above $q$, and $q-1$ isogenies whose
targets have CM by $\OO_q$; the latter form the orbit of
$x_q$ under $\Gal(K[q]/K[1])$, since $\OO_K^\times=\{\pm1\}$.
Applying the Hecke correspondence $T_q$, which acts on $E$
by $a_q=q+1-\#E(\F_q)$, and tracing to $K$ leads to the norm
relation
\begin{equation}\label{eq:norm}
\Tr_{K[q]/K}\,y_q=(a_q-2)\,y\quad\text{in }E(K)\otimes\Q
\end{equation}
\cite[Chapter~I, \S\S2--3]{GZ}, \cite[Proposition~3.9]{OA1}.

\subsection{Weighted Kummer classes}\label{ss:weighted}
Write $\mathcal G_{q_i}=\Gal(K[q_i]/K)$, use the
right-action convention $y^g=g^{-1}y$, and let $\bar g$
be the image of $g$ in $\Delta_{q_i}$ and
$u_{q_i}(g)\in\{0,1,\ldots,p^{n_i}-1\}$ its representative under
$\Delta_{q_i}\simeq\Z/p^{n_i}\Z$.

\begin{definition}\label{def:weighted}
The \emph{weighted Heegner element} and the
\emph{weighted logarithms} are
\begin{align*}
\mathscr Y_{q_i}&=\sum_{g\in\mathcal G_{q_i}}
y_{q_i}^{\,g}\otimes[\bar g]^{-1}
\in E(K[q_i])\otimes_\Z\OO[\Delta_{q_i}],\\
\CL_{q_i}^\pm(E/K)(t)&=
\sum_{g\in\mathcal G_{q_i}}
(1+t)^{\mp u_{q_i}(g)}\log_{E,p}(y_{q_i}^{\,g}).
\end{align*}
The logarithms are taken at the chosen embedding into
$\overline\Q_p$.
\end{definition}
The element $\mathscr Y_{q_i}$ has augmentation $(a_{q_i}-2)y$ in $E(K)\otimes\Q$, by
\eqref{eq:norm}. It is a Heegner element of
Mazur--Tate--Darmon type \cite{MT,Darmon}. The Kummer
map and weighted corestriction to $K$ give finite-stage
classes $\mathcal K_{q_i}^\pm$. After the truncated
substitution of Section~\ref{ss:finite-precision} and
passage to the bounded limit, write
$\mathscr K_{b'}^\pm$ for the resulting class
at level $b'$. Here $q_i$ is the conductor prime, while $b'$ is the truncation level
in $t$; the exact divisions below concern $\mathscr K_{b'}^\pm$. The local
logarithmic images at the finite stages are
$\CL_{q_i}^\pm(E/K)$. 
\begin{remark}[Character convention and moments]
The inverse exponent matches
the right-action convention with the coefficient action
$\rho\psi^{\pm1}$. Changing sign is the involution
$t\mapsto(1+t)^{-1}-1$. The first three coefficients of
$\CL_{q_i}^+(E/K)$, namely the trace, the first weighted
moment and the second weighted moment, are
\[
\sum_g\log_{E,p}(y_{q_i}^{\,g}),\qquad
-\sum_gu_{q_i}(g)\log_{E,p}(y_{q_i}^{\,g}),\qquad
\sum_g\frac{u_{q_i}(g)(u_{q_i}(g)+1)}2\log_{E,p}(y_{q_i}^{\,g}).
\]
All sums are unnormalized (see Remark~\ref{rem:raw}).
\end{remark}

The weighted classes satisfy the finite Kummer condition
at both $p$-places. Since $\tau_{q_i}$ is trivial on the
decomposition groups at $p$, the weight of each retained
degree is constant on their cosets, and the localization
of a weighted class is the Kummer class of a sum of local
norms (see~\eqref{eq:local-norm}).
Lemma~\ref{lem:division} preserves these conditions under
division by $t$. At the other fixed places the local groups
$H^1(K_w,V)$ vanish, and
Lemma~\ref{lem:constant} removes the ramification at the
auxiliary primes in constant specializations. Hence the
constant specialization of every divided class lies in
$H_f^1(K,V)\otimes k$.

The same grouping controls the logarithms. By compactness
of $E(K_v)=E(\Qp)$ there is $C_0\ge0$ with
\[
\log_{E,p}\bigl(E(\Qp)\bigr)\subset p^{-C_0}\Zp,
\]
since a sufficiently small formal subgroup has finite index
and its logarithm is a $\Zp$-lattice in $\Qp$. The
coefficients of $\CL_{q_i}^\pm(E/K)$ are logarithms of points
of $E(\Qp)$, so no bound on the local degrees of $K[q_i]$
at $p$ enters. For the same reason, another choice of
integer representatives depending only on $\bar g$, which
changes the retained weights by multiples of
$p^{n_i-c_b}$, changes these coefficients only by terms of
valuation at least $n_i-c_b-C_0$.

\subsection{Divisions of the weighted classes}\label{ss:heegner-divisions}
The upper bound leaves length two in the zero-localization
case. We therefore need three vanishing logarithmic
coefficients. They arise from three successive
specializations, with the last vanishing only locally.

\begin{definition}\label{def:bstar}
Put
\[
b_*=1\quad\text{if }\loc_v(H_f^1(K,V))\ne0,\qquad
b_*=3\quad\text{if }\loc_v(H_f^1(K,V))=0.
\]
\end{definition}
For a divided class $\mathscr K^\pm_{b'-j,j}$, the second
index counts divisions and the first is the remaining
truncation level. Multiplication by $t$ means the
coefficient inclusion from the shorter truncation, as in
Lemma~\ref{lem:division}. Write $z_j^\pm$ for its constant
specialization. A family of truncated polynomials tends
to zero if each retained coefficient has valuation tending
to $+\infty$ along $\mathcal U$.

\begin{proposition}\label{prop:heegner}
In each fixed degree, the coefficients of
$\CL_{q_i}^\pm(E/K)$ have valuation bounded below
independently of $i$. Suppose that $y$ is torsion. Then for
every $b'\ge2$ the class $\mathscr K_{b'}^\pm$ is uniquely
divisible by $t$, $\mathscr K_{b'}^\pm=t\mathscr K_{b'-1,1}^\pm$.
If moreover $\loc_v(H_f^1(K,V))=0$, then for every $b'\ge3$
it is uniquely divisible by $t^2$,
\[
\mathscr K_{b'}^\pm=t^2\mathscr K_{b'-2,2}^\pm,
\]
and its localizations at the $p$-places are divisible by
$t^3$:
\begin{equation}\label{eq:cubic-local-division}
\loc_w(\mathscr K_{b'}^\pm)
 \in t^3\bigl(H^1(K_w,V\otimes k)\otimes_kR_{b'-3}\bigr),
\qquad w=v,\bar v,
\end{equation}
where $t^3$ denotes coefficient inclusion into level $b'$,
and $R_0=0$. Consequently
\begin{equation}\label{eq:log-vanish}
\CL_{q_i}^\pm(E/K)\longrightarrow0\pmod{t^{b_*}}.
\end{equation}
\textup{(cf.~\cite[Proposition~3.9]{OA1})}
\end{proposition}

These are identities in bounded admissible cohomology. In the
finite sums the constant terms vanish for every $i$, while
the linear and quadratic coefficients tend to zero. The boundary
comparison requires $b'\ge2b_*$.

\begin{proof}
\emph{The first global division.}
The trace relation \eqref{eq:norm} identifies the
augmentation, in $E(K)\otimes\Q$, with $(a_{q_i}-2)y$. Its torsion
error, and this point when $y$ is torsion, lie in the fixed
finite group $E(K)_{\rm tors}$. A fixed power of $p$ kills
their integral Kummer classes. The augmentation is
therefore zero in admissible cohomology with coefficients
$V\otimes k$, and
Lemma~\ref{lem:division} provides the unique first division.
Its specialization $z_1^\pm$ lies in $H_f^1(K,V)\otimes k$:
division preserves the finite conditions at both
$p$-places, Lemma~\ref{lem:constant} removes inertia at the
moving primes, and $H^1(K_w,V)=0$ at the remaining finite
places $w\nmid p$. The same reasoning applies to every
subsequent divided specialization.

\emph{The second global division.}
Suppose the Selmer line has zero localization.
Proposition~\ref{prop:base-groups} implies $r=1$, $a^c=a$
and $H_f^1(K,V)\otimes k=ka$; parity implies $w(E)=-1$.
For a proper fractional ideal $\mathfrak a$ of
$\OO_{q_i}$, write
\[
x(\mathfrak a,\mathfrak n):
\C/\mathfrak a\longrightarrow\C/\mathfrak n^{-1}\mathfrak a.
\]
Here $\mathfrak n$ is read in the order of conductor
$q_i$. Dualizing the conjugate isogeny yields
\begin{equation}\label{eq:CM-conjugation}
x(\mathfrak a,\mathfrak n)^c
 =w_Nx(\mathfrak n\overline{\mathfrak a},\mathfrak n).
\end{equation}
On the right, conjugation inverts the ideal class of
$\mathfrak a$, followed by translation by $[\mathfrak n]$.
On the elliptic quotient,
$\varphi\circ w_N=-w(E)\varphi+Q$ with $Q$ a fixed torsion
cusp image, so the scalar here is $+1$.

Let $c_*$ be conjugation preserving $t$, which exchanges
the coefficient signs, and let $\iota^*$ be the coefficient
map for
\[
\iota(t)=(1+t)^{-1}-1=-t(1+t)^{-1},
\]
which also exchanges the signs. Their composition
$\mathfrak c=\iota^*c_*$ acts on either sign's cohomology,
is semilinear for $\iota$, and reduces to ordinary
conjugation at augmentation. Formula~\eqref{eq:CM-conjugation} and reindexing give
\[
\mathfrak c(\mathscr K_{b'}^\pm)=\mathscr K_{b'}^\pm.
\]
Indeed, the translation by $[\mathfrak n]$ acts trivially at the
working precision, since $\tau_{q_i}$ is trivial at the primes
dividing $N$; the torsion cusp term disappears after inverting $p$.
On the $j$th graded piece of the $t$-adic filtration,
$\mathfrak c$ acts as $(-1)^jc$. Thus the first divided
specialization satisfies $z_1^\pm=-(z_1^\pm)^c$.
Since $z_1^\pm\in ka$ and $a^c=a$, it is zero.
Lemma~\ref{lem:division} provides the second global division.

\emph{The third, local division.}
The next specialization $z_2^\pm$ again lies in $ka$.
It need not vanish globally, but $\loc_w(z_2^\pm)=0$ at
both $p$-places. The local character is trivial, so the
coefficient exact sequence there makes
$\loc_w(\mathscr K_{b'-2,2}^\pm)$ divisible by one further
$t$. For $b'=3$ the twice-divided local class is already zero;
for $b'>3$ the same exact sequence produces its third division.
This proves \eqref{eq:cubic-local-division}.

\emph{The logarithms and their uniform bound.}
Let $D_{q_i,v}\subset\mathcal G_{q_i}$ be the decomposition
group at the chosen place of $K[q_i]$ above $v$, and put
\[
b_{q_i,j}^\pm(g)=[t^j](1+t)^{\mp u_{q_i}(g)}\in\Z.
\]
Since $u_{q_i}(g)$ depends only on $\Delta_{q_i}$ and $\tau_{q_i}$
kills $D_{q_i,v}$, these integers are constant on its cosets.
Thus
\begin{equation}\label{eq:local-norm}
Y_{q_i,j,v}^\pm=
\sum_{g\in\mathcal G_{q_i}/D_{q_i,v}}b_{q_i,j}^\pm(g)
 \sum_{d\in D_{q_i,v}}y_{q_i}^{\,gd}\ \in E(K_v)=E(\Qp).
\end{equation}
Each inner sum is a local norm. Mackey's formula
identifies the raw localized Kummer coefficient with
$\operatorname{Kum}(Y_{q_i,j,v}^\pm)$, and
\[
[t^j]\CL_{q_i}^\pm(E/K)=\log_{E,p}(Y_{q_i,j,v}^\pm).
\]
The fixed bound
$\log_{E,p}(E(\Qp))\subset p^{-C_0}\Zp$ yields the uniform
lower bound for every coefficient. 
The corrected divided classes control these \emph{raw}
local coefficients, as follows. If a
representative begins $c_0+tc_1+t^2c_2$, first remove its
constant coboundary $\partial_\rho b_0$, then its corrected
linear coboundary $\partial_\rho b_1$. The changes to the
linear and quadratic coefficients are
\[
c_1'=c_1-s\tau_{q_i}\rho b_0,\qquad
c_2'=c_2-\binom{s\tau_{q_i}}{2}\rho b_0-s\tau_{q_i}\rho b_1,
\qquad s=\pm1.
\]
Appendix~\ref{app:cocycle} supplies the cochain formulas
and uniform denominators. On $G_{K_v}$, $\tau_{q_i}=0$ at
every stage. The correction terms that mix different degrees vanish
locally. At the degree being removed, subtraction
changes the coefficient by an ordinary local coboundary.
Consequently the local coefficient classes computed from the original
Heegner sums agree with those obtained after the successive divisions. The same
holds at $\bar v$.

For $j<b_*$ the local coefficient classes consequently
vanish in bounded cohomology. Taking the maximum of the
finitely many denominator bounds and the minimum of the
finitely many precisions leads to one fixed $C$ and
precisions $A_i\to\infty$ such that,
after reducing precision by a fixed amount if necessary,
\[
\operatorname{Kum}(p^C Y_{q_i,j,v}^\pm)=0
 \quad\text{in }H^1(K_v,E[p^{A_i}]).
\]
The Kummer injection from $E(K_v)/p^{A_i}E(K_v)$ implies
$p^CY_{q_i,j,v}^\pm\in p^{A_i}E(K_v)$. Applying the logarithm
on this fixed group yields the explicit estimate
\begin{equation}\label{eq:uniform-Kummer-log}
v_p\bigl([t^j]\CL_{q_i}^\pm(E/K)\bigr)
 \ge A_i-C-C_0\longrightarrow+\infty,\qquad j<b_*.
\end{equation}
A fixed integral basis handles extension to $k$.
All losses are independent of $i$, the size of
$\mathcal G_{q_i}$, and the local degree at $p$, since the
sums are unnormalized (see Remark~\ref{rem:raw}).
\end{proof}

The three vanishings can be read as follows.
\begin{center}\small
\begin{tabularx}{\textwidth}{@{}P{0.12\textwidth}P{0.17\textwidth}L@{}}
\toprule
Coefficient & Where it vanishes & Reason after removing lower terms\\
\midrule
$1$ & Globally & The trace is torsion, killed by a fixed
power of $p$.\\
$t$ & Globally & $z_1^\pm$ is both invariant and
anti-invariant under $c$.\\
$t^2$ & At $v,\bar v$ & $z_2^\pm\in ka$ and the Selmer
line has zero localization.\\
\bottomrule
\end{tabularx}
\end{center}

\begin{remark}\label{rem:divisions}
On degree $j$ of the augmentation filtration, character
inversion acts by $(-1)^j$. Higher terms of $\iota(t)$
cannot change the first
surviving class. This is the sign familiar from one-prime
Kolyvagin derivatives \cite{K}.

The conditional ordinary-tower calculation of
Section~\ref{ss:ordinary-cubic} has the same filtration pattern,
although its local character varies at $p$.
\end{remark}

\subsection{Toric periods and uniform vanishing}
\label{ss:period-hypothesis}
We now express this vanishing through toric periods. They
depend on a weight $m$, and they are the periods that
occur in the boundary of the theta lift.

For the fixed character $\mathcal C$ of
Section~\ref{ss:fixed-character} and tame character
$\nu_{q_i}$, put $\eta=\mathcal C^m\nu_{q_i}$, where the positive
integer $m$ varies the holomorphic weight. We pull
characters of the norm-one torus back by $z\mapsto z/z^c$;
subscripts $K,L$ denote these pullbacks. We regard the
universal ring-class character as a character of
$U_1(K/\Q)(\A_\Q)$, trivial on $U_1(K/\Q)(\Q)$, by descent
through the same map; its pullback to the ideles of $K$ is
the universal character attached to $\tau_{q_i}$ by
reciprocity. We write $\nu_{q_i}$ both for the descended
character and for its norm pullback\footnote{Restriction
of an anticyclotomic character to the norm-one ideles,
followed by pullback, would square it. The logarithms, the
periods and the modules $H_b^\pm$ use the same parameter
$\tau_{q_i}$.} to $U_1(L/F)$.

The periods are taken over the CM torus
\[
\mathscr T_K=
\operatorname{Res}_{K/\Q}\mathbf G_m/\mathbf G_m
\simeq U_1(K/\Q),
\]
whose orbits on the modular curve are the CM points of
Section~\ref{ss:cm-points}. Multiplication on the
two-dimensional $\Q$-space $K$ defines its embedding in
$\mathrm{PGL}_2$; before dividing by scalars it is
\[
a+b\sqrt D\longmapsto
\begin{pmatrix}a&bD\\ b&a\end{pmatrix}
\quad\text{in }\GL_2(\Q).
\]
Moreover $K\otimes_\Q F=L$, so
$\mathscr T_K\times_\Q F\simeq U_1(L/F)$; this explains
the norm pullback of characters.

\begin{definition}
\label{def:toric-periods}
Put $[\mathscr T_K]=K^\times\A_\Q^\times\backslash\A_K^\times$.
For $j=0,1$ let $f_j$ be the newform of $E$ and of
$E^{D'}$, respectively, and let $F_{j,q_i,m}$ be the adelic
form attached to the iterated Maass--Shimura derivative $\delta^{m-1}f_j$, with the following choices among the tests of
\cite[\S5.2]{OA1}. At every fixed prime away from $p$,
take the oriented Heegner newvector. This is possible for
both forms because every prime dividing $NN_{f_1}$
splits in $K$. At a prime not dividing the level of $f_j$, this is the spherical
vector.
We restrict the weight branch so that $\mathcal C^m$
is trivial on the fixed finite torus-unit subgroups away
from $p$. At $p$ its Kirillov function before
raising is $\mathbf1_{\Zp^\times}$, so that its classical
expression involves the $p$-depletion
\[
f_j^{[p]}=\sum_{p\nmid n}a_n(f_j)u^n,
\]
with $u$ a cusp parameter (see Section~\ref{ss:primitive});
at $q_i$ it is translated by
$n(1/q_i)=\bigl(\begin{smallmatrix}1&1/q_i\\0&1\end{smallmatrix}\bigr)$
and multiplied by the measure factor $q_i-1$. The
\emph{toric period} is the algebraically normalized
integral
\begin{equation}\label{eq:toric-period}
P_{j,q_i}(m)=\int_{[\mathscr T_K]}F_{j,q_i,m}(x)\,\eta_K^{-1}(x)\,dx.
\end{equation}
We use the classical CM-sum normalization of
\cite[\S5.2]{OA1}, made explicit in
\eqref{eq:period-cm-expression} below.
\end{definition}
The torus quotient for these tests is the ring-class
orbit of conductor $q_i$. Its finite measure and its
differential frames are computed in
Lemma~\ref{lem:actual-cm-sum} below. At $p$ the Kirillov
model of every generic representation contains
$\mathbf1_{\Zp^\times}$, so this test is available at
every reduction type. It corresponds to $f_j^{[p]}$ on the
canonical section. The Maass--Shimura derivative supplies
the holomorphic weight, and its algebraic CM values agree
with those of the Katz derivative in ordinary CM frames
\cite[Section~1.4, Theorem~1.2]{HT}.
The limit $m\to0$ is then the inverse derivative
$\theta^{-1}f_j^{[p]}$.

Weights are taken on a fixed branch of weight space:
positive integers $m$ divisible by $p-1$ and by the
finite torsion orders attached to $\mathcal C$, its compact
$p$-adic avatar and the fixed product character $\xi_0$
\cite[\S4.1]{OA1}. These data determine the branch before the inverse auxiliary
twists are chosen; those twists cancel in the product. On this branch,
positive integers that are $p$-adically close to zero
give characters $x\mapsto x^m$ of $\Zp^\times$ close to
the trivial character; this is what makes
$n^{m-1}\to n^{-1}$ for all $p$-adic units $n$ in
Section~\ref{ss:primitive}. For fixed $i$, letting $m$
tend to zero means taking positive integers on that
branch, arbitrarily large in the usual ordering and
arbitrarily close to zero $p$-adically.

The two limits are taken in a fixed order. For each $i$
the vanishing is required throughout a neighborhood of
zero in the weight, and the precision may depend on $i$;
then $i$ tends to infinity along $\mathcal U$. The
normalized periods may have a fixed denominator;
finite-precision substitutions are made after clearing it,
and the available precisions are reduced by that fixed
amount (cf.~\cite[\S5.2]{OA1}).

\begin{definition}\label{def:uniform-vanishing}
Fix $b\ge1$ and a comparison level $b'\ge2b$, as required
for the boundary estimate of Proposition~\ref{prop:boundary}. Let
$P_{q_i}(m)\in\C_p[\Delta_{q_i}]$ have coefficients of valuation
at least $-C$, with $C$ fixed. Substitution means applying
$X_{q_i}\mapsto1+t$ to $p^CP_{q_i}(m)$ modulo
$(p^{n_i-c_{b'}},t^{b'})$, then dividing by $p^C$.
Its coefficients are thus determined modulo
$p^{n_i-c_{b'}-C}$. The family
\emph{vanishes uniformly to order $b$} if there
are precisions $N_i\to\infty$ along $\mathcal U$, with
$N_i\le n_i-c_{b'}-C$, and neighborhoods $\mathcal W_i$ of
zero on the fixed weight branch, with the following
property. For each $i$ and every sufficiently large
positive integer $m\in\mathcal W_i$, the preceding substitution at level $b'$
takes $P_{q_i}(m)$ to an element whose coefficients of degree
less than $b$ have valuation at least $N_i$. The
neighborhood and the threshold for $m$ may depend on $i$.
\end{definition}

In applying this definition to the boundary calculation,
we also use the uniform denominator bounds through degree
$b'-1$ for both $P_{0,q_i}$ and $P_{1,q_i}$ supplied by
Proposition~\ref{prop:period-log}. These bounds are separate
from the vanishing of the coefficients of $P_{0,q_i}$ below
degree $b$.

Uniformity on a whole neighborhood leaves room to
choose weights that also keep the valuation of the
index-one coefficient of the theta lift bounded above (see
Section~\ref{ss:bhty}).

\subsection{From the logarithms to the toric period}
\label{ss:primitive}
We now prove the period--logarithm comparison at every reduction
type of $E$ at $p$, and deduce the uniform vanishing of the toric
periods. When $p\nmid N$ the comparison is due to
Bertolini--Darmon--Prasanna \cite[Proposition~3.24]{BDP}, who use
Coleman integration; see also \cite{LZZ}. The approach below works
on the canonical section of the ordinary locus and relies on the
operator $U$ in place of Coleman integration. This treats all
reduction types at once.

\subsubsection{A primitive on the canonical section}
Write $N=N'p^a$ with $p\nmid N'$. Let $A$ be the ordinary locus of
$X_0(N')$ over $\C_p$, the affinoid of points with ordinary
reduction, cusps included. Its reduction is irreducible, so $A$ is
connected. An elliptic curve $E'$ over $\OO_{\C_p}$ with ordinary
reduction has, for every $n$, a canonical subgroup $C_{p^n}(E')$ of
order $p^n$, the connected part of $E'[p^n]$. The map
$(E',C)\mapsto(E',C,C_{p^a}(E'))$ identifies $A$ with an affinoid
$X^{\rm can}\subset X_0(N)^{\rm an}$, the canonical section; for
$a=0$ it is $A$ itself, and residue discs of $X^{\rm can}$ are
those of $A$. The cusp $\infty$ lies on $X^{\rm can}$, and so do the
Heegner points of Definition~\ref{def:heegner-points}: for a curve
with CM by an order of $K$, the subgroup killed by $v^a$ is the
connected part of its $p^a$-torsion at the place induced by the
fixed embedding $\overline\Q\hookrightarrow\overline\Q_p$.

The Frobenius lift $\mathsf V$ sends $(E',C,C_{p^a}(E'))$ to the quotient
$E'/C_p(E')$ with the images of $C$ and of $C_{p^{a+1}}(E')$; it is
a finite flat endomorphism of $X^{\rm can}$ of degree $p$ that
reduces to Frobenius. For a function $g$ on $X^{\rm can}$ put
\[
(Ug)(x)=\frac1p\sum_{\mathsf V(y)=x}g(y),
\]
with multiplicities. The points of $\mathsf V^{-1}(x)$ are the quotients of
$x$ by the $p$ subgroups of order $p$ other than the canonical one,
and they lie in a single residue disc, since the reduction of $\mathsf V$
is bijective on $\overline\F_p$-points.

Here $u$ is the cusp parameter at $\infty$ and $\theta=u\,d/du$. We
use the following facts from Katz's theory of $p$-adic modular forms
\cite{Ka73,Katz76}, together with the $q$-expansion principle on
the connected affinoid $X^{\rm can}$. The restriction of $f=f_0$
to $X^{\rm can}$ is a $p$-adic modular form of weight two and tame
level $N'$, with $q$-expansion $\sum a_nu^n$. For such a form $g$
we write $\omega_g$ for the differential attached to it by the
Kodaira--Spencer isomorphism, with $q$-expansion $g(u)\,d\log u$,
and $\mathsf V g$ for the form with $q$-expansion $g(u^p)$, so that
$\mathsf V^*\omega_g=p\,\omega_{\mathsf V g}$. The depleted form is
$f^{[p]}=\sum_re_r\mathsf V^rf$, where the depletion polynomial
$E_p(X)=\sum_re_rX^r$ is
\[
E_p(X)=
\begin{cases}
1-a_pX+pX^2,&a=0,\\
1-a_pX,&a=1,\\
1,&a\ge2.
\end{cases}
\]
We compare varying weights in the common completed
ring of functions on the ordinary Igusa tower, evaluated
in its universal multiplicative differential.
Weight-zero functions descend to $X^{\rm can}$.
The integral expansion principle is applied in this
ring \cite{Ka73,Katz76}.

For $m$ on the fixed branch, $\Theta_m=\theta^{m-1}f^{[p]}$ is a
$p$-adic modular form of weight $2m$ with $q$-expansion
$\sum_{p\nmid n}n^{m-1}a_nu^n$, and the limit
\[
F_0=\theta^{-1}f^{[p]}=\lim_{m\to0}\Theta_m,\qquad
F_0(u)=\sum_{p\nmid n}\frac{a_n}{n}u^n,
\]
is a rigid analytic function on $X^{\rm can}$. It satisfies
$dF_0=\omega_{f^{[p]}}$, and $UF_0=0$ because $U$ acts on
$q$-expansions by $\sum b_nu^n\mapsto\sum b_{pn}u^n$. Only indices
prime to $p$ occur, so the division by $n$ introduces no $p$-adic
denominators; this is the role of depletion.

Let $\omega_E$ be a fixed invariant differential, put
$\varphi^*\omega_E=c_\varphi\,\omega_f$, and let
$\log_{E,p}\colon E(\C_p)\to\C_p$ be the logarithm attached to
$\omega_E$, the unique homomorphism extending the formal logarithm.
In the multiplicative case it is induced, on the Tate
parametrization over a quadratic extension, by the branch
$\operatorname{Log}_{Q_E}$ of the $p$-adic logarithm that kills
the Tate period $Q_E$. Put $L_E=\log_{E,p}\circ\varphi$ on
$X^{\rm can}$.

The next lemma concerns analyticity on a whole residue disc.
Pointwise local analyticity would not suffice: a function with
zero derivative on $\C_p$-points can be locally constant without
being constant on the disc. Analyticity on the disc will make the
derivative identity in Proposition~\ref{prop:primitive} decisive.

\begin{lemma}\label{lem:log-discs}
The function $L_E$ is analytic on every residue disc of
$X^{\rm can}$.
\end{lemma}

\begin{proof}
Let $\mathcal D$ be a residue disc, viewed as an open disc,
and put $h=\varphi|_{\mathcal D}$. We may assume that $h$
is non-constant. We use Berkovich spaces \cite{Berk}:
$h$ is the restriction of the finite morphism $\varphi$ to
the Berkovich open disc $\mathcal D$, which is contractible. If $E$ has potentially good
reduction, in particular if $p\nmid N$, let $\mathcal E$ be a model
with good reduction over a finite extension. The complement in
$E^{\rm an}$ of the Gauss point $\zeta$ of $\mathcal E$ is a
disjoint union of residue discs, on each of which $\log_{E,p}$ is
analytic. If $h(\xi)=\zeta$, then $\xi$ is of type~II and $h$
embeds the function field $\overline\F_p(\widetilde{\mathcal E})$
into the residue field $\widetilde{\mathscr H}(\xi)\simeq
\overline\F_p(T)$, which is impossible by L\"uroth's theorem, since
$\widetilde{\mathcal E}$ has genus one. Hence the connected set
$h(\mathcal D)$ lies in one residue disc. If $E$ has potentially
multiplicative reduction, then over a finite extension
$E^{\rm an}\simeq\mathbf G_m^{\rm an}/Q_E^{\Z}$, and $\log_{E,p}$ is
induced by $\operatorname{Log}_{Q_E}$. As $\mathcal D$ is contractible, $h$
lifts to an invertible analytic function $g$ on $\mathcal D$. In a coordinate
$w$ identifying $\mathcal D$ with $|w|<1$, the series $g=\sum a_nw^n$ has no
zeros, so $|a_n|r^n<|a_0|$ for $n\ge1$ and $r<1$, whence
$|g-a_0|<|a_0|$ on $\mathcal D$. On the disc $|z-a_0|<|a_0|$ the function
$\operatorname{Log}_{Q_E}(z)=\operatorname{Log}_{Q_E}(a_0)+\log(z/a_0)$
is analytic, and so is $L_E=\operatorname{Log}_{Q_E}\circ g$ on $\mathcal D$.
\end{proof}

\begin{proposition}\label{prop:primitive}
On $X^{\rm can}$, the primitive $F_0$ of $f^{[p]}$ satisfies
\begin{equation}\label{eq:primitive-log}
F_0=c_\varphi^{-1}\sum_re_rp^{-r}\,L_E\circ \mathsf V^r.
\end{equation}
\end{proposition}

\begin{proof}
Put $G=\sum_re_rp^{-r}L_E\circ \mathsf V^r$ and $H=G-c_\varphi F_0$. Since
$dL_E=\varphi^*\omega_E=c_\varphi\omega_f$ and
$(\mathsf V^r)^*\omega_f=p^r\omega_{\mathsf V^rf}$, we have
$dG=c_\varphi\omega_{f^{[p]}}=c_\varphi\,dF_0$. By
Lemma~\ref{lem:log-discs}, and since $\mathsf V$ maps residue discs into
residue discs, $G$ is analytic on every residue disc, and so is
$F_0$. Hence $H$ is constant on every residue disc.

We show that $UH=0$. First, $UF_0=0$. For $G$ we use the Hecke
operator at $p$. If $a=0$, then $T_px=\mathsf V(x)+\sum_{\mathsf V(y)=x}y$ as
divisors on $X^{\rm can}$. If $a\ge1$, then $U_px=\sum_{\mathsf V(y)=x}y$,
because the subgroups of order $p$ meeting $C_{p^a}(E')$ trivially
are the non-canonical ones, and $C_{p^a}(E')$ maps onto the
canonical subgroup of each such quotient. Since $\varphi(\infty)=0$,
$T_p\infty=(p+1)\infty$, $U_p\infty=p\infty$, and $T_p$ and $U_p$ act
on $E$ through $a_p$, applying $\log_{E,p}\circ\varphi$ yields
\[
L_E\circ \mathsf V+pUL_E=a_pL_E\quad(a=0),\qquad pUL_E=a_pL_E\quad(a\ge1).
\]
As $U(L_E\circ \mathsf V^{r+1})=L_E\circ \mathsf V^r$, and $a_p=0$ when $a\ge2$,
\[
pUG=
\begin{cases}
pUL_E-a_pL_E+L_E\circ \mathsf V=0,&a=0,\\
pUL_E-a_pL_E=0,&a=1,\\
pUL_E=0,&a\ge2.
\end{cases}
\]
Thus $UH=0$. Write $H(x)=h(\bar x)$, where $\bar x$ is the reduction
of $x$. The points of $\mathsf V^{-1}(x)$ lie in the residue disc of the
unique $\bar x'$ with $\bar x'^{(p)}=\bar x$, so
$(UH)(x)=h(\bar x')$. As $\bar x'\mapsto\bar x'^{(p)}$ is bijective
on ordinary $\overline\F_p$-points, $h=0$.
\end{proof}

The identity agrees with the cusp normalizations
$F_0(\infty)=0=\log_{E,p}\varphi(\infty)$. At a Heegner point
$x(\mathfrak a,\mathfrak n)$ of conductor prime to $Np$, the canonical
subgroup of order $p$ is $v^{-1}\mathfrak a/\mathfrak a$, so $\mathsf V$ maps
it to $x(v^{-1}\mathfrak a,\mathfrak n)$, its translate by the Artin
symbol of $v$. Since $\tau_{q_i}$ is trivial on the decomposition groups
at $p$, $\mathsf V$ permutes the points $x_{q_i}^{\,g}$, $g\in\mathcal G_{q_i}$,
without changing $\bar g$. Summing \eqref{eq:primitive-log} against
the weights of Definition~\ref{def:weighted} yields, in
$\C_p[\Delta_{q_i}]$,
\begin{equation}\label{eq:weighted-primitive}
\sum_{g\in\mathcal G_{q_i}}F_0(x_{q_i}^{\,g})\,[\bar g]^{-1}
=c_\varphi^{-1}E_p(p^{-1})
\sum_{g\in\mathcal G_{q_i}}\log_{E,p}(y_{q_i}^{\,g})\,[\bar g]^{-1},
\end{equation}
whose right-hand coefficients have one fixed denominator
by the local-norm grouping in \eqref{eq:local-norm}. After
clearing that denominator, the finite-precision substitution
$X_{q_i}\mapsto1+t$ is legitimate. Restoring the denominator leads to
$c_\varphi^{-1}E_p(p^{-1})\CL_{q_i}^+(E/K)(t)$ at the working
precision. At augmentation, by
\eqref{eq:norm},
\begin{equation}\label{eq:augmentation}
\sum_{g\in\mathcal G_{q_i}}F_0(x_{q_i}^{\,g})
=c_\varphi^{-1}E_p(p^{-1})(a_{q_i}-2)\log_{E,p}(y).
\end{equation}

\subsubsection{CM evaluation of the toric integrals}
For $j=0,1$ let $\Theta_{j,m}=\theta^{m-1}f_j^{[p]}$, where $f_1$ is
the newform of $E^{D'}$. Its level $ND'^2$ has the same $p$-part as
$N$, and its Heegner points $x_{1,q_i}^{\,g}$ of conductor $q_i$ are
defined as in Section~\ref{ss:cm-points}, since every prime
dividing $D'$ splits in $K$; we write $x_{0,q_i}^{\,g}=x_{q_i}^{\,g}$.
A $p$-adic modular form of weight $2m$ is evaluated at an ordinary
point $x$ together with a trivialization $\varsigma$ of the formal
group of the corresponding curve, and changing $\varsigma$ by
$\lambda\in\Zp^\times$ multiplies the value by $\lambda^{\pm2m}$,
an element of $1+p^{1+v_p(m)}\Zp$ on the branch.

\begin{definition}\label{def:cm-sums}
An \emph{admissible CM sum} for $f_j$ is a family
\[
Q_{j,q_i}(m)=\sum_{g\in\mathcal G_{q_i}}w_{i,m}(g)\,
\Theta_{j,m}\bigl(x_{j,q_i}^{\,g},\varsigma_g\bigr)\,[\bar g]^{-1}
\in\C_p[\Delta_{q_i}],
\]
indexed by $i$ and by $m$ on the fixed branch, where the
$\varsigma_g$ are integral trivializations over $\OO_{\C_p}$ and the weights
$w_{i,m}(g)\in\OO_{\C_p}^\times$ satisfy
$|w_{i,m}(g)-1|\le\epsilon(m)$, with $\epsilon(m)\to0$ as $m\to0$ on
the branch, independently of $i$ and $g$.
\end{definition}

\begin{lemma}\label{lem:actual-cm-sum}
For the oriented newvectors of
Definition~\ref{def:toric-periods}, the toric periods are
given by CM sums:
\begin{equation}\label{eq:period-cm-expression}
P_{j,q_i}(m)=\kappa_{j,q_i}(m)\mathfrak u_{j,q_i}Q_{j,q_i}(m),
\qquad j=0,1,
\end{equation}
where $Q_{j,q_i}$ is an admissible CM sum,
$\mathfrak u_{j,q_i}=[\bar a_{j,q_i}]$ is a group-ring unit
recording the choice of the CM base point, and
$\kappa_{j,q_i}(m)$ is a scalar, determined by the
comparison of CM and Igusa frames and by the period
normalization of \cite[\S\S4.4 and~5.2]{OA1}. The unit
$\mathfrak u_{j,q_i}$ has augmentation one, and both it and
its inverse have integral coefficients after truncated
substitution. The weights of the CM sums may be chosen with
$\epsilon(m)\le p^{C_{\mathcal C}-v_p(m)}$.
\end{lemma}

\begin{proof}
We compute the finite torus quotient before normalizing
its algebraic values. Write
\[
U(q)=\widehat{\OO}_q^\times/\widehat{\Z}^{\,\times}
 \subset \mathscr T_K(\A_{\Q,f}),\qquad
\OO_q=\Z+q\OO_K.
\]
The oriented embedding makes $\widehat{\OO}_K^\times$
preserve the level structures of both newvectors away
from $q$ and $p$. At $q$, use the split torus coordinates
of \cite[\S5.2]{OA1}. If $g_q=n(1/q)$, then
\[
g_q^{-1}\begin{pmatrix}a&0\\0&b\end{pmatrix}g_q
 =\begin{pmatrix}a&(a-b)/q\\0&b\end{pmatrix}.
\]
For $a,b\in\Z_q^\times$ this preserves the spherical
lattice exactly when $a\equiv b\pmod q$.
The stabilizer on the torus is $U(q)$.
The resulting CM objects have conductor $q$, with the
oriented elliptic level structure and canonical $p$-level.
This identifies the orbit, but its base point need not
be the point $x_{j,q}$ fixed in
Definition~\ref{def:heegner-points}. For example, in
coordinates identifying $\OO_K\otimes\Z_q$ with
$\Z_q^2$, the lattice of $\OO_q$ is
\[
 \begin{pmatrix}q&1\\0&1\end{pmatrix}\Z_q^2
 =\begin{pmatrix}q&0\\0&1\end{pmatrix}
   n(1/q)\Z_q^2.
\]
The diagonal factor is a torus translation. Write the base point
of this orbit as $x_{j,q}^{\,a_{j,q}}$ for
$a_{j,q}\in\mathcal G_q$, using CM reciprocity with
the right-action convention of Section~\ref{ss:weighted}.
Consequently
\[
K^\times\backslash\A_{K,f}^\times/
 \bigl(\A_{\Q,f}^\times\widehat{\OO}_q^\times\bigr)
 \simeq\operatorname{Pic}(\OO_q)=\mathcal G_q .
\]
The archimedean character cancels the weight of the
raised form, so its integral contributes the fixed
archimedean normalization. Since
$[U(1):U(q)]=q-1$, multiplication of the torus integral
by $q-1$ yields
\[
(q-1)\frac{\operatorname{vol}(U(q))}
                   {\operatorname{vol}(U(1))}=1.
\]
It leaves
$\operatorname{vol}(U(1))$ times the sum over
$\mathcal G_q$. Reindexing this sum by
$h=a_{j,q}g$ replaces $[\bar g]^{-1}$ by
$[\bar a_{j,q}][\bar h]^{-1}$, giving the factor
$\mathfrak u_{j,q}$ in
\eqref{eq:period-cm-expression}. In particular no factor
$|\mathcal G_q|^{-1}$ is introduced.

At a fixed prime dividing the conductor of $\mathcal C$,
its restriction to torus units has finite order.
Take $m$ divisible by these orders. The character
$\mathcal C^m$ is then trivial on these units, so the same
quotient applies. At a split level prime the oriented
newvector has non-zero toric pairing at weight zero,
given by its diagonal Mellin integral, a non-zero local
central $L$-factor \cite[\S5.2]{OA1}. This also applies to
the primes dividing $D'$, all of which split in $K$.
Hence no deeper fixed local translate is needed for
either elliptic toric period with the fields chosen here.
The other theta tests in Sections~\ref{s:automorphic}--
\ref{s:galois-ext} enter the local comparison factors of
the period identity.

Choose idele representatives for these classes integral
and equal to one at $p$, and transport an Igusa
trivialization by the associated prime-to-$p$ CM
isogenies. Any further change of Igusa frame is by
$\lambda_g\in\Zp^\times$ and contributes
$\lambda_g^{-2m}$. Algebraic normalization of the
Maass--Shimura values in these frames produces the Katz
values $\Theta_{j,m}$ \cite[Section~1.4, Theorem~1.2]{HT}.
The remaining character and frame factors have the form
\[
 w_{i,m}(g)=\alpha_i(g)^m\lambda_g^{-2m}.
\]
Here $\alpha_i(g)$ is the value of the $p$-adic avatar of
$\mathcal C$ on the CM reciprocity representative, with
the inverse prescribed by $\eta_K^{-1}$. These values
belong to the compact unit image of that fixed avatar.
Fixed period-unit choices may be included in the same
compact subgroup. On the chosen torsion branch, powers
of every element of this subgroup tend uniformly to one
as $m\to0$. Indeed, a fixed power puts the subgroup in
$1+p\OO_{\C_p}$, where the logarithm and exponential give
$v_p(w_{i,m}(g)-1)\ge v_p(m)-C_{\mathcal C}$.
The factor $\nu_{q_i}^{-1}$ is $[\bar g]^{-1}$.
Reindexing to the chosen Heegner base point
permutes the weights and the transported frames, so
the same uniform estimate holds for the resulting
admissible sum. If
$\bar a_{j,q_i}=X_{q_i}^{u}$, then the translation and
its inverse substitute to $(1+t)^u$ and $(1+t)^{-u}$.
Their coefficients in every fixed degree are integers,
hence of $p$-adic absolute value at most one. Thus the
translation introduces no denominator or loss of
vanishing order.

This proves the orbit, volume, base-point and weight
assertions; the remaining factor is the scalar
$\kappa_{j,q_i}(m)$.
\end{proof}

The scalar $\kappa_{j,q_i}(m)$ is controlled by the
following uniform bound, quoted from OA1.
\begin{equation}\tag{N}\label{hyp:N}
\parbox{0.86\textwidth}{\emph{Uniform normalization.} There
are a neighborhood $\mathcal W_0$ of zero on the weight branch
and a constant $C$ such that $|\kappa_{j,q_i}(m)|\le p^C$ for
$j=0,1$, all $i$ and all $m\in\mathcal W_0$.}
\end{equation}
In \cite[\S\S4.4 and~5.2]{OA1} the scalar is computed from
the integral CM differentials and the period normalization:
the comparison with Igusa frames contributes powers of fixed
algebraic $p$-units, fixed conductor, ideal-class and measure
denominators are cleared once, and the volume calculation
above accounts for the growing index $q_i-1$. The cleared
square identity of \cite[Lemma~5.2]{OA1}, used in
Section~\ref{ss:rallis}, is a separate statement.

The oriented newvectors are compatible with that identity.
At a fixed split place,
a toric Mellin integral of a fixed vector is a rational
function of the unramified character parameter. Its
value at weight zero is non-zero for both the reference
test and the oriented newvector. Their ratio and its
inverse are therefore bounded on a fixed neighborhood
of zero. Since $\nu_{q_i}$ is trivial at every fixed
place in $S$, this ratio depends only on $m$, and is a
scalar in the full tame group algebra. It can be absorbed
in the cleared factors of Proposition~\ref{prop:boundary}
before substitution. The tests at $p$ and $q_i$ are
already the tests of \cite[\S5.2]{OA1}. A change of
CM base point multiplies the cleared factor on the
period side by
$\mathfrak u_{0,q_i}^{-2}\mathfrak u_{1,q_i}^{-2}$;
this preserves its augmentation and its coefficient
bounds in every fixed truncation. Thus the change
of fixed elliptic toric tests costs one fixed
denominator in that identity and in its local bounds.

\subsubsection{Uniform comparison in weight}
\begin{proposition}
\label{prop:period-log}
Let $Q_{0,q_i}$ and $Q_{1,q_i}$ be admissible CM sums. Their coefficients
lie in $\OO_{\C_p}$, and for every $m$ on the branch the coefficients
of
\[
Q_{0,q_i}(m)-c_\varphi^{-1}E_p(p^{-1})
\sum_{g\in\mathcal G_{q_i}}\log_{E,p}(y_{q_i}^{\,g})\,[\bar g]^{-1}
\]
have absolute value at most $\max(\epsilon(m),p^{-1-v_p(m)})$,
uniformly in $i$; the same bounds hold after the substitution
$X_{q_i}\mapsto1+t$.

For any fixed $b\ge1$, if the coefficients of
$\CL_{q_i}^+(E/K)$ below degree $b$ tend to zero, then
$Q_{0,q_i}$ vanishes uniformly to order $b$. Under
\eqref{hyp:N}, the coefficients of $P_{0,q_i}$ and of
$P_{1,q_i}$ are bounded through every fixed degree,
uniformly in $i$ and in $m\in\mathcal W_0$, and the same
hypothesis on $\CL_{q_i}^+(E/K)$ makes $P_{0,q_i}$ vanish
uniformly to order $b$. In particular, if \eqref{hyp:N}
holds and $y$ is torsion, then $P_{0,q_i}$ vanishes uniformly
to order $b_*$.
\end{proposition}

\begin{proof}
The $q$-expansion of $\Theta_{j,m}$ has the integral coefficients
$n^{m-1}a_n(f_j)$, $p\nmid n$, so by the $q$-expansion principle its
values at ordinary points with trivializations over $\OO_{\C_p}$ are
integral. The Heegner points have good ordinary reduction, since $p$
splits in $K$; the weights are units and the sums are unnormalized,
which proves the first assertion. For $p\nmid n$ and $m$ divisible by
$p-1$ we have $n^m\in1+p^{1+v_p(m)}\Zp$, so the $q$-expansion of
$\Theta_{0,m}-F_0$ has coefficients in $p^{1+v_p(m)}\Zp$, and
$|\Theta_{0,m}(x,\varsigma)-F_0(x)|\le p^{-1-v_p(m)}$ for every
ordinary point $x$ and trivialization $\varsigma$. Hence each
coefficient of $Q_{0,q_i}(m)$ differs from the corresponding
coefficient of the left side of \eqref{eq:weighted-primitive} by at
most $\max(\epsilon(m),p^{-1-v_p(m)})$, and
\eqref{eq:weighted-primitive} implies the bound. The substitution has
integral coefficients, so the bound survives it.

Fix $b\ge1$ and suppose that there are precisions
$N_i'\to\infty$ along $\mathcal U$ such that
all coefficients of $\CL_{q_i}^+(E/K)$ below degree
$b$ have valuation at least $N_i'$.
Choose $C_1\ge0$ with
$|c_\varphi^{-1}E_p(p^{-1})|\le p^{C_1}$, and let
$C\ge0$ clear the denominators of both scalars
$\kappa_{j,q_i}$ in \eqref{hyp:N}. Put
\[
N_i=\min\bigl(N_i'-C_1-C,\ n_i-c_{b'}-C\bigr).
\]
Choose $\mathcal W_i\subset\mathcal W_0$ so that
$\max(\epsilon(m),p^{-1-v_p(m)})\le p^{-N_i-C}$ there.
The coefficients of $Q_{0,q_i}$ below degree $b$
then have valuation at least $N_i+C$.
Multiplication by $\mathfrak u_{0,q_i}$ preserves these
lower-degree valuations, since its substituted
coefficients are integral. Multiplication by
$\kappa_{0,q_i}$ then leads to valuation at least $N_i$
for $P_{0,q_i}$, at the precision allowed
by Definition~\ref{def:uniform-vanishing}.
The remaining coefficients of both periods are bounded
because the CM sums are integral and the scalars have
one common denominator. Since $N_i\to\infty$ along
$\mathcal U$, this proves uniform vanishing at order $b$.
If $y$ is torsion, Proposition~\ref{prop:heegner} supplies
the required logarithmic vanishing for $b=b_*$.
\end{proof}

The approximation in the proposition is uniform in $i$, and the
vanishing holds on whole neighborhoods $\mathcal W_i$ of zero;
the weights can be chosen later inside them to satisfy the
degree conditions \eqref{eq:degrees} of the unary periods as well.

\section{The comparison of the two bounds}\label{s:deduction}

Sections~\ref{s:tame} and~\ref{s:heegner} provide an upper
bound for the modules $H_b^\pm$ and, when $y$ is torsion,
the vanishing of the toric period. We quote the automorphic
lower bound of \cite[\S\S5--9]{OA1}, for the prime system
of Section~\ref{s:tame} and the fixed test vectors at finite
places of \cite[\S\S4--6]{OA1}, in terms of the period
estimate at $b=b_*$, and deduce the odd-prime converse (see
Theorem~\ref{thm:deduction}). Sections~\ref{s:automorphic}
and~\ref{s:galois-ext} describe the proof of the lower
bound in OA1, including the extensions over the full ring
$R_b$, and Appendix~\ref{app:source-map} compares its
hypotheses with the data here.

\subsection{The automorphic lower bound}\label{ss:lower-statement}
\begin{theorem}[Automorphic lower bound]
\label{thm:automorphic}
Let $b=b_*$ be as in Definition~\ref{def:bstar}, and retain
the prime system and the fixed test vectors at finite places of
Sections~\ref{s:tame} and~\ref{s:automorphic}. Fix a comparison level
$b'\ge2b$. Assume that the coefficients of both $P_{0,q_i}(m)$
and $P_{1,q_i}(m)$ through degree $b'-1$ have uniformly
bounded denominators near weight zero.
If $P_{0,q_i}$ vanishes
uniformly to order $b$ in the sense of
Definition~\ref{def:uniform-vanishing}, then
$\dim_kH_b^\pm\ge b$ for at least one sign.
\textup{(cf.~\cite[\S\S5--9]{OA1})}
\end{theorem}

Proposition~\ref{prop:period-log} supplies the denominator
bounds in the theorem under \eqref{hyp:N}.

All boundary and nonconstant coefficients are measured
in the same integral lattice. After the square-root
comparison in Section~\ref{ss:rallis}, let $B_i\to\infty$
be an available boundary precision. The cusp and Hecke
steps may then use
\[
M_i\le\min(B_i,n_i-c_{b'})-C_{\rm loss},\qquad M_i\to\infty,
\]
where $C_{\rm loss}$ depends on the fixed tests and
$b'$. This includes the denominator losses in products
and in inverses in the fixed truncation. The
square-root step itself is used only to obtain
$B_i\to\infty$; it can decrease a valuation by a fixed
factor, as well as a fixed amount.
The resulting injection is over $R_b$, as stated in
Theorem~\ref{thm:length}.

The lower bound measures the order of the period
$P_{0,q_i}$ itself, not that of its square, which
corresponds to the $p$-adic $L$-function of
\eqref{eq:BDP}. A square identity converts order $b$ for
$P_{0,q_i}$ into order $b$ for the boundary of the theta
lift (see Section~\ref{ss:rallis}). This is why the third,
local vanishing in Proposition~\ref{prop:heegner} is
needed: order two only matches the upper bound two, whereas
order three exceeds it.

\subsection{The deduction}\label{ss:deduction}
We compare the bounds for the same auxiliary primes and the same
coefficient sign. The upper
bound holds for both signs; choose the sign supplied by
the quoted automorphic lower bound. Restriction identifies $H_b^\pm$ over $L$ with $S_b^\pm$ over $K$.
The comparison is
\begin{center}\small
\begin{tabular}{@{}llll@{}}
\toprule
Localization of $H_f^1(K,V)$ & Level & Upper bound & Lower bound if $y$ is torsion\\
\midrule
Non-zero & $b=1$ & $\dim_k S_1^\pm=0$ & $\dim_k S_1^\pm\ge1$\\
Zero & $b=3$ & $\dim_k S_3^\pm=2$ & $\dim_k S_3^\pm\ge3$\\
\bottomrule
\end{tabular}
\end{center}

\begin{theorem}
\label{thm:deduction}
Assume the normalization \eqref{hyp:N} and the automorphic
lower bound of Theorem~\ref{thm:automorphic}, both from
OA1. Then for odd $p$,
\[
s_p(E)\in\{0,1\}
\quad\Longrightarrow\quad
\ord_{s=1}L(E,s)=\rank E(\Q)=s_p(E),
\qquad \#\Sha(E/\Q)<\infty.
\]
\end{theorem}

\begin{proof}
Put $r=s_p(E)$, and choose the auxiliary fields and the
prime system of Section~\ref{s:tame}. Suppose that $y$ is
torsion. Propositions~\ref{prop:heegner}
and~\ref{prop:period-log} make $P_{0,q_i}$ vanish uniformly
to order $b_*$, and Theorem~\ref{thm:automorphic} implies
$\dim_kH_{b_*}^\pm\ge b_*$ for at least one sign. By
Proposition~\ref{prop:upper} this dimension is zero if
$b_*=1$ and two if $b_*=3$, a contradiction in either
case. Hence $y$ has infinite order. In particular the
zero-localization case, in which $y$ is torsion by
Proposition~\ref{prop:base-groups}, does not occur.

The Gross--Zagier formula implies $\ord_{s=1}L(E/K,s)=1$.
Since $L(E/K,s)=L(E,s)L(E^D,s)$ and $E^D$ has analytic
rank $1-r$, the analytic rank of $E$ is $r$, and
Kolyvagin's theorem yields $\rank E(\Q)=r$ and the
finiteness of $\Sha(E/\Q)$.
\end{proof}

\section{The theta lift and its Fourier--Jacobi coefficients}\label{s:automorphic}

This section and the next describe OA1's proof of
Theorem~\ref{thm:automorphic}. We quote the automorphic
results, and give the elementary estimates and the deduction
of the length bound for every fixed $b\ge1$.
The construction needs an
automorphic form whose boundary becomes arbitrarily small
while the whole form, suitably normalized, does not. A
theta lift has this property: its boundary is controlled
by the toric period $P_{0,q_i}$, and an index-one
Fourier--Jacobi coefficient has valuation bounded above in
the same integral lattice. Section~\ref{ss:length-statement}
states the lower bound in the form of a module with zero
Fitting ideal. Sections~\ref{ss:unitary-groups}--\ref{ss:bhty}
construct the theta lift and estimate the two coefficients;
Section~\ref{s:galois-ext} passes from the resulting
congruence to cusp forms, Galois representations and
Selmer classes. Three parameters vary: the weight $m$; the
index $i$ of the auxiliary prime, which controls the
conductor and the available precision; and the variable
$t$, which records the retained character coefficients.

\subsection{The role of the theta lift}\label{ss:why-theta}
In the theta construction, the boundary and an interior
coefficient come from two orbits in one Schwartz model: the zero vector leads to the
binary theta lift in the boundary, and a norm-one vector leads,
after torus averaging, to a fixed elliptic period times two unary
theta periods. This separates vanishing and non-vanishing into
explicit factors of one expansion.

The construction still requires common integral lattices,
compatible local tests, estimates at every boundary component
and cusp lifting. Its Rallis comparison rests on Siegel--Weil, and
Wan's Eisenstein construction also involves theta functionals
(see Remark~\ref{rem:char-zero}). The advantage here is the orbit
description of the two coefficients needed for the congruence.

\subsection{The lower bound and Fitting ideals}\label{ss:length-statement}
For a finitely generated module $M$ over a commutative ring
$A$ we use the zeroth Fitting ideal $\Fitt_A^0(M)$, generated
by the $n\times n$ minors of a relation matrix of a
presentation $A^{(I)}\to A^n\to M\to0$; it lies in
$\Ann_A(M)$ and commutes with base change. Presentations
with infinite $I$ are needed in
Section~\ref{ss:length-calculation}, where the limiting
Hecke algebra need not be Noetherian. Over $R_b$, writing
$M\simeq\bigoplus_jR_b/(t^{e_j})$ with $1\le e_j\le b$, one
has $\Fitt^0_{R_b}(M)=(t^{\sum_je_j})$ and
$\Hom_{R_b}(R_b/(t^e),R_b)\simeq(t^{b-e})$. Hence
\begin{equation}\label{eq:fitting}
\Fitt^0_{R_b}(M)=0\quad\Longrightarrow\quad
\dim_k\Hom_{R_b}(M,R_b)=\dim_kM\ge b.
\end{equation}
This is a bound for length; it does not give a free
submodule. For instance, $R_3/(t)\oplus R_3/(t^2)$ has zero
Fitting ideal and length three, but no element generating
a copy of $R_3$.

\begin{proposition}[Congruences and length]\label{prop:congruence-length}
Let $k$ be a field, let $b\ge1$ be an integer, and put $R_b=k[t]/(t^b)$.
Let $\lambda:A\to R_b$ be a map of commutative rings,
and let $\mathcal B$ be a finitely generated $A$-module such that
$\lambda(\Fitt_A^0(\mathcal B))=0$. If an $R_b$-module
$\mathcal H$ admits an injection
\[
\Hom_{R_b}(\mathcal B\otimes_{A,\lambda}R_b,R_b)
 \lhook\joinrel\longrightarrow\mathcal H,
\]
then $\dim_k\mathcal H\ge b$. The Fitting condition
holds in particular when $\mathcal B$ is faithful over
$A$.
\end{proposition}
\begin{proof}
Put $D=\mathcal B\otimes_{A,\lambda}R_b$. Base change
implies $\Fitt^0_{R_b}(D)=0$, so \eqref{eq:fitting} and
the injection give
\[
\dim_k\mathcal H\ge\dim_k\Hom_{R_b}(D,R_b)
 =\dim_kD\ge b.
\]
For the last assertion, use
$\Fitt_A^0(\mathcal B)\subseteq\Ann_A(\mathcal B)$.
\end{proof}

The proposition is purely algebraic. In the application, the Hecke
congruence supplies $\lambda$, while the Galois
construction supplies $\mathcal B$ and the injection
into $\mathcal H=H_b^\pm$. The choice $b=1$ or $3$
is made for the comparison with the arithmetic upper
bound.

\begin{theorem}
\label{thm:length}
Fix $b\ge1$, and retain the prime system and the fixed test vectors at finite places of Sections~\ref{s:tame}
and~\ref{s:automorphic}. Fix $b'\ge2b$. Suppose that
Propositions~\ref{prop:boundary}, \ref{prop:theta-output},
\ref{prop:hecke}, \ref{prop:extension} and
\ref{prop:faithfulness} hold at these levels, with the same
weights, local tests, coefficient lattices and Hecke map
$\lambda:\T\to R_b$.
If $P_{0,q_i}$ vanishes uniformly to
order $b$, then, for at least one sign,
there are a finitely generated $R_b$-module $D_b$ and an
injection
\begin{equation}\label{eq:automorphic-injection}
\Hom_{R_b}(D_b,R_b)\lhook\joinrel\longrightarrow H_b^\pm,
\qquad \Fitt^0_{R_b}(D_b)=0.
\end{equation}
\textup{(cf.~\cite[\S\S5--9]{OA1} for $b=b_*$)}
\end{theorem}

In the application, the denominator bounds through degree
$b'-1$ are supplied by Proposition~\ref{prop:period-log}
under \eqref{hyp:N}. By \eqref{eq:fitting},
Theorem~\ref{thm:length} implies
Theorem~\ref{thm:automorphic}. The boundary estimate is
\cite[\S5]{OA1}, the index-one estimate \cite[\S6]{OA1},
and the cusp and Galois steps \cite[\S\S7--9]{OA1}; for
$b\ne b_*$ the theorem is conditional on their analogues at
that level.

\subsection{The fields, unitary groups, and their embeddings}
\label{ss:unitary-groups}
The lift must retain the elliptic representation both in
its boundary and in its Galois parameter. For a lift from a compact
$U(2)$ to a group of signature $(3,1)$, the boundary is a binary theta lift and the
standard parameter has the shape $2+1+1$. A norm-one
vector of the Hermitian plane has stabilizer $U(1)$, so that the
index-one coefficient is controlled by unary periods. The
groups are those of \cite[\S\S4--6]{OA1}.

Retain the fields of Proposition~\ref{prop:fields}:
$F/\Q$ is real quadratic, $L/F$ is CM, and
$K\subset L$ is imaginary quadratic. All unitary
groups in this section are algebraic groups
over $F$. Their real points have one factor
for each of the two real embeddings of $F$.
The signatures below are specified at each
embedding, with the fixed CM type of OA1. We use the CM
type on $L$ induced by the chosen embedding of $K$, with
$p$-adic type given by the places above $v$. In particular the
distinguished places $w\mid p$ of Section~\ref{ss:theta-representation}
lie above $v$, and their conjugates $\bar w$ are precisely
the places above $\bar v$ at which
Definition~\ref{def:deformed-selmer} has the zero local
condition.

For a Hermitian or skew-Hermitian space $\mathsf X$ over
$L$, $U(\mathsf X)$ denotes its unitary group over $F$.
Multiplying the form by a scalar does not change the
group, but it changes the Weil representation.

The spaces in \cite[\S4.1]{OA1} are
\begin{equation}\label{eq:spaces}
\mathsf A=(L^2,1_2),\qquad
B=(L^2,b_0\sqrt D\,1_2),\qquad W=B\oplus\mathbb H,
\end{equation}
where $\mathbb H=L e\oplus L f$ is a
skew-Hermitian hyperbolic plane and $b_0\in F^\times$
is totally positive and a unit at $p$.
Its additional local norm conditions, needed for
the integral test vectors, are recorded in
Appendix~\ref{app:lattice}. The space
$\mathsf A$ is Hermitian; $B$ and $W$ are
skew-Hermitian. At the real places, multiplying
their skew-Hermitian forms by the chosen
imaginary scalar produces the indicated signatures.
For later use, $\mathsf A^-$ means $\mathsf A$
with its form negated, and $e_1,e_2$ is the
standard basis of $\mathsf A$.

\begin{center}
\small
\begin{tabularx}{\textwidth}{@{}P{0.23\textwidth}P{0.14\textwidth}P{0.16\textwidth}L@{}}
\toprule
Group & Dimension of space over $L$ & Real group at each place & Role\\
\midrule
$U(\mathsf A)$ & $2$ & $U(2)$, compact &
Carries the elliptic automorphic form.\\[3pt]
$U(W)$ & $4$ & $U(3,1)$ &
Carries the holomorphic theta family and the congruent cusp forms.\\[3pt]
$U(B)=U(\mathsf A)$ & $2$ & $U(2)$, compact &
Receives the smaller theta lift in the constant term; equal to
$U(\mathsf A)$ as an isometry group in these coordinates, but in a
different theta pair.\\[3pt]
$U(\mathsf A\oplus\mathsf A^-)$ & $4$ & $U(2,2)$ &
Doubling group for the Rallis identity.\\[3pt]
$\mathscr T_0=U(Le_2)$ & $1$ & $U(1)$, compact &
Stabilizer of $e_1$ in the index-one calculation.\\
\bottomrule
\end{tabularx}
\end{center}
The group $U(W)$ is isotropic over $F$, whereas
$U(\mathsf A)$ and $U(B)$ are anisotropic.

At a finite place $w$ split in $L$, choosing
one factor of $L\otimes_FF_w=F_w\times F_w$
identifies
\[
U(\mathsf A)(F_w)\simeq\GL_2(F_w),\qquad
U(W)(F_w)\simeq\GL_4(F_w).
\]
The finite Hecke parameters and levels below use these
identifications, so local methods for general linear
groups apply. Since $p$ splits completely in $L$,
$F_w=\Qp$ at every $w\mid p$. Non-split finite
places use the unramified unitary models and spherical
vectors specified in \cite[\S4.1]{OA1}.

The theta kernel comes from the commuting actions of two
unitary groups on one symplectic space: for a Hermitian
space $\mathsf X$ and a skew-Hermitian space $\mathsf Y$,
the tensor actions of $U(\mathsf X)$ and $U(\mathsf Y)$ on
$\mathbb W(\mathsf X,\mathsf Y)=\operatorname{Res}_{L/F}
(\mathsf X\otimes_L\mathsf Y)$ form a reductive dual pair.
Two such pairs are used, $U(\mathsf A)\times U(W)$ for the
theta lift and $U(\mathsf A)\times U(B)$ for its constant
term, and the second is obtained from the first by
removing the hyperbolic plane $\mathbb H$. The definite unitary
group acts on both summands of
$\mathbb W(\mathsf A,W)=\mathbb W(\mathsf A,B)\oplus
\mathbb W(\mathsf A,\mathbb H)$. Appendix~\ref{app:dual-pairs}
contains the embeddings, the metaplectic splitting and the
normalizations of additive and splitting characters.

\subsection{From the elliptic modular form to the definite unitary group}
\label{ss:compact-source}
We first transfer the elliptic form to $U(\mathsf A)$.
The two real places of $F$ permit a quaternion algebra
ramified only at infinity, so this transfer requires
no finite discrete-series place.

Write $\pi_{E,M}$ for the base change of $\pi_E$ to a
field $M$.
Let $D_{\rm quat}/F$ be the quaternion algebra
ramified at the two real places and at no finite
place. Its projective multiplicative group is
$PU(\mathsf A)$. The representation $\pi$ of $U(\mathsf A)$ is
obtained by the following transfers:
\[
\begin{tikzcd}[column sep=5em]
\pi_E \arrow[r,"\text{base change}"] &
\pi_{E,F} \arrow[r,"\text{Jacquet--Langlands}"] &
\pi_{D_{\rm quat}} \arrow[r,"\text{projective pullback}"] &
\pi\text{ on }U(\mathsf A).
\end{tikzcd}
\]
The central character is trivial, so the quaternionic
representation descends to the projective quotient
before pullback. The pullback to $U(\mathsf A)(\A_F)$ need
not be irreducible; by $\pi$ we mean its constituent
containing the prescribed local test vectors,
and the multiplicity argument after
Proposition~\ref{prop:binary-lift} leaves a single scalar
for these test vectors. The weight-two discrete series at
each real place transfers to the trivial compact
type. Consequently $\pi$ has trivial archimedean
component and trivial adelic central character.
This is the construction in \cite[\S4.1]{OA1}, using
quadratic base change \cite{AC} and Jacquet--Langlands
transfer \cite{JL}. The condition $K_{\rm CM}\not\subset L$ of
Proposition~\ref{prop:fields} keeps the successive base
changes cuspidal when $E$ has CM; the further passage to
$L$ leads to the factorization of
\eqref{eq:Lfactor}; and
Section~\ref{s:over-K} discusses the construction without
these base changes.

\subsection{The theta lift, its weight, and its parameter}
\label{ss:theta-representation}
Integrating the theta kernel against the compact
automorphic form produces a form on $U(W)$.
The determinant character in the integral determines its weight; the
local Schwartz functions are its finite test vectors.
The integral below is first a classical theta lift at
each finite-order specialization of the tame character;
OA1 assembles these lifts in the full tame group algebra,
with uniform coefficient bounds.

\begin{definition}\label{def:theta-lift}
For a vector $\phi\in\pi^\vee$ and
Schwartz data $\Phi$, define
\begin{equation}\label{eq:theta}
\Theta_{\phi,\Phi,\eta}(g)=
\int_{[U(\mathsf A)]}\phi(h)\,
\theta_\Phi(h,g)\eta^{-1}(\det h)\,dh,\qquad
[U(\mathsf A)]=U(\mathsf A)(F)\backslash U(\mathsf A)(\A_F).
\end{equation}
The theta kernel $\theta_\Phi$ is obtained by applying the Weil
representation to $\Phi$ and summing over the rational points of a
chosen Lagrangian (a maximal isotropic $F$-subspace) in $\mathbb
W(\mathsf A,W)$. The Haar measures are those of
\cite[\S2.3]{OA1}. The quotient $U(\mathsf A)(F)\backslash U(\mathsf A)(\A_F)$ is compact, so
the integral converges.
\end{definition}

The determinant twist in the integral specifies the
type on $U(\mathsf A)$. Two Hecke operators at $p$ will later lead to
the strict local conditions: they isolate the two
character constituents of the parameter while leaving
the elliptic rank-two piece unrestricted. They require a
fixed level of type $(2,1,1)$, defined using the flag
with dimensions two and three in the standard
four-dimensional representation. The places of $L$ above
$p$ in the fixed CM type, that is, the places above $v$, are
called distinguished. At a
distinguished place, choose a fixed $s\ge1$ large enough
for the local vector of $\pi^\vee$, and put
\[
J=\left\{g\in\GL_4(\Zp):
g\equiv
\begin{pmatrix}1_2&*&*\\0&*&*\\0&0&*\end{pmatrix}
\pmod{p^s}\right\}.
\]
The blocks have sizes $(2,1,1)$. So the first
Levi factor has principal congruence level $p^s$,
the other two diagonal factors contain all units,
and the lower blocks have depth $s$.
The depth $s$ is independent of $i$ and $m$.
Define the unnormalized right-coset operators
\[
t_j=\operatorname{diag}(1_j,p^{-1}1_{4-j}),\qquad
U_j=[Jt_jJ],\quad j=2,3
\qquad\text{\cite[(4.9)]{OA1}.}
\]

The weight, the eigenvalues of these operators, and the
standard parameter of the lift are as follows.

\begin{proposition}
\label{prop:theta-parameter}
For the prescribed Schwartz vectors the lift is holomorphic
of weight
\[
\lambda=(m,m,1;-1)
\]
at both real places. At the distinguished split
places above $p$ it is $J$-invariant and satisfies
\begin{equation}\label{eq:Uoriginal}
p^{-2}U_2\Theta=\Theta,\qquad p^{-2}U_3\Theta=\Theta.
\end{equation}
\begin{samepage}
At good split finite places its standard unramified
parameter is
\begin{equation}\label{eq:parameter}
(\pi_{E,L}\otimes\eta_L)\oplus
|\cdot|^{-1/2}\oplus|\cdot|^{1/2}.
\end{equation}
\textup{(cf.~\cite[Lemmas~4.1--4.2 and Proposition~4.3]{OA1})}
\end{samepage}
\end{proposition}

The weight is determined by the vacuum vector of the
Fock model, which carries the determinant twist, and by
polynomials of degree $m-1$ in the $2\times2$ minors of
the positive coordinates; Appendix~\ref{app:dual-pairs}
contains the calculation. The finite parameter is quoted from
\cite[(4.11)]{OA1}; the finite assertions use the split
Schwartz functions of \cite[\S4.3]{OA1}.
Appendix~\ref{app:lattice} explains the two operator
eigenvalues and the dual-monomial lattice used integrally.

Formula~\eqref{eq:parameter} is the local theta
correspondence in dimensions two and four. The elliptic
standard parameter occupies a two-dimensional summand;
the two extra characters are its non-tempered complement
in this lift. After the algebraic Galois normalization, these give the $2+1+1$
blocks used to construct elliptic Selmer classes from extensions of a
character by the elliptic block (see Section~\ref{ss:galois}).

\begin{remark}
At classical character specializations the same block
structure is encoded by the formal Arthur parameter
\[
\Psi_\Theta=(\pi_{E,L}\otimes\eta_L)\boxtimes S_1
\boxplus\mathbf1\boxtimes S_2,
\]
where $S_a$ is the $a$-dimensional irreducible
representation of $\mathrm{SL}_2(\C)$. The $S_2$ block
produces the two norm characters in \eqref{eq:parameter}.
Congruences through non-tempered lifts to obtain Selmer
classes have precedents in the Saito--Kurokawa
construction of \cite{SUSK} and the $U(3)$ construction
of \cite{BCU3}.
\end{remark}

\subsection{The boundary parabolic and Fourier--Jacobi coefficients}
\label{ss:fourier-jacobi}
The comparison needs two coefficients of the theta form:
a boundary constant term, which must become small, and a
coefficient of non-zero index, which must not. Both come
from one Fourier expansion, through different orbits of vectors
in $\mathsf A$.

The central Fourier expansion of the theta kernel is
indexed by the norms $h_{\mathsf A}(x,x)=\alpha$ of vectors
$x\in\mathsf A$. Definiteness makes $x=0$ the only rational
vector of norm zero. Its stabilizer is the whole
group $U(\mathsf A)$, and averaging over the remaining
unipotent variables yields a binary theta lift, which
retains the elliptic representation. At index one, the
stabilizer of $x=e_1$ is only $U(Le_2)$, acting on the
orthogonal line. After the Heisenberg factor is separated,
the remaining theta variables lie in $Le_2\otimes_LB$, and
the decomposition $B=B_1\oplus B_2$ into coordinate lines
leads to two line theta correspondences for the same
stabilizer. The orbit $x=0$ leads to the binary lift, and
the orbit of $e_1$ the two unary periods below.

Let $P$ be the stabilizer of $Le\subset\mathbb H$
in $U(W)$. In the ordered decomposition
$W=Le\oplus B\oplus Lf$, its
Levi subgroup has the explicit embedding
\[
M_P=\operatorname{Res}_{L/F}\GL_1\times U(B)
\lhook\joinrel\longrightarrow U(W),\qquad
(a,g_B)\longmapsto
\operatorname{diag}(a,g_B,(a^c)^{-1}).
\]
Write $N_P$ for the unipotent radical. It is a
Heisenberg group, with central extension
\[
0\longrightarrow Z_P\simeq\mathbf G_a
\longrightarrow N_P
\longrightarrow\operatorname{Res}_{L/F}B
\longrightarrow0.
\]
Hence the remaining unipotent variables form the
four-dimensional $F$-space underlying $B$; their
commutator is measured by its alternating trace
pairing. The Jacobi subgroup $U(B)\ltimes N_P$
is contained in $P$.

The full constant term averages over all of $N_P$.
A Fourier--Jacobi coefficient takes a non-zero
Fourier frequency only in its center and retains
the other Heisenberg variables. In general, the
zero central Fourier coefficient still needs
an average in those remaining variables to give
the full constant term.

\begin{definition}
\label{def:fourier-jacobi}
Choose the coordinate $z(u)$ on $Z_P$ and the
trace additive character $\psi_{\rm add}$ as
in the prescribed mixed polarization. For $\alpha\in F$,
the central Fourier coefficient of a theta
form $\Theta$ is
\[
\Theta_\alpha(g)=
\int_{F\backslash\A_F}
 \Theta(z(u)g)\psi_{\rm add}(-\alpha u)\,du.
\]
For $\alpha\ne0$ this is its Fourier--Jacobi
coefficient, viewed as a function on the Jacobi
subgroup. It still depends on the non-central
Heisenberg variables. The full constant term is
\[
\Theta_P(g)=
\int_{N_P(F)\backslash N_P(\A_F)}\Theta(ng)\,dn.
\]
Since $\mathsf A$ is definite, among non-zero indices
$\alpha$ only those positive at both real embeddings of
$F$ can give non-zero coefficients.
\end{definition}

For each $\eta$, once the local intertwiners and the
reference vector are specified, the binary lift is
encoded by one scalar $S_{q_i}(m)$. At other boundary
representatives, bounded local operators are needed in
addition
(see Proposition~\ref{prop:boundary}).

\begin{proposition}
\label{prop:binary-lift}
The constant term of \eqref{eq:theta} along $P$, with its
prescribed Levi characters removed, is the binary theta
lift from $U(\mathsf A)$ to $U(B)$ of the projected Schwartz
data, and lies in $\pi\otimes\eta(\det)$. For the reference
local intertwiners and their normalized compact automorphic
vector $\phi_\eta^{\rm ref}$, the reference binary lift is a
scalar multiple
\[
\Theta_{q_i}^{\rm bin,ref}(g)=S_{q_i}(m)\phi_\eta^{\rm ref}(g)
\]
in the algebraic CM evaluation frames. At other boundary
representatives the binary contribution is the lift of the
corresponding projected test vectors.
\textup{(cf.~\cite[\S5.1]{OA1})}
\end{proposition}

The proposition rests on three facts. First, the tower
property \cite{Ral} for $W=B\oplus\mathbb H$ identifies the
smaller lift: definiteness of $\mathsf A$ makes $0$ its only
$F$-rational vector of norm zero, so the zero orbit removes
the hyperbolic pair and leaves the oscillator
representation on $\mathbb W(\mathsf A,B)$.

Next, a multiplicity-one argument shows that the lift is a scalar
multiple of the reference vector. Equal-rank local theta
correspondence identifies the binary representation
locally; global multiplicity one is established in
\cite[\S5.1]{OA1}. After removing $\eta(\det)$, Galois
representations of parallel-weight-two Hilbert modular
forms \cite{Carayol,TaylorHMF}, Chebotarev at the places
split in $L$, and strong multiplicity one determine the
quaternionic transfer up to twist by $\omega_{L/F}$. The
Hasse norm theorem and positivity of definite quaternion
norms identify the image of $[U(\mathsf A)]$ in the
projective quaternionic automorphic quotient with the part
cut out by $\omega_{L/F}(\operatorname{Nrd})=1$. The two
twists therefore restrict identically. The prescribed
non-split spherical lines are one-dimensional, leaving a
single scalar once the local maps are fixed.

Finally, uniform estimates for the projected test vectors control all
boundary components: at other cusps the projected
Schwartz data change, and the binary operators and the
terms from rank-deficient matrix strata require the
uniform estimates included in
Proposition~\ref{prop:boundary} and detailed in
Appendix~\ref{app:local-factors}.

\subsection{The Rallis inner product formula and toric periods}
\label{ss:rallis}
Small $P_{0,q_i}$ will make every boundary coefficient small.
This follows from three identities:
\[
\begin{aligned}
S_{q_i}(m)^2&\ \xrightarrow{\ \text{Rallis}\ }\ L(\tfrac12,\pi_{E,L}\otimes\eta_L)\\
&\ \xrightarrow{\ \text{factorization}\ }\
L(\tfrac12,\pi_{E,K}\otimes\eta_K)\,L(\tfrac12,\pi_{E^{D'},K}\otimes\eta_K)\\
&\ \xrightarrow{\ \text{Waldspurger}\ }\ P_{0,q_i}(m)^2P_{1,q_i}(m)^2.
\end{aligned}
\]
The Rallis formula measures the binary theta pairing by a
standard $L$-value over $L$; quadratic base change
factors this value; and Waldspurger's formula expresses
each factor through a toric period. We retain the local
factors in the identity so that its bounds remain uniform
as the weight and conductor vary. The proposition below
contains more than this identity: it also controls
denominators, inverses, the projected operators at other
cusps and the lower strata.

\begin{proposition}
\label{prop:boundary}
Fix a truncation level $b'\ge2b$ for the boundary
comparison. There are cleared factors
$\mathfrak A_{q_i}(m)$ and $\mathfrak B_{q_i}(m)$ in the full
tame group algebra such that
\[
\mathfrak A_{q_i}(m)S_{q_i}(m)^2
=\mathfrak B_{q_i}(m)P_{0,q_i}(m)^2P_{1,q_i}(m)^2.
\]
Through degree $b'-1$, the coefficients of
$S_{q_i}(m)$, both periods and the cleared factors
have uniformly bounded denominators, with the
reference intertwiners of
Proposition~\ref{prop:binary-lift} fixed. After
sufficiently accurate weight approximation at each
stage, the constant coefficient of
$\mathfrak A_{q_i}(m)$ has valuation bounded above, so its
inverse has uniformly bounded denominators at
that truncation. The projected boundary operators
have the corresponding uniform bounds. The
terms from rank-deficient matrices contain
group-ring norm sums; after truncated substitution
they tend to zero as $n_i\to\infty$.
\textup{(cf.~\cite[\S5.1 and Lemma~5.2]{OA1})}
\end{proposition}

The bound on $S_{q_i}$ comes from evaluating the reference binary lift
at a point where a fixed algebraic automorphic form is non-zero.
The determinant-character factors are units,
and division by that value costs a fixed
denominator \cite[\S5.1]{OA1}.

The square of the scalar is measured by the equal-rank
Rallis inner product formula, whose origin can be seen
through the doubling seesaw:
\[
\begin{tikzcd}[column sep=huge,row sep=large]
U(\mathsf A\oplus\mathsf A^-)
 \arrow[r,dash,"\text{dual pair}"] &
U(B) \arrow[d,hook,"\text{diagonal}"]\\
U(\mathsf A)\times U(\mathsf A^-)
 \arrow[u,hook,"\text{block diagonal}"]
 \arrow[r,dash,"\text{dual pair}"'] &
U(B)\times U(B).
\end{tikzcd}
\]
By the seesaw, the pairing of the binary lift with a dual
lift becomes a standard $L$-value. Both
rows act on the oscillator representation for
$(\mathsf A\oplus\mathsf A^-)\otimes_LB$; negating the
form in the second factor yields the dual
oscillator there. Pairing the smaller theta lift of
$\phi$ with the lift of dual data and interchanging the
integrals pairs $\phi(h_1)\phi^\vee(h_2)$ with the theta
integral for $U(\mathsf A\oplus\mathsf A^-)\times U(B)$,
restricted to $U(\mathsf A)\times U(\mathsf A)$. The
Siegel--Weil formula identifies this latter theta
integral with a Siegel Eisenstein value, and the
resulting doubling zeta integral computes the standard
central $L$-value. On the doubled $U(2,2)$,
\cite[\S5.4]{OA1} applies the unitary Siegel--Weil
formula\footnote{The
evaluation point is $s_{n_1,n_2}=(n_1-n_2)/2=0$. This is
the equal-dimension case of the unitary formula in
\cite[Theorems 2.1(i), 2.2(i) and Proposition 5.8(i)]{Yamana},
with proportionality constant $2$. Equivalently,
\cite[Theorem 7.1]{GQT} has $c_{n_1,n_2}=2$ for $r_0=0$
and $s_{n_1,n_2}\le0$. In the notation of
\cite[\S2.3]{GQT}, the doubled space has half-dimension
$n=2$, the anisotropic space has $m=2$, and $d(n)=n$ in the
unitary case; thus $s_{m,n}=0$ and $\tau(H_0)/[L:F]=1$.}
in the equal-rank case $(n_1,n_2,r_0)=(2,2,0)$,
\[
E(0,\Phi)=2I(\Phi),
\]
where $I$ is the theta integral over $[U(B)]$,
convergent because $B$ is anisotropic.
Since $p$ is odd, the constant $2$ is a $p$-adic unit.

Since $\eta_L$ is the pullback of $\eta_K$ by the norm,
the identity
$\operatorname{Ind}_{G_L}^{G_K}\mathbf1=\mathbf1\oplus\chi_{D'}|_{G_K}$
yields
\begin{equation}\label{eq:Lfactor}
L(\tfrac12,\pi_{E,L}\otimes\eta_L)
=L(\tfrac12,\pi_{E,K}\otimes\eta_K)\,
L(\tfrac12,\pi_{E^{D'},K}\otimes\eta_K).
\end{equation}
Waldspurger's formula expresses each factor in
\eqref{eq:Lfactor} in terms of the corresponding elliptic
toric period \cite{Wal}. Only $P_{0,q_i}$
must become small; boundedness of $P_{1,q_i}$ suffices.

The pairing in the Rallis formula is bilinear: it pairs a
binary lift with a dual lift, and the toric formula
initially has the opposite characters $\eta_K^{-1}$ and
$\eta_K$ in its two slots. Following
\cite[\S5.4, after (5.7)]{OA1}, field conjugation on the
oscillator data and the rational normalizer of the
elliptic torus, which acts on $\mathscr T_K$ by inversion,
identify the two paired evaluations. The resulting character values are
units of the tame group algebra, and the local factors are
among the cleared factors; both are absorbed into
$\mathfrak A_{q_i}(m)$ and $\mathfrak B_{q_i}(m)$. This is why
Proposition~\ref{prop:boundary} is an identity between
squares in the same group ring. Its uniform estimates use
\cite[Lemmas~4.5--4.6 and \S\S5.4--5.6]{OA1},
in addition to the scalar identity.
At $p$, matching the character and gamma-factor
orientation in the matrix and toric functional
equations cancels the weight-dependent factors.
At $q_i$ the convention of unnormalized sums avoids
division by $q_i-1$. Appendix~\ref{app:local-factors}
contains these local calculations.

Vanishing is recovered coefficient by coefficient from the square
identity. In a shallow
truncation this would fail: $z^2=0$ in $k[t]/(t^2)$ does
not imply $z=0$. The bounded coefficients and a deeper
truncation make it valid in the limit.

\begin{lemma}
\label{lem:truncation}
Let $b\ge1$ and $b'\ge2b-1$. If $z_i(t)$ has uniformly
bounded coefficients through degree $b'-1$ and
$z_i(t)^2\to0$ through degree $2b-2$, then $z_i(t)\to0$
through degree $b-1$. If the coefficients of $a_i(t)$
through degree $b-1$ have valuation at least $-C_{\rm den}$
and $v_p(a_i(0))\le C_{\rm aug}$, for fixed
$C_{\rm aug},C_{\rm den}\ge0$, then the coefficients of
$a_i(t)^{-1}$ through degree $b-1$ have valuation at least
\[
-B_b,\qquad B_b=bC_{\rm aug}+(b-1)C_{\rm den},
\]
independently of the coefficient fields.
\end{lemma}
\begin{proof}
For the first assertion, the constant coefficient shows
$z_{i,0}^2\to0$ and hence $z_{i,0}\to0$. The coefficient
of $t^{2j}$ is $z_{i,j}^2$ plus products involving a
coefficient of degree less than $j$. Induction and the
uniform lower bounds make those products tend to zero,
so $z_{i,j}\to0$. This argument supplies precisions tending
to infinity, possibly smaller than the initial precisions
by a factor depending on $b$. For the second assertion,
write $a_i(t)=a_i(0)(1+r_i(t))$ with $r_i(t)\in(t)$.
Its coefficients have valuation at least
$-C_{\rm den}-C_{\rm aug}$, and
\[
a_i(t)^{-1}=a_i(0)^{-1}
 \sum_{r=0}^{b-1}(-r_i(t))^r\pmod{t^b}.
\]
The $r$th summand has coefficients of valuation at least
$-C_{\rm aug}-r(C_{\rm den}+C_{\rm aug})$,
which proves the bound.
\end{proof}

If $P_{0,q_i}$ vanishes uniformly to order $b$, then
$P_{0,q_i}^2P_{1,q_i}^2$ vanishes below degree $2b$: in a
coefficient of degree less than $2b$, one of the two
$P_0$ factors has degree less than $b$, while all other
factors are bounded. Proposition~\ref{prop:boundary} and
Lemma~\ref{lem:truncation} make $S_{q_i}$ vanish below
degree $b$. The bounded projected operators do the same
for every boundary coefficient. Since the substitution
$X_{q_i}\mapsto1+t$ is multiplicative only up to errors
whose valuations tend to infinity with $n_i$, each
open-stratum boundary coordinate $Z$ is related to
$S_{q_i}(m)$ in the tame group algebra before substitution. For each such coordinate, the quoted comparison of projected operators
provides a cleared identity
$\mathfrak DZ=\mathfrak NS_{q_i}(m)$ in that group algebra, with uniformly bounded coefficients and with the
augmentation of $\mathfrak D$ non-zero of valuation
bounded above; substituting both sides and inverting
$\mathfrak D$ by Lemma~\ref{lem:truncation} carries the
vanishing of $S_{q_i}$ to $Z$. This assertion at every cusp, with identities before substitution and
the common denominator bounds, is part
of \cite[\S5.5]{OA1}, recorded in
Proposition~\ref{prop:boundary}. For the
group-ring norm
sums from rank-deficient strata, the relevant
coefficients are sums of $\binom{p^{n_i}}{r+1}$ at fixed
$r$; their valuations tend to infinity. The comparison
level $b'\ge2b$ retains all coefficients needed for the
full boundary calculation; the square-root estimate alone
requires only $b'\ge2b-1$. Thus the boundary has the order
$b$ of the period itself, as explained after
Theorem~\ref{thm:automorphic}.

\subsection{The index-one coefficient and two unary theta periods}
\label{ss:positive}
The boundary term is a theta lift of the elliptic representation. At
index one, the orbit calculation instead involves the stabilizer of a
norm-one vector in $\mathsf A$.
It suffices to bound an index-one coefficient at the
augmentation: if an index-one evaluation $a_i(t)$ has
uniformly bounded coefficients and $v_p(a_i(0))$ is
bounded above, then by Lemma~\ref{lem:truncation} it can
be cancelled through every fixed degree with a bounded
loss of precision. For this coefficient we set
$\nu_{q_i}=1$, so $\eta=\mathcal C^m$, while
the weight and conductor prime still vary. The boundary
estimates and the comparison of Hecke eigenvalues retain the full
dependence on $t$.

For $x=e_1$, Witt's theorem makes the rational
norm-one vectors a single $U(\mathsf A)$-orbit.
Their stabilizer fixes $Le_1$ pointwise and acts
on its orthogonal complement:
\[
\mathscr T_0=U(Le_2)\lhook\joinrel\longrightarrow
U(\mathsf A),\qquad
s\longmapsto\operatorname{diag}(1,s).
\]
Unfolding this orbit with the local support
conditions below reduces the coefficient to a
period over $[\mathscr T_0]$. Here and below $[G]=
G(F)\backslash G(\A_F)$ for these groups.

On the remaining coordinates, put
$\mathbb W_j=\mathbb W(Le_2,B_j)$, a symplectic
$F$-space of dimension two. The torus $\mathscr T_0$
acts diagonally on $\mathbb W_1\oplus\mathbb W_2$, through
the two line correspondences $\mathscr T_0\times U(B_j)$,
and the restriction of the Weil representation is the
tensor product of their two Weil representations. The
line correspondences require splitting characters. They
are chosen inverse to each other, so that their product
recovers the binary normalization \cite[\S6.2]{OA1}; see
also \cite{Ku}.

Unfolding the orbit of $e_1$ leaves a Heisenberg theta
factor and the following period over $\mathscr T_0$.

\begin{proposition}
\label{prop:positive-orbit}
For the prescribed finite test vectors and the minor coefficient
of degrees $j_1,j_2$ with $j_1+j_2=m-1$, the
Fourier--Jacobi coefficient of index $1$ is a
first-row Heisenberg theta function times
\begin{equation}\label{eq:FJintegral}
\int_{[\mathscr T_0]}
\phi(s)\eta^{-1}(s)\,
\vartheta_{1,j_1}(sb_1)\vartheta_{2,j_2}(sb_2)\,ds,
\qquad j_1+j_2=m-1.
\end{equation}
Here $b_j\in U(B_j)(\A_F)\simeq U_1(L/F)(\A_F)$
translate the two line-theta arguments,
and the subscripts denote their archimedean degrees.
The known splitting-character factors have been
removed. The first-row factor is non-zero at a fixed
finite set of prime-to-$p$ torsion points;
these finitely many values cost a fixed
denominator.
\textup{(cf.~\cite[Lemma~6.1]{OA1})}
\end{proposition}

The finite set of torsion evaluations and its denominator
loss are independent of $i$ and the weight. In the mixed polarization the first row is
selected by $x=e_1$; its Heisenberg action produces the
first theta function. The remaining row belongs to
$Le_2\otimes_LB$, whose orthogonal decomposition leads to
the two line-theta factors. At infinity, the chosen
minors select their second-row powers of degrees
$j_1,j_2$. The local support choices in
\cite[Lemma~6.1]{OA1} perform this orbit restriction
while preserving the $p$-level and the conductor-$q_i$
test vectors. At $q_i$ the orbit measure is the ratio of the
compact volume in $U(\mathsf A)$ to that in the stabilizer,
as in Remark~\ref{rem:raw}. The non-zero Heisenberg
evaluations are made in the compatible differential
frames.

Three periods have different roles. The boundary period
$P_{0,q_i}(m)$ varies with the tame character and the
weight, and becomes small by the Heegner-point analysis
of Section~\ref{s:heegner}.
In the index-one coefficient, an elliptic torus period is
fixed and non-zero, while two unary theta periods vary
with the degrees. To separate them, choose a finite-order
character $\xi_0$ for which
\[
I_{\mathscr T_0}(\phi,\xi_0)=
\int_{[\mathscr T_0]}\phi(s)\xi_0(s)\,ds\ne0,
\]
allowing a translate in $U(\mathsf A)$ \cite[(6.1)]{OA1}.
A suitable translate makes the restriction
to this compact torus non-zero with the prescribed
local test vectors. Fourier expansion of that restriction
then supplies $\xi_0$.
For characters $\xi_j$ of the two line tori,
identified with $U_1(L/F)$, put
\[
T_j(d)=\int_{[U_1(L/F)]}
\vartheta_{j,d}(s)\xi_j(s)^{-1}\,ds.
\]
The infinity types of $\xi_j$ vary with the degrees;
their finite-order parts will be fixed below.
Averaging \eqref{eq:FJintegral} in $b_1,b_2$ against
$\xi_1^{-1},\xi_2^{-1}$ isolates the chosen Fourier
components of the two line factors. The change of
variables $b_j\mapsto sb_j$, on the compact quotients, then
leads to
\begin{equation}\label{eq:unary-product}
I_{\mathscr T_0}(\phi,\xi_0)\,T_1(j_1)T_2(j_2),
\qquad \xi_1\xi_2=\mathcal C^m\xi_0
\end{equation}
\cite[(6.5)]{OA1}. Thus the \emph{averaged} index-one
evaluation is the product of the three scalar periods
$I_{\mathscr T_0}(\phi,\xi_0)$, $T_1(j_1)$ and $T_2(j_2)$. A single evaluation with bounded valuation is recovered by averaging
over a fixed finite set and using the factor at the moving prime (see the paragraph after \eqref{eq:degrees}); the unaveraged
coefficient is the integral \eqref{eq:FJintegral}.

The unary periods have a line-theta norm formula
involving Hecke $L$-values of $L$. They can be varied
subject to $\xi_1\xi_2=\mathcal C^m\xi_0$, with the
elliptic representation fixed. Recovering a single
index-one coefficient from the averaged identity retains
the Heisenberg evaluation and local factors; their bounds
are established in \cite[\S\S6.1--6.3]{OA1}. This toric
restriction is a low-rank case of the Gross--Prasad
setting; for line-lift criteria see \cite{BFGYYZ}, and
for close unitary groups \cite{HLS}.

\subsection{Non-vanishing of unary periods and bounded valuation}
\label{ss:bhty}
The orbit unfolding and prescribed local supports of
\cite[Lemmas~6.1--6.3]{OA1}, the bounded passage from the average
to a single evaluation, the analytic unit moments and the moving
$q_i$ factors, and their estimates in one common coefficient
lattice are quoted here. We explain how these estimates
interact with characteristic-zero non-vanishing.

The congruence requires a quantitative separation: the
boundary valuations must tend to infinity while an
index-one evaluation has valuation bounded above in the
same lattice. Non-vanishing alone is not enough, since
non-zero values in a varying family can tend to zero
$p$-adically. The non-vanishing theorem below fixes the
finite-order parts of the unary characters; their
unit-restricted moments then vary analytically with the
degrees, and choosing limiting degrees at which both
moments are non-zero bounds their valuations along close
classical approximations. The same weights must also make
the boundary small. Only characteristic-zero
non-vanishing of Hecke $L$-values is used; Remark~\ref{rem:char-zero}
compares this with the Eisenstein congruence method.

Three primes have distinct roles in this subsection:
$p$ is the coefficient prime, a fixed odd prime
$\ell\ne p$ supplies a fixed non-vanishing twist, and
$q_i$ is the varying conductor prime.

We first choose an inverse pair of auxiliary finite-order
twists, preserving the product constraint of
\eqref{eq:unary-product} and the required local test vectors,
for which both unary periods are non-zero. The following
lemma is obtained from the characteristic-zero
non-vanishing theorem of Burungale--He--Tian--Ye
\cite[Theorem~1.1 and Corollary~4.20]{BHTY} and the
line-theta formulas. Since the two twists are inverse to
each other, it would not suffice to know that each line
period is non-zero for infinitely many twists: the two
sets of good twists might be disjoint after inversion.
The theorem excludes only
finitely many characters in each family, so the two
exceptional sets can be avoided simultaneously and one
auxiliary twist works for both line periods.

\begin{lemma}
\label{lem:unary}
The finite-order parts of the line characters
$\xi_1,\xi_2$ of \eqref{eq:unary-product} can be chosen,
ramified only at fixed places away from $p$, such that for
some classical degrees $j_1,j_2$ above a fixed bound
\[
\xi_1\xi_2=\mathcal C^{\,j_1+j_2+1}\xi_0,\qquad
T_1^\times(j_1)\ne0,\qquad T_2^\times(j_2)\ne0,
\]
where $T_j^\times$ denotes the period $T_j$ formed with the
unit-restricted local test vectors of \cite[\S6.2]{OA1}. The
prescribed local test vectors at the other fixed places are
unchanged. The degrees can be chosen with $j_1+j_2+1$
on the fixed branch, that is, divisible by $p-1$ and by
the fixed torsion orders of $\mathcal C$ and $\xi_0$, and divisible
by a prescribed sufficiently large power of $p$; the discs
containing $j_1$ and $j_2$ then correspond under
$s\mapsto-1-s$.
\textup{(cf.~\cite[Lemma~6.2]{OA1})}
\end{lemma}
The torsion congruences and the power of $p$ are fixed
before the two classical degrees are chosen, and the
auxiliary twists are chosen afterwards; they change the
local test vectors but not the width of these discs. At the
fixed split places, which do not include the prime
$\mathfrak l$ chosen below, the auxiliary twists are
unramified.
There they preserve the local characters on units, so the
functionals of unit-restricted test vectors are unchanged,
but they may change the values on a uniformizer; for the
remaining test vectors at these places, non-vanishing after
the twist is the local assertion of \cite[Lemma~6.2]{OA1}.

Write $u_j$ for the unitary standard Hecke
character of the $j$th line correspondence. In the
convention of \cite[\S6.2]{OA1},
$u_j=\chi_{W,j}^{-1}(\xi_j)_L$, where $\chi_{W,j}$ is the
splitting character of the $j$th line correspondence and
$(\xi_j)_L$ is the pullback of $\xi_j$ by $z\mapsto z/z^c$.
Set
\[
\lambda_j=u_j|\cdot|_{\A_L}^{-1/2}.
\]
Let $\omega_{L/F}$ be the quadratic Hecke character of $F$
attached to $L$. Since $u_j$ restricts to $\omega_{L/F}$ on
$\A_F^\times$ and $|\cdot|_{\A_L}$ restricts to the square of
the norm there,
\[
\lambda_j|_{\A_F^\times}
=\omega_{L/F}|\cdot|_{\A_F}^{-1},\qquad
L(1,\lambda_j\nu')=L(\tfrac12,u_j\nu')
\]
for finite-order Hecke characters $\nu'$ of $L$. With the
fixed CM type, the degree
components give $\lambda_j$ the self-dual infinity type of
\cite[\S1.2]{BHTY}, once $j_1,j_2$ exceed a bound fixed by
the splitting characters; this is the choice of
\cite[\S6.2]{OA1}. The line-theta epsilon dichotomy
yields central sign $+1$ for each line separately
\cite[Theorems 3.5, 4.2 and Proposition 4.3]{BFGYYZ}.

Only the characteristic-zero assertion of
\cite[Theorem~1.1]{BHTY} is used, and its tower prime,
denoted $p$ there, is here an auxiliary prime $\ell\ne p$.
Its proof \cite[Corollary~4.20]{BHTY} applies
\cite[Theorem~4.19]{BHTY}, for the split conductor prime
used here, after reduction modulo a further auxiliary
prime. That prime may be taken different from $p$, so no
reduction modulo $p$ is needed, and the valuation theorem
\cite[Theorem~1.4]{BHTY} is not used. Choose a
degree-one prime $\mathfrak l$ of $F$,
split in $L$, above an odd rational prime
$\ell\ne p$ and outside the fixed conductors.
By \cite[Lemma~4.12 and \S4.4.3]{BHTY},
both signs remain $+1$ for all sufficiently
ramified characters in this split-prime tower,
including the inverse-twist family.
With sign $+1$ for each line, the
characteristic-zero non-vanishing applies to both
families of self-dual Hecke characters over the quartic
CM field $L$ in this single-prime $\Z_\ell$-tower. It
leaves only finitely many exceptional finite-order
characters in the anticyclotomic $\Z_\ell$-extension at
$\mathfrak l$, for each of the two inverse-twist families.
Choose $\nu'$ in this extension outside their union. Since
$\ell$ is odd, $\nu'$ has a unique square root among $\ell$-power
characters. Restrict this square root to the
norm-one torus and denote it by $\tau'$.
Then $\tau'_L=\nu'$.
Replacing $(\xi_1,\xi_2)$ by
$(\xi_1\tau',\xi_2(\tau')^{-1})$ preserves their
product and makes both central values non-zero.
At $\mathfrak l$ the local test vectors are chosen after
$\nu'$, with non-zero image in the local theta quotients
of the twisted characters; this is the order of choices
in \cite[Lemma~6.2]{OA1}.
By the line-theta formula and the local calculation with these test vectors
of \cite[Lemma~6.2]{OA1}, the chosen unit-restricted local
functionals detect these non-zero central values, which
leads to the non-zero periods.

Fix these finite-order twists once and for all.
Their conductors are added to $S$ before
Proposition~\ref{prop:primes} is finally applied, in the
order of Section~\ref{ss:fixed-character}.

It remains to pass from non-vanishing at classical degrees
to an upper bound for valuations at the weights used in
the boundary calculation. On units, powers of the
position coordinate vary analytically with the degree on
a fixed $p$-adic branch. On non-units they tend to zero as
the positive integer degree grows. Consequently the moments of the
full second unary test vector at $p$, supported on all integral
positions, approach those of its unit restriction. The
resulting unit moments give analytic functions
$\mathcal T_1,\mathcal T_2$ on fixed degree discs
\cite[Lemmas~4.5 and~6.3]{OA1}.
The integral expansion and differentiation arguments
use \cite{Katz76,KatzCM}; comparison of ordinary
unit-root and CM Hodge projections uses
\cite[Section 1.4, Theorem 1.2]{HT}.
Their non-zero classical values make both functions
non-zero.

The degrees must satisfy $m=j_1+j_2+1$ with $m\to0$. This
fixes only the limiting sum $j_1+j_2=-1$, leaving one free
variable $s$ for the limit of $j_1$. By
Lemma~\ref{lem:unary} the discs containing $j_1$ and $j_2$
correspond under $s\mapsto-1-s$, so
\[
\mathcal T_1(s)\mathcal T_2(-1-s)
\]
is a non-zero analytic function on one closed disc. By
Strassmann's theorem it has only finitely many zeros there.
Restoring the unit restrictions at $q_i$ introduces
finitely many factors
\[
1-\alpha_{iv}\mathcal C_p(\Frob_{iv})^{\pm s}
\]
\cite[Lemma~6.3 and (6.7)]{OA1},
where the $\alpha_{iv}$ have unit limits along the selected system. Here the non-torsion condition on
$\mathcal C_p(\gamma)$ in Proposition~\ref{prop:primes}
enters: the $p$-adic Galois avatar of $\mathcal C$, evaluated
at Frobenius elements, has unit values, and its
logarithm on the fixed branch is non-zero, so the
limiting functions of $s$ are non-constant and non-zero,
and the factors converge to them uniformly on the fixed
disc. Choose $s_0$ in the disc away from the zeros of all
these functions. Then positive integers can be
chosen with
\begin{equation}\label{eq:degrees}
j_{1i}\to s_0,\qquad j_{2i}\to-1-s_0,\qquad
m_i=j_{1i}+j_{2i}+1\to0
\end{equation}
$p$-adically, while all three grow in the usual ordering.
Approximation can be as accurate as the fixed-$i$
boundary calculation requires; in particular $m_i$ can be
taken in the neighborhood $\mathcal W_i$ of
Definition~\ref{def:uniform-vanishing}. The selected
product has valuation bounded above by a constant.

The averages in \eqref{eq:unary-product} recover a
single evaluation with a bounded denominator. At $q_i$
the local test vectors are invariant under the torus units
(see Remark~\ref{rem:raw}), so no averaging is needed there;
the $q_i$-contribution is the local factor controlled
above. Away from $q_i$ the averages run over a fixed
finite set of translates. An average is therefore a fixed
finite combination of evaluations, divided by a fixed
integer. If its valuation is bounded above, so is the
valuation of one of the evaluations, by the
non-archimedean triangle inequality. Since the translates
form a fixed finite set, one of them serves for
$\mathcal U$-almost all $i$.

\subsubsection{Non-vanishing and cancellation}
\label{sss:char-zero-cancellation}
Lemma~\ref{lem:unary} relies on characteristic-zero
non-vanishing to fix the unary twists. The analytic moment
functions, the moving local factors and the choice of
$s_0$ then give index-one evaluations $a_i(t)$ with
\[
v_p([t^j]a_i(t))\ge-C_{\rm den}\quad(0\le j<b),\qquad
v_p(a_i(0))\le C_{\rm aug},
\]
for fixed $C_{\rm aug},C_{\rm den}$. Here $a_i(0)$ is the value of a
\emph{positive-index} coefficient at the trivial tame
character. It need not be a unit modulo $p$. If a scalar relation
makes $a_i(t)x_i(t)$ zero modulo $p^{N_i}$, then
Lemma~\ref{lem:truncation} implies
\[
v_p([t^j]x_i(t))\ge N_i-B_b,
\qquad B_b=bC_{\rm aug}+(b-1)C_{\rm den}.
\]
Since $b$ is fixed, this loss is fixed. For example,
\[
(p+t)^{-1}=p^{-1}-p^{-2}t+p^{-3}t^2\pmod{t^3}.
\]
The coefficient $p+t$ can be cancelled at
order three at a cost of three powers of $p$.

For the Hecke application, clear denominators by one fixed
power of $p$ and write $\Theta_i$ for the integral theta
form and $g_i$ for a congruent cusp form. The cusp
lifting step of Section~\ref{ss:cusp-lift} supplies
\[
\Theta_i\equiv g_i\pmod{p^{N_i}}.
\]
For a polynomial $h$ in the selected Hecke operators,
let $\lambda_i(h)$ be its value on the comparison
eigenvalues. The eigenrelations give
\[
h\Theta_i\equiv\lambda_i(h)\Theta_i\pmod{p^{N_i}}.
\]
If $h$ acts as zero on all cusp forms, then $hg_i=0$.
The two congruences, followed by the selected index-one
evaluation, give
\[
\lambda_i(h)a_i(t)\equiv0\pmod{p^{N_i}}.
\]
Cancellation shows that the comparison values satisfy
the cuspidal Hecke relations modulo $p^{N_i-B_b}$.
Thus precisions $N_i\to\infty$ still tend to infinity
after the coefficient is cancelled. The later descent
to the selected characteristic-zero systems relies on a
separate uniform annihilator, as explained in
Section~\ref{sss:hecke-descent}.

The characteristic-zero non-vanishing theorem supplies
the non-zero unary periods, while the uniform estimates
permit their use at the same weights as the small
boundary. These estimates include the bounded measures defining the moments and the decay of non-unit
contributions
\cite[Lemmas~4.5 and~6.3]{OA1}, the local tests detecting
the non-zero central values \cite[Lemma~6.2]{OA1},
the factors at $q_i$ \cite[Lemma~6.3 and (6.7)]{OA1},
and the common coefficient lattice of
Proposition~\ref{prop:theta-output}.
Choosing weights near one non-zero limiting product
provides the upper valuation bound used above.

\begin{remark}[Comparison with Iwasawa divisibility]
\label{rem:char-zero}
In a congruence proof of a full Iwasawa divisibility,
one seeks a Fourier--Jacobi functional coprime to the
$p$-adic $L$-function at the height-one primes under
consideration. An integral statement including the
prime above $p$ can require modulo-$p$ non-vanishing;
the relevant results include
\cite{HidaNV,Finis,HsiehNV,HsiehEis}.
After inverting $p$ that prime disappears, but the other
height-one primes remain. Non-vanishing at augmentation
does not by itself control all of them. For example, for
$\Lambda_0=\OO[[u]]$ and $k=\operatorname{Frac}(\OO)$,
\[
\Lambda_0[1/p]\subsetneq k[[u]],\qquad
\widehat{(\Lambda_0)_{(u)}}\simeq k[[u]].
\]
The element $p+u$ is invertible in every fixed
$k[u]/(u^b)$, but its formal inverse has unbounded
denominators as $b\to\infty$, so it is not invertible
in $\Lambda_0[1/p]$. Cancellation works at every fixed
$b$; the converse deduction requires $b=1$ and $3$.

This distinction concerns the divisibility being
proved, rather than the choice of theta or Eisenstein
series. Wan's Eisenstein construction already permits a
rational theta functional whose value is a fixed
non-zero scalar times an Iwasawa unit
\cite[Remark~1.4]{W}. Such a scalar is invertible after
inverting $p$; a unit modulo $p$ is a stronger condition.
The Hecke $L$-values used here select the unary periods,
and no global central value is divided out in the
boundary identity of Proposition~\ref{prop:boundary}.
\end{remark}

The replacements of test vectors needed for local Galois
control use a further result of OA1, a spanning statement
with bounded denominators \cite[Lemma~6.4]{OA1} at the
finitely many fixed places concerned. A determinant witnessing this spanning property is non-zero at weight
zero, so its valuation stays bounded above as $m_i\to0$.

\begin{proposition}
\label{prop:theta-output}
Let $b=b_*$ and suppose that $P_{0,q_i}$ vanishes uniformly
to order $b$. Then the weights and test vectors can be chosen
with the following properties at truncation level $b$:
\begin{enumerate}
\item all theta coefficients in the ordinary
differential frames and dual-monomial lattices
have one uniform denominator bound;
\item the infimum of the valuations of the retained
boundary coefficients, over all boundary representatives,
tends to $+\infty$;
\item at augmentation, one index-one
coefficient has an evaluation in an integral differential frame
whose valuation is bounded above;
\item the fixed $p$-level and operators
\eqref{eq:Uoriginal}, the unramified parameters
\eqref{eq:parameter}, and the local controls
at the fixed bad places and $q_i$ hold simultaneously.
\end{enumerate}
\textup{(cf.~\cite[Proposition~6.5]{OA1})}
\end{proposition}

The local controls in (4) are used for the Galois
representations in Section~\ref{s:galois-ext}, and are
those of \cite[\S\S6.4--6.5]{OA1}. At the upper block
levels of type $(2,2)$, the normalized Jacquet module of
the final $\GL_2$ block has spherical data
$|\cdot|^{-1/2}\oplus|\cdot|^{1/2}$. Its central operator
is the double coset expanding that block by
$\varpi_v^{-1}1_2$, for a local uniformizer $\varpi_v$,
and has invertible comparison value. At the designated
places where the elliptic local representation is an
unramified twist of Steinberg, the level is the parahoric
of type $(3,1)$.

The separation between the boundary and the interior
survives normalization of the whole form. Let $v_i$ be the infimum of the valuations of
all retained coefficients, $v_i^\partial$ that of the
boundary coefficients, and $v_i^+$ the valuation of the
selected index-one evaluation at $t=0$. The estimates give
$v_i-v_i^+\ge-C$ and $v_i^\partial-v_i^+\to+\infty$.
Evaluation in these frames costs at most a fixed
denominator $C_{\rm ev}$, so $v_i\le v_i^++C_{\rm ev}$.
Hence
\[
-C\le v_i-v_i^+\le C_{\rm ev},\qquad
v_i^\partial-v_i\longrightarrow+\infty.
\]
Normalizing by the content of the whole form therefore
leaves an index-one evaluation of bounded valuation while
every boundary valuation tends to infinity.

\section{Congruences with cusp forms and Galois extensions}\label{s:galois-ext}

The theta estimates of Proposition~\ref{prop:theta-output}
give a congruence between the theta form and cusp forms.
This section describes how OA1 turns that congruence into
Selmer classes: the cusp forms have Galois representations
close to a reducible parameter, and an off-diagonal block
produces extensions whose length is the lower bound of
Theorem~\ref{thm:length}.

\subsection{From the small boundary to cusp forms}
\label{ss:cusp-lift}
The theta estimates give a cusp section modulo
increasing powers of $p$ on the ordinary locus of the
auxiliary unitary Shimura variety. To obtain Galois
classes, first lift it to characteristic-zero cusp forms
by raising the weight with a Hasse invariant, then pass
to the Hecke algebra detected by the selected cuspidal
eigensystems. The congruence must survive both steps over
the full truncated ring: its $t$-coefficients will
measure the length of the extension module.

\subsubsection{Lifting to characteristic zero}\label{sss:cusp-lift}
Let $\T_i^0$ be the integral order generated by
the prescribed Hecke operators on the relevant
space of characteristic-zero cusp forms.
The ordinary locus used here is that of the PEL Shimura
variety of $U(W)$. It is non-empty because the unitary
datum is totally split at $p$; no ordinarity of $E$ is
involved. We use Lan's integral moduli spaces and compactifications \cite{Lan},
and Serre--Tate theory \cite{KatzST} for the ordinary coordinates.
\cite[Lemma~7.1 and \S7.1]{OA1} specifies the canonical component
at the $p$-level $J$. The depth $s$ is fixed; after one fixed
coefficient extension containing the required $p^s$th roots of
unity, the remaining flag and frame data are finite \'etale data
on the multiplicative character group. In the boundary charts
they do not ramify the central Fourier parameter.

The available precision must be shared between the
boundary estimate and the losses in the following steps.
Choose precisions $M_i\to\infty$ below the available
boundary precision and with
\[
M_i\le n_i-c_{b'}-C_{\rm loss},
\]
where $b'\ge2b$ is the retained boundary level
and $C_{\rm loss}$ absorbs the fixed denominator
and comparison losses. Vanishing of the boundary makes
the theta section a cusp section modulo $p^{M_i}$
on the ordinary locus. Integrality and vanishing modulo
$p^{M_i}$ are read off from expansions, or from evaluations
at prime-to-$p$ torsion points, on the ordinary cusp
charts. Passing from these to the section itself needs
the joint Fourier--Jacobi expansion at level $J$ to be
injective modulo a uniformizer. The argument of
\cite[\S7.1, after Lemma~7.1]{OA1} works with a cusp on each canonical
ordinary component: vanishing of the reduced expansions detects
divisibility by a uniformizer, and iteration yields the assertion
at every finite precision. Lemma~7.3 there then turns the positive
Fourier--Jacobi coefficients into a cusp section in the same
coefficient bundle. Both assertions apply coefficientwise over
$\OO[t]/(p^{M_i},t^b)$ and after finite coefficient extension.

Multiplication by a sufficiently high power of a lift of
the Hasse invariant extends the section and produces a
characteristic-zero cusp lift, congruent to it, in weight
\[
\lambda_i'=(m_i+H_i,m_i+H_i,1+H_i;-1-H_i),
\]
where $H_i$, a multiple of $p-1$, is the parallel
weight of this power. We use $H_i$ to record the weight
shift. The exponent can be
taken divisible enough that this power of the Hasse lift
is $1$ modulo $p^{M_i}$ in the ordinary multiplicative
frames, and with $H_i\ge3$; the last condition is needed
for the transfer in Section~\ref{ss:transfer}. The coefficient module keeps
the same degree $m_i-1$ in the minors; only its
determinant and opposite-line factors change. The same
coefficient lattice can be used before and
after the shift. These facts are proved in
\cite[Lemmas~7.2--7.5]{OA1}.

\subsubsection{Normalizing the Hecke operators}\label{sss:hecke-normalization}
After the weight shift, the normalized comparison
eigenvalues of the two operators at $p$ must remain one,
and the operators must preserve the same integral
lattice. For $\lambda'=(\lambda'_1,\lambda'_2,
\lambda'_3;\lambda'_4)$, \cite[\S7.4]{OA1} takes
\[
\widetilde U_2=p^{-(2+\lambda'_3+\lambda'_4)}U_2,
\qquad
\widetilde U_3=p^{-(3+\lambda'_4)}U_3.
\]
At the original weight these are both $p^{-2}U_j$; after
the weight shift the exponents are $2$ and $2-H_i$. These
powers come from the trace in the Hecke correspondence and
the pullback of the Hodge differentials
(see Appendix~\ref{app:lattice}). The normalized operators
preserve the integral coefficient lattice used for the
theta estimates and cusp lifting. Multiplication by the
Hasse lift intertwines them at the chosen precision, so
their comparison values remain $1$ after the weight
shift.

\begin{proposition}
\label{prop:hecke}
Under the conclusions of Proposition~\ref{prop:theta-output},
the comparison eigenvalues of the theta lift
define maps
\[
\lambda_i^0:\T_i^0\longrightarrow
(\OO/p^{M_i})[t]/(t^b),
\]
with uniformly bounded losses of precision.
They descend, after such a bounded loss, to
the orders $\T_i$ attached to the characteristic-zero cuspidal systems
used for Galois representations.
The unramified values are
\eqref{eq:parameter}, and
$\lambda_i(\widetilde U_2)=
\lambda_i(\widetilde U_3)=1$.
\textup{(cf.~\cite[Propositions~7.6 and~8.9]{OA1})}
\end{proposition}

\subsubsection{Hecke relations and descent}\label{sss:hecke-descent}
Proposition~\ref{prop:hecke} has two parts: the
comparison values must define a map on the initial cusp
Hecke order $\T_i^0$, and this map must descend to the
order $\T_i$ of the selected systems. Both use bounded
inverses; the second also requires an annihilator of the
kernel of $\T_i^0\to\T_i$.

The first part is the cancellation calculation of
Section~\ref{sss:char-zero-cancellation}, applied to
the selected index-one evaluation $a_i(t)$. A polynomial
relation annihilating the cusp lift yields
$\lambda_i(h)a_i(t)\equiv0$ at the working precision.
Lemma~\ref{lem:truncation} then makes $\lambda_i(h)$
zero after the fixed loss $B_b$, while retaining every
coefficient of degree less than $b$.

For the second, the comparison must also kill the kernel
of $\T_i^0\to\T_i$. A uniform annihilator of this kernel
comes from the local controls in
\cite[Lemmas~8.7--8.8]{OA1}. Its comparison value has
constant term of bounded valuation, so the same inverse
estimate applies. The proof rests on the binary and parahoric
calculations of Proposition~\ref{prop:theta-output} at
the fixed ramified places and at $q_i$. This makes the
comparison map factor through $\T_i$.

\subsection{Weak transfer and Galois representations}
\label{ss:transfer}
For each selected cuspidal system we need a
four-dimensional Galois representation with its
polarization, and with enough local information at $p$ to
produce flags and to control ramification.
Proposition~\ref{prop:cuspidal-galois} provides such a representation and
states the available local compatibility. The
standard transfer of a cuspidal unitary representation
need not be cuspidal on $\GL_4$; its cuspidal factors
supply the Galois representation, which therefore need
not be irreducible.

Write $\operatorname{WD}$ for the Weil--Deligne functor and
$\operatorname{rec}$ for the geometrically normalized
local Langlands parameter; $\mathrm{F\text{-}ss}$ denotes
Frobenius semisimplification. The Weil--Deligne
representation of a local Galois representation is formed
with the geometric Frobenius, so that it is compared with
$\operatorname{rec}$ in the same normalization; the
unramified characters $\operatorname{unr}$ in the local
flags are likewise evaluated at geometric Frobenius. In the
cohomological calculations, as in the rest of the notes,
Frobenius elements are arithmetic. In this subsection $u$ denotes a
place of $F$; at a split place we write $u=w\bar w$ in $L$.
The local parameters are transported to
$\overline{\Q}_p$ through a fixed coefficient
identification $\overline{\Q}_p\simeq\C$.

\begin{proposition}
\label{prop:cuspidal-galois}
For every characteristic-zero cuspidal system
$\varpi$ selected by Proposition~\ref{prop:hecke},
there is a continuous semisimple representation
\[
\rho_\varpi:G_L\longrightarrow\GL_4(\overline{\Q}_p),
\qquad \rho_\varpi^c\simeq\rho_\varpi^\vee\eps^{-3}.
\]
It is de Rham above $p$, hence potentially
semistable there. At a distinguished
place its increasing de Rham weights are
\[
(h_1,h_2,h_3,h_4)=
(1-m_i-H_i,\ 2-m_i-H_i,\ 2-H_i,\ 1+H_i).
\]
It is unramified at finite places non-split
over $F$. At every finite split place $u=w\bar w$,
including $u\mid p$, its local parameter satisfies
the comparison
\[
\operatorname{WD}(\rho_\varpi|_{G_{L_w}})^{\mathrm{F\text{-}ss}}
\preceq
\operatorname{rec}_w(\varpi_u\otimes|\det|^{-3/2}).
\]
For $w\mid p$, $\operatorname{WD}$ is formed from
the potentially semistable module $D_{\mathrm{pst}}$.
Here $\preceq$ means equality of semisimplified
Weil representations together with domination
of the monodromy partitions on each inertial
class.
\textup{(cf.~\cite[Proposition~8.5]{OA1})}
\end{proposition}

The proof of the proposition has three parts. For the
existence of a weak transfer, it combines Clozel--Delorme
pseudocoefficients \cite{CD} at the two real places with
Labesse's weak base change \cite[Corollary 5.3]{La}, which
provides matching at split and unramified places under his
sign property $(*)$. The sign property follows from the
unitary-dual results of Salamanca Riba and
Adams--Johnson \cite{SR,AJ}. The gap between the relevant
infinitesimal coordinates is $2H_i-1\ge5$, which is why the
Hasse weight shift is chosen to satisfy $H_i\ge3$. In outline, a
term of the Adams--Johnson resolution \cite{AJ} attached
to a non-compact Levi subgroup would place the coordinate
of the negative direction in a consecutive string of
length at least two, so that the next coordinate exceeds
it by one; the gap excludes such terms, and the terms for
compact Levi subgroups have the required sign
\cite{CD,SR}. The exclusion of non-compact blocks and the resulting
sign property are the assertion of
\cite[Lemma~8.1]{OA1} used here. The transfer
retains the local standard parameters at split and
unramified places and the full infinitesimal character.
Two hypotheses of different kinds enter.
\cite[Theorem~5.1]{La} is stated for inner forms over a
totally real field of degree at least two, here
$[F:\Q]=2$; \cite[Remark~5.2]{La} leaves the case of $\Q$
outside the proof. Separately, OA1 relies on the fact that $U(W)$ is
quasi-split at every finite place, with spherical data at
the non-split places, for the particular local matching;
in this setting the simple trace formula requires no
weighted fundamental lemma \cite[Lemma~8.1]{OA1}.
Section~\ref{ss:automorphic-K} returns to both points.

For the Galois representation, the
resulting formal standard transfer has cuspidal factors
$\tau_\beta$ on $\GL_{d_\beta}(\A_L)$, with positive
integers $a_\beta$ and $\sum_\beta d_\beta a_\beta=4$,
and shifted blocks
\[
\boxplus_\beta\ \boxplus_{s\in S_{a_\beta}}
\tau_\beta|\det|^s,
\qquad
S_a=\{(1-a)/2,(3-a)/2,\ldots,(a-1)/2\}.
\]
By \cite[Lemma~8.2 and Proposition~8.3]{OA1}, these
factors are regular algebraic and conjugate-self-dual
after the prescribed parity-correcting twists.
The Galois theorems of
\cite{BGHT,CH,BLGGT} apply to those cuspidal
factors \cite[Theorem~8.4]{OA1}. Undoing the twists
by algebraic Hecke characters and taking their
direct sum yields $\rho_\varpi$ and the displayed
weights of \cite[(8.3)--(8.6)]{OA1}.

Finally, the monodromy comparison is an upper
bound; the binary and Steinberg arguments of
\cite[\S8.4]{OA1} control the inertia itself.

\subsection{The local flag at $p$ and additive reduction}
\label{ss:local-p}
Recall that the places of $L$ above $p$ in the fixed CM
type, at which the level $J$ and the operators
$\widetilde U_2,\widetilde U_3$ are defined, are called distinguished; we write $\bar w$ for their conjugates. The
unit eigenvalues of these two operators determine the slopes of the
final character constituents. The resulting contacts between the Newton
and Hodge polygons give a stable flag, leaving a
two-dimensional piece for the elliptic representation.
That piece need not be ordinary, so the reduction type of
$E$ at $p$ is unrestricted. The flag has a character quotient at the distinguished places and a
subline at their conjugates; this asymmetry later produces the strict
local condition.

The flag is obtained in each characteristic-zero field
component. The Selmer classes are defined over $R_b$, so their local condition
must hold over this whole ring. The flag alone therefore does
not give the local condition, and
Section~\ref{sss:local-splitting} carries the identities
from the field components to $R_b$.

\begin{proposition}
\label{prop:local-flag}
At each distinguished $w\mid p$, the
representation $\rho_\varpi$ has a stable flag
\[
0\subset W_{2,w}\subset W_{3,w}\subset W_{4,w}
=\rho_\varpi|_{G_{L_w}},\qquad \dim W_{j,w}=j.
\]
Its last quotient has character
\[
X_w=\eps^{-h_4}\operatorname{unr}
 \bigl(\widetilde U_3(\varpi)^{-1}\bigr),
\]
where $\operatorname{unr}(a)$ takes geometric
Frobenius to $a$. At the conjugate place there
is a first subline of character
$Y_{\bar w}=X_w^{-c}\eps^{-3}$.
Under the comparison map these characters
approach $\eps^{-1}$ and $\eps^{-2}$ uniformly
on local Galois elements, coefficientwise in $t$.
\textup{(cf.~\cite[Lemma~8.6]{OA1})}
\end{proposition}

\begin{proof}
The systems $\varpi$ are those selected in
Proposition~\ref{prop:hecke}. That their eigenvalues of
$\widetilde U_2$ and $\widetilde U_3$ are $p$-adic units
is part of this selection \cite[Proposition~8.9]{OA1}, a
condition on each characteristic-zero system. The unit eigenvalues of the two operators fix the slopes
$h_3$ and $h_4$ of the last two Frobenius eigenvalues,
so the Newton polygon meets the Hodge polygon at ranks
two and three; weak admissibility then provides stable
subobjects there.

The last two Jacquet characters at $w$ have
Frobenius eigenvalues $\alpha_3,\alpha_4$,
with the cohomological norm shift of
Proposition~\ref{prop:cuspidal-galois}.
The operator normalization yields
\[
\widetilde U_2=
\frac{p^{h_3+h_4}}{\alpha_3\alpha_4},\qquad
\widetilde U_3=\frac{p^{h_4}}{\alpha_4}
\quad\text{\cite[(8.9)]{OA1}.}
\]
The eigenvalues of $\widetilde U_2$ and $\widetilde U_3$ are units, so
$v_p(\alpha_3)=h_3$ and
$v_p(\alpha_4)=h_4$.
Weak admissibility makes the sum of the other
two slopes $h_1+h_2$, and places the Newton
polygon above the Hodge polygon. The sum of
the lowest two slopes is at most $h_1+h_2$
and at least that number, so there is contact
at position two. The same argument shows
contact at position three. The strict Hodge
gaps $h_3-h_2=m_i$ and $h_4-h_3=2H_i-1$
imply strict Newton gaps at these positions.

By the $p$-adic monodromy theorem, pass to a
finite extension over which the representation
is semistable. The canonical lower-slope subspaces are stable
under inertia, monodromy and descent. Their
induced Hodge numbers are at least the sums
of the corresponding lowest Hodge weights;
weak admissibility bounds them above by the
Newton numbers, which are those same sums.
Thus the subspaces are weakly admissible.
The Colmez--Fontaine subobject correspondence
\cite{CF} provides the stable flag and its descent.
This is the filtered-module argument of
\cite[Lemma~8.6]{OA1}.

The last two diagonal factors of $J$ contain all of
$\Zp^\times$, so the Jacquet characters of the
$J$-invariant vectors in these positions are unramified.
By the comparison of Proposition~\ref{prop:cuspidal-galois}
at $w$, the last quotient has unramified Weil part; its de
Rham weight is $h_4$, which identifies $X_w$. Polarization yields
$Y_{\bar w}$.
The Hasse weight shift $H_i$ is divisible by a sufficiently
large multiple of $(p-1)p^{M_i}$, so
$u^{H_i}\equiv1\pmod{p^{M_i}}$ uniformly for
$u\in\Z_p^\times$. Also
$\lambda_i(\widetilde U_3)=1$ in the full
truncated ring. These facts give the uniform
character congruences of \cite[(8.7)--(8.8)]{OA1}.
\end{proof}

The rank-two piece can carry non-ordinary elliptic
coefficients, as in the related semi-ordinary
construction of \cite{CLW}.

\subsection{The Galois extensions and their local conditions}
\label{ss:galois}
Classes in $H_b^\pm$ come from extensions
of a character constituent by the elliptic block,
followed by untwisting. The choice of
constituent and the local splitting determine the
Selmer condition. As in the congruence method
of \cite{SU,W}, the extensions come from cuspidal
systems close to a reducible comparison parameter.

The selected Hecke systems of \cite[\S9]{OA1} form a limiting
Henselian local algebra $\T$ with a comparison
map $\lambda:\T\to R_b$. Its residue field is
$k$, a field of characteristic zero; $p$ is
a unit. The maximal ideal records the tame
deformation and congruence parameters, not
reduction modulo $p$. An element with non-zero
residue in $k$ is a unit in this local algebra,
even if that residue has positive $p$-adic
valuation. Integral lattice estimates can therefore
still cost a fixed $p$-adic denominator.

After the normalization in OA1, the trace of the
limiting representation, composed with $\lambda$,
is the sum of the traces of the following blocks:
\[
\mathsf e=(V\otimes k)(-2)\otimes\psi^{\pm1},
\qquad \chi_1=\eps^{-1},\qquad\chi_2=\eps^{-2}.
\]
Here $V(-2)=V\otimes\Qp(-2)$. Schematically, the limiting
representation has the block shape
\[
\begin{pmatrix}
\mathsf e&\mathcal M_{e1}&\mathcal M_{e2}\\
\mathcal M_{1e}&\chi_1&\mathcal M_{12}\\
\mathcal M_{2e}&\mathcal M_{21}&\chi_2
\end{pmatrix},
\]
with a rank-two elliptic block and two character blocks;
the desired corner is $\mathcal M_{e2}$, from $\chi_2$ to
$\mathsf e$. At $t=0$ the elliptic block is absolutely
irreducible over $G_L$, by the condition
$K_{\rm CM}\not\subset L$ of Proposition~\ref{prop:fields} when $E$ has CM.
The three constituents are pairwise non-isomorphic.
The lattice method for these three blocks follows
Ribet and Wiles \cite{Ri,Wi}, in the generalized
matrix-algebra formalism of \cite{BC}.
OA1 constructs a finite $\T$-algebra of limiting
matrices. Henselian projectors and matrix units
separate the two coordinates of the elliptic
block and the two character coordinates; the off-diagonal
matrix units within the rank-two block identify its two
coordinates.
Write $\mathcal M_{rs}$ for the single-entry
corner module from block $s$ to block $r$,
where $r,s\in\{e,1,2\}$ and the label $e$ denotes the
elliptic block $\mathsf e$. Composition defines products of
corner modules, and each diagonal single-entry corner
is $\T$. Let
$\mathcal B=\mathcal M_{e2}$ and
put
\[
D_b=\mathcal B\otimes_{\T,\lambda}R_b.
\]
An $R_b$-linear functional on $D_b$ defines an extension
of $\chi_2$ by $\mathsf e$. The choice of this corner
is dictated by its coefficient representation:
\[
\operatorname{Hom}_{R_b}(\chi_2,\mathsf e)
=\mathsf e\otimes\chi_2^{-1}
=(V\otimes k)\otimes R_b(\psi^{\pm1}).
\]
The other corners have coefficient representations
\[
\Hom(\chi_1,\mathsf e)=(V\otimes k)(-1)\otimes R_b(\psi^{\pm1}),
\qquad \Hom(\chi_2,\chi_1)=R_b(\eps).
\]
A matrix entry defines a genuine extension of $\chi_2$ by
$\mathsf e$ only after the other paths from block $2$ to the
elliptic block are eliminated, which is done in
Section~\ref{sss:cyclotomic-extension}. The extension--cocycle
correspondence at finite precision, followed by the
admissible limit, produces the elliptic classes from
$\mathcal M_{e2}$.

\begin{proposition}
\label{prop:extension}
Sending an $R_b$-linear functional on $D_b$ to the class
of the associated extension of $\chi_2$ by $\mathsf e$
defines an injection
$\Hom_{R_b}(D_b,R_b)\hookrightarrow H_b^\pm$ as in
\eqref{eq:automorphic-injection}. The classes are
admissible in the sense of Definition~\ref{def:admissible},
and they vanish at the places above $\bar v$ over the full
ring $R_b$.
\textup{(cf.~\cite[Proposition~9.7]{OA1})}
\end{proposition}

The proof involves bounded matrix entries, the
elimination of the path through the cyclotomic corner,
and splitting over the full ring $R_b$, which we explain
in turn.

\subsubsection{Admissible matrix entries}\label{sss:admissible-entries}
A uniform bound for the number of generators
of the finite-stage matrix algebras over their
Hecke orders is given by
\cite[Lemmas~9.1--9.2]{OA1}. A common denominator
for the images of these generators bounds every
off-diagonal cochain before decomposition into
corners (see Appendix~\ref{app:matrix}).

\subsubsection{Eliminating the cyclotomic extension}\label{sss:cyclotomic-extension}
Extensions between the two character blocks create an
alternative path from block $2$ to the elliptic block,
through block $1$. Their coefficients are cyclotomic,
$\chi_1\chi_2^{-1}=\eps$, so the inertia-removal argument
for elliptic coefficients does not apply:
Lemma~\ref{lem:constant} fails here, since
$\eps(\Frob_{\mathfrak q_i})-q_i=0$, and the vanishing of
$H^1(K_w,V)$ for $w\nmid p$
(see Section~\ref{s:prior}) concerns elliptic coefficients
only. The obstruction is removed by a calculation with
global units.

Each $k$-valued $\T$-linear functional on the quotient
$\mathcal M_{12}/\mathcal M_{1e}\mathcal M_{e2}$ of the
$(1,2)$ corner yields a class in $H^1(L,k(1))$, and
distinct functionals give distinct classes
\cite[\S1.5]{BC}. \cite[Proposition~9.4]{OA1}
proves that these classes are unramified away from $p$, including at
the auxiliary primes, and split at \emph{every} place
above $p$. At the conjugate places it rests on a common
character line; at the places of the CM type it rests on a
common character quotient and the transposed determinant
argument.

Kummer theory first places each such class in
$\OO_L[1/p]^\times\otimes_\Z k$.
Splitting at all four $p$-places makes its
valuation zero at each one, leaving
\[
\OO_L^\times\otimes_\Z k
=\OO_F^\times\otimes_\Z k.
\]
This space is one-dimensional. The logarithm
of a fundamental unit of $F$ at a split
$p$-place is non-zero. Since the class has zero localization,
it must vanish. Hence
$(\mathcal M_{12}/\mathcal M_{1e}\mathcal M_{e2})\otimes_\T k=0$,
and since $\mathcal M_{12}$ is finitely generated over
$\T$, Nakayama's lemma yields
$\mathcal M_{12}=\mathcal M_{1e}\mathcal M_{e2}$.
The paths from block $2$ to the elliptic block
through block $1$ therefore contribute
\[
\mathcal M_{e1}\mathcal M_{12}
=(\mathcal M_{e1}\mathcal M_{1e})\mathcal M_{e2}.
\]
The comparison map kills the cycle
$\mathcal M_{e1}\mathcal M_{1e}$
\cite[(9.4)--(9.5)]{OA1}. The alternative path
vanishes after comparison, and the
representation becomes block triangular in the elliptic
block and $\chi_2$. A functional on $D_b$ defines an
extension of $\chi_2$ by $\mathsf e$ from this triangular
representation. The idempotents show, separately, that a
functional whose extension splits is zero. Together these
give the injection.

\subsubsection{Strict local splitting}\label{sss:local-splitting}
The need to retain every coefficient already appears at
$b=2$. At a conjugate $p$-place $\bar w$, the
character $\psi$ is trivial. A non-zero class
$z\in H^1(L_{\bar w},V\otimes_{\Qp}k)$ therefore defines a
non-zero local class $tz$ over $R_2$ whose augmentation is
zero. Splitting at augmentation does not exclude such
classes; the strict condition must hold through every
power of $t$.

This is achieved through determinant identities, in three steps.
The conjugate-place line of
Proposition~\ref{prop:local-flag} first makes certain
determinants vanish in every field component.
\cite[Lemma~9.3]{OA1} expresses these determinants as
elements of the corner modules, so their vanishing in the
faithful matrix realization passes to the triangular
representation over $R_b$; this rests on the fact that the realization
is over the reduced ring $C\otimes_A\T$, into which $\T$
injects (see Section~\ref{ss:length-calculation}). The
conditions $V^{G_{L_{\bar w}}}=0$ and $\chi_1\ne\chi_2$
supply a $3\times3$
minor whose constant comparison value is non-zero; solving
the corresponding three equations over $R_b$ produces a
section. The remaining determinant identities make this
section satisfy all other local equations. This proves
splitting through every power of $t$ in the truncation.

\subsection{Non-zero corners and the length}\label{ss:length-calculation}
\begin{proposition}[Faithfulness of the elliptic corner]
\label{prop:faithfulness}
The elliptic corner $\mathcal B$ of
Proposition~\ref{prop:extension} is a finitely generated
faithful $\T$-module. Consequently, for the Hecke map
$\lambda:\T\to R_b$ and
$D_b=\mathcal B\otimes_{\T,\lambda}R_b$,
\[
\Fitt^0_{\T}(\mathcal B)=0,\qquad \Fitt^0_{R_b}(D_b)=0.
\]
\textup{(cf.~\cite[Lemmas~9.1--9.2, 9.5 and Corollary~9.6]{OA1})}
\end{proposition}
Finite generation follows from the uniform bound on the
number of generators \cite[Lemmas~9.1--9.2]{OA1}. We recall
the approach of OA1 to faithfulness, including the quoted
specialization assertion.

Let $A=\prod_{\mathcal U}\T_i$ be the ultraproduct of the
Hecke algebras of the selected systems. Fix embeddings of
their coefficient fields into $\overline{\Q}_p$, and put
\[
C=\prod_{\mathcal U}\prod_{\varpi\text{ at }i}\overline{\Q}_p.
\]
The algebra $\T$ is the henselization of $A$ at the kernel
of the residue map $A\to k$, and the ambient ring of \cite[(9.2)]{OA1} is
$C\otimes_A\T$; a field component is obtained by a homomorphism from this ring to a
field, and the faithful realization and the field evaluations
use this base change.
The ring $C$ is absolutely flat, and its residue fields are
algebraically closed ultraproducts obtained from ultrafilters on
the individual systems that prolong $\mathcal U$. Localization and
\'etale base change preserve absolute flatness. Thus the field
evaluations of the ambient ring may be made in these residue
ultraproducts, where the finite \'etale choices split. This is the
property of \cite[(9.2)]{OA1} used in the specialization argument.

The matrix algebra has a set of module generators of uniformly
bounded size, as in Appendix~\ref{app:matrix}. Hence a
relation among corners in a field evaluation amounts to
finitely many equations among these generators. Include in this finite list the local minor of
Section~\ref{sss:local-splitting} and the matrices at the fixed pair
of units $g,g^c$ used below. The specialization
argument of \cite[Lemma~9.5]{OA1} passes these equations
through the localization and henselization and produces
an individual selected cuspidal system with the required
stable line and local conditions if the corner
vanishes in a field evaluation. We use this specialization assertion together with the uniform bound
on the number of generators. The relations of any elements introduced by
henselization are also included, after passing to algebraically
closed residue fields. Thus stability is tested by finitely many matrix equations before
using the weights and local properties of the resulting
characteristic-zero character.

The corner must be non-zero in \emph{every}
component, not merely in some; otherwise an annihilator
could survive on part of the Hecke algebra.
\cite[Lemma~9.5]{OA1} proves this, using the local
conditions, the path relation, and the weights of a
putative isolated character block. We recall the
argument. The global representations have polarization
$\rho_\varpi^c\simeq\rho_\varpi^\vee\otimes\eps^{-3}$, which
exchanges the two comparison characters and preserves the
elliptic block. If the corner vanishes in a field
component, the path relation makes the
$\chi_2$-coordinate a globally stable line. Testing the
finitely many equations above on individual systems,
\cite[Lemma~9.5]{OA1} obtains from this line a rank-one
constituent $\xi$ of an individual characteristic-zero system.
The same local minor identifies the line at $\bar w$
with the local line $Y_{\bar w}$ of
Proposition~\ref{prop:local-flag}. Its isolated lowest
weight excludes a shifted cuspidal string of length
greater than one. At an unramified split place $w$ of norm
$Q$, the bounds for the unramified unitary cuspidal
parameters, together with the cohomological shift
$|\det|^{-3/2}$, give
\[
Q^{-2}<|\xi(\Frob_w^{\rm ar})|_\C<Q^{-1}
\]
for the arithmetic Frobenius. For a Hecke character of
parallel conjugate weight sum $w(\xi)$ this absolute value
is $Q^{-w(\xi)/2}$, so $w(\xi)=3$, the weight sum being
integral. The
fixed level bounds the conductors of its smooth local
factors. On a common sufficiently deep local unit $g$,
chosen with $\eps(g)$ non-torsion, the weight identity
yields
\[
\xi(g)\,\xi(g^c)=\eps(g)^{-3},
\]
whereas $\chi_2(g)\chi_2(g^c)=\eps(g)^{-4}$. Let
$r_{22}(g)\in\T$ be the diagonal entry of the limiting
representation on the $\chi_2$-coordinate. The element
$r_{22}(g)r_{22}(g^c)-\eps(g)^{-3}$ of $\T$ vanishes
in the chosen field component, but has non-zero residue
$\eps(g)^{-4}-\eps(g)^{-3}$, so it is a unit in the local
Hecke algebra, in the sense of Section~\ref{ss:galois}, a
contradiction \cite[(9.7)--(9.8)]{OA1}.

It follows that $\Ann_{\T}(\mathcal B)=0$, since field
evaluations detect non-zero elements of the reduced rings
involved. Each
$\T_i$ is an order in a product of coefficient fields, so
$A=\prod_{\mathcal U}\T_i$ is reduced. The algebra $\T$ is
ind-\'etale over a localization of $A$, and $C\otimes_A\T$ is
ind-\'etale over a localization of the reduced ring $C$, so
both are reduced, and the scalar map
$\T\to C\otimes_A\T$ is injective, since $\T$ is flat over a
localization of $A$ and $A\to C$ is injective
(cf.~\cite[(9.2)]{OA1}).
An element of $\T$ annihilating $\mathcal B$ has zero image in
every field component, since the corner is non-zero there.
Its image in $C\otimes_A\T$ is therefore nilpotent, hence
zero, and the element is zero. Since the zeroth Fitting
ideal of a finitely generated module lies in its
annihilator,
\[
\Fitt^0_{\T}(\mathcal B)=0,\qquad
\Fitt^0_{R_b}(D_b)=0
\]
by base change \cite[Corollary~9.6]{OA1}.
Proposition~\ref{prop:extension} provides the injection
\eqref{eq:automorphic-injection}; this is the approach of
OA1 to Theorem~\ref{thm:length}. By \eqref{eq:fitting},
\[
\dim_kH_b^\pm\ge\dim_k\Hom_{R_b}(D_b,R_b)\ge b
\]
for the sign of the construction, which proves
Theorem~\ref{thm:automorphic}; one sign suffices.

\section{The construction over the imaginary quadratic field}\label{s:over-K}

Apart from the theta construction, the approach takes
place over the imaginary quadratic field $K$: the tame
characters and the upper bound of Section~\ref{s:tame},
and the Heegner points and toric periods of
Section~\ref{s:heegner}. The real quadratic field $F$, and
with it $K'$ and $L$, enter because the unitary groups of
Sections~\ref{s:automorphic}--\ref{s:galois-ext} are
defined over $F$, whose two real places allow a definite
quaternion algebra with no finite ramification. This
section examines the construction with unitary groups over
$\Q$ relative to $K$, which would need only one auxiliary
twist and one toric period.

Two requirements arise. In the Jacquet--Langlands and
projective-pullback construction used here, a definite
unitary group in two variables over $\Q$ carries
$\pi_E$ only if $\pi_E$ is a
discrete series at a prime non-split in $K$ (see
Corollary~\ref{cor:compact-source}), whereas Heegner points
require the root number $w(E/K)$ to be $-1$ (see
Section~\ref{ss:which-curves}). With $2$ and $p$ split in
$K$, both can be met exactly when $E$ satisfies
\begin{equation}\tag{Q}\label{eq:Q}
\parbox{0.86\textwidth}{$\pi_{E,\ell}$ is a discrete series
at some odd prime $\ell\ne p$ at which $E$ does not have
split multiplicative reduction, or at two odd primes
$\ell\ne p$}
\end{equation}
(see Proposition~\ref{prop:Q}); this criterion, which
concerns only the Jacquet--Langlands construction and the
root number, is unconditional. Condition~\eqref{eq:Q}
holds, for instance, when $E$ has non-split multiplicative
or additive potentially multiplicative reduction at an odd
prime $\ell\ne p$, and fails for the curves of
conductor~$11$. It retains only the characteristic-zero
part of the corresponding hypothesis of the Klingen
Eisenstein method over $\Q$ (see
Remark~\ref{rem:skinner-wan}).

For such curves Theorem~\ref{thm:reduction} reduces the converse
to the lower bound \eqref{hyp:AK} and period vanishing
\eqref{hyp:PK}. Under its stated normalization bound,
Proposition~\ref{prop:PK} proves the latter in the non-split multiplicative case. We retain the
local parity and root-number calculations because they explain
the restriction on $E$; the remaining automorphic requirements
are collected at the end of the section.

\subsection{Definite unitary groups over \texorpdfstring{$\Q$}{Q}}
\label{ss:compact-over-Q}
Let $K/\Q$ be imaginary quadratic of discriminant $D$, and
let $\omega_K=\prod_v\omega_{K,v}$ be the quadratic character
of $\A_\Q^\times$ attached to $K$. The
parity obstruction is recorded by a local invariant. For a
non-degenerate Hermitian space $\mathsf H$ over $K$ of
dimension $n$ and a place $v$ of $\Q$, put
\[
e_v(\mathsf H)=\omega_{K,v}\bigl((-1)^{n(n-1)/2}\det\mathsf H\bigr)\in\{\pm1\}.
\]
Then $e_v(\mathsf H)=1$ at the places split in $K$, and
$\prod_ve_v(\mathsf H)=1$. For $n$ even and $v$ finite,
$U(\mathsf H)(\Q_v)$ is quasi-split if and only if
$e_v(\mathsf H)=1$. For a skew-Hermitian space $W$ we use
the invariants of $\sqrt D^{\,-1}W$. A Hermitian plane
$\mathsf H\simeq\langle1,a\rangle$ is anisotropic at $v$
exactly when $e_v(\mathsf H)=-1$, and the projective group
of $U(\mathsf H)$ is the projective multiplicative group
of the quaternion algebra $\mathcal Q_{\mathsf H}=(D,-a)_\Q$,
which contains $K$ and is ramified exactly at the places
with $e_v(\mathsf H)=-1$.

\begin{lemma}\label{lem:parity}
If $\mathsf H$ is a positive-definite Hermitian plane over
$K$, then $U(\mathsf H)$ is not quasi-split at an odd
number of finite primes, each non-split in $K$, and
$\mathcal Q_{\mathsf H}$ is the definite quaternion algebra
ramified exactly at $\infty$ and at these primes. If
$\mathsf W$ is a Hermitian space of dimension four and
signature $(3,1)$, then $U(\mathsf W)$ is not quasi-split
at an odd number of finite primes, each non-split in $K$.
\end{lemma}
Indeed, the archimedean component of $\omega_K$ is the
sign character. In both cases the signed discriminant
$(-1)^{n(n-1)/2}\det\mathsf H$ is negative, so
$e_\infty=-1$, and the product formula leaves an odd
number of finite primes with $e_v=-1$.

Over $F$ the two real places contribute $(-1)^2$. This is
why $D_{\rm quat}$, ramified exactly at the two real
places, exists, and why the group $U(W)$ of
Section~\ref{s:automorphic} is quasi-split at every finite
place \cite[\S8.1]{OA1}. Over $\Q$ the definite group acquires a
finite ramified prime, and the target group of signature
$(3,1)$ is not quasi-split at some prime, whatever the
curve.

The following corollary identifies which local
representations permit a transfer to a definite unitary
group over $\Q$.

\begin{corollary}\label{cor:compact-source}
The representation $\pi_E$ yields, by Jacquet--Langlands
transfer and projective pullback as in
Section~\ref{ss:compact-source}, an automorphic
representation of $U(\mathsf H)$ for some positive-definite
Hermitian plane $\mathsf H$ over $K$ if and only if
$\pi_{E,\ell}$ is a discrete series at some prime $\ell$
non-split in $K$. In that case $\mathsf H$ may be chosen
with $\mathcal Q_{\mathsf H}$ ramified exactly at $\infty$
and $\ell$.
\end{corollary}

\begin{proof}
By Lemma~\ref{lem:parity}, $\mathcal Q_{\mathsf H}$ is
ramified at $\infty$ and at a non-empty set of primes
non-split in $K$, and $\pi_E$ transfers to
$\mathcal Q_{\mathsf H}^\times$ if and only if
$\pi_{E,\ell}$ is a discrete series at each of them
\cite{JL}. Conversely, the definite quaternion algebra
ramified exactly at $\infty$ and $\ell$ contains $K$, since
$\ell$ is non-split in $K$. It is therefore of the form
$(D,-a)_\Q$ with $a>0$, and $\mathsf H=\langle1,a\rangle$
has $\mathcal Q_{\mathsf H}$ equal to it.
\end{proof}

The reduction to Heegner points requires, in addition,
that the root number $w(E/K)$ of $E$ over $K$ be $-1$. In
the construction over $F$, we could choose $K$ with every
prime dividing $N$ split, and the root number is then $-1$
automatically. A definite unitary group over $\Q$ requires a
different local choice: the prime $\ell$ of
Corollary~\ref{cor:compact-source} is non-split in $K$ and
contributes to $w(E/K)$. The next subsection shows that
\eqref{eq:Q} is the condition under which both
requirements can be met by one field $K$, in which $2$
and $p$ split as in Proposition~\ref{prop:fields}.

\subsection{The choice of \texorpdfstring{$K$}{K}}
\label{ss:which-curves}
For an odd prime $\ell$ and a quadratic extension
$K_\ell/\Q_\ell$, let $w(E/K_\ell)$ be the root number of
the base change of $\pi_{E,\ell}$ to $\GL_2(K_\ell)$. If $2$
splits in $K$, then
\begin{equation}\label{eq:root-number-K}
w(E/K)=-\prod_{\ell}w(E/K_\ell),
\end{equation}
the product running over the odd primes $\ell$ non-split
in $K$ \cite[\S2.1]{Sk}. Whether a non-split completion at
a discrete-series prime can contribute $+1$ is decided by
the following lemma.

\begin{lemma}\label{lem:local-root-numbers}
Let $\ell$ be odd, and let $K_u$ be the unramified and
$K_1,K_2$ the ramified quadratic extensions of $\Q_\ell$.
If $\pi_{E,\ell}$ is a principal series, then
$w(E/K_\ell)=+1$ for all three extensions. If
$\pi_{E,\ell}$ is a discrete series, then $w(E/K_\ell)=+1$
for at least one of them, unless $E$ has split
multiplicative reduction at $\ell$, in which case
$w(E/K_\ell)=-1$ for all three. Moreover, with
$a=\ord_\ell(N)$ and $a_1$ the conductor exponent of
$\pi_{E,\ell}\otimes\omega_{K_1}$,
\[
w(E/K_u)=(-1)^a,\qquad w(E/K_2)=(-1)^{a_1}\,w(E/K_1).
\]
\end{lemma}

\begin{proof}
Write $\pi=\pi_{E,\ell}$, use an unramified additive
character, and let $\omega_K$ be the quadratic character of
$K_\ell/\Q_\ell$. Inductivity of root numbers in degree
zero yields
$w(E/K_\ell)=\varepsilon(\tfrac12,\pi)\,\varepsilon(\tfrac12,\pi\otimes\omega_K)\,
\omega_K(-1)$, and $\varepsilon(\tfrac12,\pi)^2=1$ since
$\pi$ is self-dual with trivial central character. For an
unramified character $\chi$ one has
$\varepsilon(\tfrac12,\tau\otimes\chi)=\chi(\ell)^{a(\tau)}\varepsilon(\tfrac12,\tau)$,
where $a(\tau)$ is the conductor exponent. Applied to
$\omega_{K_u}$, which takes the value $-1$ at $\ell$, this
proves the first formula; applied to
$\tau=\pi\otimes\omega_{K_1}$ and
$\omega_{K_2}=\omega_{K_1}\omega_{K_u}$, with
$\omega_{K_2}(-1)=\omega_{K_1}(-1)$, it proves the second.

If $\pi=\pi(\chi,\chi^{-1})$, the base change is
$\pi(\chi\circ\Nm,\chi^{-1}\circ\Nm)$, of root number
$\chi(\Nm(-1))=1$. If $\pi=\mathrm{St}\otimes\mu$ with
$\mu^2=1$, the base change is
$\mathrm{St}\otimes(\mu\circ\Nm)$, whose root number is
$-1$ if $\mu\circ\Nm=1$, that is, if
$\mu\in\{1,\omega_K\}$, and $+1$ otherwise: for
$\mu\circ\Nm$ unramified and non-trivial this is the root
number of an unramified twist of the Steinberg
representation, and for $\mu\circ\Nm$ ramified it is
$\varepsilon(\tfrac12,\mu\circ\Nm)^2=(\mu\circ\Nm)(-1)=1$.
Thus $w(E/K_\ell)=-1$ for all $K_\ell$ if $\mu=1$, which is
split multiplicative reduction, while for $\mu\ne1$ at
least two of the three extensions give $+1$. Finally let
$\pi$ be supercuspidal. If $a$ is even, $w(E/K_u)=+1$. If
$a$ is odd, recall that for $\ell$ odd every supercuspidal
representation of $\GL_2(\Q_\ell)$ is induced from a
character of a quadratic extension
\cite[Chapter~5 and \S34]{BH}. Induction from the
unramified extension leads to an even conductor exponent, so
$\pi$ is induced from a ramified extension, say $K_1$.
Then $\pi\otimes\omega_{K_1}\simeq\pi$, so $a_1=a$ is odd,
and $w(E/K_2)=-w(E/K_1)$.
\end{proof}

\begin{proposition}\label{prop:Q}
The curve $E$ satisfies \eqref{eq:Q} if and only if there
are a prime $\ell\nmid2p$ at which $\pi_{E,\ell}$ is a
discrete series and an imaginary quadratic field $K$, in
which $2$ and $p$ split and $\ell$ does not, with
$w(E/K)=-1$. In that case such fields are given by local
conditions at the primes dividing $2Np$; their
discriminants are the fundamental discriminants in a
union of congruence classes, a set of positive density,
and $K$ may be taken different from the CM field of $E$.
\end{proposition}

\begin{proof}
Let $\Sigma_{\rm ds}$ be the set of odd primes $\ell\ne p$
at which $\pi_{E,\ell}$ is a discrete series. By
\eqref{eq:root-number-K} and
Lemma~\ref{lem:local-root-numbers}, for $K$ in which $2$
and $p$ split, $w(E/K)=-\prod w(E/K_\ell)$ over the primes
$\ell\in\Sigma_{\rm ds}$ non-split in $K$. If some
$\ell\in\Sigma_{\rm ds}$ is not of split multiplicative
type, prescribe at $\ell$ a completion with
$w(E/K_\ell)=+1$, and splitting at the other primes
dividing $2Np$. If $\Sigma_{\rm ds}$ contains two primes of
split multiplicative type, prescribe non-split completions
at both and splitting at the other primes dividing $2Np$.
In both cases $w(E/K)=-1$. Conversely, if \eqref{eq:Q}
fails, then either $\Sigma_{\rm ds}$ is empty, or
$\Sigma_{\rm ds}=\{\ell\}$ with split multiplicative
reduction at $\ell$, and every $K$ non-split at $\ell$ has
$w(E/K)=-w(E/K_\ell)=+1$. Fundamental discriminants with
prescribed completions at finitely many primes, including
$D\equiv1\pmod8$, are the fundamental discriminants in a
union of congruence classes, and form a set of positive
density.
\end{proof}

For $\ell$ odd, $\pi_{E,\ell}$ is a discrete series exactly
when $E$ has multiplicative reduction at $\ell$, additive
potentially multiplicative reduction (a ramified quadratic
twist of a Tate curve), or potentially good reduction with
$\pi_{E,\ell}$ supercuspidal. Let $\Delta_E$ be the minimal
discriminant. For $\ell\ge5$ and potentially good
reduction, $\pi_{E,\ell}$ is supercuspidal exactly when
$\ell\not\equiv1$ modulo $e=12/\gcd(12,\ord_\ell(\Delta_E))$
\cite[Proposition~2(ii) and~(v)]{Ro93}; equivalently, the
Weil representation is reducible exactly when
$(\ell-1)\ord_\ell(\Delta_E)\equiv0\pmod{12}$; at $\ell=3$ the representation-theoretic
criterion above governs. Hence \eqref{eq:Q} holds if $E$
has, at an odd prime $\ell\ne p$, non-split multiplicative
reduction, additive potentially multiplicative reduction,
or potentially good reduction with $\ell\ge5$ and
$\ell\not\equiv1\pmod e$; it also holds if $E$ has
multiplicative reduction at two odd primes different from
$p$. Condition~\eqref{eq:Q} fails exactly when
$\pi_{E,\ell}$ is a principal series at every odd prime
$\ell\ne p$ except at most one, at which $E$ has split
multiplicative reduction; for example for the curves of
conductor $11$, and for curves whose conductor
is divisible only by $2$ and $p$.

\begin{remark}\label{rem:skinner-wan}
Skinner's criterion \cite[Theorem~B]{Sk}, recalled in
Section~\ref{s:prior}, assumes that $N$ is squarefree, that
$p\ge5$ is a prime of good ordinary reduction, that $E[p]$
is irreducible and ramified at an odd prime non-split in
$K$, local conditions at the primes dividing $(D,N)$, and
non-zero localization. Wan's divisibility \cite{W} starts
from a cusp form on a definite unitary group of rank two
over $\Q$, and the ramification of $E[p]$ at a prime
non-split in $K$ is what places $\pi_E$ there
\cite[Remark~2.9.1(vi)]{Sk}. Of this requirement,
\eqref{eq:Q} retains the characteristic-zero part, a
discrete-series prime different from $p$, and excludes
only a single split multiplicative one. It involves no
condition at $p$, on $E[p]$, or on localization. The
construction over $K$ still needs the results described
below. Those semistable curves of
Skinner's Theorem~A \cite{Sk} that have non-split
multiplicative reduction at an odd prime, or
multiplicative reduction at two odd primes, satisfy
\eqref{eq:Q}: there $p$ is a prime of good reduction, so
these primes differ from $p$.
\end{remark}

\subsection{A conditional converse over \texorpdfstring{$K$}{K}}\label{ss:target}
Fix $E$ satisfying \eqref{eq:Q}, $r=s_p(E)\in\{0,1\}$, and
$\ell$ and $K$ as in Proposition~\ref{prop:Q}, with $K$
different from the CM field of $E$ if $E$ has CM, and with
\begin{equation}\label{eq:twist-K}
\ord_{s=1}L(E^D,s)=1-r.
\end{equation}
Such a field exists. The root number of $E^D$ is
$w(E/K)w(E)=(-1)^{1-r}$, by the $p$-parity theorem
\cite[Theorem~1.4]{DD}. For $r=1$, \eqref{eq:twist-K} asks for
$L(E^D,1)\ne0$ in the family of Proposition~\ref{prop:Q},
which follows from the theorem of Friedberg--Hoffstein
\cite[Theorem~B]{FH}, as in \cite[\S3]{Sk}. For $r=0$ it
asks for a simple zero. The theorem of Bump, Friedberg and
Hoffstein \cite{BFH} provides this for twists in which every
prime of a prescribed finite set splits, and a preliminary
twist brings the family of Proposition~\ref{prop:Q} to
this form. Let $R$ be the product of the odd primes at which
the prescribed completion in Proposition~\ref{prop:Q} is ramified.
Choose a prime $q_0\nmid2Np$ such that $Rq_0\equiv1\pmod8$
and $Rq_0$ has the prescribed squareclass at every odd prime
dividing $Np$. At a prime dividing $R$, this prescribes the
unit part of the ramified squareclass. The conditions on $q_0$
are compatible residue conditions modulo
$8\prod_{\ell\mid Np,\,\ell\text{ odd}}\ell$, so the Chinese
remainder theorem and Dirichlet's theorem give such a prime.
Then $D_1=Rq_0>0$ is a fundamental discriminant with exactly
one prime factor outside $2Np$, and has all the prescribed
completions, including splitting at $2$. Let $f_1$ be the newform of
$E^{D_1}$, of level $N_1$. The prime factor of $D_1$
outside $2Np$ is a prime of good reduction, where twisting
the unramified local representation by a ramified quadratic
character produces conductor exponent two; hence every prime
dividing $D_1$ divides $2NpN_1$. If $D_0<0$ is a fundamental
discriminant in which every prime dividing $2NpN_1$
splits, then $D_0$ and $D_1$ are coprime,
$D=D_1D_0$ is a fundamental discriminant,
$\Q(\sqrt D)$ has the prescribed completions at $2Np$, and
$L(E^D,s)=L(f_1\otimes\chi_{D_0},s)$ has root number
$\chi_{D_0}(-N_1)\,\varepsilon(f_1)=-\varepsilon(f_1)$.
This root number is $-1$, so $\varepsilon(f_1)=1$, and
\cite{BFH} provides infinitely many such $D_0$ with
$\ord_{s=1}L(f_1\otimes\chi_{D_0},s)=1$; in particular $K$
may be taken different from the CM field of $E$.
Gross--Zagier and Kolyvagin applied to
$E^D$, together with the decomposition
\eqref{eq:finite-quadratic} and $s_p(E)=r$, make
$H_f^1(K,V)$ one-dimensional. In particular the choice of
$K$ does not rest on Theorem~\ref{thm:mm-fixed-split}.

The remaining data are those of Sections~\ref{s:tame}
and~\ref{s:heegner}, with $L$ replaced by $K$. Let
$\mathcal C$ be a character of
$U_1(K/\Q)(\Q)\backslash U_1(K/\Q)(\A_\Q)$ of infinity type
$z\mapsto z$, with finite conductor supported on primes
split in $K$ and prime to $2NpD$, and let $S$ consist of the
archimedean place, the places above $NpD$ and the places
dividing the conductors of $\mathcal C$ and of the auxiliary
twists of Section~\ref{ss:bhty}, together with their conjugates.
Proposition~\ref{prop:primes} and its proof hold with
$q_i$ split in $K$ and $\gamma\in G_K$, the list
$\mathcal R$ being formed for this $S$: the proof involves $L$
only through these two requirements, and $\OO_K^\times=\{\pm1\}$
since $2$ splits in $K$. Define $S_b^\pm$ by
Definition~\ref{def:deformed-selmer}.

Let $X$ be the modular or Shimura curve that carries the
CM points of $K$ for $\pi_E$, as determined by the local
root numbers, and let $y\in E(K)$ be the trivial-character
CM projection: the image of the CM points of conductor one
under the projection to $\pi_E$ formed with the local toric
test vectors of the Gross--Zagier formula of \cite{YZZ}, so
that $y$ is non-torsion if and only if
$\ord_{s=1}L(E/K,s)=1$ \cite{YZZ}. Define the toric
periods $P_{0,q_i}(m)$ by Definition~\ref{def:toric-periods},
on $X$, with $\eta=\mathcal C^m\nu_{q_i}$ and with the same local
test vectors, and uniform
vanishing by Definition~\ref{def:uniform-vanishing}. Let
$b_*=1$ if $\loc_v(H_f^1(K,V))\ne0$, and $b_*=3$ otherwise.
The constructions of Section~\ref{s:heegner} take place on
$X_0(N)$, with its cusps and a specific level component. On
a general $X$ we use instead the two statements below, the
analogues over $K$ of Theorem~\ref{thm:automorphic} and of
Propositions~\ref{prop:heegner} and~\ref{prop:period-log}.
\begin{equation}\tag{A$_K$}\label{hyp:AK}
\parbox{0.86\textwidth}{\emph{Automorphic lower bound.} If
$P_{0,q_i}$ vanishes uniformly to order $b_*$, then
$\dim_kS_{b_*}^\pm\ge b_*$ for at least one sign.}
\end{equation}
\begin{equation}\tag{P$_K$}\label{hyp:PK}
\parbox{0.86\textwidth}{\emph{Period vanishing for a
torsion Heegner point.} If $y$ is torsion, then $P_{0,q_i}$ vanishes
uniformly to order $b_*$.}
\end{equation}

We write the desired conclusion as
\begin{equation}\label{eq:conclusion-K}
s_p(E)=r\in\{0,1\}\quad\Longrightarrow\quad
\ord_{s=1}L(E,s)=\rank E(\Q)=r,\qquad\#\Sha(E/\Q)<\infty.
\end{equation}

\begin{theorem}\label{thm:reduction}
Let $E$, $\ell$ and $K$ be as above, with
\eqref{eq:twist-K}. Then \eqref{hyp:AK} and \eqref{hyp:PK}
imply \eqref{eq:conclusion-K}.
\end{theorem}

\begin{proof}
Section~\ref{s:tame} applies over
$K$. Proposition~\ref{prop:primes} was treated above, and
Lemma~\ref{lem:lift-kernel} is stated over $K$ and rests only on
that proposition; otherwise
the proofs of Section~\ref{s:tame} use $L$ only through the
decomposition of
$H_b^\pm$ following Definition~\ref{def:deformed-selmer},
the comparison for $V\otimes\chi_{D'}$ in
Lemmas~\ref{lem:constant} and~\ref{lem:division}, and the
passage to the subgroup
over $L$ in the proof of
Proposition~\ref{prop:obstruction}. None of these is
needed for $S_b^\pm$. The image properties in that proof
hold over $K$, since $K$ is not the CM field of $E$.
Hence Propositions~\ref{prop:base-groups},
\ref{prop:obstruction} and~\ref{prop:upper} hold for
$S_b^\pm$: these modules vanish when $H_f^1(K,V)$ has
non-zero localization at $v$, and have dimension two at
every fixed $b$ otherwise.

With \eqref{hyp:AK} and \eqref{hyp:PK} in place of
Theorem~\ref{thm:automorphic} and of
Propositions~\ref{prop:heegner} and~\ref{prop:period-log},
the proof of
Theorem~\ref{thm:deduction} applies, with the field $K$ and
the prime system fixed above in place of those of
Section~\ref{s:tame}; in particular
Theorem~\ref{thm:mm-fixed-split} is not needed. The bounds
would give $0\ge1$ at $b=1$ or $2\ge3$ at $b=3$.
Hence $y$ is non-torsion, so
$\ord_{s=1}L(E/K,s)=1$, and \eqref{eq:twist-K} implies
$\ord_{s=1}L(E,s)=r$. Gross--Zagier and Kolyvagin over
$\Q$ give the rank and the finiteness of $\Sha(E/\Q)$.
\end{proof}

When $\ell$ is the only prime dividing $N$ that is
non-split in $K$, and $\ell$ is ramified in $K$ with
$\ell\,\|\,N$, the Heegner points are the classical points
on $X_0(N)$, and Proposition~\ref{prop:heegner} applies, as does the
period--logarithm comparison of Section~\ref{ss:primitive}.

\begin{proposition}\label{prop:PK}
Suppose that $E$ has non-split multiplicative reduction at
the odd prime $\ell\ne p$, that $K$ is ramified at $\ell$,
and that every other prime dividing $N$ splits in $K$.
Then $X=X_0(N)$, and $y$ is the Heegner point of
Section~\ref{s:heegner}. Define $P_{0,q_i}$ with the fixed
local test vector at $\ell$ given in the proof, and with the
$p$-orientation and differential frames of
Proposition~\ref{prop:period-log}, using the classical CM-sum
normalization \eqref{eq:period-cm-expression}. Assume
\eqref{hyp:N} for these tests. Then \eqref{hyp:PK} holds.
\end{proposition}
The period--logarithm comparison holds in this case by
Section~\ref{ss:primitive}; the test vector at $\ell$
contributes only a fixed non-zero factor to the CM sum.

\begin{proof}
Let $\lambda$ be the prime of $K$ above $\ell$. Since
$\ell\,\|\,N$, the ideal
$\mathfrak n=\lambda\prod_q\mathfrak q^{\ord_q(N)}$, with
$\mathfrak q$ one prime above each split $q\mid N$ and the
orientation at $p$ of Section~\ref{s:heegner}, satisfies
$\mathfrak n\overline{\mathfrak n}=(N)$ and
$\OO_K/\mathfrak n\simeq\Z/N\Z$. The points
$x_f\in X_0(N)(K[f])$, $y_f$ and $y$ are therefore defined
as in Section~\ref{s:heegner}, and $w(E/K)=-1$ by
Lemma~\ref{lem:local-root-numbers}. This is the case of
Heegner points with $(D,N)\ne1$ treated in \cite[\S2.4]{Sk}
and \cite{BDP}.

The facts about CM points and their level structures remain valid. The finite torus
quotient in Lemma~\ref{lem:actual-cm-sum} is unchanged:
at $\ell$, the calculation below replaces the argument used at split
primes and leads to a non-zero toric factor. At all other places its proof applies with the
same tests and frames. In the proof of
Proposition~\ref{prop:heegner}, the norm relation
\eqref{eq:norm} concerns split primes $q\nmid N$; the
conjugation formula
$x(\mathfrak a,\mathfrak n)^c=w_Nx(\mathfrak n\bar{\mathfrak a},\mathfrak n)$
rests only on $\mathfrak n\overline{\mathfrak n}=(N)$; the
Fricke scalar on the elliptic quotient is $-w(E)$; and
translation by the class of $\mathfrak n$ multiplies the
weighted class by one at the working precision because $\tau_{q_i}$ is trivial on
the decomposition groups at $S$, which contains $\lambda$.
The local-norm step at the end of that proof takes
place at $v$. Hence Proposition~\ref{prop:heegner} holds.

Proposition~\ref{prop:primitive} and the proof of
Proposition~\ref{prop:period-log} apply on $X_0(N)$, at the CM
points of conductor $q_i$ on the canonical section at $p$; the
primes dividing $N$ enter only through $\mathfrak n$. The
new local test vector is at $\ell$. Write $K_\ell=\Q_\ell(\varpi)$ with
$\varpi^2=\ell u_\ell$, $u_\ell\in\Z_\ell^\times$, and use the oriented
embedding
\[
a+b\varpi\longmapsto
\begin{pmatrix}a&b\\ \ell u_\ell b&a\end{pmatrix}.
\]
The units of $\OO_{K_\ell}$ map into $K_0(\ell)$, and the
image of $\varpi$ is the Atkin--Lehner element
$\left(\begin{smallmatrix}0&1\\ \ell&0\end{smallmatrix}\right)$
times $\operatorname{diag}(u_\ell,1)\in K_0(\ell)$. Since
$\pi_{E,\ell}=\mathrm{St}\otimes\mu$ with $\mu$ the
non-trivial unramified quadratic character, the
Atkin--Lehner eigenvalue on the newvector is
$-\mu(\ell)=+1$. Thus $K_\ell^\times/\Q_\ell^\times$ fixes the
newvector. The toric characters are trivial at $\ell$, so
the torus projection is a fixed non-zero multiple of the
newvector, with non-zero pairing against the dual
newvector; the fixed torus volume costs only a fixed
denominator. Thus the classical CM-sum expression
\eqref{eq:period-cm-expression} holds with this test vector,
and Proposition~\ref{prop:period-log} implies \eqref{hyp:PK}.
\end{proof}

\begin{corollary}\label{cor:nonsplit}
Let $p$ be an odd prime, and suppose that $E$ has non-split
multiplicative reduction at an odd prime $\ell\ne p$. Let
$K$ be ramified at $\ell$ and split at the other primes
dividing $2Np$, and satisfy \eqref{eq:twist-K}. Use the
toric periods and the test vector at $\ell$ of
Proposition~\ref{prop:PK}, and assume \eqref{hyp:N} for
them. If \eqref{hyp:AK} holds for $K$, then
\[
s_p(E)=r\in\{0,1\}
\quad\Longrightarrow\quad
\ord_{s=1}L(E,s)=\rank E(\Q)=r,
\qquad \#\Sha(E/\Q)<\infty.
\]
\end{corollary}

When some prime dividing $N$ is inert in $K$, or ramified
with $\ell^2\mid N$, the curve $X$ is a Shimura curve, or a
modular curve with a level at $\ell$ other than $\Gamma_0$
\cite{YZZ}. Statement~\eqref{hyp:PK} then requires the
analogues of Section~\ref{s:heegner} on $X$: the
conjugation formula with the Atkin--Lehner involutions in
place of $w_N$, and, on a Shimura curve, a
period--logarithm comparison with Serre--Tate expansions at
CM points in place of $q$-expansions and cusps
\cite{Brooks,LZZ}.

\subsection{The automorphic lower bound over \texorpdfstring{$K$}{K}}\label{ss:automorphic-K}
We now examine the proof of Theorem~\ref{thm:length}, that
is, \cite[\S\S4--9]{OA1}, with $F$ replaced by $\Q$ and $L$
by $K$, in the situation of Corollary~\ref{cor:nonsplit}.
The non-split finite places in $S$ are then the primes
above divisors of $D$, and $\ell$ is one of them. Passing from $F$ to
$\Q$ changes the construction in two ways: there is one real
place instead of two, which is the parity of
Lemma~\ref{lem:parity}, and $K/\Q$ has ramified places,
whereas $L/F$ is unramified at every finite place. The
transfer used for the Galois representations changes in
substance (see Section~\ref{sss:galois-K}), and new local
compatibilities are needed at the primes dividing $D$
(see Section~\ref{sss:coefficients-K}).

At split places the local calculations have the same general
linear groups as before. Their use globally still requires
the common lattice, cusp lifting and Hecke descent at the
level of the new inner form. At primes dividing $D$
one must choose the binary and unary theta data simultaneously.

\subsubsection{The Hermitian planes $\mathsf A$ and $B$}
By Corollary~\ref{cor:compact-source} there is a
positive-definite Hermitian plane
$\mathsf A=\langle1,a\rangle$ over $K$, whose first basis
vector has norm one, with $\mathcal Q_{\mathsf A}$ ramified
exactly at $\infty$ and $\ell$. Then $\pi_E$ defines a representation $\pi$ of
$U(\mathsf A)$ with trivial archimedean component. At every
non-split finite place $v$ the characters are trivial.
Since $\mathcal C$ is unramified at $v$, its restriction to
$U_1(K/\Q)(\Q_v)\simeq K_v^\times/\Q_v^\times$ factors through
a group of order at most two, and $m$ is even on the weight
branch; and $\nu_{q_i}$ is trivial on the decomposition groups
at $S$ and unramified elsewhere away from $q_i$. Hence
$\eta_v=1$ at every non-split $v$, for all $i$ and $m$.

\begin{lemma}\label{lem:plane-B}
In the situation of Corollary~\ref{cor:nonsplit}, let
$b_0\in\Q$ be positive and a unit at $p$, and put
$B=\sqrt D\,b_0\mathsf A$, a skew-Hermitian plane, definite
at $\infty$, with $U(B)=U(\mathsf A)$. At every place $v$,
after each finite-order specialization of $\nu_{q_i}$, the local
theta lift of $\pi_v\otimes(\eta_v\circ\det)$ from
$U(\mathsf A)(\Q_v)$ to $U(B)(\Q_v)$ is non-zero, for all $i$
and all weights $m$ on the branch.
\end{lemma}

\begin{proof}
At a split place both groups are $\GL_2$, and the lift is
non-zero. At $\infty$ the plane $\sqrt D^{\,-1}B=b_0\mathsf A$
is positive-definite, and the positive-weight Fock model of
Appendix~\ref{app:dual-pairs}, with the orientation of
Section~\ref{ss:unitary-groups}, provides a non-zero lift.

Let $v$ be a non-split finite place, so that $\eta_v=1$. Put
$\delta=\sqrt D$ and
$\psi_v^\delta(x)=\psi_v(\Tr_{K_v/\Q_v}(\delta x))$, and let
$\phi_v$ be the standard unitary parameter of
$\pi_{E,K_v}$. We use the stable base change, for which
$\phi_v$ is the restriction to the Weil--Deligne group of
$K_v$ of the parameter of $\pi_{E,v}$; it identifies the
parameter of the projective pullback of
Corollary~\ref{cor:compact-source} with $\phi_v$, and at the
ramified Steinberg place $\ell$ it is
$\mathrm{St}\otimes(\mu\circ\Nm)$. The epsilon criterion is
applied after this identification. By the theta dichotomy and the equal-rank
epsilon dichotomy \cite[Theorem~6.1]{HKS},
\cite[Theorem~11.1]{GI}, in the normalization of
\cite[\S2.1 and Theorem~4.1(ii)]{GIloc} with trivial
splitting characters, the lift of $\pi_v$ is non-zero
exactly on the plane with
\[
e_v(B)\,e_v(\mathsf A)
=\varepsilon(\tfrac12,\phi_v,\psi_v^\delta)
=\varepsilon(\tfrac12,\pi_{E,K_v}).
\]
The skew-Hermitian invariant of \cite{GIloc} is the
invariant of $\delta^{-1}B$ used here, and the last equality
holds because $\det\phi_v=1$, so that changing the additive
character introduces no factor. In the situation of
Corollary~\ref{cor:nonsplit} this root number is $+1$ at
each non-split $v$. Away
from $\ell$, the primes dividing $N$ split in $K$, so
$\pi_{E,v}$ is unramified and its base change has root
number $+1$. At $\ell$ the base change is
$\mathrm{St}\otimes(\mu\circ\Nm_{K_\ell/\Q_\ell})$, where $\mu$
is the non-trivial unramified quadratic character; since
$K_\ell/\Q_\ell$ is ramified, $\mu\circ\Nm_{K_\ell/\Q_\ell}$ is
again non-trivial and unramified, and the root number is
$+1$ (see the proof of Lemma~\ref{lem:local-root-numbers}).
Hence the lift is non-zero on the plane with
$e_v(B)=e_v(\mathsf A)$. This holds for
$B=\delta b_0\mathsf A$, since scaling by $b_0$ multiplies the
determinant by a square. None of these choices depends on
$i$ or $m$.
\end{proof}

\enlargethispage{3pt}
Positive weight enters at the archimedean place. The
finite invariants\footnote{For curves satisfying
\eqref{eq:Q} in another way, the non-split invariants of $B$
prescribed by the same dichotomy need not be those of
$\mathsf A$. Since the finite root number of $\pi_{E,K}$ is
$+1$ whenever $w(E/K)=-1$, the product formula and
Landherr's theorem \cite{Landherr} still give $B$, but
$U(B)$ may differ from $U(\mathsf A)$.} of $B$ are those of
$\mathsf A$, so the product formula makes $B$ definite
at $\infty$. The positive-weight Fock model provides the
archimedean lift on this plane.

Removing $F$ also simplifies the boundary. The Rallis
formula for $U(\mathsf A)\times U(B)$ over $K/\Q$ involves the
single value $L(\tfrac12,\pi_{E,K}\otimes\eta_K)$, and
Waldspurger's formula expresses it through the single
period $P_{0,q_i}(m)$. Since $U(B)=U(\mathsf A)$, the binary
scalar $S_{q_i}(m)$ is defined as in
Proposition~\ref{prop:binary-lift}, and the multiplicity-one
step following it applies with $\mathcal Q_{\mathsf A}$ in
place of $D_{\rm quat}$ and the Hasse norm theorem for
$K/\Q$; at the primes dividing $D$ the local lines used are
those of \eqref{hyp:ThetaS}. Put $W=B\oplus\mathbb H$. By
Lemma~\ref{lem:parity}, applied to $\sqrt D^{\,-1}W$, the
group $U(W)$ is not quasi-split at an odd number of primes
non-split in $K$.

\subsubsection{The two coefficient estimates}\label{sss:coefficients-K}
The Siegel--Weil comparison of Section~\ref{ss:rallis} applies to
$(n_1,n_2,r_0)=(2,2,0)$ and the single period $P_{0,q_i}(m)$;
\eqref{eq:Lfactor} is not used. To
obtain the square identity of Proposition~\ref{prop:boundary}
with $P_{1,q_i}(m)^2$ omitted, one must identify the paired
binary lifts algebraically and choose compatible non-zero
local evaluations. The existence of the local lifts in
Lemma~\ref{lem:plane-B} does not by itself make the chosen
evaluations non-zero. Subject to \eqref{hyp:ThetaS} and this
algebraic identification, the binary factors at the
non-split places of $S$ are fixed non-zero constants, since
$\eta_v=1$ there. With the corresponding uniform bounds at
the given level, small $P_{0,q_i}$ then leads to small boundary
values as in Section~\ref{ss:rallis}.

For the index-one coefficient, the stabilizer of a
norm-one vector is $U(1)$ over $\Q$, and the norm-one
vectors form one orbit of $U(\mathsf A)(\Q_v)$ at every
place, by Witt's theorem. The unary theta periods are those
of Hecke characters of $K$, and the auxiliary twists of
Section~\ref{ss:bhty} are taken in an anticyclotomic
$\Z_{\ell'}$-extension of $K$ at a prime $\ell'$ split in
$K$; the non-vanishing theorem used is the case of $K$ in
\cite{BHTY} (see also \cite{Finis}). The difference is
local. At the non-split places of $S$ the orbit integral and
the line-theta functionals are no longer those of matched
self-dual lattices \cite[Lemmas~6.1--6.2]{OA1}. Non-zero
local functionals exist one at a time. One needs a
single choice of test vectors, together with global unary
characters satisfying the product constraint and the
non-vanishing of Lemma~\ref{lem:unary}, for which the
binary intertwiner, the orbit integral and both line-theta
functionals are non-zero simultaneously at the primes
dividing $D$. This is statement \eqref{hyp:ThetaS}.

\subsubsection{Galois representations and extensions}\label{sss:galois-K}
The transfer of Proposition~\ref{prop:cuspidal-galois}
requires a different approach. OA1 obtains it from Labesse's simple
trace formula; there $U(W)$ is quasi-split at every finite
place and $F$ has two real places, which allows the simple
trace formula without the weighted fundamental lemma
\cite[\S8.1]{OA1}. Over $\Q$ the group $U(W)$ is not
quasi-split at some prime, by Lemma~\ref{lem:parity};
Labesse's results \cite[Theorem~5.1 and Corollary~5.3]{La} apply
over the real quadratic field $F$, while
\cite[Remark~5.2]{La} leaves the case of $\Q$ outside the
proof; the transfer can be sought in
the endoscopic classification of inner forms of unitary
groups \cite{Mok,KMSW} or in the cohomological
constructions discussed in Section~\ref{ss:prospects-K}. A weak transfer alone does not
suffice: the construction of extensions also needs the local properties used
for the cyclotomic corner, and these ramification and parameter requirements
have to be established for the transfer obtained from the
classification.

In the construction of extensions in Section~\ref{ss:galois}, the elliptic
corner needs no condition at the non-split places of $S$:
the modules $S_b^\pm$ are relaxed there, and the local
cohomology of $V$ vanishes. The cyclotomic corner changes.
OA1 proves that the associated cyclotomic classes are unramified away
from $p$ and applies a fundamental unit of $F$ to show that they vanish \cite[Proposition~9.4]{OA1}. Over $K$ the
global units are finite. The following lemma shows which
ramification can still be allowed: one non-split prime may
occur in the cyclotomic class, but the other new ramified
places need unramified Galois representations.

\begin{lemma}\label{lem:units}
Let $\lambda$ be a prime of $K$ above a prime $\ell\ne p$
non-split in $K$, and put $\mathcal P_\lambda=\{v,\bar v,\lambda\}$.
A class in $H^1(G_{K,\mathcal P_\lambda},k(1))$ whose
localizations at $v$ and $\bar v$ vanish is zero.
\end{lemma}

\begin{proof}
Kummer theory and the finiteness of the class group give
\[
H^1(G_{K,\mathcal P_\lambda},k(1))
\simeq\OO_{K,\mathcal P_\lambda}^{\times}\otimes_{\Z}k.
\]
The units of $K$ are finite. Vanishing of the localizations
at $v$ and $\bar v$ makes the valuations there vanish, so
the class lies in the one-dimensional subspace supported at
$\lambda$. Since $\ell$ is non-split, the ideal $(\ell)$ is a
positive power of $\lambda$, and the rational number $\ell$
spans this subspace. Its localization at $v$ has logarithm
$\log_p\ell\ne0$, since an integer prime to $p$ and greater
than one is not a root of unity in $\Qp$. Thus the class is
zero.
\end{proof}

For several non-split primes $\lambda_j$ above distinct
$\ell_j$, the subspace left after the two zero valuations at
$p$ is spanned by the rational numbers $\ell_j$. The two local
logarithm conditions agree there, leaving a kernel of dimension
one less than their number. Thus the cyclotomic corner needs
ramification confined to one such prime, or another independent
condition.

\subsubsection{Transfer and simultaneous local non-vanishing}
Two new ingredients of different kinds remain: a transfer
with local Galois control, and a simultaneous choice of
characters and local test vectors.
\begin{equation}\tag{T$_K$}\label{hyp:TK}
\parbox{0.86\textwidth}{each cuspidal automorphic
representation $\Pi$ of $U(W)(\A_\Q)$ selected by the
cusp-lifting and Hecke comparison construction at the
given level, with holomorphic weight
$\lambda_i'=(m_i+H_i,m_i+H_i,1+H_i;-1-H_i)$, has a weak
base change to $\GL_4(\A_K)$ as in \cite[Lemma~8.1]{OA1},
with the local parameters of $\Pi$ at $p$, at the
controlled split places, and at the places where $\Pi$
and $K$ are unramified, and with the infinitesimal
character of $\Pi_\infty$; the associated four-dimensional
semisimple Galois representation has the polarization and
normalization of Proposition~\ref{prop:cuspidal-galois} and
satisfies the de Rham and Weil--Deligne
comparisons of Proposition~\ref{prop:cuspidal-galois} at
the split places, with the control of inertia used
for the cyclotomic corner; and at a prime $q\mid D$ other
than $\ell$ at which $\Pi_q$ has non-zero vectors fixed by a
special maximal compact subgroup, the local Langlands
parameter of $\Pi_q$, restricted to the Weil--Deligne group
of $K_q$, is unramified with zero monodromy, and the
associated Galois representation of $G_K$ is unramified
above $q$;}
\end{equation}
\begin{equation}\tag{$\Theta_S$}\label{hyp:ThetaS}
\parbox{0.86\textwidth}{there are global characters
$\xi_1,\xi_2$ with $\xi_1\xi_2=\mathcal C^m\xi_0$ satisfying
the conclusions of Lemma~\ref{lem:unary} over $K$ along the
chosen degree branches, and Schwartz data at each prime
$q\mid D$, fixed independently of $i$ and of the weight,
such that at each such $q$ the binary intertwiner of
Lemma~\ref{lem:plane-B}, the norm-one orbit integral of
\cite[Lemma~6.1]{OA1}, and the two line-theta functionals
of \cite[\S6.2]{OA1} for $\xi_{1,q},\xi_{2,q}$ are non-zero,
with valuations bounded above along the weights $m_i$ of
\eqref{eq:degrees}; for $q\ne\ell$ these data are invariant
under special maximal compact subgroups.}
\end{equation}
The last clause of \eqref{hyp:TK} kills the cyclotomic corner
by Lemma~\ref{lem:units}. In \eqref{hyp:ThetaS}, non-zero
functionals at one weight do not suffice: the tests must work
along the same degree branches as the boundary estimate.
The paired binary lifts must also be identified algebraically.
Together with uniform coefficient estimates, cusp lifting and
Hecke descent for the new group, these are the remaining ingredients
for \eqref{hyp:AK}.

\subsection{The role of the real quadratic field}\label{ss:role-of-F}
The real quadratic base change removes the parity
obstruction of Lemma~\ref{lem:parity}: over $F$ the definite
quaternion algebra is ramified only at the real places,
$L/F$ is unramified at every finite place, and $U(W)$ is
quasi-split at every finite place, so that the simple trace
formula applies. It costs the second field $K'$, the
simultaneous non-vanishing of Theorem~\ref{thm:mm-fixed-split}
and the second toric period $P_{1,q_i}$. Over $K$ a single
twist and a single period suffice; the price is
condition~\eqref{eq:Q} and the two ingredients
\eqref{hyp:TK} and \eqref{hyp:ThetaS}, used with the global
estimates of OA1 for the new group.

\subsection{Prospects}\label{ss:prospects-K}
The endoscopic classification of inner forms
\cite{Mok,KMSW} and the cohomological constructions of
\cite{SkGal} suggest routes to \eqref{hyp:TK}. Two issues remain. The algebraic highest weight
$(m_i+H_i-1,m_i+H_i-1,H_i,2-H_i)$ has equal first entries,
so increasing the Hasse weight shift does not give the regularity
required in \cite{SkGal}. Moreover the inertia comparison at
primes dividing $D$ and the passage to the required inner form at finite places require separate arguments. A useful first case
would be Corollary~\ref{cor:nonsplit}, with compatible local
theta tests at its ramified primes.

The approach to Proposition~\ref{prop:primitive}
also suggests extensions: higher inverse derivatives would
lead to higher-weight Abel--Jacobi maps, and Serre--Tate
expansions could replace cusps on a Shimura curve
\cite{Brooks,LZZ}. Each would need analyticity on whole
residue discs, the corresponding Hecke relation and a
uniform comparison of weighted CM sums.

For a totally real ground field the parity of its degree
enters the quaternionic construction. The field selection would
also need a mixed moment with the required local splitting;
the estimates of Section~\ref{s:completed-mixed-moment} prove
this only over $\Q$.

\begin{remark}[On condition \eqref{eq:Q}]
\label{rem:hypotheses-K}
Condition~\eqref{eq:Q} is of a different nature from the
hypotheses above. The boundary of a unitary group of
signature $(3,1)$ over $\Q$ is a definite unitary group in
two variables. When the boundary form is obtained by
Jacquet--Langlands transfer and projective pullback as in
Corollary~\ref{cor:compact-source}, it places $\pi_E$ on a
definite quaternion algebra containing $K$, whether the
form on $U(W)$ is a theta lift or an Eisenstein series; for
$K$ in which $2$ and $p$ split and with $w(E/K)=-1$, this is
condition~\eqref{eq:Q}. Level raising at auxiliary primes
inert in $K$, as in \cite{Z}, can produce a congruent form
with additional discrete-series places, but works modulo
powers of $p$ and, in that method, requires residual
hypotheses.
\end{remark}

\section{A mixed non-vanishing theorem}\label{s:completed-mixed-moment}

The field $K$ of Proposition~\ref{prop:fields} is chosen
so that two different elliptic curves, $E$ and $E^{D'}$,
have quadratic twists by the same character, one with a
non-vanishing central value and the other with a
non-vanishing central derivative; which one depends on
$r$ (see the proof of Proposition~\ref{prop:fields}).
Non-vanishing theorems for one
family of twists give infinitely many discriminants for
each condition separately; a discriminant satisfying both
is obtained here by averaging the product of the two
quantities.

Theorem~\ref{thm:mm-fixed-split} provides an asymptotic for
this mixed moment over negative discriminants with
prescribed splitting, for forms of arbitrary fixed levels.
The double pole of the kernel in the approximate functional
equation of the derivative contributes $\log X$ to the
diagonal, while the long remainders are $o(X\log X)$. For
the product of two central values the expected main term
has size $X$, and the same estimates would not suffice (see
Remark~\ref{rem:mixed}).

The proof follows Li, Zhou and Huang
\cite{LiTwists,ZhouTwists,HuangMix}. Approximate functional
equations express both $L$-values as Dirichlet series
twisted by the quadratic character. Poisson summation over
the discriminants separates a diagonal contribution, which
produces the main term, from dual sums of quadratic Gauss
sums, which are bounded by a mean-square estimate for
twisted Dirichlet polynomials (see
Section~\ref{ss:mm-estimates}). The new features are the
negative-discriminant family with prescribed splitting at
$2$ and the primes of $P$, arbitrary fixed levels including
even levels, bounds uniform when Dirichlet indices divisible
by primes dividing $a$ are omitted, and the estimate for two
long remainders before opening the squarefree sieve. The
dyadic separation and local Gauss formulas are cited where
used.

\subsection{The mixed moment with prescribed splitting}\label{ss:mm-completed-moment}

Let $f,g$ be distinct weight-two primitive forms with trivial
nebentypus, of levels $N_f,N_g$, and let $M=8P$ with $P$ odd and
squarefree, divisible by the odd prime divisors of $N_fN_g$. Write
\[
 \mathscr D_M^{\mathrm{sp}}=\{d>0\text{ squarefree}:\ d\equiv7\pmod8,
             \ \chi_{-d}(q)=1\text{ for }q\mid P\}.
\]
On this family the twisted $L$-functions\footnote{All
$L$-functions in this section are in unitary
normalization.} of $f$ and $g$ have root numbers
$-w(f)$ and $-w(g)$, where $w(h)$ is the
root number of $h$, since $\chi_{-d}(-1)=-1$ and
$\chi_{-d}(q)=1$ for every prime $q$ dividing $N_fN_g$; assume
that they are $+1$ and $-1$, respectively. We use
$e(x)=e^{2\pi ix}$ and, for integrable $F$ on $\mathbf R$,
the transform
$\widehat F(y)=\int_{\mathbf R}F(x)e(-xy)\,dx$.

\begin{theorem}[Mixed moment with prescribed splitting]\label{thm:mm-fixed-split}
For every non-negative, non-zero function $J\in C_c^\infty((1,2))$, one has
\begin{equation}\label{eq:mm-completed-moment}
 \sum_{d\in\mathscr D_M^{\mathrm{sp}}}
 L(\tfrac12,f\otimes\chi_{-d})L'(\tfrac12,g\otimes\chi_{-d})J(d/X)
 = C X\log X + O_{f,g,M,J}\bigl(X(1+\log\log X)^3\bigr),
\end{equation}
where $C>0$. In particular the product is non-zero for arbitrarily
large $d\in\mathscr D_M^{\mathrm{sp}}$.
\end{theorem}

\begin{corollary}\label{cor:mm-nonvanishing}
There are arbitrarily large $d\in\mathscr D_M^{\mathrm{sp}}$
for which
\[
L(\tfrac12,f\otimes\chi_{-d})\ne0,\qquad
\ord_{s=1/2}L(s,g\otimes\chi_{-d})=1.
\]
\end{corollary}
\begin{proof}
The main term of Theorem~\ref{thm:mm-fixed-split} is
positive and its error is $o(X\log X)$, so at least one
product in its support is non-zero for every sufficiently
large $X$. The prescribed root number of the second
factor is $-1$.
\end{proof}
This is the consequence used in
Proposition~\ref{prop:fields}. The twists there are
$E^D$ and $E^{DD'}$, obtained from $E$ and $E^{D'}$ by
the same character $\chi_D$.

Huang proves a mixed value--derivative asymptotic for twists by
$\chi_{8d}$, with $d>0$ odd, squarefree and prime to the levels,
for forms of odd level and with the twist signs restricted to $+1$
and $-1$, respectively \cite[Theorem~1]{HuangMix}. Here the
auxiliary fields of Section~\ref{ss:auxiliary-fields} require
negative fundamental discriminants with prescribed splitting at
$2$ and the primes dividing $P$, and the levels may be even. We
therefore give the proof for the family
$\mathscr D_M^{\mathrm{sp}}$.
It follows Li's inflation method for the mean square
\cite[\S\S3--5]{LiTwists} and the treatment of the off-diagonal
terms by Zhou and Huang \cite[\S5.3]{ZhouTwists},
\cite[\S\S5--8]{HuangMix}.

\subsection{Two estimates for dyadic sums}\label{ss:mm-estimates}

Let $M_0$ be a fixed squarefree integer divisible by $2$. In this
subsection all levels are supported on $M_0$, and $\lambda_h$ denotes
the normalized coefficients of a primitive weight-two form $h$
with trivial nebentypus. We may work simultaneously with a finite
collection of such forms closed under primitive quadratic twist by
characters ramified at finite primes only in $M_0$. There are only
finitely many such quadratic characters. Put $\mathfrak t=1+|t|$,
and write $\tau(a)=\sum_{d\mid a}1$ for the divisor function.

\begin{lemma}[Fixed-level dyadic mean square]\label{lem:mm-signed-sieve}
Fix $G\in C_c^\infty((0,\infty))$. There are exponents $A,C_1$
such that for $T,U\ge1$, real $t$ and integers $a\ge1$
\begin{equation}\label{eq:mm-signed-sieve}
 \sum_{0<|v|\le T}
 \left|\sum_{(n,aM_0)=1}\frac{\lambda_h(n)}{n^{1/2+it}}
             \left(\frac{v}{n}\right)G(n/U)\right|^2
 \ll_{h,M_0,G} T\,\tau(a)^{C_1}\mathfrak t^{A}.
\end{equation}
The symbol here is the Jacobi symbol on odd denominators, including
for nonsquarefree $v$.
\end{lemma}

The proof of Lemma~\ref{lem:mm-signed-sieve} is an induction
on the discriminant range, which uses a Gauss-sum estimate at
shorter ranges. The induction and the estimate concern the following sums.

\begin{definition}[Fundamental-discriminant mean squares]\label{def:mm-mean-square}
For $T,U\ge1$ and $t\in\mathbf R$, put
\[
 S_{h,a}^G(T,U,t)=\sum_{\substack{T\le |d|<2T\\d\text{ fundamental}}}
 \left|\sum_{(n,aM_0)=1}\frac{\lambda_h(n)\chi_d(n)}{n^{1/2+it}}
                                      G(n/U)\right|^2,
\]
with $\chi_1=1$ and $d=1$ included when $T\le1<2T$, and
$S_h^G=S_{h,1}^G$.
\end{definition}

Fix a smooth dyadic partition
$1=\sum_{k\in\Z}\omega(2^{-k}x)$ on $(0,\infty)$, with $\omega$
supported in $[1/2,2]$, and a compactly supported smooth function
$G_*$ on $(0,\infty)$ equal to one on $[1/2,2]$. For odd $k$ put
\[
 G_v(k)=\left(\frac{1-i}{2}+\left(\frac{-1}{k}\right)\frac{1+i}{2}\right)
             \sum_{x\bmod k}\left(\frac{x}{k}\right)e(vx/k).
\]
It is multiplicative in $k$ for coprime factors. If $q^j\Vert v$,
$G_v(q^r)$ is zero for odd $r\le j$, equals $\varphi(q^r)$ for
even $r\le j$, equals $-q^j$ for even $r=j+1$, equals
$\bigl(\frac{v/q^j}{q}\bigr)q^{j+1/2}$ for odd $r=j+1$, and is
zero for $r\ge j+2$ \cite[Lemma~2.2]{LiTwists}.

\subsubsection{The conditional Gauss-sum estimate}
\begin{lemma}[Dyadic Gauss sums]\label{lem:mm-gauss-engine}
Let $G_1,G_2$ be fixed smooth compactly supported functions on
$(0,\infty)$, and let $\Psi$ be a Schwartz function on $\mathbf R$. Let
$\theta$ be a fixed quadratic character whose conductor has no prime divisors
outside $M_0$, and
let $c(v)$ be a function of $v\bmod8$ bounded by one. Take $U,V\ge1$, $W>0$ and
$t_1,t_2\in\mathbf R$. Write
$v=2^{e_2} v_1v_2^2$ for $v\ne0$, with $v_1$ odd signed squarefree
and $v_2>0$ odd. In the sum below one may require
$(v_2,Q)=1$ for a fixed $Q\mid M_0$, and multiply by a function
of $(e_2,v_1)$ bounded by one:
\begin{equation}\label{eq:mm-gauss-engine}
 \sum_{v\ne0}\sum_{(mn,aM_0)=1}
 \frac{\lambda_f(m)\lambda_g(n)\theta(mn)c(v)}{m^{1/2+it_1}n^{1/2+it_2}}
 \frac{G_v(mn)}{mn}G_1(m/U)G_2(n/V)
                  \Psi\!\left(\frac{v W}{mn}\right).
\end{equation}
Here $f,g$ belong to the fixed collection, and they may coincide.
For every $h$ in the collection, every $L\ge1$ and every real
$t$, consider the bound
\begin{equation}\label{eq:mm-gauss-hyp}
 S_{h,a}^{G_*}(\Delta,L,t)\le C_0\,\tau(a)^{C_1}\Delta(1+|t|)^A.
\end{equation}
The conclusion has two forms.
\begin{enumerate}
\item If \eqref{eq:mm-gauss-hyp} holds for every $\Delta\ge1$,
the sum is
\[
 \ll_A C_0\,\tau(a)^{C_2}(1+|t_1|+|t_2|)^{A+C_4}\frac{\sqrt{UV}}{W},
\]
where $C_2,C_4$ are independent of $A$ and $C_0$, and the implied
constant depends on $A$, the fixed data and finitely many
derivatives of $G_1,G_2,\Psi$.
\item If $\Psi$ is supported in
$[-C_\Psi,C_\Psi]$ and $G_1,G_2$ in $(0,b_1]$, $(0,b_2]$, it
suffices for the same bound that \eqref{eq:mm-gauss-hyp} hold for
$1\le\Delta\le C_{\rm supp}UV/W$, with $C_{\rm supp}=128C_\Psi b_1b_2$. Increasing this fixed constant covers the passage to fundamental
discriminants and the use of full dyadic intervals.
\end{enumerate}
\end{lemma}

\begin{proof}
This is the dyadic estimate obtained by the Mellin separation in
\cite[\S5.3]{ZhouTwists}, with the omitted Euler factors and
the bounded frequency factors included. Work at one $e_2$ and one sign
of $v_1$. Since $v_2^2\equiv1\pmod8$, the factor $c(v)$ depends
only on $(e_2,v_1)$ on this part. Also
$G_{2^{e_2} v_1v_2^2}(mn)=G_{\kappa v_2^2}(mn)$, where
$\kappa=2^{e_2\bmod2}v_1$, by change of variable by a unit square.
Put $W_{e_2}=2^{e_2} W$. For fixed $v_1$, introduce
\[
 \mathcal Z(\alpha,\beta,s)=
 \sum_{\substack{v_2\ge1\\(v_2,2Q)=1}}
 \sum_{(mn,aM_0)=1}
 \frac{\lambda_f(m)\lambda_g(n)\theta(mn)}{m^\alpha n^\beta v_2^{2s}}
                \frac{G_{\kappa v_2^2}(mn)}{mn}.
\]
Let $d_\kappa$ be the fundamental discriminant of the squareclass of
$\kappa$, with $d_1=1$. Thus $|d_\kappa|\le 8|v_1|$ and the
symbols agree on odd indices. The Gauss formulas give the factorization
\begin{equation}\label{eq:mm-gauss-factorization}
 \mathcal Z(\alpha,\beta,s)=
 L^{(aM_0)}(\tfrac12+\alpha,f\otimes\theta\chi_{d_\kappa})
 L^{(aM_0)}(\tfrac12+\beta,g\otimes\theta\chi_{d_\kappa})
 \frac{H(\alpha,\beta,s)}{\mathcal L(\alpha,\beta)},
\end{equation}
where the superscript omits the indicated primes and
\[
 \mathcal L(\alpha,\beta)=
 L^{(M_0)}(1+2\alpha,\operatorname{Sym}^2 f)
 L^{(M_0)}(1+\alpha+\beta,f\times g)
 L^{(M_0)}(1+2\beta,\operatorname{Sym}^2 g).
\]
The Euler product $H$ converges absolutely and is $O(\tau(a)^{C})$
for $\Re s\ge3/5$ and $\Re\alpha,\Re\beta\ge-c_0$, where we
fix $0<c_0<1/20$, so that both error exponents below are less
than $-1$. For the uniformity, consider first, at
$q\nmid aM_0$, the term with $v_q(v_2)=0$. When $q\nmid\kappa$ it is
$1+q^{-1/2}\theta(q)\chi_{d_\kappa}(q)
(\lambda_f(q)q^{-\alpha}+\lambda_g(q)q^{-\beta})$. When $q\mid\kappa$
it is $1$ minus the terms of total degree two divided by $q$.
After division by the two degree-two twisted Euler factors, in both
cases the degree-two terms are
\[
 -q^{-1}\bigl(\lambda_f(q^2)q^{-2\alpha}
       +\lambda_f(q)\lambda_g(q)q^{-\alpha-\beta}
       +\lambda_g(q^2)q^{-2\beta}\bigr).
\]
Here $\theta(q)^2=1$. They cancel against the local factor of
$\mathcal L$. The terms with $v_q(v_2)>0$ are
$O(q^{-2\Re s+4c_0})$, by Deligne's bound and since the Gauss
formulas bound the total degree in $m,n$ by
$v_q(\kappa v_2^2)+1$.
The terms of degree at least three with $v_q(v_2)=0$ are
$O(q^{-3/2+3c_0})$. At primes $q\mid aM_0$, the conditions on $m,n$ give
$v_q(m)=v_q(n)=0$. The local factor before extracting $\mathcal L$
is either $1$ or $(1-q^{-2s})^{-1}$. In recovering $H$, the
factors of $\mathcal L$ at the primes dividing $a$ but not $M_0$
cost at most a fixed constant per such prime. The Euler
factors at the fixed omitted primes are finite products of
factors $(1-a_0q^{-z})^{\pm1}$ with $|a_0|\le1$, whose
zeros and poles lie outside the region used here. These
bounds give the stated convergence and uniformity.

Initially in a region of absolute convergence, write
\[
 \frac{H(\alpha,\beta,s)}{\mathcal L(\alpha,\beta)}
 =\sum_{r_1,r_2,r_3\ge1}
   \frac{c_\kappa(r_1,r_2,r_3)}
        {r_1^\alpha r_2^\beta r_3^{2s}}.
\]
The coefficients also depend on the fixed forms and characters
and on the omitted primes. For dyadic $R_1,R_2\ge1$ and real
$\xi,\eta$, put
\[
 \mathcal B_\kappa(R_1,R_2;\xi,\eta,s)
 =\sum_{r_1,r_2,r_3\ge1}
 \frac{c_\kappa(r_1,r_2,r_3)}
      {r_1^{i\xi}r_2^{i\eta}r_3^{2s}}
 \,\omega(r_1/R_1)\,\omega(r_2/R_2).
\]
Then, uniformly in $\kappa$ and for $\Re s\ge3/5$,
\begin{equation}\label{eq:mm-reciprocal}
 |\mathcal B_\kappa(R_1,R_2;\xi,\eta,s)|
 \ll \tau(a)^C(1+|\xi|+|\eta|)^C
       \exp\bigl(-c\sqrt{\log(2R_1R_2)}\bigr).
\end{equation}
Indeed \cite[Theorem~A.1]{HumphriesBrumley} provides a standard
zero-free region for the Rankin--Selberg factors $L(s,h\times
h')$ of the fixed self-dual cuspidal forms, including
$h\times h$. For the symmetric square we use
\[
L(s,\operatorname{Sym}^2h)^{-1}=\zeta(s)/L(s,h\times h),
\]
which applies whether or not $\operatorname{Sym}^2h$ is
cuspidal (it is not when $h$ has CM); the simple poles of
numerator and denominator at $s=1$ cancel, so the apparent
singularity at $1$ is removable. A possible fixed exceptional zero is excluded by
shrinking the region. In a slightly smaller region, the reciprocals are bounded by powers of
logarithms. This follows from the zero-free region by the
Borel--Carath\'eodory argument, as for $\zeta(s)$.
Mellin-invert the two block functions. Truncate the two imaginary
parts at $\exp(\sqrt{\log(2R_1R_2)})$ and move their real parts left
by a constant times the reciprocal of the logarithm of this cutoff.
The power of $R_1R_2$ produces the exponential in
\eqref{eq:mm-reciprocal}. When $|\xi|+|\eta|$ exceeds the cutoff,
use the original lines and absorb that exponential into a fixed
polynomial in $|\xi|+|\eta|$. The rapid decay of the block transforms
controls the other tails. This follows
\cite[Lemma~5.7]{LiTwists}.

For the assertion with compactly supported $\Psi$, first
retain the restriction
\[
 |v_1|\le C_\Psi b_1b_2UV/W_{e_2}
\]
in the outer sum; the original summand vanishes outside this
range. We keep this restriction throughout the Mellin
separation below. Thus every fundamental discriminant to which
\eqref{eq:mm-gauss-hyp} is applied satisfies
$|d_\kappa|\le C_{\rm supp}UV/W$. When the last retained dyadic
$v_1$-block is partial, the estimate is applied only to the
fundamental-discriminant blocks that meet the retained range;
their left endpoints satisfy the same bound. More
explicitly, $d_\kappa$ is $v_1$, $4v_1$ or $8v_1$,
with its prescribed sign. Split $v_1$ into its residue
classes modulo $4$ first. On each resulting piece
$|d_\kappa|=c|v_1|$ for one fixed $c\in\{1,4,8\}$,
and the map is injective. The non-negative mean squares
may be extended to whole fundamental-discriminant
blocks with left endpoints at most $C_{\rm supp}UV/W$.
This extension is made after taking absolute values, so
it introduces no endpoint weight in the Dirichlet
polynomials.

Mellin-invert the restriction of $\Psi$ to the chosen
half-line, with variable $s$, on a line of absolute
convergence. This replaces $G_1(m/U),G_2(n/V)$ by the
compactly supported weights $(m/U)^sG_1(m/U)$ and
$(n/V)^sG_2(n/V)$, whose derivatives grow polynomially in
$|s|$. Expand \eqref{eq:mm-gauss-factorization}, writing
$m=r_1n_1$ and $n=r_2n_2$, where $r_1,r_2$ are the first two
variables of $H/\mathcal L$ and $n_1,n_2$ those of the two
$L$-functions. Insert smooth dyadic blocks $\omega(r_j/R_j)$.
On a block, compact support restricts $n_1$ and $n_2$ to fixed
multiples of $U/R_1$ and $V/R_2$. Insert there compactly
supported cutoffs $\omega_*(n_1R_1/U)$ and
$\omega_*(n_2R_2/V)$, identically one on the respective
intervals and independent of $r_1,r_2$; the cutoff $\omega_*$
is a fixed finite sum of pieces of the dyadic partition.
Only now Mellin-invert the two weights, with variables $u+s$ and
$w+s$, to separate $r_j$ from $n_j$. The powers outside the
Dirichlet series are
\[
 \left(\frac{UV}{|v_1|W_{e_2}}\right)^s U^u V^w,
 \qquad \alpha=\tfrac12+it_1+u,\quad \beta=\tfrac12+it_2+w.
\]
For each $v_1$ the integrand is the product of a block sum
of $H/\mathcal L$, which depends on $\kappa$, and two
finite Dirichlet polynomials in $n_1$ and $n_2$; the $r_3$
sum is absolutely convergent for $\Re s\ge3/5$. Move $u,w$
to real part $-1/2$. The block sum is then
$\mathcal B_\kappa(R_1,R_2;t_1+\Im u,t_2+\Im w,s)$, bounded by
\eqref{eq:mm-reciprocal} uniformly in $\kappa$; this bound
is applied for each $v_1$, before any summation over
$v_1$. When $U/R_1$ or $V/R_2$ is less than one, the
corresponding sum is empty unless that ratio is bounded
below by a fixed positive constant; the remaining
bounded-length case is included by taking length at
least one. The two Dirichlet polynomials have exponents $1/2+i(t_1+\Im u)$ and
$1/2+i(t_2+\Im w)$, and their coefficients are those of
$f\otimes\theta,g\otimes\theta$ away from $aM_0$, twisted by
$\chi_{d_\kappa}$. On a block $\Delta\le|v_1|<2\Delta$, the
map $v_1\mapsto d_\kappa$ is injective, and Cauchy--Schwarz
in $v_1$ bounds the sum of the absolute products by the
mean squares over the fundamental discriminants with
$\Delta\le|d|<16\Delta$. Each piece of $\omega_*$ is reduced to the cutoff
$G_*$ by writing it as $G_*$ times a smooth weight and
Mellin-inverting that weight, which shifts the imaginary
parameter. Then \eqref{eq:mm-gauss-hyp} gives
$O_A(C_0\tau(a)^{C}\Delta(1+|t_1|+|t_2|+|\Im u|+|\Im w|)^A)$.
The rapid decay of the Mellin transforms integrates these
powers; the implied constant depends on $A$ through these
integrations. The extra polynomial exponent from
\eqref{eq:mm-reciprocal} is independent of $A$.

Put $\Xi_{e_2}=UV/W_{e_2}$, and take $\sigma=\Re s$ equal to
$3/5$ for $|v_1|\le\Xi_{e_2}$ and to $6/5$ for
$|v_1|>\Xi_{e_2}$. After integration in the Mellin variables,
the contribution of the blocks $\Delta\le|v_1|<2\Delta$ and
$r_j\asymp R_j$ is
\[
 \ll_A C_0\tau(a)^{C_2}(1+|t_1|+|t_2|)^{A+C_4}
 \frac{\Xi_{e_2}^{\sigma}}{\sqrt{UV}}\,\Delta^{1-\sigma}
 \exp\bigl(-c\sqrt{\log(2R_1R_2)}\bigr).
\]
The factor $C_0\Delta$ comes from Cauchy--Schwarz and
\eqref{eq:mm-gauss-hyp}, the factor
$\Xi_{e_2}^{\sigma}\Delta^{-\sigma}(UV)^{-1/2}$ from the powers
outside the Dirichlet series, and the exponential from
\eqref{eq:mm-reciprocal}. The sum of the exponential over
dyadic $R_1,R_2$ converges. Summing over dyadic $\Delta$
gives $\Xi_{e_2}^{\sigma}\sum_\Delta\Delta^{1-\sigma}\ll\Xi_{e_2}$;
if $\Xi_{e_2}<1$, only $\sigma=6/5$ occurs and
$\Xi_{e_2}^{6/5}\le\Xi_{e_2}$. The contribution of $e_2$ is
therefore
$\ll_A C_0\tau(a)^{C_2}(1+|t_1|+|t_2|)^{A+C_4}\sqrt{UV}/W_{e_2}$.
Sum in $e_2$ using $W_{e_2}=2^{e_2} W$. The resulting bound is
linear in $C_0$, as used in the proof of
Lemma~\ref{lem:mm-signed-sieve}. For compactly supported $\Psi$, the
outer restriction retained before Mellin inversion proves the
truncated assertion.
\end{proof}

\subsubsection{The mean-square induction}
\begin{proof}[Proof of Lemma~\ref{lem:mm-signed-sieve}]
A sum whose cutoff is a piece $\omega$ of the dyadic partition,
times an additional smooth weight $\Omega$, is reduced to the cutoff
$G_*$ as follows. Since $G_*=1$ on the support of $\Omega\omega$,
Mellin inversion of $\Omega\omega$ on its support writes the inner sum
as an integral, over $y\in\mathbf R$, of sums with cutoff $G_*$
and imaginary parameter $t+y$, against a transform which decays
rapidly in $y$; the constants depend on finitely many derivatives
of $\Omega\omega$. By Cauchy--Schwarz in $y$, a bound
$S_{h,a}^{G_*}(T,U,t')\le\mathcal N\,(1+|t'|)^{A'}$ for all $t'$ gives
$S_{h,a}^{\Omega\omega}(T,U,t)\ll_{A'}\mathcal N\,(1+|t|)^{A'}$. We call this
reduction to $G_*$.

We prove, simultaneously for the fixed collection and all real
$t$, the bound
\begin{equation}\label{eq:mm-weak-sieve}
 S_h^{G_*}(T,U,t)\le A_0\mathfrak t^\beta
                      \bigl(T+U\log(2+U/T)\bigr),
\end{equation}
by induction first on $\lceil T\rceil$ and then on $\lceil U\rceil$,
with constants $\kappa_{\rm inf},\beta,\Lambda$ and $A_0=\Lambda^{2/3}$ chosen at
the end. The fixed-conductor cases come first. For $T<2$, or for
any fixed finite set of fundamental discriminants, each twist has
fixed conductor, and Mellin inversion, the functional equation and
the convexity bound give $|\sum_n\cdots|^2\ll\mathfrak t^{c_5}$,
uniformly in $U$. For $U$ below a fixed constant the inner sums
are bounded, so $S_h^{G_*}(T,U,t)\ll T$. These cases satisfy
\eqref{eq:mm-weak-sieve} once $\beta\ge c_5$ and $\Lambda$ is
large.

The weak bound at smaller discriminant ranges yields a bound
independent of the length. Suppose that \eqref{eq:mm-weak-sieve}
holds for all $T'\le T_1$, all lengths and all $t$. Then for
$T\le T_1$, all $U$ and all $t$,
\begin{equation}\label{eq:mm-strong-sieve}
 S_h^{G_*}(T,U,t)\le C_{\rm s}A_0T\mathfrak t^{\beta+2},
\end{equation}
where $C_{\rm s}$ depends on $\beta$ and the fixed data but not on
$A_0$ or $\Lambda$. When $U\le T\mathfrak t$, this follows directly
from \eqref{eq:mm-weak-sieve}. For $U>T\mathfrak t$, write the
squareclass of $d$ as $cd_0$, with $c$ supported on $M_0$ and $d_0$
an odd fundamental discriminant prime to $M_0$. One obtains $d_0$
from the squarefree part outside $M_0$, choosing its sign so that it
is $1\pmod4$. There are finitely many possibilities for
$c=d/d_0$, each an integer with $|c|\ge1$. In the subsum for $c$
replace $h$ by its primitive twist by the character of $c$. The
new $d_0$ ranges over $T/|c|\le|d_0|<2T/|c|$, a range at most $T$;
a parameter below one leads to a fixed-conductor case.

For a smooth compactly supported function $G$ on $(0,\infty)$,
write $\widetilde G(s)=\int_0^\infty G(x)x^{s-1}\,dx$ for its
Mellin transform. With $Q_h=|d_0|\sqrt{N_h}/(2\pi)$ for the new form, the primitive
dyadic sum has a dual sum with coefficients
$\lambda_h(n)\chi_{d_0}(n)n^{-1/2+it}$ and kernel
\[
 W_t(x)=\frac1{2\pi i}\int_{(c_1)}\widetilde G_*(-z)
             \frac{\Gamma(1-it+z)}{\Gamma(1+it-z)}x^{-z}\,dz,
 \qquad x=nU/Q_h^2,
\]
up to a factor of absolute value one. This follows by Mellin
inversion and the functional equation, as in
\cite[Lemma~2.6]{LiTwists}. The omitted factors at $M_0$ on the original
side multiply the primitive $L$-function by finite Euler
polynomials. Upon expansion they give a bounded finite combination
of the same dual sums with $U$ changed by fixed factors. On the
dual side, writing $n$ as its $M_0$-part times an integer prime to
$M_0$ costs $\sum_{b\text{ supported on }M_0}\tau(b)b^{-1/2}<\infty$.
The dilation by $b$ can only decrease the length in the weak
bound. These operations are uniform in $d_0$. Stirling's formula,
moving to $\Re z=-c_2$ with $0<c_2<1$ or to $\Re z=A_1>0$, gives
for any fixed number of logarithmic derivatives of $W_t$ the bound
\[
 \ll \min\bigl((x/\mathfrak t^2)^{c_2},(x/\mathfrak t^2)^{-A_1}\bigr).
\]
On either line the gamma ratio is bounded by a constant times
$(1+|t-\Im z|)^{2\Re z}$, and the rapid decay of
$\widetilde G_*(-z)$ transfers this bound to $\mathfrak t^{2\Re z}$
after integration.

On a dyadic block $n\asymp L$ of the dual sum, the weight
$\omega(n/L)W_t(nU/Q_h^2)$ depends on $d_0$, through $Q_h$, and on
$t$. Write it as $G_*(n/L)$ times this weight, and Mellin-invert
the latter in $n/L$. The dual sums then have the cutoff
$G_*(n/L)$, independent of $d_0$ and of the imaginary shift, and
the dependence on $d_0$ and $t$ passes to the transforms. These satisfy the bound at $x\asymp LU/Q_h^2$, with rapid
decay in the Mellin variable, uniformly for $d_0$ in its dyadic
range. Minkowski's inequality and \eqref{eq:mm-weak-sieve} at the
discriminant range $T/|c|\le T$, at length $L$ and with imaginary
parameter $-t$ plus the Mellin shift, then apply. The dual lengths
are centered at $L_0\ll_{M_0} T^2\mathfrak t^2/U\ll_{M_0} T\mathfrak t$.
Summing the square roots of the weak bounds with the decay in this
estimate costs
$O_{M_0,\beta}(A_0^{1/2}\mathfrak t^{\beta/2}
(T+L_0\log(2+L_0/T))^{1/2})$, and squaring gives
\eqref{eq:mm-strong-sieve}.

Now let $T\ge2$, let $U$ exceed the fixed constant above, and
assume \eqref{eq:mm-weak-sieve} for all $T'\le T/2$ and all
lengths, and at $T$ for all lengths shorter than $U$. Then
\eqref{eq:mm-strong-sieve} holds for all $T'\le T/2$. For the
induction step inflate each fundamental discriminant by $\ell^2$
for primes $\ell\nmid M_0$ in $[\sqrt{\Lambda_1},\sqrt{2\Lambda_1}]$.
Set
\[
 \Lambda_1=\Lambda\mathfrak t^{\kappa_{\rm inf}}\max(1,(U/T)^2),\qquad X_0=\Lambda_1T.
\]
The Jacobi symbol at $d\ell^2$ equals the original one with the
$\ell$-divisible indices removed. The Hecke relation at $\ell\nmid M_0$
bounds the removed part using the same sums, with the same cutoff
$G_*$, at lengths $U/\ell$ and $U/\ell^2$ and with square factors
$O(\ell^{-1})$, $O(\ell^{-2})$. For odd primes $\ell$, the map
$(d,\ell)\mapsto d\ell^2$ is injective on fundamental
discriminants. Averaging over the primes in the interval therefore
bounds $S_h^{G_*}(T,U,t)$ by a fixed constant times
\begin{equation}\label{eq:mm-inflation}
 \frac{\log\Lambda_1}{\sqrt{\Lambda_1}}\left(S_h^{\rm all}(X_0,U,t)
 +\sum_{\ell\nmid M_0}\left(\ell^{-1} S_h^{G_*}(T,U/\ell,t)
                  +\ell^{-2} S_h^{G_*}(T,U/\ell^2,t)\right)\right),
\end{equation}
where the prime sum is in the inflation interval, and the first
sum is over all signed non-zero numerators with absolute value in
$[X_0,4X_0]$, with cutoff $G_*$. This follows
\cite[Lemma~3.1]{LiTwists}, now with the primes in $M_0$ omitted.
The last terms in \eqref{eq:mm-inflation} are controlled by the
inner induction, which is on $\lceil U\rceil$, lengths below one
being absorbed in the bounded-length case; since the inflating
primes are at least two, $\lceil U/\ell\rceil<\lceil U\rceil$ once
$U$ exceeds the fixed threshold.

Majorize the first sum by a non-negative smooth function $\Phi$ of
$v/X_0$ whose Fourier transform has compact support, with the
function at least one on $1\le|v/X_0|\le4$. Such a function can be
obtained by squaring a suitably dilated real Schwartz function
with compactly supported transform and non-zero value at zero.
Fix $C_\Psi$ with $\operatorname{supp}\widehat\Phi\subset[-C_\Psi,C_\Psi]$,
and choose $b_1,b_2$ bounding the two supports of $G_*$.

\emph{The discriminant ranges in the induction.}
Only the following consequence of the support of
$\widehat\Phi$ is needed in the outer induction. If
$|v|X_0/(mn)$ lies in that support and
$m,n$ lie in the fixed dyadic supports at scale $U$,
then, writing $v=2^{e_2}v_1v_2^2$,
\[
 |d_\kappa|\le 8|v_1|
 \le \frac{8C_\Psi b_1b_2U^2}{X_0}.
\]
The fundamental-discriminant blocks in the Gauss
estimate therefore have left endpoints
\[
T'\le \frac{C_{\rm supp}U^2}{X_0}
 \le \frac{C_{\rm supp}T}{\Lambda\mathfrak t^{\kappa_{\rm inf}}}.
\]
Take $\Lambda\ge2C_{\rm supp}$. Every such $T'$ is at most
$T/2$. The outer induction supplies the weak bound at
these endpoints for every length and every real shift.
Its functional-equation consequence, the strong bound,
is thus available at all the places where the
Gauss estimate is used.

Poisson summation with odd modulus $mn$ is now applicable with
$(mn,M_0)=1$. The zero-frequency sum is $O(X_0\mathfrak t^{c_3})$
for a fixed $c_3$. Indeed its Mellin series is the diagonal series
with weight $\varphi(mn)/(mn)$, and factors as in
\cite[Lemma~5.5]{LiTwists}, omitting $M_0$. The only pole comes from the factor $\zeta(1+u+w)$, where $u,w$ are the two variables of the
cutoff transforms. The opposite imaginary shifts from the two
Dirichlet polynomials cancel in this factor. Shifting one contour
past $u+w=0$ gives the bound by fixed-level convexity, since the
dyadic weight contributes $U^{u+w}$. The $v=0$ term in the original
majorized sum, if included, only increases it.

Before Mellin inversion retain this support restriction and
the endpoint restriction on the last dyadic block.

For the non-zero frequencies, convert the raw Gauss sum to the
normalized one by expanding its phase modulo $4$. This introduces
only quadratic characters supported on $M_0$. Apply
Lemma~\ref{lem:mm-gauss-engine} with $a=1$, $U=V$, $W=X_0$,
$G_1=G_2=G_*$ and $\Psi=\widehat\Phi$, supported in
$[-C_\Psi,C_\Psi]$. The support calculation above places every dual block in the
preceding outer range, where \eqref{eq:mm-strong-sieve} is
\eqref{eq:mm-gauss-hyp} with $C_0=C_{\rm s}A_0$ and $A=\beta+2$.
Since Lemma~\ref{lem:mm-gauss-engine} is linear in $C_0$, the
non-zero frequencies, after the prefactor $X_0$, contribute at
most $C_{\rm g}A_0U\mathfrak t^{\beta+c_4}$, where $c_4=C_4+2$ is
independent of $\beta$, and $C_{\rm g}$ depends on $\beta$ but not
on $A_0$ or $\Lambda$.

To close the induction take $\kappa_{\rm inf}/2>c_4+2$, then
$\beta>\max(\kappa_{\rm inf}/2+c_3+2,c_5)$, then $\Lambda\ge2C_{\rm supp}$ large
in terms of $\kappa_{\rm inf}$ and $\beta$, and $A_0=\Lambda^{2/3}$. Multiply
by the factor $\log\Lambda_1/\sqrt{\Lambda_1}$ of
\eqref{eq:mm-inflation} and divide by
$A_0\mathfrak t^\beta(T+U\log(2+U/T))$. Since $X_0=\Lambda_1T$,
the zero frequency contributes
$O(\Lambda_1^{1/2}\log\Lambda_1\,T\mathfrak t^{c_3})$ before this
division. After this division, the zero frequency, the non-zero
frequencies and the shorter sums contribute, respectively,
$O_{\kappa_{\rm inf},\beta}(\Lambda^{-1/6}\log\Lambda)$,
$O_{\kappa_{\rm inf},\beta}(\Lambda^{-1/2}\log\Lambda)$ and $O(\Lambda^{-1/2})$,
with implied constants independent of $A_0$ and $\Lambda$. Here
the inequalities on $\kappa_{\rm inf}$ and $\beta$ absorb the powers of
$\mathfrak t$, and the factor $T+U\log(2+U/T)$ absorbs the
logarithm of the length ratio in $\Lambda_1$; for the shorter
lengths, the inflation primes contribute
$\sum_\ell\ell^{-1}\ll1/\log\Lambda_1$. For $\Lambda$ large each
normalized contribution is at most $1/3$. This proves \eqref{eq:mm-weak-sieve} for
all parameters, and hence \eqref{eq:mm-strong-sieve} for all $T$.
There is no need for an estimate at a varying level; the twists
used in the proof belong to the fixed finite collection.

For omission of primes of $a$ outside $M_0$, expand the finite
Euler polynomials in the dyadic sum. A divisor $j$ of
$\operatorname{rad}(a)^2$ changes the length to $U/j$ and has a
weight bounded in modulus by $j^{-1/2}$ times the corresponding
product of bounded local coefficients. Since
\eqref{eq:mm-strong-sieve} does not depend on the length,
Minkowski's inequality yields
$S_{h,a}^{G_*}(T,U,t)\ll\tau(a)^{C_1}T\mathfrak t^{\beta+2}$.
Finally write each non-zero numerator as $v=w^2v_0$, with $v_0$
signed squarefree. On odd indices its symbol is the character of
the fundamental discriminant $d_0$ attached to $v_0$, with the
prime divisors of $w$ omitted. Combined with the original
omissions, the inner sum is that of $S_{h,aw}^{G_*}$ at $d_0$, and
$|d_0|\le4T/w^2$. Summing the dyadic ranges up to $4T/w^2$, using
$\tau(aw)\le\tau(a)\tau(w)$ and summing over $w$ with
$\sum_{w\ge1}\tau(w)^{C_1}/w^2<\infty$ proves
\eqref{eq:mm-signed-sieve} for $G=G_*$, with $A=\beta+2$. At a prime $q\mid a$, $q\nmid M_0$,
the additional Euler polynomial is one of
\[
1-\lambda_h(q)\chi_d(q)q^{-1/2-it}
   +\chi_d(q)^2q^{-1-2it},\qquad
1-\lambda_h(q)\chi_d(q)q^{-1/2-it}.
\]
Thus its expansion contributes at most three terms,
with the asserted dilation and bounded weights.
The product of their absolute weights is
$O(\tau(a)^C)$. This verifies the omission bound also
when $a$ and $d$ have common prime factors.
Any other fixed compactly supported smooth $G$ is
handled by a finite dyadic subdivision and reduction
to $G_*$.
\end{proof}

\subsection{Proof of the moment theorem}\label{ss:mm-completed-proof}

Put $M_0=2P$. For $h=f,g$ write $\Pi_h(z)$ for
$\prod_{q\mid M}L_q(\tfrac12+z,h)^{-1}$. Form the primitive
approximate functional equations with the even auxiliary factor
\[
 U_0(z)\frac{\Pi_h(z)\Pi_h(-z)}{\Pi_h(0)^2},
 \qquad U_0(z)=e^{z^2}\prod_{j=1}^{10}(1-z^2/j^2).
\]
This factor is one at zero. The primitive completion has conductor
$N_hd^2$ and gamma factor $\Gamma(1+z)$ at the center. In the value
case the residue uses the simple pole of $1/z$. In the odd-sign
derivative case the completed value vanishes, so the residue of
$1/z^2$ gives the derivative after removing the completion factor
at zero. Here $d$ is odd and prime to $N_h$, so the
primitive conductor is $N_hd^2$ even when $N_h$ is even.
At $2$ the condition $-d\equiv1\pmod8$ makes
$\chi_{-d}$ locally trivial. More generally,
$\chi_{-d}(q)=1$ at every prime of $M$. The sum over
the $M$-part of the Dirichlet index is therefore
$\Pi_h(z)^{-1}$. It cancels the factor $\Pi_h(z)$ in
the auxiliary function and leaves
$\Pi_h(-z)/\Pi_h(0)^2$. Define
\[
 \mathcal K_h(z)=(2\pi)^{-z}\Gamma(1+z)U_0(z)\frac{\Pi_h(-z)}{\Pi_h(0)^2},
 \qquad V_{h,j}(x)=\frac1{2\pi i}\int_{(3)}\mathcal K_h(z)x^{-z}\frac{dz}{z^j}.
\]
The value for $f$ and derivative for $g$ are respectively
\begin{equation}\label{eq:mm-completed-afe}
 2\sum_{(n,M)=1}\frac{\lambda_h(n)\chi_{-d}(n)}{\sqrt n}
 V_{h,j}\!\left(\frac{n}{d\sqrt{N_h}}\right),
 \qquad (h,j)=(f,1),(g,2).
\end{equation}
The finite Euler polynomials have no poles and the zeros of $U_0$
cancel the gamma poles in the strip used below. Since
$U_0(0)=1$, $\mathcal K_h(0)=\Pi_h(0)^{-1}$. At large argument the kernels decay rapidly.
At small argument, shifting to real part $-4$ yields
\begin{align*}
 V_{h,1}(x)&=\mathcal K_h(0)+O(x^4),\\
 V_{h,2}(x)&=\mathcal K_h(0)\log(1/x)+\mathcal K_h'(0)+O(x^4),
\end{align*}
with the same bounds on the differentiated errors for any fixed
number of logarithmic derivatives.

Set $Y=X/(\log X)^{200}$, $Z=(\log X)^{80}$, and
$\mathcal L_X=1+\log(X/Y)$. Split \eqref{eq:mm-completed-afe} into
a short sum $A_h$ and a remainder $R_h$. In $A_h$ replace the kernel
argument by $n/(Y\sqrt{N_h})$, retaining the character $\chi_{-d}(n)$.
In $R_h$ take the difference of the two kernels. Fix a smooth
dyadic partition in each Dirichlet index. On a block $n\asymp U$,
the following bounds apply to the weights and to any fixed number
of derivatives in $n/U$ and $d/X$ on the support of $J$:
\begin{equation}\label{eq:mm-envelope-table}
\begin{array}{c|ccc}
 & U\le Y & Y<U\le X & U>X\\ \hline
 A_f & 1 & (Y/U)^4 & (Y/U)^4\\
 A_g & 1+\log(Y/U) & (Y/U)^4 & (Y/U)^4\\
 R_f & (U/Y)^4 & 1 & (X/U)^4\\
 R_g & \mathcal L_X & \mathcal L_X & (X/U)^4 .
\end{array}
\end{equation}
The small-argument expansions give the entries at $U\le Y$.
The levels only affect the implied constants, including in the
blocks near the two thresholds. Write $w_h(U)$ for the appropriate
entry. Mellin inversion on each compact block separates the
dependence on $n/U$ from $d/X$, with rapid decay in the Mellin
parameter and cost $O(w_h(U))$. This statement holds with any
fixed number of derivatives in $d/X$ as well.

\paragraph{The zero frequency.}
The family is a union of
$\prod_{q\mid P}\frac{q-1}{2}=\varphi(P)/2^{\omega(P)}$
reduced classes modulo $M$. Open the squarefree sieve by
$d=a^2u$. The zero frequency for $r_0=mn$ comes only from square
$r_0$, with density
\[
 c_M\prod_{q\mid r_0}\frac{q}{q+1},\qquad
 c_M=\frac1M\prod_{q\mid P}\frac{q-1}{2}\prod_{q\nmid M}(1-q^{-2}),
\]
after extending the square-divisor sum to all $a$. For each
class the Jacobi symbol has mean $\varphi(r_0)/r_0$ on
$u$ when $r_0$ is a square, and mean zero otherwise.
The number of selected classes is
$\prod_{q\mid P}(q-1)/2$ by the Chinese remainder
theorem, and the $a$-sum is
$\sum_{(a,r_0M)=1}\mu(a)/a^2$. For $q\mid r_0$, $q\nmid M$,
its factor relative to the unrestricted squarefree
density is
\[
 \frac{1-q^{-1}}{1-q^{-2}}=\frac q{q+1}.
\]
At primes of $M$ the residue classes are already
reduced and the square-divisor sum excludes those
primes. This proves the displayed density with the
specified splitting conditions. The extension from
$a\le Z$ costs $O(XZ^{-1}(\log X)^{11})$ for the diagonal.
To see this, write $m=b_0u_0^2$, $n=b_0v_0^2$ with $b_0$ squarefree
and use the three weights $\tau(b_0)^2/b_0$, $\tau(u_0^2)/u_0$, and
$\tau(v_0^2)/v_0$. Their logarithmic powers are $4,3,3$, with one
more from the derivative kernel, giving the stated
power $11$. The ranges above the full scales
are summable by rapid decay.

The diagonal series is
\[
 \mathcal Z_{f,g}(s,t)=\sum_{\substack{mn\text{ a square}\\(mn,M)=1}}
  \frac{\lambda_f(m)\lambda_g(n)}{m^{1/2+s}n^{1/2+t}}
                              \prod_{q\mid mn}\frac q{q+1}.
\]
The series converges absolutely for $\Re s,\Re t>0$. Its values
at and near $(0,0)$ below are those of the analytic continuation
given by the Euler factorization.
The three terms of total prime exponent two yield the factors
$L^{(M)}(1+2s,\operatorname{Sym}^2 f)$,
$L^{(M)}(1+s+t,f\times g)$, and
$L^{(M)}(1+2t,\operatorname{Sym}^2 g)$. The correction product is
absolutely convergent for $\Re s,\Re t>-1/4$. At $(0,0)$ each of
its local factors is non-zero. Indeed, if
$L_{h,q}(z)=(1-\lambda_h(q)z+z^2)^{-1}$, the local diagonal factor is
\[
 \frac1{q+1}+\frac{q}{2(q+1)}\sum_{\varepsilon=\pm1}
 L_{f,q}(\varepsilon q^{-1/2})L_{g,q}(\varepsilon q^{-1/2})>0.
\]
The Rankin--Selberg value at $1$ is finite and non-zero by
distinctness and \cite{ShahidiNonvanishing}. The non-vanishing of the symmetric-square values follows from the
residues of $L(s,h\times h)$ at $s=1$. The values are
positive by their real Euler products to the right of $1$ and
continuity. At the full scales $xX\sqrt{N_h}$, integrate against
$J(x)$ and move the two Mellin contours, one after the other, a
small fixed distance left. Each shift leaves the residue at the
pole of that variable and a one-variable integral in the other,
and these one-variable integrals contribute $O(X)$. The double
residue, from the simple pole in the value variable and the
double pole in the derivative variable, is independent of the
value scale and linear in $\log(xX\sqrt{N_g})$; it supplies the
term $CX\log X$. In the strip crossed, the symmetric-square
factors are holomorphic, also when $h$ has CM: then
\[
 L(s,\operatorname{Sym}^2h)
 =L(s,\psi_h^2)L(s,\chi_{K_h}),
\]
where $\psi_h$ is the unitary normalization of the Hecke
character inducing $h$, which satisfies $\psi_h^c=\psi_h^{-1}$
since $h$ has trivial nebentypus, and $\chi_{K_h}$ is the
quadratic character of the CM field of $h$. Both characters are
non-trivial, so both factors are entire. Since $f,g$ are distinct and
self-dual, there is no Rankin--Selberg pole to cross. Hence the
full diagonal is $CX\log X+O(X)$ with
\begin{equation}\label{eq:mm-completed-constant}
 C=4c_M\left(\int_{\mathbf R}J(x)\,dx\right)
                    \mathcal K_f(0)\mathcal K_g(0) \mathcal Z_{f,g}(0,0)>0.
\end{equation}
Here $\mathcal K_h(0)=\prod_{q\mid M}L_q(\tfrac12,h)$ is positive:
the local factor is $(1-\lambda_h(q)q^{-1/2}+q^{-1})^{-1}$ with
$|\lambda_h(q)|\le2$ if $q\nmid N_h$, and
$(1-\lambda_h(q)q^{-1/2})^{-1}$ with
$\lambda_h(q)\in\{0,\pm q^{-1/2}\}$ if $q\mid N_h$.
For an individual pair of dyadic blocks the weight transforms
are entire. The same shift bounds its completed diagonal by
$O(X(UV)^{-\delta}w_f(U)w_g(V))$ for some fixed $\delta>0$.

\begin{definition}[Completed diagonal]\label{def:mm-completed-diagonal}
Let $\operatorname{Diag}(S_1,S_2)$ denote the completed
zero-frequency contribution of a pair of weighted sums
$S_1,S_2$, with the square-divisor sum extended to all $a$.
\end{definition}

Write $R_h^{>Y}$ for the sum of the dyadic blocks of $R_h$ whose
scale exceeds $Y$. Summing the block bound over $U,V>Y$ gives
\[
 \operatorname{Diag}(R_f^{>Y},R_g^{>Y})
 \ll XY^{-2\delta}\mathcal L_X=o(X).
\]
By bilinearity, the completed diagonal of all the blocks to which
Poisson summation is applied is
\[
 \operatorname{Diag}(A_f+R_f,A_g+R_g)
 -\operatorname{Diag}(R_f^{>Y},R_g^{>Y}).
\]
The first term is the full diagonal computed above. Thus
estimating the long--long contribution directly on the original
family removes no term of size $X\log X$ from the diagonal.

\paragraph{The two long remainders.}
Estimate $R_fR_g$ with $U,V>Y$ on the original squarefree family.
By Lemma~\ref{lem:mm-signed-sieve} and smooth weight separation,
each block norm in $\ell^2(d)$ is $O(X^{1/2}w_h(U))$. There are
$O(\mathcal L_X)$ blocks between $Y$ and $X$, and the blocks above
$X$ are summable. Thus the sums of the value and derivative norms
are $O(X^{1/2}\mathcal L_X)$ and $O(X^{1/2}\mathcal L_X^2)$.
Cauchy--Schwarz gives $O(X\mathcal L_X^3)$ for this part before
opening the squarefree sieve.

\paragraph{Large square divisors.}
In the other blocks open the squarefree condition. For $a>Z$,
put $d=a^2u$. The Dirichlet indices now satisfy $(n,aM)=1$ and have
character $\bigl(\frac{-u}{n}\bigr)$. The numerator range has size
at most $2X/a^2$. Dropping the restrictions on $u$ inside each
absolute square, Lemma~\ref{lem:mm-signed-sieve} and
Cauchy--Schwarz bound a pair of blocks by
$O(Xa^{-2}\tau(a)^C w_f(U)w_g(V))$. Summing these weight bounds gives $O((\log X)^4)$. The whole large-$a$ contribution is thus
$O_\epsilon(X Z^{-1+\epsilon}(\log X)^4)$.

\paragraph{Small square divisors and non-zero frequencies.}
On integers prime to $P$, expand the odd splitting conditions
as $2^{-\omega(P)}\sum_{Q\mid P}(\frac{-d}{Q})$. For $d=a^2u$ open
$(u,P)=1$ by $\sum_{b\mid (u,P)}\mu(b)$ and write $u=bu'$.
As $(a,M)=1$, we have $u'\equiv7\bar b\pmod8$. With $r_0=mnQ$
the character is $\bigl(\frac{-b}{r_0}\bigr)\bigl(\frac{u'}{r_0}\bigr)$
on $(mn,aM)=1$. Terms with $(b,Q)>1$ vanish. For a smooth weight
$F$ in the $d/X$ variable, Poisson on this class gives
\[
 \sum_{u'\equiv7\bar b\,(8)}\left(\frac{u'}{r_0}\right)F(a^2bu'/X)
 =\frac{X}{8a^2br_0}\sum_{v\in\Z}G^{\rm raw}_{v\bar8}(r_0)
  e(v(7\bar b)\overline{r_0}/8)\widehat F\!\left(\frac{vX}{8a^2br_0}\right)
\]
by the Chinese remainder theorem. For $v\ne0$, conversion to the
normalized sum introduces a phase modulo $4$, and
$G_{v\bar8}(r_0)=\bigl(\frac{8}{r_0}\bigr)G_v(r_0)$. Since $(mn,Q)=1$,
$G_v(mnQ)=G_v(mn)G_v(Q)$. For squarefree $Q$ the second factor is
$\sqrt Q\bigl(\frac vQ\bigr)$. On writing $v=2^{e_2}v_1v_2^2$,
it restricts to $(v_2,Q)=1$ and leaves a bounded factor of $(e_2,v_1)$.
Expansion of the additive phase in $mn\bmod8$ uses only quadratic
characters supported on $M_0$, with coefficients depending on
$v\bmod8$. The fixed factor $\bigl(\frac{-b}{mn}\bigr)$ is
also supported on $M_0$ as a character on odd indices. All these
terms are therefore covered by Lemma~\ref{lem:mm-gauss-engine}.
Indeed, for each fixed $v\bmod8$ the additive phase is
a function on $(\Z/8\Z)^\times$ in the variable $mn$.
All four characters of this group are quadratic.
The other new characters are
$\bigl(\frac{-b}{mn}\bigr)$ and the quadratic phases
from normalizing the Gauss sum. Their conductors are
supported on $2P=M_0$. The factor at $Q$ is a bounded
function of $(e_2,v_1)$ times the restriction
$(v_2,Q)=1$. These are the optional factors
allowed in that lemma. Thus the family of primitive
twists used in the mean square stays fixed throughout
the splitting projection.

Apply that lemma with $W=X/(8a^2bQ)$ after Mellin separation of
the two dyadic weights. Its proof bounds the constant by finitely
many smooth seminorms of the compactly supported weight $F$ and
the two block cutoffs. Thus the rapidly decreasing Mellin weights
can be integrated at cost $w_f(U)w_g(V)$. After restoring the
Poisson prefactor the bound for fixed $a,U,V$ is
$O(\tau(a)^C\sqrt{UV}w_f(U)w_g(V))$. Summing the bounds for the short weights against $\sqrt U$ gives
$O(\sqrt Y)$. The bounds for the full remainder weights give
$O(\mathcal L_X\sqrt X)$, with the factor $\mathcal L_X$
needed only on the derivative side. Restricted to $U\le Y$ they
cost $O(\sqrt Y)$ and $O(\mathcal L_X\sqrt Y)$, respectively.
The bound for the selected non-zero frequencies is therefore
\[
 O_\epsilon\bigl(Z^{1+\epsilon}\mathcal L_X\sqrt{XY}\bigr)=o(X)
\]
for fixed small $\epsilon>0$. These blocks cover the three terms
having a short factor and the part of $R_fR_g$ with at least one
index at most $Y$.

The total error is bounded by
\[
 O\!\left(X+X\mathcal L_X^3
       +XZ^{-1}(\log X)^{11}\right)
 +O_\epsilon\!\left(
       XZ^{-1+\epsilon}(\log X)^4
       +Z^{1+\epsilon}\mathcal L_X\sqrt{XY}\right).
\]
Fix $\epsilon=1/10$. With the chosen $Y$ and $Z$, the last three
terms are respectively
\[
 O\!\left(X(\log X)^{-69}\right),\qquad
 O\!\left(X(\log X)^{-68}\right),\qquad
 O\!\left(X\mathcal L_X(\log X)^{-12}\right).
\]
Since $\mathcal L_X=1+200\log\log X$, these estimates and
\eqref{eq:mm-completed-constant} prove
Theorem~\ref{thm:mm-fixed-split}.

\begin{remark}\label{rem:mixed}
The estimates above show why the mixed problem is accessible.
For distinct forms the diagonal series is regular at the
central point, and the derivative kernel supplies the
logarithm in the main term $CX\log X$, while the two long
remainders cost $X\mathcal L_X^3=o(X\log X)$. For the product
of two central values the expected main term has size $X$,
and the corresponding bound $X\mathcal L_X^2$ for the long
remainders provides no saving against it.
\end{remark}

\appendix
\section{Duality and the successive divided classes}\label{app:cohomology}

\subsection{Poitou--Tate duality in the zero-localization case}
\label{app:duality}
This subsection proves the dimension assertion in
Proposition~\ref{prop:base-groups} (cf.~\cite[Lemma~3.1]{OA1})
by an eigenspace decomposition, and constructs the relaxed
class $h$ used in the obstruction pairing.
The Weil pairing and local invariant define
a symmetric perfect pairing on
$P_w=H^1(K_w,V)$: the sign from interchanging
degree-one cochains cancels the alternating
sign of the Weil pairing.
Its finite line $F_w=H_f^1(K_w,V)$ is
self-orthogonal, so $P_w$ is a hyperbolic
plane.

The reduction in the proof of
Proposition~\ref{prop:base-groups} already shows that
$r=1$, $H_f^1(\Q,V)=\Qp a$ with $\loc_p(a)=0$,
and $H_f^1(\Q,V\otimes\chi_D)=0$.
Here $\chi_D$ is the quadratic character of $K/\Q$.
Take the finite set of places stable under
conjugation, and use its image over $\Q$ in the
notation $G_{\Q,S}$. Restriction and corestriction
identify the conjugation-invariant and anti-invariant
eigenspaces as
\[
H^1(G_{K,S},V)=H^1(G_{\Q,S},V)
\oplus H^1(G_{\Q,S},V\otimes\chi_D),
\]
with the first summand invariant and the second
anti-invariant. Since $p$ splits in $K$, the twist
$\chi_D$ is trivial on $G_{\Qp}$. Identify both $p$-local
spaces over $K$ with $P=H^1(\Qp,V)$, and put
$F_p=H_f^1(\Qp,V)$. A class $x_++x_-$ then localizes to
\[
(\loc_p(x_+)+\loc_p(x_-),\ \loc_p(x_+)-\loc_p(x_-))
\]
in the same plane $P$ at $v$ and $\bar v$.

For either self-dual representation over $\Q$,
the local groups at the other places vanish, and the linear
algebra takes place in $P$. Poitou--Tate duality
first makes the image of each global group in $P$ its own
annihilator, hence an isotropic line. The descriptions of the finite Selmer groups above show that each
image is transverse to $F_p$.
For $V$, a class with finite localization belongs to
$\Qp a$, which is locally zero; the localization kernel is
$\Qp a$, so the relaxed global group has dimension two.
For $V\otimes\chi_D$, the finite Selmer group is zero;
localization is injective and the relaxed global group is
a line. Finally, a hyperbolic plane has exactly two
isotropic lines, and one of them is $F_p$. Both images
are therefore the other isotropic line, which we denote
$F'_p$.

Choose $h_\pm$ in the two global eigenspaces
with $\loc_p(h_+)=\loc_p(h_-)\ne0$, and put
\[
h=\tfrac12(h_++h_-),\qquad
h^c=\tfrac12(h_+-h_-).
\]
Then $h$ is strict at $\bar v$ and non-zero
at $v$. The equality of the two local images
shows that every class strict at $\bar v$ is
in $\Qp a\oplus\Qp h$. Conjugation yields the
other Greenberg Selmer group, proving \eqref{eq:base-two}.
In this normalization
\[
d^-=h^c-h=-h_-
\]
spans $H^1(G_{\Q,S},V\otimes\chi_D)$.
The duality statements are the standard local
and global sequences \cite[Chapter I, \S\S2--4]{Milne}.

\subsection{Explicit cocycles for the first two divided classes}
\label{app:cocycle}
We construct the first divided specialization $z_1$ as a
continuous cocycle, then give the second correction and
its effect on the local moments.
When $y$ is torsion, the augmentation vanishes
with $\Qp$-coefficients, so the constant term
of a representative is a coboundary. Subtracting
the corresponding twisted coboundary removes
that term before division by $t$; its linear
coefficient produces the correction below. There are
three steps: the twisted cocycle identity for the
weighted corestriction, a primitive for its augmentation
with a uniform denominator, and the corrected linear
coefficient.

We use the inhomogeneous differential
$\partial_\rho f(\sigma,\sigma')
 =\rho(\sigma)f(\sigma')-f(\sigma\sigma')+f(\sigma)$.
All the following finite-stage identities are read at
the common working precision.

Choose an integral Kummer cocycle
$c_i:G_{K[q_i]}\to T$ for $y_{q_i}$, and choose
lifts $\widetilde g\in G_K$ for $g\in\mathcal G_{q_i}$.
For $\sigma\in G_K$, with image $\bar\sigma$ in
$\mathcal G_{q_i}$, put
\begin{align*}
h_i(\sigma,g)&=\widetilde{\bar\sigma g}^{-1}
  \sigma\widetilde g\in G_{K[q_i]},\\
\mathfrak b_i(\sigma,g)&=
  \rho(\widetilde{\bar\sigma g})c_i(h_i(\sigma,g)).
\end{align*}
For a coefficient sign $s\in\{\pm1\}$, set
$w_i(g)=1+su_{q_i}(g)t$ modulo $(p^{n_i},t^2)$. In the right-action
convention of Definition~\ref{def:weighted}, the substitution $h=g^{-1}$
turns the weight $(1+t)^{-su_{q_i}(h)}$ of $y_{q_i}^{\,h}$ into
$(1+t)^{su_{q_i}(g)}$ for $gy_{q_i}$ at the working precision, since
$u_{q_i}(g^{-1})\equiv-u_{q_i}(g)\pmod{p^{n_i}}$; thus $s$ is the sign
$\pm$ of Definition~\ref{def:weighted}.
The weighted corestriction is
\[
\mathscr X_{q_i}(\sigma)=\sum_{g\in\mathcal G_{q_i}}
w_i(\bar\sigma g)\mathfrak b_i(\sigma,g).
\]

For the cocycle identity, multiplying the lifts yields
\[
\mathfrak b_i(\sigma\tau,g)=
\mathfrak b_i(\sigma,\bar\tau g)
+\rho(\sigma)\mathfrak b_i(\tau,g).
\]
Reindexing proves the twisted cocycle identity
for $\mathscr X_{q_i}$, with action
$w_i(\bar\sigma)\rho(\sigma)$.

Next write $\mathscr X_{q_i}=c_{0,i}+tc_{1,i}$.
If $y$ is torsion, a fixed power of $p$ kills the
augmentation classes, including the fixed torsion error in the
norm relation \eqref{eq:norm}; this is why the correction below
has a bounded denominator. We can therefore choose
$\mathbf v_i\in p^{-C_{\mathrm{den}}}T$, with one
fixed denominator, such that
$c_{0,i}(\sigma)=\rho(\sigma)\mathbf v_i-\mathbf v_i$.

Finally subtract the twisted
coboundary $w_i(\bar\sigma)\rho(\sigma)\mathbf v_i-\mathbf v_i$.
Its corrected linear coefficient is
\[
d_i(\sigma)=
s\sum_gu_{q_i}(\bar\sigma g)\mathfrak b_i(\sigma,g)
-su_{q_i}(\bar\sigma)\rho(\sigma)\mathbf v_i.
\]
With the untwisted cocycle defect written as
$d_i(\sigma\tau)-d_i(\sigma)-\rho(\sigma)d_i(\tau)$,
it is, up to the working precision error,
\[
s\bigl(u_{q_i}(\bar\sigma)+u_{q_i}(\bar\tau)
-u_{q_i}(\overline{\sigma\tau})\bigr)
\rho(\sigma\tau)\mathbf v_i.
\]
The parenthesis is divisible by $p^{n_i}$, so
$p^{C_{\mathrm{den}}}d_i\bmod p^{n_i}T$ is a
continuous untwisted cocycle. Lemma~\ref{lem:constant}
removes inertia at the auxiliary primes after a fixed
precision loss. Selecting compatible cocycles at each finite level on the fixed group
$G_{K,S}$, as in that lemma, produces a continuous inverse limit
representing $z_1$. Proposition~\ref{prop:heegner} proves its
local conditions and conjugation.

\paragraph{The quadratic coefficient and the local moments.}
At a fixed deeper truncation, write
$\mathscr X_{q_i}=c_{0,i}+tc_{1,i}+t^2c_{2,i}+O(t^3)$ and
$u_{q_i}(\sigma)=u_{q_i}(\bar\sigma)$. With
$\partial_\rho b(\sigma)=\rho(\sigma)b-b$, the twisted
cocycle identity yields
\begin{align*}
\partial_\rho c_{0,i}&=0,\\
\partial_\rho c_{1,i}(\sigma,\tau)
 &=-su_{q_i}(\sigma)\rho(\sigma)c_{0,i}(\tau),\\
\partial_\rho c_{2,i}(\sigma,\tau)
 &=-su_{q_i}(\sigma)\rho(\sigma)c_{1,i}(\tau)
   -\binom{su_{q_i}(\sigma)}2\rho(\sigma)c_{0,i}(\tau).
\end{align*}
All finite-stage identities hold at the working precision; errors from
choosing integer representatives tend uniformly to zero. In particular the
raw coefficients $c_{1,i},c_{2,i}$ need not be global
cocycles.

Put $b_{0,i}=\mathbf v_i$. Subtracting its full twisted
coboundary leaves zero constant coefficient and linear
coefficient
\[
c_{1,i}'(\sigma)=c_{1,i}(\sigma)
 -su_{q_i}(\sigma)\rho(\sigma)b_{0,i}.
\]
Its bounded constant specialization represents $z_1$.
In the zero-localization case $z_1=0$, so in the
admissible quotient one may write
$c_{1,i}'=\partial_\rho b_{1,i}$, up to uniformly vanishing
errors, with a single bound on the denominators of
$b_{1,i}$. Subtract the twisted coboundary of $tb_{1,i}$.
The remaining quadratic term is
\begin{equation}\label{eq:corrected-second}
c_{2,i}'(\sigma)=c_{2,i}(\sigma)
 -\binom{su_{q_i}(\sigma)}2\rho(\sigma)b_{0,i}
 -su_{q_i}(\sigma)\rho(\sigma)b_{1,i}.
\end{equation}
It is an untwisted cocycle in the limit and represents
$z_2$. A fixed global linear left inverse as in
Lemma~\ref{lem:division} bounds the primitives. The
binomial coefficients are integers, so no growing
denominator is introduced by either correction.

For $\sigma\in G_{K_w}$, $w=v,\bar v$, the image in
$\Delta_{q_i}$ is zero and its chosen representative
$u_{q_i}(\sigma)$ is zero. The correction terms in
$c_{1,i}'$ and \eqref{eq:corrected-second} therefore
vanish locally. Subtracting the full twisted coboundary
of $t^r b_{r,i}$ changes its degree-$r$ coefficient by
$\partial_\rho b_{r,i}$ and introduces no higher-degree
local term. Hence the corrected divided classes yield the local Kummer coefficient
classes computed directly from \eqref{eq:local-norm}. This is the point needed before
applying the finite-level Kummer injection in
\eqref{eq:uniform-Kummer-log}.

\section{Integral normalizations}\label{app:integral}

The weight and the tame conductor both vary.
Growth of denominators in either would consume
the precision gained from period vanishing.
This appendix records the dual pairs and the Fock-model
weight, and three uniformity statements: the integral theta
lattice, cancellation of local factors, and a finite set
of generators controlling the Galois matrix entries.

\subsection{The dual pairs and the Fock model}\label{app:dual-pairs}
For a Hermitian space $\mathsf X$ and a
skew-Hermitian space $\mathsf Y$, put
\[
\mathbb W(\mathsf X,\mathsf Y)
=\operatorname{Res}_{L/F}
 (\mathsf X\otimes_L\mathsf Y).
\]
The trace of the product of the two forms is
a non-degenerate alternating $F$-pairing.
The tensor actions of $U(\mathsf X)$ and
$U(\mathsf Y)$ commute and form a unitary
reductive dual pair in its symplectic group.
For the two pairs used in the constant-term
calculation, the tensor maps and block inclusion are
\[
\begin{tikzcd}[column sep=5em,row sep=large]
U(\mathsf A)\times U(B)
  \arrow[r,"\text{tensor action}"]
  \arrow[d,hook,"1\times\text{block inclusion}"'] &
\operatorname{Sp}(\mathbb W(\mathsf A,B))\\
U(\mathsf A)\times U(W)
  \arrow[r,"\text{tensor action}"] &
\operatorname{Sp}(\mathbb W(\mathsf A,W)).
\end{tikzcd}
\]
The two symplectic spaces have $F$-dimensions
$8$ and $16$. The vertical arrow extends an isometry
of $B$ by the identity on $\mathbb H$. On the
symplectic spaces the corresponding restriction is based on
\[
\mathbb W(\mathsf A,W)
=\mathbb W(\mathsf A,B)\oplus
 \mathbb W(\mathsf A,\mathbb H),\qquad
(h,g_B)\longmapsto(h\otimes g_B)\oplus
 (h\otimes1_{\mathbb H}).
\]
The group $U(\mathsf A)$ acts on both summands.
Each horizontal map has
the central kernel $(z,z^{-1})$, with
$z\in U_1(L/F)$; the individual unitary
factors embed. Theta correspondence is formed with
the restriction of the Weil representation
of the metaplectic double cover of the symplectic
group. Fix the trace additive character
and, for these even-dimensional unitary pairs,
the trivial splitting characters
\cite[\S2.3 and (4.4)]{OA1}.

For the index-one coefficient, put
$\mathbb W_j=\mathbb W(Le_2,B_j)$, a symplectic
$F$-space of dimension two. Then
\[
\begin{tikzcd}[column sep=5em,row sep=large]
\mathscr T_0\times U(B_1)\times U(B_2)
  \arrow[r,"\text{tensor actions}"]
  \arrow[d,hook,"\text{block inclusion}"'] &
\operatorname{Sp}(\mathbb W_1)\times
\operatorname{Sp}(\mathbb W_2) \arrow[d,hook]\\
\mathscr T_0\times U(B)
  \arrow[r,"\text{tensor action}"'] &
\operatorname{Sp}(\mathbb W_1\oplus\mathbb W_2).
\end{tikzcd}
\]
On the top row $\mathscr T_0$ acts diagonally in the two
line correspondences.

At a real place the Fock model realizes the
Weil representation by polynomials multiplying
a Gaussian, called the vacuum. The maximal compact
subgroups of both groups act on these polynomials;
their types determine the holomorphic weight of
Proposition~\ref{prop:theta-parameter}.
At each real place the positive coordinates form a
$2\times3$ matrix. The vacuum contributes
the type $\det$ on $U(\mathsf A)$ and the weight
$(1,1,1;-1)$ on $U(W)$. A polynomial of degree $m-1$
in its $2\times2$ minors contributes the
type $\det^{m-1}$ and the weight
$(m-1,m-1,0;0)$. This matches the determinant
twist in \eqref{eq:theta} and leads to $\lambda$.
The same minors and their dual coefficients define the
integral lattice below.

\subsection{The coefficient lattice and the test vectors}
\label{app:lattice}
The local choice in Section~\ref{ss:unitary-groups}
supplies the self-dual lattices for the theta
identities. The scalar
$b_0\in F^\times$ in \eqref{eq:spaces} is totally
positive, a unit at $p$, and satisfies
\[
v_w(b_0\sqrt D\mathfrak d_F)\equiv0\pmod2
\quad\text{at every non-split finite place of }L/F,
\]
where $\mathfrak d_F$ is the different of $F/\Q$
\cite[(4.2)]{OA1}. Since $L/F$ is unramified, the
valuations of $\sqrt D$ and $\mathfrak d_F=(\sqrt{DD'})$ at a
place of $L$ above a prime dividing $D$ are both one, with even
sum. Above a prime dividing $D'$ their sum is one, and such a
place is non-split in $L/F$ exactly when the prime is inert in
$K$. The places at which $b_0$ needs odd valuation are therefore
those above the primes dividing $D'$ that are inert in $K$.
With the fields of
Proposition~\ref{prop:fields} every prime dividing $D'$
splits in $K$, so there are no such places, and these
conditions allow $b_0=1$. The same choice
provides compatible spherical test vectors. These lattices and test vectors are fixed with
the data on $U(\mathsf A)$, before the auxiliary primes are chosen.

Uniformity as $m_i\to+\infty$ requires
an integral coefficient lattice.
Let $\mathcal H$ be the rank-three
positive Hodge differential bundle
on the target PEL variety and set
$d=m-1$. \cite[(4.6)]{OA1} works with
\[
\mathcal P_d(\mathcal H)=
\operatorname{Sym}^d((\textstyle\bigwedge^2\mathcal H)^\vee),
\qquad
\mathcal D_d(\mathcal H)=
\mathcal P_d(\mathcal H)^\vee
=\Gamma^d(\textstyle\bigwedge^2\mathcal H).
\]
The last equality defines the divided-power
module integrally. A monomial and its dual
basis vector pair to one, so coefficient
extraction introduces no factorial as the
degree grows. By contrast, extracting the coefficient of
$x^d$ by differentiating $d$ times multiplies it by $d!$,
whose $p$-adic valuation grows with $d$; dividing by it
would introduce unbounded denominators. Including
the vacuum leads to
$\det(\mathcal H)\otimes\mathcal D_d(\mathcal H)$
and the first power of the opposite differential line,
at each real place.
The cusp-lifting step relies on this same lattice, which is
what makes the coefficient bounds comparable after the
weight change.

The moment estimate is taken in fixed Igusa position frames
\cite[Convention~4.4 and Lemma~4.5]{OA1}. Powers of the fixed
algebraic $p$-units comparing these frames with CM frames are
restored afterwards. If a scale is included in a position
coordinate, the polynomial norm must be taken on the
scaled compact support; an algebraic $p$-unit in a coefficient
extension need not belong to $\Zp^\times$. We apply the scalar moment estimate coefficientwise in the group
basis, then reassemble the expression in the tame group algebra. This preserves
one denominator bound as $q_i$ varies.

The following local calculation produces the two equal
unnormalized eigenvalues $p^2$ of
Proposition~\ref{prop:theta-parameter}. At a split place
the Schr\"odinger variables are $Y\in M_{2,4}$, and
the action is
\[
\omega(h,g)\Phi(Y)=
|\det h|^2|\det g|\,\Phi({}^thYg).
\]
At $p$ the first two columns are supported on
$\GL_2(\Zp)$, with fixed local depth, and the last
two are integral. For $j\in\{2,3\}$ and
$t_j=\operatorname{diag}(1_j,p^{-1}1_{4-j})$,
the upper shifts are indexed by
$M_{j,4-j}(\F_p)$. Rank two of the first two
columns modulo $p$ leaves exactly
$p^{(j-2)(4-j)}$ shifts: a single one for $j=2$, and $p$
of them for $j=3$. The determinant
factor contributes $p^{4-j}$, so
\[
p^{4-j}p^{(j-2)(4-j)}
=p^{(j-1)(4-j)}=p^2.
\]
Thus both operators have eigenvalue $p^2$
before normalization, as in
\cite[Lemma~4.1 and (4.7)--(4.8)]{OA1}.
After the weight shift the normalizing powers of
Section~\ref{sss:hecke-normalization} arise in two
ways: in the Serre--Tate coordinates of
\cite[\S7.4]{OA1}, the trace in the Hecke correspondence
contributes $p^j$, and the pullback of the Hodge
differentials contributes $p^{\lambda'_3+\lambda'_4}$ for
$j=2$ and $p^{\lambda'_4}$ for $j=3$.

At $q_i$ the invertible block formed by the first two columns
has an extra factor
$\eta_{q_i}(\det Y_{[1,2]})$.
Its transformation cancels
$\eta_{q_i}^{-1}(\det h)$ in
the theta integral, in accordance with the
convention of Remark~\ref{rem:raw}. These test vectors
and the ordinary CM moment
calculation give the uniform
bounds of \cite[Lemmas~4.5--4.6]{OA1}.

\subsection{The local factors and all boundary components}
\label{app:local-factors}
The period identities of
Section~\ref{ss:rallis}
identify the global $L$-values;
uniform estimates require their
local normalizations to match.
At a split place write
$\chi=\eta_v^{-1}$ and use one
trace additive character.
\cite[(5.9) and (5.11)]{OA1} compares
the matrix Godement--Jacquet
functional equation with the
Whittaker Mellin functional
equation. Both have the factor
$\gamma(s,\pi_v\otimes\chi,\psi_{\rm add})$
in the same orientation, which depends on the reciprocity
convention of Section~\ref{ss:notation}.
At $p$ the unit Kirillov test vector
has central Mellin integral one.
The gamma factors, including the
weight-dependent Euler and epsilon
factors, cancel in the quotient
of the Rallis and Waldspurger
formulas, although their individual
valuations need not be bounded.
The two local elliptic factors coincide because
$\chi_{D'}$ is trivial at $p$.

At $q=q_i$ an individual Euler factor need not be uniformly invertible
in the varying family, whereas the
cleared group-algebra factor below has non-zero limiting
augmentation. Write $D_q$ for the inverse
of the central Euler factor formed from
$\chi(q)$ by treating $\chi$ as unramified.
If $\Psi_q(a)$ is the fixed additive character
at $a/q$, the cleared toric factor is
\[
\mathfrak H_q=
D_q\sum_{a\in\F_q^\times}\chi(a)\Psi_q(a)
+(1-D_q)\sum_{a\in\F_q^\times}\chi(a).
\]
This is \cite[(5.12)--(5.13)]{OA1}.
At augmentation,
\[
\mathfrak H_q(1)=(q-1)-qD_q(1).
\]
This follows from the value $-1$ of the sum of the
non-trivial additive character over $\F_q^\times$. The
Frobenius condition $\det(\rho(\gamma)-1)\ne0$ makes the
limit of $D_q(1)$ non-zero, after sufficiently close weight
approximation as in Proposition~\ref{prop:boundary}. Since
$q_i\to1$ $p$-adically, the valuation of
$\mathfrak H_{q_i}(1)$ is bounded above.
The inverse estimate of Lemma~\ref{lem:truncation} applies to
these cleared factors, as in Remark~\ref{rem:raw}.

Separately, the growth in the weight is controlled at the
archimedean place: the determinant norms on both sides
have the same factorials and cancel \cite[(5.14)]{OA1}.
The remaining fixed local factors that are inverted are non-zero
at weight zero. Their inverses are therefore bounded on a
sufficiently small weight neighborhood.

Finally, at each cusp we project the upper Schwartz function to binary
data. The resulting operators satisfy the uniform bounds of \cite[\S5.5]{OA1},
using the same cleared Euler
factors on the open strata.
The lower strata introduce norm sums.
After substitution, each coefficient of fixed degree $r$
tends to zero $p$-adically as $n_i$ grows, because
$\sum_{a=0}^{p^{n_i}-1}\binom a r
=\binom{p^{n_i}}{r+1}$; here $r$ is fixed before $n_i$
grows. The tower property identifies the smaller lift,
and these uniform estimates on the projected test vectors control
its value at every boundary representative, not only the
reference binary scalar.

\subsection{Admissible matrix entries and local splitting}
\label{app:matrix}
The corner projectors are chosen in the limit,
whereas the uniform generator bound concerns
finite-stage Galois matrices. We first
bound a representation of the full limiting algebra;
the same bound then applies to the triangular realization
used for extensions.

Let $\rho_i$ be the product of the selected
characteristic-zero Galois representations at stage
$i$, with stable integral lattices, and put
$\mathcal A_i=\T_i[\rho_i]$. The bound of
\cite[Lemma~9.1]{OA1} provides $r_{\rm gen}$ monomials
$b_{i1},\ldots,b_{i,r_{\rm gen}}$ in Galois matrices
generating $\mathcal A_i$ as a $\T_i$-module, with
$r_{\rm gen}$ independent of $i$.
Write $\mathcal A$ for the limiting $\T$-algebra
and $b_j$ for these generators in the limit.

Suppose
$\Phi:\mathcal A\to M_4(R_b)$ is an algebra
homomorphism with scalar map $\lambda$.
The finite list $C_j=\Phi(b_j)$ has one common
denominator. At increasing finite precision,
choose locally constant integral coefficient
functions $a_{ij}(g)$, with values in $\T_i$, with
\[
\rho_i(g)\equiv
\sum_{j=1}^{r_{\rm gen}} a_{ij}(g)b_{ij}
\pmod{p^{s_i}\mathcal A_i},
\]
with $s_i\to\infty$ within the working precision. The
remainder is then $p^{s_i}$ times an element of $\mathcal A_i$
with integral coordinates in the same list of generators, and
its image under the comparison tends to zero before the
passage to the limiting matrix map. Such choices exist by
choosing a section of the surjection
$\T_i^{r_{\rm gen}}\to\mathcal A_i$ on each finite quotient.
Choose approximations $C_{ij}$ to the $C_j$
with the same common denominator. The continuous
matrix functions
\[
R_i(g)=\sum_{j=1}^{r_{\rm gen}}\lambda_i(a_{ij}(g))C_{ij}
\]
are uniformly bounded in $i$ and $g$.

Their limiting values are $\Phi(\rho_*(g))$,
where $\rho_*$ is the limiting Galois
representation. Because $\Phi$ is an algebra homomorphism, the representation
identities hold to increasing precision, uniformly on all tuples.
Indeed, failure of uniformity would select a
sequence of violating tuples and contradict the
identity in the limit. The off-diagonal cocycles
are therefore admissible in the sense of
Definition~\ref{def:admissible}. This is
\cite[Lemma~9.2]{OA1}; it rests on the finite list of full
matrix values $C_j$.

The strict local condition requires a separate argument. The
determinant identities of \cite[Lemma~9.3]{OA1} pass
through the corner products to the triangular algebra
representation. The selected minor has invertible
constant term in $R_b$. Its inverse, and the
finitely many coefficients needed to solve for
the local section, have bounded denominators
for fixed $b$ by Lemma~\ref{lem:truncation}.
This also bounds the local coboundary primitives.
Thus the splitting is realized in the local
admissible complex through the entire truncation.

\section{Correspondence with OA1}\label{app:source-map}

References to OA1 are to the edition of 7 October 2026
identified in the bibliography, and references to
\cite{GQT,La} are to the linked author versions. We first
compare the hypotheses of the quoted lower bound with the
data here, then translate notation, and finally record the
results of OA1 entering each step.

\subsection*{Hypotheses of the lower bound}
We apply the lower bound with the following data. The
first column records the hypotheses used in
\cite[\S\S4--9]{OA1}; the second identifies them here.
{\small
\begin{longtable}{@{}P{0.38\textwidth}P{0.58\textwidth}@{}}
\toprule
Hypothesis in OA1 & Data here\\
\midrule
\endfirsthead
\toprule
Hypothesis in OA1 & Data here\\
\midrule
\endhead
$D,D'$ fixed, $p$ split, $L/F$ unramified at finite
places, and no extra roots of unity or CM base change &
Proposition~\ref{prop:fields}. The stronger splitting
condition at every prime of $D'$ permits oriented
Heegner newvectors for both periods.\\
Fixed algebraic character, coefficient field and local
tests, before choosing the moving primes &
Section~\ref{ss:fixed-character}. The elliptic toric
tests are those of Definition~\ref{def:toric-periods};
the theta tests and their replacements are those of
\cite[Proposition~4.3 and Lemma~6.4]{OA1}.\\
Growing ring-class quotients, characters trivial at
$S$, and the three conditions on the limiting Frobenius &
Proposition~\ref{prop:primes}, with the refinement of
Proposition~\ref{prop:obstruction} in the
zero-localization case.\\
Bounded admissible cochains and coefficients in the
tame character or its inverse &
Definition~\ref{def:admissible}; the comparison with
\cite[Definition~3.3]{OA1} is given below.\\
The period estimate (5.3), bounded higher coefficients,
and the cleared identity (5.2) before substitution &
Proposition~\ref{prop:period-log} supplies the first
two. The last, including the bounds at all cusps, is
quoted in Proposition~\ref{prop:boundary}.\\
The same weights and local tests give small boundary,
bounded nonconstant content, and the local Hecke controls &
\cite[Lemma~6.3 and Proposition~6.5]{OA1}, stated in
Proposition~\ref{prop:theta-output}.\\
Cusp lifting, Hecke descent and strict local splitting
over the retained Artin ring &
\cite[Propositions~7.6, 8.9 and~9.7]{OA1}, stated in
Propositions~\ref{prop:hecke} and~\ref{prop:extension}.\\
Specialization and non-vanishing of the elliptic corner in every field component &
\cite[Lemma~9.5 and Corollary~9.6]{OA1}, recorded in
Proposition~\ref{prop:faithfulness}; together with finite generation this implies the zero Fitting ideal.\\
\bottomrule
\end{longtable}
}

OA1 assumes that $y$ is torsion in its
Proposition~5.1, in order to obtain the estimate (5.3) for
the periods. The cleared identity
of its Lemma~5.2 holds in the full tame group algebra,
including at zeros of the global central values.
Inserting the period estimate into that identity and
the bounds at all cusps in \cite[\S\S5.4--5.6]{OA1} leads to the
boundary estimate. The later choice of degrees in
\cite[Lemma~6.3]{OA1} can meet its precision at each
fixed $i$. Thus the period estimate is all that the
remaining congruence and extension steps require. In
our application $y$ is assumed torsion, and
Proposition~\ref{prop:period-log} proves this estimate
under \eqref{hyp:N}.

The two complexes of bounded cochains agree. An identity of
bounded finite-stage cochains holds on every sequence
of arguments exactly when its defect tends uniformly
to zero: otherwise one could choose a violating tuple
at each index. Consequently the complex of
\cite[Definition~3.3]{OA1} agrees with
Definition~\ref{def:admissible}. After clearing a
denominator $p^C$, reduce the available precision by $C$
to arrange $A_i+C\le n_i-c_b$; it still tends to infinity.
The same observation applies to the local complexes and
their coboundaries.

Over $L$, OA1 takes the full condition above $v$,
zero above $\bar v$, and allows ramification at the
fixed bad places and the moving primes. Its extracted
classes therefore lie in $H_b^\pm$. Restriction identifies
this group with $S_b^\pm$ by
Section~\ref{ss:finite-precision}. Inverting the
coefficient character changes the sign $\pm$.
Complex conjugation also exchanges the strict places,
so the upper bound applies in either orientation.

The periods are taken in the classical CM-sum normalization
of \cite[\S5.2]{OA1}. Lemma~\ref{lem:actual-cm-sum} computes
the finite CM orbit, volume, base-point translation and
character weights for the oriented newvectors; the
remaining scalar is bounded by \eqref{hyp:N}, which rests
on the comparison of CM and Igusa frames and the period
normalization in \cite[\S\S4.4 and~5.2]{OA1}, while
\cite[Lemma~5.2]{OA1} supplies the square identity after
denominators have been cleared. The proof of the lower
bound also rests on the orbit and support assertions of
\cite[Lemmas~6.1--6.3]{OA1}, the passage from averaged
coefficients to single evaluations, the analytic unary
moments and moving-prime factors, and their bounds in the
same coefficient lattice (see Section~\ref{ss:bhty}), and
on the joint Fourier--Jacobi expansion at level $J$ in cusp
lifting (see Section~\ref{sss:cusp-lift}).

\subsection*{Notation concordance}
\begin{center}\small
\begin{tabularx}{\textwidth}{@{}P{0.37\textwidth}L@{}}
\toprule
Here & OA1\\
\midrule
$E$; $\rho(g)$ & $A_0$; $V(g)$\\[2pt]
$\tau_{q_i}$; coefficient sign $\pm$, $s$ (see Appendix~\ref{app:cocycle}) &
$\ell_i$; $\eta\in\{\pm1\}$ in \S3 (distinct from its toric $\eta$).\\[2pt]
$\Sv(K,V)$, $\Svb(K,V)$ &
$H^1_{\mathrm{Gr}}(K,V)$, $H^1_{\overline{\mathrm{Gr}}}(K,V)$\\[2pt]
Zero-localization case & Strict case; OA1's ``strict'' names
this case, whereas here strict names a zero local condition.\\[2pt]
$H_b^\pm$ & $\mathcal H_b$, with the chosen
$\psi^{\pm1}$ coefficient convention.\\[2pt]
Cup-product primitive $\beta$ & $u$ in \S3\\[2pt]
$\mathfrak A_{q_i}(m),\mathfrak B_{q_i}(m)$ &
$A_i(m),B_i(m)$, the cleared factors in (5.2).\\[2pt]
$\mathfrak H_q$ & $H_q$, the cleared toric factor
in (5.13).\\[2pt]
$\chi_1,\chi_2$ & $x=\eps^{-1}$, $y=\eps^{-2}$;
$X_w,Y_{\bar w}$ are the varying local characters.\\[2pt]
Corners $\mathcal M_{rs}$ & $D_{rs}$, with indices
$1,2$ here corresponding to $x,y$ there.\\[2pt]
$\xi_0$; $m-1$ & $d_0$; $k_0$\\[2pt]
$j_1,j_2$ & $d_1,d_2$ in the index-one coefficient\\
\bottomrule
\end{tabularx}
\end{center}

\subsection*{Results and dependencies}
The table records the assertions of OA1 entering each step,
including the separate flag, determinant and splitting
results for the local Selmer condition. Its last column
records the status of each step: P, proved here; P/Q,
proved here from a quoted step or result; Q, quoted from
OA1; A, assembled from several quoted results; Ann., the
announced result (column St.). The status of
Section~\ref{s:over-K} is described at its opening. The
deduction in Theorem~\ref{thm:deduction} also rests on
\eqref{hyp:N}, to pass from logarithms to periods.

OA1 states the automorphic results at the level $b_*$,
which is the level of Theorem~\ref{thm:automorphic}.
Theorem~\ref{thm:length} formulates the implication for
any fixed $b$, conditional on the five named automorphic
and Galois statements, including faithfulness. The
coefficient estimates and
Proposition~\ref{prop:congruence-length} are proved for
general fixed $b$.

{\footnotesize
\begin{longtable}{P{0.25\textwidth}P{0.26\textwidth}P{0.34\textwidth}P{0.06\textwidth}}
\toprule
Here & OA1 & Content used & St.\\
\midrule
\endfirsthead
\toprule Here & OA1 & Content used & St.\\ \midrule
\endhead
Introduction & Theorem 1.1; Corollary 10.1 &
Scope of the announcement; Corollary 10.1 is the Sylvester application. & Ann.\\
Proposition~\ref{prop:fields} &
Lemma 2.3; Proposition 2.4; \S2.3 &
Conventions; twists chosen without Goldfeld's conjecture. & P/Q\\
Proposition~\ref{prop:base-groups};
Appendix~\ref{app:duality} & Lemma 3.1 &
Initial Bloch--Kato and Greenberg Selmer groups. & P\\
Proposition~\ref{prop:primes} & Proposition 3.2 &
Ring-class characters exactly trivial at $S$; good elements; Chebotarev realization for every good $\gamma$. & P\\
Definition~\ref{def:admissible};
Lemmas~\ref{lem:constant}--\ref{lem:division} &
Definition 3.3; Lemma 3.4; (3.3)--(3.4) &
Finite precision, constant coefficients and division by $t$. & P\\
Lemma~\ref{lem:lift-kernel} &
(3.5)--(3.12); Lemma 3.5 &
The obstruction pairing; local invariants at $q_i$. & P\\
Proposition~\ref{prop:obstruction} &
(3.13); Lemmas 3.5--3.6 &
Frobenius refinement. & P\\
Proposition~\ref{prop:upper} & Proposition 3.7 &
Length bound; division by $t$ also identifies the module. & P\\
Proposition~\ref{prop:heegner} &
Proposition 3.9; (3.19); Lemma 3.8 not needed (see Section~\ref{ss:relation}) &
Two global divisions, a third local division, both coboundary corrections and the estimate \eqref{eq:uniform-Kummer-log}; no local degree bound. & P\\
Lemma~\ref{lem:log-discs}; Propositions~\ref{prop:primitive} and~\ref{prop:period-log} &
\S5.2; cf.\ \S5.3 &
Primitive on the canonical section at every reduction
type and uniform vanishing. The torus quotient,
its volume and its character weights are computed in
Lemma~\ref{lem:actual-cm-sum}, using the ordinary CM
comparison of \cite[Section~1.4, Theorem~1.2]{HT}; the remaining scalar is bounded by \eqref{hyp:N}, from OA1, \S\S4.4 and~5.2. & P/Q\\
\eqref{eq:augmentation} & (5.4)--(5.6) &
Augmentation of the unnormalized CM sum, from \eqref{eq:primitive-log}. & P\\
Theorems~\ref{thm:automorphic} and~\ref{thm:length} &
\S\S5--9 &
Lower bound, assembled from the rows for the boundary estimate (see Proposition~\ref{prop:boundary}), the index-one estimate (see Proposition~\ref{prop:theta-output}), the Hecke comparison (see Proposition~\ref{prop:hecke}), the final injection (see Proposition~\ref{prop:extension}) and faithfulness (see Proposition~\ref{prop:faithfulness}). & A\\
Proposition~\ref{prop:congruence-length} & --- &
Base change of the zeroth Fitting ideal and length of
the dual over $k[t]/(t^b)$, for any field $k$ and fixed
$b\ge1$. & P\\
Sections~\ref{ss:unitary-groups}--\ref{ss:theta-representation};
Appendix~\ref{app:dual-pairs} &
\S4.1; Lemmas 4.1--4.2; (4.4)--(4.5), (4.11); Proposition 4.3 &
Groups, tensor embeddings, definite unitary group, holomorphic weight and standard parameter. & Q\\
\eqref{eq:spaces}--\eqref{eq:parameter};
Appendix~\ref{app:lattice} &
\S4.1; Lemmas 4.1--4.2; Proposition 4.3;
(4.4)--(4.11), especially (4.7)--(4.8) &
Theta integral, coefficient lattice, operators and parameters. & P/Q\\
Proposition~\ref{prop:binary-lift};
\eqref{eq:Lfactor} &
\S5.1; (5.7)--(5.8) &
Binary scalar, multiplicity, doubling seesaw and quadratic factorization. & P/Q\\
Propositions~\ref{prop:boundary} and \ref{prop:theta-output} &
Proposition 5.1; Lemmas 4.5--4.6; \S5.1; Lemma 5.2;
(5.2)--(5.3); \S\S5.4--5.6 &
Boundary estimate (the torsion of $y$ enters only through (5.3)), uniform moments, binary scalar, cleared square identity, and cleared identities at all cusps (see Section~\ref{ss:rallis}). & Q\\
Section~\ref{ss:positive};
Proposition~\ref{prop:positive-orbit};
\eqref{eq:unary-product}; Lemma~\ref{lem:unary} &
Lemmas 6.1--6.3; (6.3)--(6.5) &
Index-one orbit, line-pair embeddings, torus averaging, unary periods and compatible weights; quoted (see Section~\ref{ss:bhty}). & P/Q\\
Proposition~\ref{prop:theta-output} &
Lemma 6.4; Proposition 6.5 &
Fixed-place replacements, levels and central operators (\S\S6.4--6.5), and combined theta estimates. & Q\\
Proposition~\ref{prop:hecke} &
\S7.1 and Lemma 7.1; Lemmas 7.2--7.5; Proposition 7.6 &
Canonical level and detection of vertical divisibility; same integral bundle and cusp base change (Lemma 7.3), Hasse shift and Hecke relations over the full ring. & Q\\
Propositions~\ref{prop:hecke} and \ref{prop:extension} &
Lemmas 8.7--8.8; Proposition 8.9 &
Local flags, Hecke conditions on the two-dimensional block, and descent of the operator map. & Q\\
Proposition~\ref{prop:cuspidal-galois} &
\S\S8.1--8.2; Lemmas 8.1--8.2; Proposition 8.3;
Theorem 8.4; Proposition 8.5 &
Weak transfer, sign property, Galois construction for each cuspidal block and local compatibility bounds. & Q\\
Proposition~\ref{prop:local-flag} &
\S8.3; Lemma 8.6; (8.5), (8.7)--(8.9) &
Hodge--Newton contacts and uniform local character comparison. & Q\\
Proposition~\ref{prop:extension};
Appendix~\ref{app:matrix} &
Lemmas 9.1--9.3; Proposition 9.7 &
Admissible matrix entries, extension classes, strict local splitting and the final injection \eqref{eq:automorphic-injection}. & Q\\
Section~\ref{ss:galois} &
Proposition 9.4 &
Cyclotomic quotient, inertia at the auxiliary primes and unit calculation. & P/Q\\
Proposition~\ref{prop:faithfulness};
\eqref{eq:fitting} and its application &
Lemmas 9.1--9.2, 9.5; (9.2); Corollary 9.6; Proposition 9.7 &
Finite generation, specialization to algebraically closed fields and
the argument with finitely many equations in Lemma 9.5;
non-zero corners in every field component, Fitting ideal and length. & P/Q\\
Theorem~\ref{thm:deduction} & \S9.5 &
Final comparison. & P\\
Proposition~\ref{prop:ordinary-cubic} & --- &
Ordinary comparison under the stated control and reciprocity statements; square-root BDP order three, squared order six. Not used in the tame deduction. & P/Q\\
Theorem~\ref{thm:mm-fixed-split} & --- &
Mixed moment with prescribed splitting, including
even levels. Corollary~\ref{cor:mm-nonvanishing} is the
consequence used to choose $K$ without Goldfeld. & P\\
Not used in the deduction & OA1, Appendix A &
Separate measure and change-of-characteristic
arguments for weighted orbital integrals. & ---\\
\bottomrule
\end{longtable}
}

\end{document}